\documentclass[10pt,reqno]{amsart}
\usepackage{a4wide}
\numberwithin{equation}{section}
\usepackage{floatflt}
\usepackage{tikz}
\usepackage{pgfplots}
\usepackage{subfig}
\usepackage{mathrsfs}
\usepackage{amsfonts}
\usepackage{amsmath}
\usepackage{stmaryrd}
\usepackage{amssymb}
\usepackage{cancel}
\usepackage{amsthm}
\usepackage{mathrsfs}
\usepackage{url}
\usepackage{amsfonts}
\usepackage{wrapfig}
\usepackage{amscd}
\usepackage{indentfirst}
\usepackage{enumerate}
\usepackage{amsmath,amsfonts,amssymb,amsthm}
\usepackage{amsmath,amssymb,amsthm,amscd}
\usepackage{graphicx,mathrsfs}
\usepackage{appendix}
\usepackage[T1]{fontenc}
\usepackage[utf8]{inputenc}
\usepackage{wrapfig}
\usepackage[numbers,sort&compress]{natbib}
\usetikzlibrary{calc}
\usepackage{amsmath,graphicx}
\usepackage{xcolor}

\IfFileExists{indentfirst.sty}{\usepackage{indentfirst}}{}

\newif\ifCDLPextras
\CDLPextrastrue
\ifCDLPextras
  \IfFileExists{mathrsfs.sty}{%
    \IfFileExists{ursfs.fd}{\usepackage{mathrsfs}}{}%
  }{}
  \IfFileExists{natbib.sty}{%
    \usepackage[numbers,sort&compress]{natbib}
    \setlength{\bibsep}{0pt}
    
  }{}
  \IfFileExists{hyperref.sty}{%
    \usepackage[colorlinks=true,urlcolor=black,citecolor=blue,linkcolor=blue,
      linktocpage,bookmarksnumbered,bookmarksopen]{hyperref}
  }{}
\fi

\providecommand{\mathscr}[1]{\mathfrak{#1}}
\providecommand{\texorpdfstring}[2]{#1}
\providecommand{\url}[1]{\texttt{#1}}

\numberwithin{equation}{section}
\newtheorem{theoremA}{Theorem}

\newtheorem{theorem}{Theorem}[section]

\newtheorem{proposition}{Proposition}[section]
\newtheorem{lemma}{Lemma}[section]
\newtheorem{remark}{Remark}[section]
\newtheorem{example}{Example}[section]
\newtheorem{corollary}[theorem]{Corollary}
\allowdisplaybreaks[2]
\begin{document}
\raggedbottom

\title[Two-dimensional Neumann problem]
{Non-degeneracy and local uniqueness of positive solutions to a two-dimensional Neumann problem via boundary integral identities}
\author[J. Chen, S. Deng, P. Luo, W. Peng]{Jiaoping Chen, Shengbing Deng, Peng Luo, Wangwang Peng}

\address[Jiaoping Chen]{School of Mathematics and Statistics, Southwest University, Chongqing 400715, China}
\email{cjp123888@email.swu.edu.cn}

\address[Shengbing Deng]{School of Mathematics and Statistics, Southwest University, Chongqing 400715, China}
\email{shbdeng@swu.edu.cn}

\address[Peng Luo]{School of Mathematics and Statistics, and Key Laboratory of Nonlinear Analysis and Applications
(Ministry of Education), 
Central China Normal University, Wuhan 430079, China}
\email{pluo@ccnu.edu.cn}

\address[Wangwang Peng]{School of Mathematics and Statistics, Central China Normal University, Wuhan 430079, China}
\email{wwpeng@mails.ccnu.edu.cn}

\begin{abstract}
We investigate positive solutions of
\[
 \Delta u=u \quad\text{in }\Omega,
 \qquad
 \frac{\partial u}{\partial\nu}=u^p
 \quad\text{on }\partial\Omega,
\]
where $\Omega\subset\mathbb R^2$ is a bounded domain with $C^\infty$ boundary, $\nu$ is the outward unit normal and $p>1$ is sufficiently large. For the general positive solution families with bounded rescaled energy, we first derive precise expansions for the peak heights, concentration scales and rescaled profiles. And when the concentration points form a non-degenerate critical point of the Kirchhoff--Routh function, we prove non-degeneracy and local uniqueness for any fixed number of boundary peaks. The main difficulties come from the boundary geometry and the comparison of multiple peaks at exponentially small scales. We overcome them through exact boundary integral identities and weighted estimates in coordinates adapted to each peak. These estimates track the changes in the peak position and scale, so that we can study the linearization problem and compare the two solutions without first proving that the corresponding peak center is close to the concentration scale.

Besides, we show that every concentration point of least energy solutions is a global maximizer of the boundary Robin function. We also give a sufficient condition for the non-degeneracy and uniqueness of the least energy solution for all sufficiently large \(p\). We verify this condition on eccentric annuli obtained by displacing the inner circle and scaling the resulting domain. The unique least energy solution concentrates at the point on the outer circle closest to the inner circle. Finally, on sufficiently small ellipses, exactly four positive solutions satisfy \(p\|u\|_{H^1(\Omega)}^2<3\pi e\) for all sufficiently large \(p\). All four are non-degenerate, and exactly two are least energy solutions.
\end{abstract}

\keywords{Nonlinear Neumann problem, large exponent, non-degeneracy, local uniqueness, least energy solutions}
% Older amsart releases do not recognize the optional argument [2020].
\subjclass{35B25, 35B40, 35J25}
\renewcommand{\subjclassname}{\textup{2020} Mathematics Subject Classification}
\date{\today}
\maketitle

\tableofcontents

\section{Introduction and main results}
\setcounter{equation}{0}

We consider the nonlinear Neumann problem
\begin{equation}\label{Cmain}
\begin{cases}
\Delta u = u & \text{in } \Omega, \\
u > 0 & \text{in } \Omega,\\
\dfrac{\partial u}{\partial \nu} = u^p & \text{on } \partial\Omega,\\
\end{cases}
\end{equation}
where $\Omega\subset\mathbb R^2$ is a bounded domain with $C^\infty$ boundary, $\nu$ is the outward unit normal and $p>1$ is sufficiently large.

Problems with nonlinear Neumann boundary conditions arise in conformal geometry \cite{chang,cherrier} and corrosion modelling \cite{vogeliusxu,bryan}. In dimension two, problems with bistable boundary reactions, exponential boundary nonlinearities, and singular boundary terms have also been studied, we refer to \cite{dade,davila2006,medvie,deng2017,davila,montenegro} and references therein. For related constructions of concentrating solutions to two-dimensional Neumann problems, see also \cite{dade,deng,deng2014}.

It is well known that problem \eqref{Cmain} has a variational structure associated with the functional
\begin{equation*}
E_p(u)=\frac12\int_{\Omega} \bigl(|\nabla u|^2+u^2\bigr)dx-\frac{1}{p+1}\int_{\partial\Omega}|u|^{p+1}\,d\sigma(x)
\end{equation*}
defined on the Sobolev space $H^1(\Omega).$ In dimension two, the continuous trace map and the compact
boundary Sobolev embedding imply
\[
H^1(\Omega)\xrightarrow{\operatorname{Tr}}
H^{\frac12}(\partial\Omega)
\hookrightarrow L^r(\partial\Omega),
\qquad 1\le r<\infty.
\]
The existence of at least one positive solution of \eqref{Cmain} for every fixed $p>1$ follows from standard variational arguments \cite{takahash}. For the multiplicity results for \( p \) sufficiently large see for instance \cite{cas}, and for results concerning sign-changing solutions see for instance \cite{le}.

Significant progress has been made on the asymptotic behavior of positive solutions of \eqref{Cmain} as \(p\to\infty\). This result provides a basis for investigating other properties of these solutions when \(p\) is sufficiently large. Let \( u_p \) be a family of positive solutions of \eqref{Cmain} with uniformly bounded rescaled energy. Passing to a subsequence if necessary, we may assume that
\begin{equation}\label{221.2}
 p\int_\Omega(|\nabla u_p|^2+u_p^2)\,dx\longrightarrow\beta<\infty
 \qquad\text{as }p\to\infty.
\end{equation}
Takahashi \cite{takahash} proved that the least energy solutions remain uniformly bounded as $p\to+\infty$ and develop a single boundary peak. Moreover, the limit point of the peak position is a tangential critical point of the boundary Robin function \(R\) associated with the Green function $G$ for the Neumann problem
\begin{equation}\label{221.3}
\begin{cases}
\Delta_x G(y,x) = G(y,x) & x\in\Omega, \\[4pt]
\dfrac{\partial G}{\partial \nu_x}(y,x) = \delta_y(x) & x\in\partial\Omega,
\end{cases}
\end{equation}
where $y\in\partial\Omega$ is fixed and $\delta_y$ denotes the Dirac measure at $y$. In addition, the least energy solutions satisfy \eqref{221.2}  with $\beta=2\pi e$. Later, Castro \cite{castro} sharpened the above asymptotic analysis by proving
\[
\|u_p\|_{L^\infty(\partial\Omega)}\rightarrow\sqrt e
\]
and showing that, after a suitable rescaling around the maximum point, the least energy solutions converge in $C_{\mathrm{loc}}^1(\mathbb R^2_+)$ to
\begin{equation}\label{221.7}
U(t_1,t_2) = \log\left( \frac{4}{t_1^2 + (t_2 + 2)^2} \right),
\end{equation}
which is a nontrivial solution of the Liouville-type problem
\begin{equation*}
\begin{cases}
\Delta U = 0 & \text{in } \mathbb{R}^2_+, \\[4pt]
\dfrac{\partial U}{\partial \nu} = e^{U} & \text{on } \partial\mathbb{R}^2_+, \\[6pt]
\displaystyle\int_{\partial\mathbb{R}^2_+} e^{U} = 2\pi.
\end{cases}
\end{equation*}
For general positive solutions satisfying \eqref{221.2}, the analysis must also account for the interaction between several concentration points. Fourti \cite{fourti} proved that all the positive solutions concentrate at \(k \in \mathbb{N} \) distinct points \(x_{\infty,j} (j=1,\ldots,k)\) on $\partial\Omega$ and derived a tangential balance condition weighted by the concentration masses. The exact concentration masses, the limiting $L^\infty$ norm and the energy quantization were determined by De Marchis-Fourti-Ianni \cite{demf}. They proved that all concentration masses are equal to $2\pi\sqrt e$, $\|u_p\|_{L^\infty(\Omega)}\rightarrow\sqrt e$ and
\[
p\int_{\Omega}\left(|\nabla u_p|^2+u_p^2\right)\,dx
\rightarrow 2k\pi e.
\]
Furthermore, after rescaling around each local maximum, the solutions converge to the same half-plane profile $U$ given in \eqref{221.7}. With equal masses, the balance condition of Fourti \cite{fourti} shows that the point \( x_\infty := (x_{\infty,1},\ldots, x_{\infty,k})\) is a tangential critical point of the corresponding Kirchhoff--Routh function (see \eqref{221.6}). These results describe the main asymptotic behavior of concentrating solutions, but do not answer two further questions:
\begin{itemize}
    \item \emph{Does the linearized problem associated with \eqref{Cmain} at $u_p$ have only the trivial solution}? \vspace{0.5em}
    \item \emph{Must two families of positive solution of \eqref{Cmain} concentrating at the same point \(x_{\infty}\) coincide for all sufficiently large $p$}?
\end{itemize}
These are the questions of non-degeneracy and local uniqueness, respectively.

The corresponding questions have been central to the study of the planar Dirichlet Lane--Emden problem
\begin{equation}\label{eq:dlkl}
\begin{cases}
\Delta u + u^{q}=0 & \text{in } \Omega,\\
u>0 & \text{in } \Omega,\\
u=0 & \text{on } \partial\Omega,
\end{cases}
\end{equation}
where  $q>1$ is sufficiently large.
The asymptotic study of least energy solutions was initiated by
Ren and Wei \cite{ren1,ren2}. In particular, Adimurthi and Grossi
\cite{Adimurthi} derived sharp asymptotic estimates  and proved that the maximum values
of least energy solutions converge to $\sqrt e$.
Further asymptotic and qualitative properties were obtained by
El Mehdi and Grossi \cite{Mehd}, including a description of the level
sets and a non-degeneracy result.
The analysis was subsequently extended from least energy solutions
to general positive solutions. Under the bounded rescaled energy
\[
q\int_\Omega |\nabla u_q|^2\,dx\rightarrow c\in\mathbb R,
\qquad q\to+\infty,
\]
De Marchis-Ianni-Pacella \cite{demf1} obtained a detailed description of the asymptotic profile, allowing for multiple
concentration points. Subsequently, De Marchis-Grossi-Ianni-Pacella \cite{demf2} established the $L^{\infty}$-limit
$\sqrt e$ and the quantization of the energy in
multiples of $8\pi e$. Besides the asymptotic behavior of the solutions,
the linearized Lane--Emden problem around concentrating positive
solutions has also been extensively studied.
De Marchis-Grossi-Ianni-Pacella \cite{demf3} investigated the Morse index of one-spike solutions and obtained uniqueness results in smooth
bounded convex domains for sufficiently large \(q\). Later, Grossi-Ianni-Luo-Yan \cite{gro} proved the non-degeneracy of multi-spike
solutions and the local uniqueness of one-spike solutions for general
domains. Their proof is based on precise asymptotic estimates, various local
Pohozaev identities, the properties of Green's function and ODE's theory.
More recently, Ianni-Luo-Yan \cite{Ianni} computed the Morse index and the Leray--Schauder degree of multi-spike solutions by deeply investigating their asymptotic behavior. Combining these two invariants, they proved the local uniqueness result.

However, these two types of problems exhibit fundamental differences in several aspects.
In the Dirichlet problem~\eqref{eq:dlkl}, the nonlinear source term is distributed within the domain, and the limiting profile is a solution of
Liouville equation in $\mathbb R^2$. In contrast, for problem~\eqref{Cmain}, the
nonlinear source term is supported on $\partial\Omega$. The limiting
profile is the function $U$ defined in~\eqref{221.7}, and the
peak centres can move only along the boundary. Since both
$u_p$ and $\partial_\nu u_p$ are non-zero on $\partial\Omega$,
applying local Pohozaev identities near a boundary peak
introduces additional nonlinear boundary terms. Additionally, we must also account for the curvature of the boundary $\partial\Omega$ and the influence of the zeroth-order term $+u$ in the interior equation.
A further difficulty, also present in the Dirichlet problem,
arises when comparing two concentrating solution families. Knowing that the
corresponding peak centres converge to the same point does not allow control over the distance between them relative to the exponentially small concentration scales.  Moreover, if error estimates are separately performed for the two solutions, the resulting estimates after dividing by the norm of the difference between the two solutions may be overly crude.

To overcome these difficulties, we first combine the weighted
estimate in boundary normal coordinates (Lemma~\ref{geom:weighted})
with the boundary Green representation to obtain precise
expansions of the profiles, peak heights and concentration scales.
Then, we take first variations and finite differences of the
exact boundary integral identities obtained in Section~\ref{sec:common-boundary}. The uniform weighted
estimate for the logarithmic integral equation
(Lemma~\ref{lu:inverse-estimate}) allows us to control the
changes in the profiles, while the peak and position identities
provide estimates for the changes in the concentration scales
and peak centres, respectively. A key step is to estimate the first variations and finite
differences of the remainder terms directly in terms of
the corresponding changes in the profiles and peak parameters. Finally,
the first variation estimates allow us to prove non-degeneracy,
while the finite difference estimates give local uniqueness.
Both conclusions hold for all sufficiently large $p$ and any
fixed number of peaks, provided that $x_\infty$ is a
non-degenerate tangential critical point of the
Kirchhoff--Routh function.

We next introduce the reduced function and recall the concentration
theorem from \cite{demf,fourti}. On the boundary, the Green
function in \eqref{221.3} has the decomposition
\begin{equation}\label{221.4}
G(y,x)=S(y,x)+H(y,x),
\end{equation}
where $S(y,x)=\pi^{-1}\log(1/|x-y|)$.
The boundary Robin function is the diagonal value of the regular part
$R(x) := H(x,x)$. For $k\ge1$, set $
\mathcal M_k
:=
\left\{
(a_1,\ldots,a_k)\in(\partial\Omega)^k:
a_i\neq a_j\ \text{for all }i\neq j
\right\}.$
Given
\(
\boldsymbol a=(a_1,\ldots,a_k)\in\mathcal M_k,
\)
we define the Kirchhoff--Routh function by
\begin{equation}\label{221.6}
\Psi_k(\boldsymbol a)
=
\sum_{j=1}^k\Psi_{k,j}(\boldsymbol a),
\quad \text{with }
\Psi_{k,j}(\boldsymbol a)
=
R(a_j)
+
\sum_{\substack{m=1\\m\neq j}}^kG(a_j,a_m).
\end{equation}

We allow general smooth boundaries. At each concentration point, choose
an oriented arclength chart $\gamma_j$, with $\gamma_j(0)=x_{\infty,j}$,
and its inward unit normal $n_j$. The associated boundary normal map is
\[
 \mathcal F_j(s,r)=\gamma_j(s)+r n_j(s).
\]
All local charts are fixed independently of $p$. For the local maximum points and scales introduced in Theorem~\ref{TA1}, write
$x_{p,j}=\gamma_j(c_{p,j})$ and set
$\Phi_{p,j}(z)=\mathcal F_j(c_{p,j}+\varepsilon_{p,j}z_1,
\varepsilon_{p,j}z_2)$.
The flat sets $B_R^+=B_R(0)\cap\{z_2>0\}$ and
$D_R=(-R,R)\times\{0\}$ below are coordinate sets, not physical
half-balls or straight portions of $\partial\Omega$. We denote the
physical arclength interval centered at $q=\gamma_j(c)$ by
$I_r(q)=\{\gamma_j(s):|s-c|<r\}$.

We state the first-order concentration theorem of \cite{demf,fourti} in boundary normal coordinates.

\begin{theoremA}\label{TA1}
Let $u_p$ be a family of solutions to \eqref{Cmain} satisfying \eqref{221.2}. After passing to a subsequence, there are $k\geq1$ distinct points $x_{\infty,j}\in\partial\Omega$, $j=1,\ldots,k$, with the following properties. We keep the notation $p$ for this subsequence and write $\mathcal S=\{x_{\infty,1},\ldots,x_{\infty,k}\}$.
\begin{itemize}
 \item[$(1)$] The asymptotic profile satisfies
\begin{equation}\label{221.8}
\lim_{p \to +\infty} p u_{p} = 2\pi\sqrt{e}\sum_{j=1}^k
 G(x_{\infty,j},x) \quad \text{in } C^1_{\text{loc}}({\overline\Omega} \setminus \mathcal{S}).
\end{equation}
 \item[$(2)$] The energy satisfies
\begin{equation*}
\lim_{p\to+\infty} p \int_{\Omega}\bigl(|\nabla u_p(x)|^2+u_p^2\bigr)\,dx = 2k\pi e.
\end{equation*}
\item[$(3)$] The concentration points $x_{\infty,j}$, $j=1,\ldots,k$,
satisfy
\begin{equation}\label{eq:balance}
    \left.\frac{\partial}{\partial s_j}
 \Psi_k(\gamma_1(s_1),\ldots,\gamma_k(s_k))\right|_{s=(s_1,\cdots,s_k)=0}=0,
 \qquad j=1,\ldots,k.
\end{equation}
\item[$(4)$]
For a sufficiently small fixed $r_*>0$, choose $x_{p,j}\in\partial\Omega\cap B_{2r_*}(x_{\infty,j})$ so that
\begin{equation}\label{221.9}
u_{p}(x_{p,j}) = \max_{\overline\Omega\cap\overline{B_{2r_*}(x_{\infty,j})}} u_{p}(x),
\end{equation}
then it holds
\begin{equation}\label{221.10}
\lim_{p \to +\infty} x_{p,j} = x_{\infty,j}, \qquad \lim_{p \to +\infty} u_{p}(x_{p,j})=\sqrt{e}.
\end{equation}
\item[$(5)$] The rescaled solutions converge to the half-plane profile $U$. More precisely, define
\begin{equation*}
 \varepsilon_{p,j}:= \bigl( p \bigl(u_p(x_{p,j})\bigr)^{p-1} \bigr)^{-1}
\rightarrow0\qquad \mathrm{as}~p\rightarrow+\infty,
\end{equation*}
and set
\begin{equation}\label{221.11}
w_{p,j}(y):=\frac{p}{u_p(x_{p,j})}
 \big(u_p(\Phi_{p,j}(y))-u_p(x_{p,j})\big),
 \qquad y\in B_{r_0/\varepsilon_{p,j}}^+\cup D_{r_0/\varepsilon_{p,j}},
\end{equation}
where $r_0>0$ is fixed sufficiently small, then it holds
\begin{equation}\label{221.12}
\lim_{p\to +\infty} w_{p,j} = U \quad \text{in }
C^2_{\mathrm{loc}}(\mathbb{R}_+^2)
\cap C^1_{\mathrm{loc}}(\overline{\mathbb{R}_+^2}).
\end{equation}
\end{itemize}
\end{theoremA}
\begin{remark}
    Note that the boundary convergence follows from Theorem~1.1(iv) in \cite{demf}, since the change from its smooth flattening chart to the above chart tends, after rescaling and an orthonormal identification, to the identity in $C^2$ on fixed compact sets. Interior elliptic estimates give $C^2_{\mathrm{loc}}$ convergence. These convergence results provide the starting point for the higher-order expansions.
\end{remark}

\begin{remark}
Theorem~\ref{TA1} determines the limiting peak heights and profiles, but only gives $\log\varepsilon_{p,j}=-p/2+o(p)$. This does not ensure uniform comparability of different peak scales or that corresponding scales of two families with the same concentration points have ratio tending to one. Moreover, local profile convergence does not provide the required accuracy for the boundary mass, whose error is multiplied by $\log\varepsilon_{p,j}$ in the peak identities. We therefore derive more precise expansions of the peak heights, concentration scales and profiles as a basis for the subsequent proofs of non-degeneracy and local uniqueness.
\end{remark}

Throughout the paper, limits for a single family are taken along a fixed unbounded set of exponents for which Theorem~\ref{TA1} holds with the stated concentration points. We use the same convention for the estimates below. For two families, the exponents are taken in a common such set.

A critical point of $\Psi_k$ is called non-degenerate if the Hessian of
\[
 (s_1,\ldots,s_k)\longmapsto
 \Psi_k(\gamma_1(s_1),\ldots,\gamma_k(s_k))
\]
is invertible at the corresponding arclength coordinates. Throughout the paper, non-degeneracy of the concentration points is understood in this sense.

Our first result gives the precise asymptotic estimates in the peak heights, scales and profiles.
\begin{theorem}\label{Th222}
Let  $u_p$  be a family of solutions to \eqref{Cmain} satisfying \eqref{221.2}, and let $x_{\infty,j}$, $x_{p,j}$, $\varepsilon_{p,j}$ and $w_{p,j}$ with $j=1,\dots,k$
be defined in Theorem \ref{TA1}. Set $x_p = (x_{p,1},\dots,x_{p,k})$ and $x_\infty = (x_{\infty,1},\dots,x_{\infty,k})$.
 Then, for any fixed small constant $\delta>0$,
\begin{equation}\label{221.14}
u_p(x_{p,j}) = \sqrt{e}\left(
1 - \frac{\log p}{p-1}
+ \frac{1}{p}\bigl(1+2\log 2-\pi\Psi_{k,j}(x_p)\bigr)
\right)
+ O\left(\frac{1}{p^{2-\delta}}\right)\quad \text{for } j=1,\dots,k,
\end{equation}
where $\Psi_{k,j}$ is the function in \eqref{221.6}. Consequently,
\begin{equation}\label{eq222222}
\varepsilon_{p,j} = e^{-\frac{p}{2}} \biggl( e^{\pi \Psi_{k,j}(x_p) - 2\log 2- \frac{1}{2}} + O\!\left(\frac{1}{p^{1-\delta}}\right) \biggr),
\end{equation}
and
\begin{equation}\label{221.16}
\frac{\varepsilon_{p,j}}{\varepsilon_{p,s}} = e^{\pi \bigl(\Psi_{k,j}(x_p) - \Psi_{k,s}(x_p)\bigr)} + O\left(\frac{1}{p^{1-\delta}}\right)\quad \text{for } 1 \leq j,s \leq k.
\end{equation}
The rescaled profiles satisfy
\begin{equation}\label{221.17}
w_{p,j} = U + \frac{W_0}{p} + O\left(\frac{1}{p^2}\right)\quad \text{in } C_{\text{loc}}^2(\mathbb{R}^2_+),
\end{equation}
where $W_0$ is the unique solution of the following equation
\begin{equation}\label{221.18}
\begin{cases}
\Delta W_0 = 0 & \text{in } \mathbb{R}_+^2, \\[2mm]
\displaystyle\frac{ \partial W_0}{\partial\nu} - e^U W_0 = -\frac{1}{2} U^2 e^U & \text{on } \partial\mathbb{R}_+^2,
\end{cases}
\end{equation}
which satisfies $ |W_0 (z) | \leq C ( 1+ |z|)^{\tau} $ for some $ 0< \tau <1 $ and $W_0(0)=\partial_1W_0(0)=0$.
If we replace $x_p$ by $x_\infty$ only in the arguments of the
functions $\Psi_{k,i}$ on the right-hand sides of
\eqref{221.14}, \eqref{eq222222} and \eqref{221.16}, the corresponding remainders are
$o(p^{-1})$, $e^{-p/2}o(1)$ and $o(1)$, respectively.
\end{theorem}
\begin{remark}
The profiles in \eqref{221.17} are expressed in the boundary normal
coordinates of \eqref{221.11}. The rescaled interior equations retain
the curvature terms. The weighted estimate in
Lemma~\ref{geom:weighted}, together with local elliptic estimates
and the uniqueness of the normalized correction problem, shows
that these terms do not affect the first correction $W_0$.
Since the boundary is parametrized by arclength, we have
$d\sigma=ds=\varepsilon_{p,j}\,dt$ after rescaling. Thus, no
additional geometric Jacobian appears in the boundary mass expansion.
\end{remark}
\begin{corollary}\label{co3.1}
Assume the hypotheses of Theorem \ref{Th222}. If  $x_\infty$ is a
non-degenerate critical point of $\Psi_k$  defined in \eqref{221.6}, then
\begin{equation*}
|x_p - x_\infty| = O\left(\frac1p\right).
\end{equation*}
In this case, evaluating the functions $\Psi_{k,i}$ at $x_\infty$
instead of $x_p$ on the right-hand sides of
\eqref{221.14}, \eqref{eq222222} and \eqref{221.16} preserves the original remainder estimates.
\end{corollary}

Based on the above precise asymptotic estimates, we can prove the following two results.

\begin{theorem}\label{Th221}
Let $u_p$ be a family of solutions to \eqref{Cmain} satisfying \eqref{221.2}, and $x_\infty=(x_{\infty,1},\ldots,x_{\infty,k})$ is introduced in Theorem~\ref{TA1}. Suppose that $x_\infty$ is a non-degenerate critical point of the Kirchhoff-Routh function $\Psi_k$ defined in \eqref{221.6}. Then, for all sufficiently large \( p \), the following linearized problem
\begin{equation}\label{Nfeituihua}
\begin{cases}
-\Delta \xi_p+\xi_p=0 & \text{in }\Omega,\\[1mm]
\displaystyle\frac{\partial\xi_p}{\partial\nu}
=p u_p^{p-1}\xi_p & \text{on }\partial\Omega
\end{cases}
\end{equation}
has only the trivial solution in \( H^1(\Omega)\).
\end{theorem}

\begin{theorem}\label{ThLocalUnique}
Let $u_p^{(1)}$ and $u_p^{(2)}$ be two families of solutions
of \eqref{Cmain} satisfying \eqref{221.2}, which concentrate at the same critical point $x_\infty =(x_{\infty,1},\ldots,x_{\infty,k})$ of the Kirchhoff-Routh function $\Psi_k$ defined in \eqref{221.6}. If $x_\infty$ is non-degenerate, then for all sufficiently large \( p \), it holds $u_p^{(1)}\equiv u_p^{(2)}$.
\end{theorem}

We now outline the proofs of Theorem \ref{Th221} and Theorem \ref{ThLocalUnique}. In boundary normal coordinates,
curvature enters the interior equation through variable
coefficients, while the boundary measure in rescaled arclength
coordinates is exactly $d\sigma=\varepsilon_{p,j}\,dt$.
Using the weighted estimate of Lemma~\ref{geom:weighted},
we show that the first correction to $U$ is $W_0/p$ at every
peak, independently of the local curvature. This correction
enters the expansion of the local boundary mass in
Proposition~\ref{prop223.10}. Substituting this expansion into
the Green representation at each peak gives the asymptotics
of the peak heights and scales in~\eqref{eq:sc-peak-expansions}.

To locate the peaks and control their displacements, we use
the decomposition of the boundary Green function in
Lemma~\ref{geom:green}. In arclength coordinates, we have
\[
 G(\gamma_j(s),\gamma_j(t))
 =\frac{1}{\pi}K_0(|s-t|)+\mathscr H_j(s,t),
 \qquad \mathscr H_j\in C^{2,\beta},\quad 0<\beta<1,
\]
where $K_0$ is the order-zero modified Bessel function of the
second kind. Since $(\partial_s+\partial_t)K_0(|s-t|)=0$ for
$s\ne t$, symmetrization cancels the entire Bessel term in the
tangential self interaction integral. At leading order in the balance
equations~\eqref{223.75}, the regular part gives the tangential
derivative of the Robin function, while interactions between
distinct peaks give the tangential derivatives of the Green
function. To track changes in the peak positions, we retain
the remainder explicitly when applying the same symmetrization
in Section~\ref{sec:common-boundary}. The resulting exact position
identity~\eqref{common:position-identity} plays a role analogous
to that of the local Pohozaev identities associated with
translations in the Dirichlet problem~\cite{gro}.

When $D_\tau^2\Psi_k(x_\infty)$ is invertible, the balance equation \eqref{eq:balance} implies the location estimate
$|x_p-x_\infty|=O(p^{-1})$ of Corollary~\ref{co3.1}. For two families
concentrating at the
same boundary points, this estimate does not control the
distance between corresponding peak centres on the exponentially
small scales $\varepsilon_{p,j}^{(\ell)}\sim e^{-p/2}$. We therefore rescale
each solution about its own peak centres using the corresponding
scales. For each solution, we subtract the Green representation
at the peak from that at a nearby boundary point, as
in~\eqref{common:centered-identity}. The scale cancels from
the logarithmic part of the Bessel term because
\[
 -\frac{1}{\pi}\log\bigl(\varepsilon_{p,j}^{(\ell)}|s-t|\bigr)
 +\frac{1}{\pi}\log\bigl(\varepsilon_{p,j}^{(\ell)}|t|\bigr)
 =\frac{1}{\pi}\log\frac{|t|}{|s-t|},
 \qquad \ell=1,2.
\]
The common logarithmic kernel allows us to compare the profiles
at the same rescaled tangential coordinate. By normalization at
the maxima, the profile difference and its tangential derivative
vanish at the origin. These conditions eliminate the dilation and tangential
translation modes, so the uniform weighted estimate of
Lemma~\ref{lu:inverse-estimate} applies on the full expanding
intervals.

Let $d_p$ and $\ell_p$ measure the differences in peak centres
and logarithmic scales, respectively, and set $D_p=d_p+\ell_p$.
If we estimated the remainders separately, we would lose the
factor $D_p$ needed for local uniqueness. Therefore, we estimate
their finite differences directly in the peak and position
identities~\eqref{common:peak-identity} and~\eqref{common:position-identity}.
For the self interaction term, we use the $C^{1,\beta}$
regularity of $(\partial_s+\partial_t)\mathscr H_j$.
Combining the profile estimate~\eqref{lu:profile-final}
with~\eqref{lu:peak-remainder-difference}
and~\eqref{lu:position-remainder-difference}, we find that both
remainder differences are bounded by $o(1)D_p$. Thus, we obtain
\eqref{lu:scale-comparison-final} and~\eqref{lu:centre-comparison-final},
namely
\[
 \ell_p\leq Cd_p+o(1)D_p,\qquad
 d_p\leq \frac{C}{p}\ell_p+o(1)D_p.
\]
The second estimate relies on the invertibility of
$D_\tau^2\Psi_k(x_\infty)$. Owing to the factor $p^{-1}$,
the two inequalities together give $D_p\leq o(1)D_p$, and hence
$D_p=0$ for sufficiently large $p$. Local uniqueness then follows
from the profile and exterior estimates.

We further observe that non-degeneracy can be proved by
taking the first variations of the same boundary integral
identities used in the proof of local uniqueness. To this end,
we consider the perturbation $u_{p,\theta}=u_p+\theta\xi_p$,
where $\xi_p$ solves the linearized problem~\eqref{Nfeituihua}.
Since $u_{p,\theta}$ still satisfies the interior equation,
the identities remain exact provided that we retain the
boundary residual
$\mathcal Q_{p,\theta}=\partial_\nu u_{p,\theta}-u_{p,\theta}^p$.
For each fixed $p$, we have
\[
 \mathcal Q_{p,0}=0,\qquad
 \left.\partial_\theta\mathcal Q_{p,\theta}\right|_{\theta=0}=0.
\]
Thus, the boundary residual makes no contribution to the first
variations. By a similar argument, we obtain the first variation
estimates~\eqref{nd:profile}, \eqref{nd:scale}
and~\eqref{nd:center}. Combining these with the exterior
estimate~\eqref{nd:exterior}, we conclude that $\xi_p\equiv0$.

Both proofs rely on the refined decomposition of the
boundary Green function and the characterization of
the kernel of the limiting linearized problem.
The former allows us to derive integral identities that
reflect the geometry of the domain and the interactions
between peaks, while the latter is essential for establishing
uniform weighted estimates for the rescaled profiles
and their variations.
Within this framework, we prove non-degeneracy by estimating
the first variations of the remainder terms and local
uniqueness by estimating their finite differences.
This approach may also apply to other boundary concentration
problems with similar Green kernels, particularly those
involving more general elliptic operators or nonlinear
boundary conditions with variable coefficients.

In Theorem \ref{Th221} and Theorem \ref{ThLocalUnique}, the concentration
points $x_{\infty,1},\ldots,x_{\infty,k}$ form a non-degenerate
critical point $x_\infty=(x_{\infty,1},\ldots,x_{\infty,k})$
of $\Psi_k$. In the fixed arclength coordinates, this means that
\[
  \nabla_\tau\Psi_k(x_\infty)=0,\qquad
  \det D_\tau^2\Psi_k(x_\infty)\ne0.
\]
The first condition follows from Theorem~\ref{TA1} for every
concentrating family. The second allows us to control variations
in the peak positions through the tangential balance equations.

Rotational symmetry provides a simple example of how the
second condition can fail. Indeed, for a disk or a concentric
annulus, the Green function satisfies $G(Qy,Qx)=G(y,x)$
for every rotation $Q$ about the centre of the domain.
It follows that the Robin function $R$ is constant on each
boundary component. More generally, if $(a_1,\ldots,a_k)$
is a critical point of $\Psi_k$, then
$(Q_\theta a_1,\ldots,Q_\theta a_k)$ is also a critical
point for every $\theta$, where $Q_\theta$ denotes the
rotation through an angle $\theta$ about the centre.
Differentiating the critical point equation along this
curve at $\theta=0$, we obtain a nonzero vector in the
kernel of $D_\tau^2\Psi_k(a_1,\ldots,a_k)$.

We next present two families of planar domains for which
the required non-degeneracy can be verified explicitly.
The proofs are given in Appendix~\ref{AAA}.
Set $e(\theta)=(\cos\theta,\sin\theta)$ and $e_1=(1,0)$.
Recall that $\Psi_1=R$ in the single-peak case.
In the first example, we break the rotational symmetry
of a concentric annulus by translating the inner circle
while keeping both radii fixed. We then rescale the
resulting eccentric annulus.

\begin{example}\label{intro:example-domain1}
Let \(a=1/\sqrt3\). For \(0<s<1-a\) and \(h>0\), set
\[
 D_s=B_1(0)\setminus\overline{B_a(-s e_1)},\qquad
 \Omega_{h,s}=hD_s .
\]
For every sufficiently small \(s>0\) and every sufficiently small
\(h>0\) depending on \(s\), the point
\[
 a_{h,s}=-h e_1=(-h,0)
\]
on the outer circle closest to the inner circle is the unique
global maximizer of \(R_{\Omega_{h,s}}\) on \(\partial\Omega_{h,s}\).
Moreover, \(D_\tau^2R_{\Omega_{h,s}}(a_{h,s})<0\).
\end{example}

For \(k\ge2\), the interaction terms in~\eqref{221.6} also
contribute to the Hessian. We perturb the radius of a disk by
a single Fourier mode of order \(k\). Let \(a_1,\ldots,a_k\) be
the boundary points of minimum radius. Reflection symmetry gives
\(\nabla_\tau\Psi_k(a_1,\ldots,a_k)=0\). To prove positive
definiteness of the Hessian, we compute the leading change in
\(\Psi_k\) when all \(k\) angles vary by the same amount.

\begin{example}\label{intro:example-domain}
Fix an integer \(k\ge2\). For \(0<\varepsilon<1\) and \(h>0\), let
\[
 \begin{aligned}
 D_{\varepsilon,k}
  &=\big\{r e(\theta):0\le r<1+\varepsilon\cos(k\theta),\
                         0\le\theta<2\pi\big\},\\
 X_\varepsilon(\theta)&=(1+\varepsilon\cos(k\theta))e(\theta),
 \qquad \Omega_{h,\varepsilon,k}=hD_{\varepsilon,k}.
 \end{aligned}
\]
The curve \(hX_\varepsilon\) parametrizes the smooth boundary of
\(\Omega_{h,\varepsilon,k}\). Set
\[
 \vartheta_{k,j}=\frac{(2j-1)\pi}{k},\qquad
 a_j=hX_\varepsilon(\vartheta_{k,j})
     =h(1-\varepsilon)e(\vartheta_{k,j}),\qquad 1\le j\le k .
\]
For every sufficiently
small \(\varepsilon>0\) and then every sufficiently small \(h>0\)
depending on \(k,\varepsilon\), the tangential gradient and Hessian satisfy
\[
 \nabla_\tau\Psi_{k,\Omega_{h,\varepsilon,k}}(a_1,\ldots,a_k)=0
\]
and
\[
 \lambda_{\min}\!\left(
 D_\tau^2\Psi_{k,\Omega_{h,\varepsilon,k}}(a_1,\ldots,a_k)\right)
 =\frac1{h^2}\left[\frac{k^2(k-1)}{\pi}\varepsilon
       +O_k(\varepsilon^2)+O_{k,\varepsilon}(h^2)\right]>0 .
\]
\end{example}

We next turn our attention to least energy solutions
and give a more precise characterization of their
concentration points.
Takahashi~\cite{takahash} proved that least energy
solutions of~\eqref{Cmain} develop a single boundary
peak as $p\to\infty$ and that every concentration
point is a tangential critical point of the boundary
Robin function $R$.

We further show that every concentration point of
least energy solutions is a global maximizer of $R$
on $\partial\Omega$. To this end, we use the dual
variational characterization of least energy solutions.
We transfer the density $u_p^p$ from a short arc
centred at the concentration point to an arc of the
same length centred at an arbitrary boundary point.
In the comparison of the two Green integrals, the
singular terms cancel in arclength coordinates.
Passing to the limit then gives a comparison of the
values of $R$ at the two points. If the global
maximizer is unique, all least energy solutions
concentrate at the same point. If this point is
also non-degenerate, Theorem ~\ref{Th221}
and Theorem  ~\ref{ThLocalUnique} show the non-degeneracy
and uniqueness of the least energy solution for
all sufficiently large $p$.

\begin{theorem}\label{ThLeastEnergy}
Let $\Omega\subset\mathbb R^2$ be a bounded domain with $C^\infty$ boundary.
Let $u_p$ be a family of least energy solutions of \eqref{Cmain},
and let $x_{p,1}\in\partial\Omega$ be a maximum point of $u_p$.
Every sequence $p_n\to\infty$ admits a subsequence, still denoted by
$p_n$, along which
\[
 x_{p_n,1}\to x_{\infty,1}\in\partial\Omega,\qquad
 R(x_{\infty,1})=\max_{x\in\partial\Omega}R(x).
\]
If $R$ attains its global maximum at a unique point $a\in\partial\Omega$
and $D_\tau^2R(a)<0$, then for all sufficiently large $p$, the
least energy solution $u_p$ is unique and non-degenerate. In particular, uniqueness and non-degeneracy hold if $R$ is a Morse
function with pairwise distinct critical values.
\end{theorem}

Consider the classical singularly perturbed Neumann problem
\[
 -\varepsilon^2\Delta v+v=v^q,\quad v>0\quad\text{in }\Omega,
 \qquad \partial_\nu v=0\quad\text{on }\partial \Omega,
\]
where $\Omega\subset\mathbb R^N$ $(N\geq2)$ is a smooth bounded
domain and $q>1$ is fixed, with $q<(N+2)/(N-2)$ if $N\geq3$.
Ni and Takagi~\cite{NiTakagi1991,NiTakagi1993} proved that least energy solutions concentrate at
global maximizers of the mean curvature of $\partial \Omega$
as $\varepsilon\to0$. For problem~\eqref{Cmain},
Theorem~\ref{ThLeastEnergy} shows that the boundary Robin
function $R$ plays an analogous role in determining the concentration
points of least energy solutions as $p\to\infty$.

A natural question is whether the uniqueness of the global
maximizer of \(R\) can be characterized in terms of the boundary
curvature. In Example~\ref{intro:example-domain1}, varying \(s\)
at fixed \(h\) leaves the curvatures of both boundary components
unchanged. For \(s=0\), rotational symmetry makes \(R\) constant
on each circle, so every global maximizer is degenerate.
For small \(s>0\) and then sufficiently small \(h>0\), the minimum
of \(R_{\Omega_{h,s}}\) on the outer circle exceeds its maximum on
the inner circle. Moreover, by~\eqref{annulus:circle-expansion},
\[
 R_{\Omega_{h,s}}(h e(\theta))
 =\frac{1}{h^2|D_s|}+\frac{\log h}{\pi}+R_{N,D_0}(e_1)-\frac{6s}{\pi}\cos\theta
       +O_{C^2}(s^2)+O_{C^2,s}(h^2).
\]
The leading angular term has a unique non-degenerate maximum
at \(\theta=\pi\) modulo \(2\pi\). The $C^2$ estimates show that $R$ has a unique non-degenerate
maximum near $\theta=\pi$. By symmetry about the $x_1$-axis,
it occurs at $(-h,0)$. Thus, shifting the inner circle makes
the maximizer unique without changing the curvature of
either circle.

Based on the above analysis, we can obtain the following corollary by applying Theorem~\ref{ThLeastEnergy}.

\begin{corollary}\label{cor:annulus-uniqueness}
Let \(\Omega_{h,s}\) be the eccentric annulus in
Example~\ref{intro:example-domain1}. Fix \(s>0\) sufficiently
small and then \(h>0\) sufficiently small depending on \(s\).
There exists \(p_0(h,s)>1\) such that, for every \(p\ge p_0(h,s)\),
problem~\eqref{Cmain} on \(\Omega_{h,s}\) admits a unique least
energy solution \(u_p\), which is non-degenerate. Moreover, every choice of
maximum points \(x_p\) of \(u_p\) satisfies
\[
 x_p\longrightarrow a_{h,s}=(-h,0)\qquad\text{as }p\to+\infty .
\]
\end{corollary}

We next determine the number of single-peak solutions on
a small ellipse. As shown in Appendix~\ref{AAA}, the boundary
Robin function has exactly four critical points, all
non-degenerate. It attains its maximum at the endpoints of
the major axis and its minimum at those of the minor axis.

Since $2\pi e<3\pi e<4\pi e$, Theorem~\ref{TA1} implies that
any family satisfying~\eqref{least:window} develops, up to a
subsequence, a single peak at one of these four points.
Minimizing the trace quotient separately over functions even
in $x_2$ and those even in $x_1$ gives one solution for each
axis. The other two follow by central symmetry.
For large $p$, local uniqueness rules out a fifth solution,
while the energy expansion identifies the two least energy
solutions.

\begin{theorem}\label{ThFourSolutions}
Let
\[
 E=\left\{x=(x_1,x_2)\in\mathbb R^2:
       \frac{x_1^2}{11^2}+\frac{x_2^2}{9^2}<1\right\},\qquad
 \Omega_h=hE,\qquad P_h=(11h,0),\quad Q_h=(0,9h).
\]
For every sufficiently small \(h>0\), there exists \(p_0(h)>1\)
such that, for every \(p\ge p_0(h)\), exactly four positive
solutions of~\eqref{Cmain} on \(\Omega_h\) satisfy
\begin{equation}\label{least:window}
 p\int_{\Omega_h} (|\nabla u|^2+u^2)\,dx<3\pi e .
\end{equation}
All four solutions are non-degenerate, and exactly two of them
are least energy solutions. As \(p\to\infty\), the peaks of the
two least energy solutions converge to \(P_h\) and \(-P_h\),
respectively. The peaks of the other two solutions converge to
\(Q_h\) and \(-Q_h\), respectively. Central inversion
\(x\mapsto-x\) interchanges the two solutions in each pair.
\end{theorem}

\begin{remark}
Fix $h$ as in Theorem~\ref{ThFourSolutions}.
By the energy quantization in Theorem~\ref{TA1},
replacing $3\pi e$ in~\eqref{least:window} by any fixed
$\Lambda\in(2\pi e,4\pi e)$ gives the same four positive
solutions for all $p\geq p_0(h,\Lambda)$.
\end{remark}

We conclude this section with the following remark. The arguments used to prove Theorem \ref{Th221} and Theorem \ref{ThLocalUnique} also provide quantitative estimates for both finite differences and first variations.

\begin{remark}
In addition to the boundary residual in Section~\ref{sec:common-boundary},
we may allow a nonzero interior residual. For a smooth positive function $v$,
define
\[
 \mathcal P_p(v):=(-\Delta+1)v \quad\text{in }\Omega,\qquad
 \mathcal Q_p(v):=\partial_\nu v-v^p \quad\text{on }\partial\Omega.
\]
To extend \eqref{common:residual-representation} to this case, replace the
boundary residual potential by the total residual potential
\[
 W_p(v):=\mathcal N\mathcal P_p(v)
 +\int_{\partial\Omega}G(y,\cdot)\mathcal Q_p(v)(y)\,d\sigma_y,
\]
where $\mathcal N$ is the inverse of $-\Delta+1$ with homogeneous Neumann
data. For $h\in C^1([-L_{p,j},L_{p,j}])$, define
\[
 \|h\|_{*,p,j}:=
 \sup_{|s|\le L_{p,j}}\frac{|h(s)|}{(1+|s|)^{1/4}}
 +\|h\|_{C^1([-1,1])}.
\]
By the arguments of Sections~\ref{sec:common-boundary}--\ref{five}, we can obtain that the
following estimates for $q>2$, $0<\beta<1$ and all sufficiently large $p$.

\smallskip
\noindent\textup{(i) First variations.}
Let $u_p$ be as in Theorem~\ref{Th221} and $\xi_p\in C^\infty(\overline\Omega)$.
Along $u_p+\theta\xi_p$, the linearized residuals and their total potential at $\theta=0$ are
\[
\begin{gathered}
 \widehat{\mathcal P}_p=(-\Delta+1)\xi_p,\qquad
 \widehat{\mathcal Q}_p=\partial_\nu\xi_p-pu_p^{p-1}\xi_p,\\
 \widehat W_p:=\left.\partial_\theta W_p(u_p+\theta\xi_p)\right|_{\theta=0}
 =\mathcal N\widehat{\mathcal P}_p
 +\int_{\partial\Omega}G(y,\cdot)\widehat{\mathcal Q}_p(y)\,d\sigma_y.
\end{gathered}
\]
With the peak data of $u_p$ in Subsection~\ref{nd:parameters-section}, define
\[
\begin{aligned}
 \widehat H_{p,j}(s)
 &:=\frac{p}{m_{p,j}}\big[\widehat W_p(y_{p,j,0}(s))-\widehat W_p(x_{p,j})\big],
 \qquad
 \widehat K_{p,j}:=\frac{p}{m_{p,j}}\widehat W_p(x_{p,j}),\\
 \widehat{\mathcal T}_{p,j}
 &:=\frac{2p}{b_{p,j,0}}\int_{-L_{p,j}}^{L_{p,j}}
 D_{\tau_j}\widehat W_p(y_{p,j,0}(t))\,d\mu_{p,j,0}(t).
\end{aligned}
\]
Define the weighted total residual by
\[
 \widehat{\mathfrak R}_p
 :=p\sup_{x\in\partial\Omega\setminus\bigcup_{j=1}^k I_{\rho/2}(x_{p,j})}
 |\widehat W_p(x)|
 +p\max_{1\le j\le k}\|\widehat H_{p,j}\|_{*,p,j}
 +\sum_{j=1}^k\big(|\widehat K_{p,j}|+|\widehat{\mathcal T}_{p,j}|\big).
\]
Then, \(\widehat{\mathfrak R}_p\) controls the quantities
$\widehat D_p$, $\widehat S_p$ and $\widehat A_p$ defined in
\eqref{defDSA1} and \eqref{defDSA}. More precisely,
\[
 \widehat D_p+p\widehat S_p+p\widehat A_p
 \le C\widehat{\mathfrak R}_p\le Cp\|\widehat W_p\|_{C^1(\partial\Omega)}
 \le C_{q,\beta}p\big(\|\widehat{\mathcal P}_p\|_{L^q(\Omega)}
 +\|\widehat{\mathcal Q}_p\|_{C^{0,\beta}(\partial\Omega)}\big).
\]

\smallskip
\noindent\textup{(ii) Finite differences.}
Let $v_p^{(1)}$ and $v_p^{(2)}$ be two families of smooth positive
functions concentrating at the same non-degenerate critical point
$x_\infty$ of $\Psi_k$.
Assume that $\varepsilon_{p,j}^{(\ell)}\sim e^{-p/2}$ and that
the profiles satisfy the normalization condition \eqref{lu:normalization},
converge locally in $C^1$ to $U(\cdot,0)$, and satisfy the logarithmic
decay estimate on the full intervals specified in
Subsection~\ref{common:parameters-section}.
Assume further that $v_p^{(\ell)}\leq C_0/p$ on $\partial\Omega$
outside the arcs of radius $\rho/4$ about the respective peaks. For $\ell=1,2$, define
\[
\begin{aligned}
 H_{p,j}(v_p^{(\ell)},s)
 &:=\frac{p}{m_{p,j}^{(\ell)}}\Big[
 W_p(v_p^{(\ell)})\big(y_{p,j}^{(\ell)}(s)\big)
 -W_p(v_p^{(\ell)})\big(x_{p,j}^{(\ell)}\big)\Big],\\
 K_{p,j}(v_p^{(\ell)})
 &:=\frac{p}{m_{p,j}^{(\ell)}}W_p(v_p^{(\ell)})\big(x_{p,j}^{(\ell)}\big),\\
 \mathcal T_{p,j}(v_p^{(\ell)})
 &:=\frac{2p}{b_{p,j}^{(\ell)}}\int_{-L_{p,j}}^{L_{p,j}}
 D_{\tau_j}\big[W_p(v_p^{(\ell)})\big]\big(y_{p,j}^{(\ell)}(t)\big)
 \,d\mu_{p,j}^{(\ell)}(t).
\end{aligned}
\]
Define the weighted total residual by
\[
\begin{aligned}
 \mathfrak R_p:={}&p\sup_{x\in\partial\Omega\setminus\bigcup_{j=1}^k
 I_{\rho/2}(x_{p,j}^{(1)})}
 \big|W_p(v_p^{(1)})(x)-W_p(v_p^{(2)})(T_p x)\big|\\
 &+p\max_{1\le j\le k}
 \big\|H_{p,j}(v_p^{(1)},\cdot)-H_{p,j}(v_p^{(2)},\cdot)\big\|_{*,p,j}\\
 &+\sum_{j=1}^k\big|K_{p,j}(v_p^{(1)})-K_{p,j}(v_p^{(2)})\big|
 +\sum_{j=1}^k\big|\mathcal T_{p,j}(v_p^{(1)})-\mathcal T_{p,j}(v_p^{(2)})\big|.
\end{aligned}
\]
Then, \(\mathfrak R_p\) controls the differences $D_p,S_p,A_p$ defined in
\eqref{lu:parameters}, \eqref{lu:density-def} and \eqref{lu:exterior-def},
respectively. If $D_p\le d_*$ for a sufficiently small fixed $d_*>0$, it holds
\[
\begin{aligned}
 D_p+pS_p+pA_p
 &\le C\mathfrak R_p\le Cp\sum_{\ell=1}^2\|W_p(v_p^{(\ell)})\|_{C^1(\partial\Omega)}\\
 &\le C_{q,\beta}p\sum_{\ell=1}^2\big(
 \|\mathcal P_p(v_p^{(\ell)})\|_{L^q(\Omega)}
 +\|\mathcal Q_p(v_p^{(\ell)})\|_{C^{0,\beta}(\partial\Omega)}\big).
\end{aligned}
\]
In both estimates the constants are independent of $p$ and the residual sizes.
Taking $\widehat{\mathcal P}_p=\widehat{\mathcal Q}_p=0$ in \textup{(i)}
gives non-degeneracy (Theorem~\ref{Th221}), while taking
$\mathcal P_p(v_p^{(\ell)})=\mathcal Q_p(v_p^{(\ell)})=0$ for $\ell=1,2$
in \textup{(ii)} gives local uniqueness (Theorem~\ref{ThLocalUnique}).
\end{remark}

This paper is organized as follows. Section~\ref{two} establishes the classification of the limiting linearized
problem, the first correction $W_0$, and the geometric and weighted
estimates. Section~\ref{three} proves the precise
asymptotic expansions. Section~\ref{sec:common-boundary} develops the boundary identities and the estimates for
their finite differences and first variations. Sections~\ref{four} and~\ref{five}
apply this framework to prove non-degeneracy and local uniqueness,
respectively. Section~\ref{least:section} derives the energy expansion and proves Theorem~\ref{ThLeastEnergy}, Corollary~\ref{cor:annulus-uniqueness}, and Theorem~\ref{ThFourSolutions}. Appendix~\ref{AAA} gives the Green and Robin function calculations for the eccentric annulus in Example~\ref{intro:example-domain1}, the radial perturbation in Example~\ref{intro:example-domain} and the ellipse in Theorem~\ref{ThFourSolutions}.

\vskip 0.3cm

\noindent\textbf{Notation.}
We denote by $\nu$ and $\nu_0=-e_2$ the outward unit normals
on $\partial\Omega$ and $D_R$, respectively.
In each fixed arclength chart $\gamma_j$, the unit tangent
and inward unit normal at $\gamma_j(s)$ are
\[
\tau_j(\gamma_j(s))=\gamma_j'(s),
\qquad
n_j(s)=-\nu(\gamma_j(s)).
\]
For $G(y,x)$, we use $\partial_{\tau_y}$
and $D_{\tau_x}$ for tangential differentiation in the first
and second variables, respectively. Thus,
\[
\partial_{\tau_m}G(\gamma_m(t),x)=\partial_tG(\gamma_m(t),x),\qquad
D_{\tau_j}G(y,\gamma_j(s))=\partial_sG(y,\gamma_j(s)).
\]
We retain $B_R^+$, $D_R$ and $I_r(q)$ as defined above and write
$S_R=\partial B_R(0)\cap\{z_2>0\}$.
Throughout, $C>0$ denotes a constant independent of $p$
that may change from line to line. For a fixed constant $C_0>0$, let
\[
 \sigma_p=\frac{C_0}{p},\qquad
 \beta_p=p\sigma_p^{p-1},\qquad
 \eta_p=p^4\sigma_p^{p-2}.
\]
In the applications, $C_0$ will be chosen so that the relevant boundary values outside the inner arcs are bounded above by $\sigma_p$. For positive quantities $a_p$ and $b_p$, we write $a_p\sim b_p$ as
$p\to\infty$ if there exist constants $0<c\le C<\infty$, independent of
$p$, such that $c\,b_p\le a_p\le C\,b_p$ for all sufficiently large $p$.

\vskip 0.5cm

\section{Linearized analysis and estimates in boundary coordinates}\label{two}

This section supplies the estimates used throughout the paper. We first classify solutions of the linearized half-plane problem with sublinear growth. This classification gives uniqueness of the normalized correction $W_0$ and identifies the possible limits in the proof of the weighted estimate. We then derive the equations in boundary coordinates and establish the Green kernel decomposition used in Section~\ref{sec:common-boundary}. Finally, we prove a weighted estimate in boundary normal coordinates.

\subsection{The linearized half-plane problem and the first correction}$\,$  \vskip 0.2cm

The bounded kernel of the linearized Liouville problem in the half-plane
is well known, see for instance \cite{cas,dade}.
Since in Proposition~\ref{prop223.5} the limiting function is only known a priori
to satisfy a sublinear growth estimate, we shall use the following
extension of the classical kernel characterization.
\begin{lemma}\label{JM222.1}
Let $\mu>0$ and $U_\mu(x)=\log\frac{2\mu}
{x_1^2+(x_2+\mu)^2},$ $x=(x_1,x_2)\in\mathbb R^2_+.$
Assume that $\phi\in C^2(\mathbb R^2_+)\cap C^1(\overline{\mathbb R^2_+})$ satisfies
\begin{equation}
\begin{cases}
\Delta\phi=0 & \text{in }\mathbb R^2_+,\\[1mm]
\dfrac{\partial\phi}{\partial\nu}
-e^{U_\mu}\phi=0
& \text{on }\partial\mathbb R^2_+,
\end{cases}
\label{222.1}
\end{equation}
and, for some $\tau\in[0,1)$,
\begin{equation}\label{eq:hp-growth}
|\phi(x)|
\le C(1+|x|)^\tau
\qquad\text{in }\overline{\mathbb R^2_+}.
\end{equation}
Then $\phi=c_0z_{0,\mu}+c_1z_{1,\mu}$
for some $c_0,c_1\in\mathbb R$, where
\begin{equation}\label{eq:hp-dilation}
z_{0,\mu}(x)
=
-\frac1\mu\bigl(x\cdot\nabla U_\mu(x)+1\bigr)
=
\frac1\mu
-\frac{2(x_2+\mu)}
{x_1^2+(x_2+\mu)^2},
\end{equation}
and
\begin{equation}\label{eq:hp-translation}
z_{1,\mu}(x)
=
\frac{\partial U_\mu}{\partial x_1}(x)
=
-\frac{2x_1}
{x_1^2+(x_2+\mu)^2}.
\end{equation}
\end{lemma}

\begin{proof}
Set
\begin{equation}\label{eq:hp-map}
\mathcal T_\mu(z)=\frac{z-i\mu}{z+i\mu}, \quad
\mathcal T_\mu^{-1}(\zeta)=i\mu \frac{1+\zeta}{1-\zeta}, \quad
\psi=\phi\circ\mathcal T_\mu^{-1} .
\end{equation}
Then
\begin{equation}\label{xin2.3}
 |\mathcal T_\mu'(z)|=2\mu|z+i\mu|^{-2}=e^{U_\mu(z)}.
\end{equation}
By conformal invariance and the boundary scaling in \eqref{xin2.3}, one has
\begin{equation}\label{xin2.4}
 \Delta\psi=0\quad\text{in }\mathbb D,\qquad
 (\partial_\nu-1)\psi=0
 \quad\text{on }\partial\mathbb D\setminus\{1\},
\end{equation}
while \eqref{eq:hp-growth} and the bound $1+|\mathcal T_\mu^{-1}(\zeta)|\leq C|1-\zeta|^{-1}$ from \eqref{eq:hp-map} give
\begin{equation}\label{xin2.5}
 |\psi(\zeta)|\leq C|1-\zeta|^{-\tau},
 \qquad 0\leq\tau<1.
\end{equation}
For $1/2\leq r<1$ and $|\theta|\leq\pi$, we have
\[
 |1-re^{i\theta}|^2
 =(1-r)^2+2r(1-\cos\theta)
 \geq c\bigl((1-r)^2+\theta^2\bigr).
\]
Consequently,
\begin{equation*}
 \sup_{0<r<1}\int_{-\pi}^{\pi}
 |\psi(re^{i\theta})|\,d\theta
 \leq C+C\int_0^\pi\theta^{-\tau}\,d\theta<\infty.
\end{equation*}
Taking a weak-$*$ subsequential limit of
$\psi(re^{it})\,dt/(2\pi)$ as $r\uparrow1$, by the Poisson formula, we obtain that there exists
a finite signed measure $\sigma$ such that
\[
 \psi(re^{i\theta})
 =\int_{-\pi}^{\pi}P_r(\theta-t)\,d\sigma(t),
 \qquad
 P_r(t)=\frac{1-r^2}{1-2r\cos t+r^2}.
\]
On each closed boundary arc away from $1$, boundary regularity gives
local uniform convergence to $f(t)=\psi(e^{it})$. Hence
\[
 d\sigma(t)=\frac{f(t)}{2\pi}\,dt+c\delta_0,
 \qquad
 f\in L^1(-\pi,\pi),
\]
where integrability follows from the finite total variation of $\sigma$.
Moreover,
\[
 0\leq(1-r)P_r(t)\leq2,\qquad
 (1-r)P_r(t)\longrightarrow0\quad(t\ne0).
\]
By dominated convergence and \eqref{xin2.5}, we obtain
\[
 (1-r)\psi(r)=\frac1{2\pi}\int_{-\pi}^{\pi} (1-r)P_r(t)f(t)\,dt+c(1+r) \longrightarrow2c,
\]
\[
 |(1-r)\psi(r)| \leq C(1-r)^{1-\tau}\longrightarrow0.
\]
Thus $c=0$, and $\psi$ is the Poisson extension of $f$.

For the Dirichlet-to-Neumann operator for harmonic functions on the disk $\mathcal D_{\mathbb D}^{(0)}$,
\[
 \widehat{\mathcal D_{\mathbb D}^{(0)}f}(n)=|n|\widehat f(n),
 \qquad
 \widehat f(n)=\frac1{2\pi}\int_{-\pi}^{\pi}
 f(t)e^{-int}\,dt,\quad n\in\mathbb Z.
\]
Interpreting the Robin condition in \eqref{xin2.4} distributionally gives
\[
 h=(\mathcal D_{\mathbb D}^{(0)}-I)f,
 \qquad
 \operatorname{supp}h\subset\{0\},
\]
and
\[
 |\widehat f(n)|\leq\frac{\|f\|_{L^1(-\pi,\pi)}}{2\pi},
 \qquad
 \widehat h(n)=(|n|-1)\widehat f(n)=O(1+|n|).
\]
By the structure theorem for point-supported distributions, $\widehat h(n)$ is a polynomial in $n$, and the preceding bound forces its degree to be at most one. Hence
\begin{equation*}
 h=a\delta_0+b\delta'_0,\qquad
 0=2\pi\widehat h(\pm1)=a\pm ib
 \quad\Longrightarrow\quad a=b=0.
\end{equation*}
It follows that $(|n|-1)\widehat f(n)=0$, so only the Fourier modes
$n=\pm1$ remain. Their Poisson extensions show
\begin{equation*}
 \psi(\zeta)=A\operatorname{Re}\zeta+B\operatorname{Im}\zeta,
 \qquad A,B\in\mathbb R.
\end{equation*}
From \eqref{eq:hp-dilation}, \eqref{eq:hp-translation} and \eqref{eq:hp-map}, we obtain
\[
 \operatorname{Re}\mathcal T_\mu(z)=\frac{|z|^2-\mu^2}{|z+i\mu|^2}
 =\mu z_{0,\mu}(z),\qquad
 \operatorname{Im}\mathcal T_\mu(z)=-\frac{2\mu x_1}{|z+i\mu|^2}
 =\mu z_{1,\mu}(z).
\]
Thus,
\[
 \phi=\psi\circ\mathcal T_\mu
 =\mu A z_{0,\mu}+\mu B z_{1,\mu}.
\]
\end{proof}

We next construct the first correction to the profile $U$. The two conditions at the origin remove the two homogeneous solutions described in Lemma~\ref{JM222.1}.
\begin{lemma}\label{lem:w0}
Let $U$ be the function defined in \eqref{221.7}. There exists a unique
solution $W_0$ of \eqref{221.18} in the class
$|W_0(z)|\leq C(1+|z|)^\tau$ for some $\tau\in(0,1)$, satisfying
\begin{equation}\label{xin2.9}
W_0(0)=0,
\qquad
\partial_{z_1}W_0(0)=0.
\end{equation}
Moreover, $W_0$ is even with respect to $z_1,$ and as
$r=|z|\to+\infty$,
\begin{equation}\label{222.3}
W_0(z)
=
a_0\log r+b_{W_0}+o(1),
\qquad
\partial_rW_0(z)
=
\frac{a_0}{r}+o\left(\frac1r\right),
\end{equation}
for some $b_{W_0}\in\mathbb R$, where
\begin{equation*}
a_0=2+4\log2.
\end{equation*}
\end{lemma}

\begin{proof}
Recall that $U(z)=\log\frac{4}{z_1^2+(z_2+2)^2},$ $z=(z_1,z_2)\in\mathbb R^2_+.$
The functions in Lemma~\ref{JM222.1}, evaluated at $\mu=2$, are
$
z_{0,2}
=
\left.\partial_\mu U_\mu\right|_{\mu=2}
=
\frac12-\frac{2(z_2+2)}
{z_1^2+(z_2+2)^2}$ and
$z_{1,2}=\partial_{z_1}U
=
-\frac{2z_1}{z_1^2+(z_2+2)^2}.$
Then
\begin{equation}\label{2.10}
\begin{cases}
\Delta z_{i,2}=0 & \text{in }\mathbb R^2_+,\\[1mm]
\dfrac{\partial z_{i,2}}{\partial\nu_0}-e^Uz_{i,2}=0
& \text{on }\partial\mathbb R^2_+,
\end{cases}
\qquad i=0,1.
\end{equation}
Set $
g_0:=-\frac12U^2.$
Since $g_0$ and $z_{0,2}$ are even with respect to $z_1$, while $z_{1,2}$
is odd, we obtain
\begin{equation}\label{eq:w0-odd}
\int_{\partial\mathbb R^2_+}e^Uz_{1,2}g_0\,d\sigma=0.
\end{equation}
Moreover, writing $z=(t,0)$ on $\partial\mathbb R^2_+$, we have
$e^{U(t,0)}=\frac{4}{t^2+4}$ and
$z_{0,2}(t,0)=\frac{t^2-4}{2(t^2+4)}.$
Hence
\begin{equation}\label{2.11}
A_0:=
\int_{\partial\mathbb R^2_+}e^Uz_{0,2}g_0\,d\sigma  =
-\int_{\mathbb R}
\frac{t^2-4}{(t^2+4)^2}
\left(\log\frac{4}{t^2+4}\right)^2\,dt =
-\pi(1+2\log2).
\end{equation}
For the last equality in \eqref{2.11}, put $t=2\tan\theta$ and define
\begin{equation}\label{eq:w0-angular}
 I(a):=\int_{-\pi/2}^{\pi/2}\cos^a\theta\,d\theta
     =\frac{\sqrt\pi\,\Gamma((a+1)/2)}{\Gamma((a+2)/2)},
 \qquad J(a):=2I(a+2)-I(a)=\frac a{a+2}I(a).
\end{equation}
Since $I(0)=\pi$, $I'(0)=-\pi\log2$, one has
\[
 A_0=2J''(0)=2\left(I'(0)-\frac12I(0)\right)
             =-\pi(1+2\log2).
\]
The nonzero integral in \eqref{2.11} shows why a logarithmic term is needed. We choose its coefficient so that the remaining boundary data are orthogonal to both homogeneous solutions. To do this, introduce the auxiliary function $\mathcal L_0(z):=
\frac12\log\bigl(z_1^2+(z_2+2)^2\bigr).$
Since the singular point $(0,-2)$ lies outside
$\overline{\mathbb R^2_+}$, it follows
\[
\Delta\mathcal L_0=0
\qquad\text{in }\mathbb R^2_+.
\]
On the boundary $z=(t,0)$, recalling that
$\nu_0=(0,-1)$, we know $\frac{\partial\mathcal L_0}{\partial\nu_0}(t,0)
=
-\frac{2}{t^2+4}.$
Therefore,
\begin{equation}\label{2.12}
\frac{\partial\mathcal L_0}{\partial\nu_0}
-e^U\mathcal L_0
=
e^Uq
\qquad\text{on }\partial\mathbb R^2_+,
\end{equation}
where $
q(t)
=
-\frac12-\frac12\log(t^2+4).$
A direct computation gives
\begin{equation}\label{eq:w0-q-moments}
\int_{\partial\mathbb R^2_+}
e^Uz_{0,2}q\,d\sigma
=
-\frac{\pi}{2},
\qquad
\int_{\partial\mathbb R^2_+}
e^Uz_{1,2}q\,d\sigma
=
0.
\end{equation}
Indeed, in the same angular variable, we have
\[
 e^U\,dt=2\,d\theta,\qquad z_{0,2}=-\tfrac12\cos2\theta,\qquad
 q=-\tfrac12-\log2+\log\cos\theta,
\]
so the formula for $J$ in \eqref{eq:w0-angular} gives
\[
 \int_{\mathbb R}e^Uz_{0,2}q\,dt=-J'(0)=-\frac\pi2.
\]
Choose
\begin{equation}\label{2.14}
a_0
:=
-\frac{2}{\pi}A_0
=
2+4\log2
\end{equation}
and define $
\widetilde g:=g_0-a_0q.$
By \eqref{eq:w0-odd}, \eqref{2.11}, \eqref{eq:w0-q-moments} and \eqref{2.14}, we get
\begin{equation}\label{2.15}
\int_{\partial\mathbb R^2_+}
e^Uz_{i,2}\widetilde g\,d\sigma
=
0,
\qquad i=0,1.
\end{equation}
The function $\widetilde g$ is even in $t$ and satisfies
$\widetilde g(t)=O(\log^2(2+|t|))$. For completeness, we construct
the required solution without an additional growth assumption on the
inhomogeneous half-plane problem. Use the conformal map
$\zeta=\mathcal T_2(z)$ of \eqref{eq:hp-map} from the proof of Lemma~\ref{JM222.1}, and
write $\zeta=e^{i\theta}$ on the unit circle. Then
$t=-2\cot(\theta/2)$ and
\[
 L(\theta):=\log(2|\sin(\theta/2)|),\qquad
 \widetilde g(t(\theta))=-2L(\theta)^2-2L(\theta)+C_0
 =:\widetilde g_{\mathbb S^1}(\theta),
\]
where $C_0$ is a constant. Let hats denote complex Fourier
coefficients normalized by $1/(2\pi)$. The identities
\[
 \widehat L(n)=-\frac1{2|n|}\quad(n\ne0),\qquad
 \widehat{L^2}(n)=\frac{H_{n-1}}n+\frac1{2n^2}
 \quad(n\geq1),\qquad
 H_n:=\sum_{m=1}^n\frac1m,\qquad H_0:=0,
\]
follow, for $n\geq1$, from the convolution identity
\[
 \widehat{L^2}(n)
 =\frac14\sum_{m\in\mathbb Z\setminus\{0,n\}}
                \frac1{|m|\,|n-m|}
 =\frac{H_{n-1}}{2n}+\frac{H_n}{2n}
 =\frac{H_{n-1}}n+\frac1{2n^2}.
\]
Consequently,
\[
 \widehat{\widetilde g_{\mathbb S^1}}(n)
 =\frac{1-2H_{n-1}}n-\frac1{n^2},\qquad n\geq1.
\]
In particular, the coefficients at $n=\pm1$ vanish, in agreement
with \eqref{2.15}. Define the real, even function $f$ by
\[
 \widehat f(n)=
 \frac{\widehat{\widetilde g_{\mathbb S^1}}(n)}{|n|-1}
 \quad(n\ne\pm1).
\]
These coefficients are $O(\log(2+|n|)/(1+|n|)^2)$.
The coefficients at $n=\pm1$ are free because the corresponding modes solve the homogeneous boundary equation. Choose them equal and real, with their common value fixed by $f(0)=0$. Here $f(0)$ means the value at the circle angle $\theta=0$, which corresponds to infinity in the half-plane.
The Fourier series is absolutely convergent, and its harmonic extension
$\Phi$ to the disk is continuous on the closed disk and satisfies
$(\partial_\nu-1)\Phi=\widetilde g_{\mathbb S^1}$ on every closed
arc avoiding $1$. Therefore
$\phi_1(z):=\Phi(\mathcal T_2(z))$ is even in $z_1$ and solves
\begin{equation}\label{2.16}
\begin{cases}
\Delta\phi_1=0 &\text{in }\mathbb R^2_+,\\
\partial_{\nu_0}\phi_1-e^U\phi_1=e^U\widetilde g
&\text{on }\partial\mathbb R^2_+.
\end{cases}
\end{equation}
Continuity of $\Phi$ already gives the limit of $\phi_1$ at infinity. To obtain the radial derivative in \eqref{222.3}, we also need a gradient estimate. Write
$\Phi=\Re F$ with $F$ analytic in the disk. The preceding Fourier
coefficients imply
\[
 F'(\zeta)=c-\frac{2\log(1-\zeta)}\zeta-2
 -4\operatorname{Li}_2(\zeta)-2\log^2(1-\zeta),
 \qquad
 \operatorname{Li}_2(\zeta):=\sum_{n=1}^{\infty}\frac{\zeta^n}{n^2},
\]
where $c$ is real and the quotient at $\zeta=0$ is interpreted
continuously. More explicitly,
\[
\begin{gathered}
 F'(\zeta)-c
 =2\sum_{m\geq1}\left(\frac{1-2H_m}{m}
                            -\frac1{m(m+1)}\right)\zeta^m,\\
 \sum_{m\geq1}\frac{H_m}{m}\zeta^m
 =\operatorname{Li}_2(\zeta)+\frac12\log^2(1-\zeta),\qquad
 \sum_{m\geq1}\frac{\zeta^m}{m(m+1)}
 =-\log(1-\zeta)+\frac{\log(1-\zeta)}\zeta+1.
\end{gathered}
\]
Since the dilogarithm series is bounded on the closed disk, it follows that
\[
 |F'(\zeta)|\leq C(1+|\log|1-\zeta||^2).
\]
Using $f(0)=0$, $|1-\mathcal T_2(z)|\sim|z|^{-1}$ and
$|\mathcal T_2'(z)|=O(|z|^{-2})$, uniformly for
$z\in\overline{\mathbb R^2_+}$ as $|z|\to\infty$, we obtain
\begin{equation}\label{2.17}
 \phi_1(z)=O\!\left(\frac{\log^2|z|}{|z|}\right)=o(1),
 \qquad
 |\nabla\phi_1(z)|=O\!\left(\frac{\log^2|z|}{|z|^2}\right)
 =o(|z|^{-1}).
\end{equation}
Then, we first define $\widehat W_0:=a_0\mathcal L_0+\phi_1$.
Combining \eqref{2.12} and \eqref{2.16}, we obtain
\begin{equation*}
\frac{\partial\widehat W_0}{\partial\nu_0}
-e^U\widehat W_0
=
a_0e^Uq+e^U(g_0-a_0q) =
-\frac12U^2e^U.
\end{equation*}
Thus $\widehat W_0$ satisfies \eqref{221.18}. Moreover,
$\widehat W_0$ is even in $z_1$. Since $
\mathcal L_0(z)=\log r+O(r^{-1})$ and $\partial_r\mathcal L_0(z)=
\frac1r+O(r^{-2}),$
we obtain from \eqref{2.17} that
\begin{equation}\label{2.18}
\widehat W_0(z)
=
a_0\log r+o(1),
\qquad
\partial_r\widehat W_0(z)
=
\frac{a_0}{r}+o(r^{-1}).
\end{equation}
We now normalize $\widehat W_0$.
From $z_{0,2}(0)=-\frac12,$  we define
\begin{equation}\label{2.19}
W_0
:=
\widehat W_0
+
2\widehat W_0(0)z_{0,2}.
\end{equation}
Since $z_{0,2}$ solves the homogeneous problem in \eqref{2.10}, $W_0$
still satisfies \eqref{221.18}. Furthermore,
\[
W_0(0)
=
\widehat W_0(0)
+
2\widehat W_0(0)z_{0,2}(0)
=
0.
\]
Both $\widehat W_0$ and $z_{0,2}$ are even with respect to $z_1$.
Consequently, $W_0$ is even in $z_1$ and hence
\eqref{xin2.9} is proved.
We next determine the behavior of $W_0$ at infinity. Since
\[
z_{0,2}(z)
=
\frac12+O(r^{-1}),
\qquad
\partial_rz_{0,2}(z)
=
O(r^{-2})
\qquad\text{as }r\to+\infty,
\]
it follows from \eqref{2.18} and \eqref{2.19} that
\[
W_0(z)
=
a_0\log r+b_{W_0}+o(1),
\qquad
\partial_rW_0(z)
=
\frac{a_0}{r}+o(r^{-1}),
\]
where $
b_{W_0}:=\widehat W_0(0)\in\mathbb R.$
This shows that \eqref{222.3} holds. The full gradient estimate in \eqref{2.17},
together with the explicit formulas for $\mathcal L_0$ and $z_{0,2}$, also implies
\begin{equation}\label{geom:W0-gradient}
 |\nabla W_0(z)|\leq C(1+|z|)^{-1}.
\end{equation}
It remains to prove uniqueness. Let $W_0^{(1)}$ and $W_0^{(2)}$ satisfy the stated equation, growth condition and normalizations. Their difference is harmonic and satisfies the homogeneous boundary condition in \eqref{222.1} with $\mu=2$. It also has sublinear growth, taking the larger of the two growth exponents if necessary. Lemma~\ref{JM222.1} gives
\[
 W_0^{(1)}-W_0^{(2)}=c_0z_{0,2}+c_1z_{1,2}.
\]
By \eqref{eq:hp-dilation} and \eqref{eq:hp-translation}, $z_{0,2}(0)=-1/2$ and $z_{1,2}(0)=0$. Therefore, the normalization of the two solutions implies $c_0=0$. Differentiating in $z_1$ at the origin and using $\partial_{z_1}z_{1,2}(0)=-1/2$, we get $c_1=0$. Thus $W_0^{(1)}=W_0^{(2)}$, which proves uniqueness.
\end{proof}

\subsection{Boundary coordinates and the Green kernel}$\,$  \vskip 0.2cm

All boundary coordinates in this paper are arclength coordinates. Fix
an oriented parametrization $\gamma_j$ near $x_{\infty,j}$, with
$\gamma_j(0)=x_{\infty,j}$ and $|\gamma_j'|=1$, and let $n_j$ be the
inward unit normal. Write $\gamma_j''=\kappa_j n_j$ and
\[
 \mathcal F_j(s,r)=\gamma_j(s)+r n_j(s),\qquad
 \mathfrak h_j(s,r)=1-r\kappa_j(s).
\]
By the Frenet identities, we have
\[
 n_j'=-\kappa_j\gamma_j',\qquad
 \partial_s\mathcal F_j=\mathfrak h_j\gamma_j',\qquad
 \partial_r\mathcal F_j=n_j,\qquad
 (D\mathcal F_j)^TD\mathcal F_j=\operatorname{diag}(\mathfrak h_j^2,1).
\]
Choose $r_0\|\kappa_j\|_\infty<1/2$. Then
\[
 \tfrac12\leq \mathfrak h_j\leq\tfrac32,\qquad
 dx=\mathfrak h_j\,ds\,dr,\qquad d\sigma|_{r=0}=ds,\qquad
 \partial_\nu=-\partial_r\quad(r=0).
\]
If $x_{p,j}=\gamma_j(c_{p,j})$, define
\begin{equation}\label{geom:scaled-map}
 \begin{gathered}
 \Phi_{p,j}(z)=\mathcal F_j(c_{p,j}+\varepsilon_{p,j}z_1,
                                      \varepsilon_{p,j}z_2),\\
 \mathfrak h_{p,j}(z)=1-\varepsilon_{p,j}z_2
                  \kappa_j(c_{p,j}+\varepsilon_{p,j}z_1),\qquad
 \mathsf A_{p,j}=\begin{pmatrix}\mathfrak h_{p,j}^{-1}&0\\[1mm]0&\mathfrak h_{p,j}\end{pmatrix}.
 \end{gathered}
\end{equation}
The boundary coordinate expression of the Laplacian is
\[
 \mathfrak h_j(\Delta u_p)\circ\mathcal F_j
 =\partial_s\!\left(\mathfrak h_j^{-1}\partial_s(u_p\circ\mathcal F_j)\right)
  +\partial_r\!\left(\mathfrak h_j\partial_r(u_p\circ\mathcal F_j)\right).
\]
With $m_{p,j}:=u_p(x_{p,j})$, the rescaled profile satisfies
\[
 u_p(\Phi_{p,j}(z))=m_{p,j}\left(1+\frac{w_{p,j}(z)}p\right),
 \qquad p\varepsilon_{p,j}m_{p,j}^{p-1}=1.
\]
Therefore, the changes $s=c_{p,j}+\varepsilon_{p,j}z_1$, $r=\varepsilon_{p,j}z_2$ imply the following exact equations
\begin{equation}\label{geom:profile-equation}
 \operatorname{div}(\mathsf A_{p,j}\nabla w_{p,j})
 =p\varepsilon_{p,j}^2\mathfrak h_{p,j}(1+w_{p,j}/p),\qquad
 \partial_{\nu_0}w_{p,j}=(1+w_{p,j}/p)^p\quad(z_2=0),
\end{equation}
where $\nu_0=-e_2$ denotes the outward unit normal to the half-plane $\mathbb R^2_+$, so that $\partial_{\nu_0}=-\partial_{z_2}$ on $\{z_2=0\}$. In particular, $\mathsf A_{p,j}=I$ on $z_2=0$ and $|\mathsf A_{p,j}-I|\leq C\varepsilon_{p,j}z_2$. Thus curvature enters the interior equation through $\mathsf A_{p,j}$ and $\mathfrak h_{p,j}$. The boundary equation has exactly the same form as in flat coordinates because arclength measure is $ds$ at $r=0$.

The next decomposition separates the translation invariant singular part of the boundary kernel. This is useful because its two tangential derivatives cancel when we symmetrize a self-interaction integral.
\begin{lemma}\label{geom:green}
Let $\gamma_j$ be any of the fixed arclength charts. On a smaller coordinate square,
\begin{equation}\label{geom:green-split}
 G(\gamma_j(s),\gamma_j(t))=\frac1\pi K_0(|s-t|)+\mathscr H_j(s,t),
 \qquad \mathscr H_j(s,t)=\mathscr H_j(t,s),\qquad
 \mathscr H_j\in C^{2,\beta}\quad(0<\beta<1).
\end{equation}
Here $K_0$ is the modified Bessel function, and
\begin{equation}\label{geom:bessel}
 \frac1\pi K_0(r)=-\frac1\pi\log r+b_0(r),\qquad
 b_0(r)=b_0(0)+O(r^2|\log r|),\qquad
 |b_0'(r)|+r|b_0''(r)|\leq Cr(1+|\log r|).
\end{equation}
Consequently,
\begin{equation}\label{geom:robin}
 R(\gamma_j(s))=b_0(0)+\mathscr H_j(s,s),\qquad
 \frac{d}{ds}R(\gamma_j(s))
  =(\partial_s+\partial_t)\mathscr H_j(s,t)\big|_{t=s}.
\end{equation}
Kernels belonging to distinct concentration charts are smooth.
\end{lemma}

\begin{proof}
For $v|_{\partial\Omega}=f$ and $(-\Delta+1)v=0$, set $\mathcal D_\Omega^{(1)} f=\partial_\nu v$.
It follows from Green's identity that
\[
 \int_{\partial\Omega} f\mathcal D_\Omega^{(1)} f\,d\sigma
 =\int_\Omega(|\nabla v|^2+v^2)\,dx>0\quad(f\ne0),
 \qquad ((\mathcal D_\Omega^{(1)})^{-1}g)(x)=\int_{\partial\Omega} G(y,x)g(y)\,d\sigma_y.
\]
Thus the boundary Green kernel is the kernel of $(\mathcal D_\Omega^{(1)})^{-1}$ with respect to arclength measure. We compute the first terms of its symbol using the local elliptic factorization in Section~2 of \cite{lagace-stamant}. The terms through order $-3$ determine the singular part needed here; the remaining terms will give a $C^{2,\beta}$ kernel.

In the $j$th boundary chart, $\mathfrak h_j(s,r)=1-r\kappa_j(s)$ and
\begin{equation*}
 \Delta v =\mathfrak h_j^{-1}\partial_s(\mathfrak h_j^{-1}v_s)+\mathfrak h_j^{-1}\partial_r(\mathfrak h_j v_r)=v_{rr}-\frac{\kappa_j}{\mathfrak h_j} v_r+\mathfrak h_j^{-2}v_{ss}+\frac{r\kappa_j'}{\mathfrak h_j^3}v_s.
\end{equation*}
By the local factorization and boundary symbol identification in Proposition~2.1 and Corollary~2.3 of
\cite{lagace-stamant}, the decaying branch satisfies $v_r=-B(r)v$ modulo smoothing operators
in the tangential variables. With $b$ the left symbol of $B(r)$,
the symbolic equation is
\begin{equation}\label{detail:riccati-symbol}
 b\# b-\partial_rb+\frac{\kappa_j}{\mathfrak h_j} b
 -\frac{\xi^2}{\mathfrak h_j^2}+\frac{ir\kappa_j'\xi}{\mathfrak h_j^3}-1\sim0,
 \qquad
 b\# b\sim\sum_{m\geq0}\frac{i^{-m}}{m!}
                 (\partial_\xi^m b)(\partial_s^m b).
\end{equation}
For $\xi\ne0$, put $b\sim b_1+\widetilde b_0+b_{-1}+\cdots$.
Substituting this expansion into \eqref{detail:riccati-symbol} and comparing equal powers of $|\xi|$, we have
\[
\begin{gathered}
 b_1^2=\mathfrak h_j^{-2}\xi^2,\qquad b_1>0,\\
 2b_1\widetilde b_0-\partial_rb_1+\frac{\kappa_j}{\mathfrak h_j} b_1
       -i\partial_\xi b_1\partial_s b_1
       +\frac{ir\kappa_j'\xi}{\mathfrak h_j^3}=0,\qquad 2b_1b_{-1}-1=0.
\end{gathered}
\]
Indeed,
\[
 b_1=\frac{|\xi|}{\mathfrak h_j},\quad
 \partial_rb_1=\frac{\kappa_j|\xi|}{\mathfrak h_j^2},\quad
 \partial_sb_1=\frac{r\kappa_j'|\xi|}{\mathfrak h_j^2},\quad
 \partial_\xi b_1=\frac{\operatorname{sgn}\xi}{\mathfrak h_j},\quad
 \partial_\xi^2b_1=0.
\]
Hence the terms of order one cancel in pairs, giving
\[
 -\partial_rb_1+\frac{\kappa_j}{\mathfrak h_j} b_1=0,
 \qquad
 -i\partial_\xi b_1\partial_sb_1
       +\frac{ir\kappa_j'\xi}{\mathfrak h_j^3}=0,
\]
and
\[
 \widetilde b_0=0,\qquad b_{-1}=\frac{\mathfrak h_j}{2|\xi|},\qquad
 \sigma(\mathcal D_\Omega^{(1)})=b|_{r=0}=|\xi|+\frac1{2|\xi|}+S^{-2}.
\]
Writing $q\sim q_{-1}+q_{-2}+q_{-3}+\cdots$ for the inverse symbol,
the equations $\sigma(\mathcal D_\Omega^{(1)})\#q\sim1$ show
\[
 |\xi|q_{-1}=1,\qquad |\xi|q_{-2}=0,\qquad
 |\xi|q_{-3}+\frac1{2|\xi|}q_{-1}=0.
\]
The tangential derivative terms vanish at these orders because the
displayed coefficients at $r=0$ are independent of $s$. Thus
\begin{equation*}
 q=|\xi|^{-1}-\frac12|\xi|^{-3}+S^{-4}
   =(1+\xi^2)^{-1/2}+S^{-4}.
\end{equation*}
Set \(\widetilde q(s,\xi)=q(s,\xi)-(1+\xi^2)^{-1/2}\). Since \(\widetilde q\in S^{-4}\), we have
\[
 |\partial_s^a\partial_\xi^b \widetilde q(s,\xi)|
 \leq C_{a,b}(1+|\xi|)^{-4-b}.
\]
Low frequencies and localization errors have smooth kernels on a smaller coordinate square. The corresponding half-plane Neumann-to-Dirichlet operator has Fourier multiplier $(1+\xi^2)^{-1/2}$, whose integral kernel is
\[
 \mathcal F^{-1}\big[(1+\xi^2)^{-1/2}\big](s-t)
   =\frac1\pi K_0(|s-t|).
\]
The remaining kernel satisfies
\[
\mathscr H_j(s,t)
-\frac{1}{2\pi}\int_{\mathbb R}e^{i(s-t)\xi}\,\widetilde q(s,\xi)\,d\xi
\in C^\infty.
\]
For $a+b\leq2$, we have
\[
 |\partial_s^a\partial_t^b \mathscr H_j(s,t)|
 \leq C+C\int_{\mathbb R}(1+|\xi|)^{-4+a+b}\,d\xi\leq C.
\]
For $a+b=2$, $z=(s,t)$, $z'=(s',t')$ and $0<\beta<1$, we have
\begin{equation*}
 |\partial_s^a\partial_t^b \mathscr H_j(z)-\partial_s^a\partial_t^b \mathscr H_j(z')| \leq C|z-z'|
   +C|z-z'|^\beta\int_{\mathbb R}(1+|\xi|)^{-2+\beta}\,d\xi \leq C_\beta|z-z'|^\beta.
\end{equation*}
The integral converges because $\beta<1$. Hence $\mathscr H_j\in C^{2,\beta}$. The operator $(\mathcal D_\Omega^{(1)})^{-1}$ is self-adjoint and the Bessel kernel is symmetric, so their difference $\mathscr H_j$ is symmetric as well.

Let $H_m=\displaystyle\sum_{j=1}^m j^{-1}$. The convergent series in Eq. (10.31.2) of \cite{DLMF-K0} is
\[
 K_0(r)=-\bigl(\log(r/2)+\gamma_{\rm E}\bigr)I_0(r)
       +\sum_{m=1}^{\infty}H_m\frac{(r^2/4)^m}{(m!)^2},
 \qquad I_0(r)=\sum_{m=0}^{\infty}\frac{(r^2/4)^m}{(m!)^2}.
\]
Termwise differentiation for $r>0$ shows
\[
 \begin{gathered}
 b_0(0)=\frac{\log2-\gamma_{\rm E}}\pi,\qquad
 b_0(r)-b_0(0)=O(r^2|\log r|),\\
 b_0'(r)=O(r(1+|\log r|)),\qquad
 b_0''(r)=O(1+|\log r|).
 \end{gathered}
\]
Finally, by arclength parametrization, we obtain
\[
 |\gamma_j(s)-\gamma_j(t)|=|s-t|\bigl(1+O(|s-t|^2)\bigr).
\]
Therefore, the difference between $\log|\gamma_j(s)-\gamma_j(t)|$ and $\log|s-t|$ tends to zero as $t\to s$. Using \eqref{geom:green-split} and \eqref{geom:bessel} to take the diagonal limit in \eqref{221.4} gives the first identity in \eqref{geom:robin}. Differentiating that identity along the diagonal gives the second.
\end{proof}

For $x,y$ in the $j$th boundary chart, define the physical boundary kernel
\begin{equation}\label{bdry}
     \mathscr {\widehat{H}}_j (y,x)
 =\mathscr H_j(\gamma_j^{-1}(y),\gamma_j^{-1}(x)).
\end{equation}

\subsection{A weighted estimate in boundary normal coordinates}$\,$  \vskip 0.2cm

We establish the following estimate to control the error terms at each step of the profile expansion. The polynomial bound prevents points where the weighted error is large from moving too far from the origin, so that the curvature terms still tend to zero there. Requiring both the function and its tangential derivative to vanish at the origin rules out the two kernel modes of the limiting problem.

\begin{lemma}\label{geom:weighted}
Let $\varepsilon_p=\exp(-p/2+o(p))$, $R_p=d_0/\varepsilon_p$,
and let $\mathsf A_p$ be the matrix in \eqref{geom:scaled-map}, with uniformly
smooth curvatures and bounded centers. Suppose $Y_p$ is smooth on
$B_{R_p}^+\cup D_{R_p}$, $Y_p(0)=\partial_1Y_p(0)=0$, and
\begin{equation*}
 \operatorname{div}(\mathsf A_p\nabla Y_p)=F_p+\operatorname{div}\mathbf E_p,
 \qquad \partial_{\nu_0}Y_p=b_pY_p+f_p\quad\hbox{on }D_{R_p}.
\end{equation*}
Assume $\mathbf E_p=0$ on $D_{R_p}$ and, for a fixed $M$,
\begin{equation}\label{eq:wt-poly}
 |Y_p|\leq Cp^M,\qquad |F_p|\leq Cp^M\varepsilon_p^2,
 \qquad |\mathbf E_p|\leq Cp^M\varepsilon_p.
\end{equation}
On fixed half-balls assume $F_p,\mathbf E_p\to0$ in $C^{0,\eta}$ for some
$\eta>0$. Fix $0<\tau<1$. Suppose, for some $0<\delta<1-\tau$,
\begin{equation}\label{eq:wt-decay}
 |b_p(t)|+|f_p(t)|\leq C(1+|t|)^{-2+\delta},\qquad
 b_p\to e^{U(t,0)}\text{ locally in }C^{0,\eta},
\end{equation}
and $f_p$ is locally bounded in $C^{0,\eta}$. Then
\begin{equation}\label{geom:weighted-bound}
 |Y_p(z)|\leq C_\tau(1+|z|)^\tau
       \quad(z\in B_{R_p}^+\cup D_{R_p}).
\end{equation}
\end{lemma}

\begin{proof}
Suppose, along a subsequence, that
\begin{equation}\label{eq:wt-norm}
N_p:=
\sup_{B_{R_p}^+\cup D_{R_p}}
\frac{|Y_p(z)|}{(1+|z|)^\tau}
\longrightarrow\infty,
\qquad
\widehat Y_p:=\frac{Y_p}{N_p}.
\end{equation}
Then
\[
|\widehat Y_p(z)|\leq(1+|z|)^\tau,
\qquad
\widehat Y_p(0)=\partial_1\widehat Y_p(0)=0,
\]
and
\[
\begin{cases}
\displaystyle
\operatorname{div}(\mathsf A_p\nabla\widehat Y_p)
=\frac{F_p}{N_p}
+\operatorname{div}\frac{\mathbf E_p}{N_p},
&\text{in }B_{R_p}^+,\\[3mm]
\displaystyle
\partial_{\nu_0}\widehat Y_p
=b_p\widehat Y_p+\frac{f_p}{N_p},
&\text{on }D_{R_p}.
\end{cases}
\]
On every fixed half-ball, we have
\[
\mathsf A_p\to I\quad\text{in }C^1,
\qquad
\frac{F_p}{N_p},\frac{\mathbf E_p}{N_p}\to0
\quad\text{in }C^{0,\eta},
\]
and, on its flat boundary,
\[
b_p\to e^U,
\qquad
\frac{f_p}{N_p}\to0
\quad\text{in }C^{0,\eta}.
\]
Therefore, from local elliptic estimates and a diagonal extraction, we get
\[
\widehat Y_p\longrightarrow\widehat Y
\quad\text{in }C^1_{\mathrm{loc}}
(\overline{\mathbb R^2_+}),
\]
where
\[
\begin{cases}
\Delta\widehat Y=0,
&\text{in }\mathbb R^2_+,\\
\partial_{\nu_0}\widehat Y=e^U\widehat Y,
&\text{on }\partial\mathbb R^2_+,\\
\widehat Y(0)=\partial_1\widehat Y(0)=0,
\end{cases}
\qquad
|\widehat Y(z)|\leq(1+|z|)^\tau.
\]
It follows from Lemma~\ref{JM222.1} that
\[
\widehat Y=c_0z_{0,2}+c_1z_{1,2},
\qquad
0=\widehat Y(0)=-\frac{c_0}{2},
\qquad
0=\partial_1\widehat Y(0)=-\frac{c_1}{2}.
\]
Hence
\[
\widehat Y\equiv0,
\qquad
\widehat Y_p\longrightarrow0
\quad\text{in }C^1_{\mathrm{loc}}
(\overline{\mathbb R^2_+}).
\]

Choose $z_p\in B_{R_p}^+\cup D_{R_p}$ such that
\begin{equation}\label{eq:wt-point}
|\widehat Y_p(z_p)|
\geq\frac12(1+|z_p|)^\tau,
\qquad r_p:=|z_p|.
\end{equation}
The local convergence implies $r_p\to\infty$, while \eqref{eq:wt-poly} and \eqref{eq:wt-norm} give
\begin{equation}\label{geom:polynomial-radius}
\frac12N_p(1+r_p)^\tau
\leq |Y_p(z_p)|\leq Cp^M,
\qquad
r_p\leq Cp^{M/\tau},\qquad
\varepsilon_pr_p\longrightarrow0,
\qquad
\frac{r_p}{R_p}
=\frac{\varepsilon_pr_p}{d_0}
\longrightarrow0.
\end{equation}

Define
\begin{equation}\label{eq:wt-scaling}
\begin{aligned}
\phi_p(\zeta)
&:=\frac{Y_p(r_p\zeta)}{N_pr_p^\tau},
&
\widetilde{\mathsf A}_p(\zeta)
&:=\mathsf A_p(r_p\zeta),\\
\widetilde F_p(\zeta)
&:=\frac{r_p^{2-\tau}}{N_p}F_p(r_p\zeta),
&
\widetilde{\mathbf E}_p(\zeta)
&:=\frac{r_p^{1-\tau}}{N_p}\mathbf E_p(r_p\zeta).
\end{aligned}
\end{equation}
Then
\begin{equation}\label{eq:wt-scaled}
\begin{cases}
\operatorname{div}(\widetilde{\mathsf A}_p\nabla\phi_p)
=\widetilde F_p+\operatorname{div}\widetilde{\mathbf E}_p,
&\text{in }B_{R_p/r_p}^+,\\[2mm]
\displaystyle
\partial_{\nu_0}\phi_p
=r_pb_p(r_pt)\phi_p
+\frac{r_p^{1-\tau}}{N_p}f_p(r_pt),
&\text{on }D_{R_p/r_p},
\end{cases}
\end{equation}
with
\[
\widetilde{\mathsf A}_p=I,
\qquad
\widetilde{\mathbf E}_p=0
\quad\text{on }D_{R_p/r_p}.
\]
For every fixed $L>0$, \eqref{geom:scaled-map} and \eqref{eq:wt-poly}, together with \eqref{geom:polynomial-radius}, give
\begin{equation}\label{eq:wt-matrix}
\|\widetilde{\mathsf A}_p-I\|_{C^1(\overline{B_{2L}^+})}\leq C_L\varepsilon_pr_p=o(1),
\end{equation}
\begin{equation}\label{eq:wt-errors}
\|\widetilde F_p\|_{L^\infty(B_{2L}^+)}
\leq
\frac{Cp^M\varepsilon_p^2r_p^{2-\tau}}{N_p}
=o(1),\qquad
\|\widetilde{\mathbf E}_p\|_{L^\infty(B_{2L}^+)}
\leq
\frac{Cp^M\varepsilon_pr_p^{1-\tau}}{N_p}
=o(1),
\end{equation}
and
\begin{equation}\label{eq:wt-growth}
|\phi_p(\zeta)|
\leq\bigl(|\zeta|+r_p^{-1}\bigr)^\tau.
\end{equation}

Let $\chi\in C_c^\infty(B_{2L})$ satisfy
$0\leq\chi\leq1$ and $\chi=1$ on $B_L$.
Testing with $\chi^2\phi_p$ and applying Young's inequality, we obtain
\begin{equation}\label{eq:wt-energy}
\begin{aligned}
\int_{B_{2L}^+}\chi^2|\nabla\phi_p|^2
\leq &
C\int_{B_{2L}^+}
\left(
|\nabla\chi|^2\phi_p^2
+\chi^2|\widetilde{\mathbf E}_p|^2
+\chi^2|\widetilde F_p\phi_p|
\right)\\
&+C\int_{D_{2L}}
r_p|b_p(r_pt)|\chi^2\phi_p^2\,dt +\frac{Cr_p^{1-\tau}}{N_p}
\int_{D_{2L}}|f_p(r_pt)|\chi^2|\phi_p|\,dt.
\end{aligned}
\end{equation}
With $s=r_pt$, the boundary terms satisfy
\begin{equation}\label{eq:wt-b-energy}
\begin{aligned}
\int_{D_{2L}}r_p|b_p(r_pt)|\phi_p(t,0)^2\,dt
&\leq
Cr_p^{-2\tau}
\int_{|s|<2Lr_p}
(1+|s|)^{-2+\delta+2\tau}\,ds\\
&\leq
C_L\left[
r_p^{-2\tau}(1+\log r_p)+r_p^{-1+\delta}
\right]
\longrightarrow0,
\end{aligned}
\end{equation}
and
\begin{equation}\label{eq:wt-f-energy}
\frac{r_p^{1-\tau}}{N_p}
\int_{D_{2L}}|f_p(r_pt)|\,|\phi_p(t,0)|\,dt
\leq
\frac{Cr_p^{-2\tau}}{N_p}
\int_{\mathbb R}(1+|s|)^{-2+\delta+\tau}\,ds \longrightarrow 0,
\end{equation}
where $\delta+\tau<1$.
Inserting \eqref{eq:wt-errors}, \eqref{eq:wt-growth}, \eqref{eq:wt-b-energy} and \eqref{eq:wt-f-energy} into \eqref{eq:wt-energy}, we obtain
\[
\sup_p\|\phi_p\|_{H^1(B_L^+)}\leq C_L.
\]
After a diagonal extraction, it holds
\begin{equation}\label{eq:wt-weak}
\phi_p\rightharpoonup\phi
\quad\text{in }H^1_{\mathrm{loc}},
\qquad
\phi_p\to\phi
\quad\text{in }L^2_{\mathrm{loc}}
\text{ and almost everywhere},
\end{equation}
and
\[
|\phi(\zeta)|\leq|\zeta|^\tau
\quad\text{almost everywhere in }\mathbb R^2_+.
\]

For $\psi\in C_c^\infty(\overline{\mathbb R^2_+})$,
choose $L$ so that $\operatorname{supp}\psi\subset B_{2L}$.
Using \eqref{eq:wt-decay} and \eqref{eq:wt-growth} again, we obtain
\begin{equation}\label{eq:wt-b-weak}
\left|
\int_{D_{2L}}
r_pb_p(r_pt)\phi_p(t,0)\psi(t,0)\,dt
\right|
\leq
C_\psi r_p^{-\tau}
\int_{\mathbb R}(1+|s|)^{-2+\delta+\tau}\,ds
\longrightarrow0,
\end{equation}
and
\begin{equation}\label{eq:wt-f-weak}
\left|
\frac{r_p^{1-\tau}}{N_p}
\int_{D_{2L}}f_p(r_pt)\psi(t,0)\,dt
\right|
\leq
\frac{C_\psi r_p^{-\tau}}{N_p}
\int_{\mathbb R}(1+|s|)^{-2+\delta}\,ds
\longrightarrow0.
\end{equation}
Using \eqref{eq:wt-matrix}, \eqref{eq:wt-errors} and \eqref{eq:wt-weak} for the interior terms and \eqref{eq:wt-b-weak} and \eqref{eq:wt-f-weak} for the boundary terms, we pass to the limit in the weak formulation of \eqref{eq:wt-scaled} and obtain
\begin{equation}\label{eq:wt-identity}
\int_{\mathbb R^2_+}\nabla\phi\cdot\nabla\psi=0
\qquad
\text{for every }\psi\in
C_c^\infty(\overline{\mathbb R^2_+}),
\end{equation}
with no restriction on $\psi(0)$.

For fixed $0<a<L$, it follows that
\[
\begin{aligned}
\sup_{a\leq|t|\leq L}
\left(
r_p|b_p(r_pt)|
+\frac{r_p^{1-\tau}}{N_p}|f_p(r_pt)|
\right)
\leq
C_{a,L}\left(
r_p^{-1+\delta}
+\frac{r_p^{-1-\tau+\delta}}{N_p}
\right)
\longrightarrow0.
\end{aligned}
\]
Therefore, local interior and Neumann $W^{1,q}$ estimates, with $q>2$,
and Sobolev embedding imply, after extraction,
\[
\phi_p\longrightarrow\phi
\quad\text{uniformly on every compact subset of }
\overline{\mathbb R^2_+}\setminus\{0\}.
\]

Define the even reflection
\[
\phi^e(\zeta_1,\zeta_2)
:=\phi(\zeta_1,|\zeta_2|).
\]
The weak identity \eqref{eq:wt-identity} shows
\[
\Delta\phi^e=0
\quad\text{in }\mathcal D'(\mathbb R^2),
\]
and hence
\[
\phi^e\in C^\infty(\mathbb R^2),
\qquad
|\phi^e(z)|\leq|z|^\tau,
\qquad
\phi^e(0)=0.
\]
For every fixed $x\in\mathbb R^2$ and $R>2|x|$, we have
\[
|\nabla\phi^e(x)|
\leq\frac C R\sup_{B_R(x)}|\phi^e|
\leq CR^{\tau-1}
\longrightarrow0.
\]
Thus $\phi^e$ is constant, and $\phi^e(0)=0$ gives
$\phi\equiv0$.

On the other hand, after extraction, we can see that
\[
\frac{z_p}{r_p}\longrightarrow\zeta_*,
\qquad
|\zeta_*|=1,
\]
while \eqref{eq:wt-point} and \eqref{eq:wt-scaling} give
\[
\left|\phi_p\left(\frac{z_p}{r_p}\right)\right|
=
\frac{|\widehat Y_p(z_p)|}{r_p^\tau}
\geq
\frac12\left(1+\frac1{r_p}\right)^\tau.
\]
Then, by uniform convergence near $\zeta_*$, we get
\[
0=|\phi(\zeta_*)|
=\lim_{p\to\infty}
\left|\phi_p\left(\frac{z_p}{r_p}\right)\right|
\geq\frac12,
\]
a contradiction. This proves \eqref{geom:weighted-bound}.
\end{proof}

\vskip 0.5cm

\section{Asymptotic expansions for boundary peaks}\label{three}

We prove Theorem~\ref{Th222} and Corollary~\ref{co3.1} in this section. We begin with a decay estimate for the rescaled boundary profiles. This estimate controls the contribution to the boundary integrals from regions far from the origin in the rescaled coordinates and gives the first Green function expansion. We then apply Lemma~\ref{geom:weighted} to the first and second profile corrections. The resulting estimates justify the expansion of the local boundary mass in Proposition~\ref{prop223.10}. In Section~\ref{se3.2}, we insert this mass expansion into the Green representation formula at each peak to determine the peak values and concentration scales. Finally, we use an integrated tangential identity to complete the proof of Corollary~\ref{co3.1}.

\subsection{Decay and expansion of the rescaled profiles}$\,$  \vskip 0.2cm

Let $w_{p,j}$ be defined by \eqref{221.11}. Keeping the radius
$r_*$ in \eqref{221.9} fixed, choose $0<4r<r_0$ so that, for all
large $p$, the images under $\mathcal F_j$ of the coordinate
half-balls of radius $4r$ about $(c_{p,j},0)$ are pairwise disjoint
and contained in the respective balls $B_{2r_*}(x_{\infty,j})$.
This is possible since $c_{p,j}\to0$ and the charts are fixed.
Thus $-p<w_{p,j}\leq0$ on the corresponding rescaled neighborhoods.
All fixed coordinate radii below are chosen within this range.

By the definition of $\varepsilon_{p,j}$ and \eqref{221.10}, we have
\begin{equation}\label{sc:coarse-scale}
\begin{aligned}
\log\varepsilon_{p,j}
&=-\log p-(p-1)\log u_p(x_{p,j})
=-\frac p2+o(p),\\
p^m\varepsilon_{p,j}^{\sigma}&\longrightarrow0
\qquad\text{for every fixed }m,\sigma>0.
\end{aligned}
\end{equation}

Testing the equation with $u_p$ and using the boundary condition, the energy bound, and H\"older's inequality, we obtain
\begin{equation}\label{eq:sc-energy}
\int_{\partial\Omega}u_p^{p+1}\,d\sigma =\int_\Omega(|\nabla u_p|^2+u_p^2)\,dx \leq \frac Cp, \qquad
\int_{\partial\Omega}u_p^p\,d\sigma \leq |\partial\Omega|^{1/(p+1)}(C/p)^{p/(p+1)} \leq \frac{C'}p.
\end{equation}

The following decay estimate is the arclength version of Lemma~4.7 in
\cite{demf}. We prove it directly on curved boundaries
using only Theorem~\ref{TA1} and
Lemma~\ref{geom:green}.
\begin{lemma}\label{lem223.1}
For any $\gamma\in(0,2)$, there exist $R_\gamma>1$ and
$p_\gamma>1$ such that
\begin{equation}\label{eq:sc-decay-log}
w_{p,j}(z)
\leq
(2-\gamma)\log\frac{1}{|z|}
+\widetilde C_\gamma,
\qquad j=1,\ldots,k,
\end{equation}
for some $\widetilde C_\gamma>0$, provided that
\[
R_\gamma\leq |z|\leq \frac{r}{\varepsilon_{p,j}},
\qquad
z\in D_{\frac{r}{\varepsilon_{p,j}}}(0),
\qquad
p\geq p_\gamma.
\]
As a consequence,
\begin{equation}\label{eq:sc-decay-power}
0\leq
\left(1+\frac{w_{p,j}(z)}{p}\right)^p
\leq
\begin{cases}
1
& |z|\leq R_\gamma,\\[2mm]
\dfrac{C_\gamma}{|z|^{2-\gamma}}
& R_\gamma\leq |z|\leq
\dfrac{r}{\varepsilon_{p,j}},
\end{cases}
\end{equation}
for $z\in D_{\frac{r}{\varepsilon_{p,j}}}(0)$ and
$j=1,\ldots,k$.
\end{lemma}
\begin{proof}
For $\mu_p=pu_p^p\,d\sigma$, the bound in \eqref{eq:sc-energy} and \eqref{221.8} give, along subsequences,
\[
 \mu_p(\partial\Omega)\leq C,\qquad
 \mu_p\rightharpoonup\sum_{j=1}^kb_j\delta_{x_{\infty,j}}.
\]
For $x\in\partial\Omega\setminus\mathcal S$, choose $\chi_x=1$ near $x$,
$\operatorname{supp}\chi_x \subset \subset \partial\Omega\setminus\mathcal S$. Then
\[
 \begin{gathered}
 \left|\int_{\partial\Omega}\chi_x(y)G(y,x)\,d\mu_p(y)\right|
 \leq p(C_x/p)^p\|G(\cdot,x)\|_{L^1(\partial\Omega)}=o(1),\\
 \sum_{j=1}^kb_jG(x_{\infty,j},x)
 =\lim_{p\to\infty}pu_p(x)=2\pi\sqrt e\sum_{j=1}^kG(x_{\infty,j},x),\\
 G(x_{\infty,i},x)=\frac{\delta_{ij}}\pi\log\frac1{|x-x_{\infty,j}|}+O(1)
 \quad(x\to x_{\infty,j})
 \quad\Longrightarrow\quad b_j=2\pi\sqrt e.
 \end{gathered}
\]
Since every subsequential limit is the same, the full sequence \(\mu_p\) converges weakly to this measure. Note that
$I_{d/2}(x_{\infty,j})\subset I_d(x_{p,j})\subset I_{2d}(x_{\infty,j})$, it follows that
\begin{equation*}
 \frac p{u_p(x_{p,j})}\int_{I_d(x_{p,j})}u_p^p\,d\sigma\longrightarrow2\pi.
\end{equation*}
With $y=\gamma_j(c_{p,j}+\varepsilon_{p,j}t)$, we have
\begin{equation}\label{eq:sc-density}
 \begin{gathered}
 u_p(y)^p\,d\sigma_y=\frac{u_p(x_{p,j})}{p}
 \left(1+\frac{w_{p,j}(t,0)}p\right)^pdt,\\
 0\leq\left(1+\frac{w_{p,j}(t,0)}p\right)^p\leq1,\qquad
 \left(1+\frac{w_{p,j}(t,0)}p\right)^p\to e^{U(t,0)}
 \quad\text{locally uniformly},\\
 \int_{|t|<2r/\varepsilon_{p,j}}
 \left(1+\frac{w_{p,j}(t,0)}p\right)^pdt\to2\pi.
 \end{gathered}
\end{equation}
Subtracting the Green representations and using Lemma~\ref{geom:green}, we obtain
\begin{equation*}
 w_{p,j}(s,0)=\frac1\pi\int_{|t|<2r/\varepsilon_{p,j}}
 \log\frac{|t|}{|s-t|}\left(1+\frac{w_{p,j}(t,0)}p\right)^pdt+O(1),
 \quad |s|\leq r/\varepsilon_{p,j},
\end{equation*}
with remainder bounded by $Cp\displaystyle\int_{\partial\Omega}u_p^p\,d\sigma/u_p(x_{p,j})\leq C$.
For $0<\eta<\pi\gamma/2$, choose $R>1$ and then $p$ large so that
\[
 \int_{|t|\leq R}\left(1+\frac{w_{p,j}(t,0)}p\right)^pdt\geq2\pi-\eta,
 \qquad
 \int_{R<|t|<2r/\varepsilon_{p,j}}\left(1+\frac{w_{p,j}(t,0)}p\right)^pdt\leq\eta.
\]
Thus, for $2R\leq|s|\leq r/\varepsilon_{p,j}$, we have
\begin{align*}
 \int_{|t|\leq R}\log\frac{|t|}{|s-t|}
 \left(1+\frac{w_{p,j}(t,0)}p\right)^pdt
 &\leq-(2\pi-\eta)\log\frac{|s|}{2R},\\
 \int_{R<|t|<2r/\varepsilon_{p,j}}\log\frac{|t|}{|s-t|}
 \left(1+\frac{w_{p,j}(t,0)}p\right)^pdt
 &\leq\eta\log(1+|s|)+2.
\end{align*}
Here $\log(|t|/|s-t|)\leq\log(1+|s|)+
|\log|s-t||\mathbf1_{\{|s-t|<1\}}$. Therefore,
\[
 \begin{gathered}
 w_{p,j}(s,0)\leq-(2-2\eta/\pi)\log|s|+C_R
 \leq-(2-\gamma)\log|s|+C_\gamma,\\
 \left(1+\frac{w_{p,j}(s,0)}p\right)^p
 \leq e^{w_{p,j}(s,0)}\leq C_\gamma|s|^{-2+\gamma}.
 \end{gathered}
\]
Taking $R_\gamma=2R$ proves the claim uniformly in $j$, since $k<\infty$.
\end{proof}

\begin{lemma}
For every sufficiently small fixed $d>0$ and $j=1,\ldots,k$, we have
\begin{equation*}
\lim_{p\to+\infty}
\int_{D_{\frac{d}{\varepsilon_{p,j}}}(0)}
\left(1+\frac{w_{p,j}(z)}{p}\right)^p
\,d\sigma_z
=2\pi.
\end{equation*}
Hence, setting
\begin{equation}\label{223.2}
 C_{p,j}
:=
\int_{I_d(x_{p,j})}u_p^p(y)\,d\sigma_y,
\end{equation}
one has
\begin{equation}\label{eq:sc-C-leading}
 C_{p,j} =
\frac{u_p(x_{p,j})}{p}
\int_{D_{\frac{d}{\varepsilon_{p,j}}}(0)}
\left(1+\frac{w_{p,j}(z)}{p}\right)^p
\,d\sigma_z
=
\frac{1}{p}\left(2\pi\sqrt e+o(1)\right).
\end{equation}
\end{lemma}
\begin{proof}
For $0<\gamma<1$, by \eqref{eq:sc-decay-power} in Lemma~\ref{lem223.1} and \eqref{221.12}, we have
\[
 \begin{gathered}
 0\leq\left(1+\frac{w_{p,j}(t,0)}p\right)^p
 \leq C_\gamma(1+|t|)^{-2+\gamma},\qquad |t|<d/\varepsilon_{p,j},\\
 \left(1+\frac{w_{p,j}(t,0)}p\right)^p\to e^{U(t,0)}
 \quad\text{locally uniformly}.
 \end{gathered}
\]
Since $\displaystyle\int_{\mathbb R}(1+|t|)^{-2+\gamma}\,dt<\infty$, dominated convergence after zero extension implies
\[
 \int_{|t|<d/\varepsilon_{p,j}}
 \left(1+\frac{w_{p,j}(t,0)}p\right)^pdt
 \longrightarrow\int_{\mathbb R}e^{U(t,0)}\,dt=2\pi.
\]
Note that $p\varepsilon_{p,j}u_p(x_{p,j})^{p-1}=1$, by a direct computation, we obtain
\[
 C_{p,j}
 =\varepsilon_{p,j}u_p(x_{p,j})^p
 \int_{|t|<d/\varepsilon_{p,j}}\left(1+\frac{w_{p,j}(t,0)}p\right)^pdt
 =\frac{u_p(x_{p,j})}{p}(2\pi+o(1))
 =\frac{2\pi\sqrt e+o(1)}p.
\]
\end{proof}

The preceding decay estimate also controls the first moments of the source near each peak. We use this fact to replace each local source by its total mass in the Green representation formula.

\begin{lemma}\label{lem223.3}
For every sufficiently small fixed $d>0$ and every $\alpha\in(0,1)$, we have
\begin{equation}\label{3.4}
u_p(x)
=
\sum_{j=1}^{k} C_{p,j}G(x_{p,j},x)
+
o\left(
\sum_{j=1}^{k}\frac{\varepsilon_{p,j}^{\alpha}}{p}
\right) \quad \text{in } C^1\left(\Omega\setminus \bigcup_{j=1}^k B_{2d}(x_{p,j})\right),
\end{equation}
where $C_{p,j}$ is defined in \eqref{223.2}.
\end{lemma}

\begin{proof}
Fix $0<\gamma<1-\alpha$. For
$x\in\overline\Omega\setminus\bigcup_{j=1}^kB_{3d/2}(x_{p,j})$, the Green representation gives
\begin{equation}\label{223.5}
 u_p(x)=\sum_{j=1}^k\int_{I_d(x_{p,j})}G(y,x)u_p(y)^p\,d\sigma_y
 +\int_{\partial\Omega\setminus\bigcup_{j=1}^kI_d(x_{p,j})}
 G(y,x)u_p(y)^p\,d\sigma_y.
\end{equation}
By \eqref{221.8} and $\sup_{x\in \overline{\Omega}}\|G(\cdot,x)\|_{L^1(\partial\Omega)}\leq C$, we have
\begin{equation}\label{223.6}
 \sup_x\left|\int_{\partial\Omega\setminus\bigcup_{j=1}^kI_d(x_{p,j})}
 G(y,x)u_p(y)^p\,d\sigma_y\right|\leq C\left(\frac{C}{p}\right)^p.
\end{equation}
And the separation and Lemma~\ref{lem223.1} show
\begin{equation}\label{223.8}
 |G(\gamma_j(c_{p,j}+\varepsilon_{p,j}t),x)-G(x_{p,j},x)|
 \leq C\varepsilon_{p,j}|t|,
\end{equation}
\begin{equation}\label{3.9}
 \int_{|t|<d/\varepsilon_{p,j}}|t|
 \left(1+\frac{w_{p,j}(t,0)}p\right)^pdt
 \leq C\int_0^{d/\varepsilon_{p,j}}t(1+t)^{-2+\gamma}\,dt
 \leq C\varepsilon_{p,j}^{-\gamma}.
\end{equation}
Hence
\begin{equation*}
 \begin{aligned}
 &\int_{I_d(x_{p,j})}G(y,x)u_p(y)^p\,d\sigma_y-C_{p,j}G(x_{p,j},x)\\
 &\quad=\frac{u_p(x_{p,j})}{p}\int_{|t|<d/\varepsilon_{p,j}}
 [G(\gamma_j(c_{p,j}+\varepsilon_{p,j}t),x)-G(x_{p,j},x)]
 \left(1+\frac{w_{p,j}(t,0)}p\right)^pdt.
 \end{aligned}
\end{equation*}
Then, combining \eqref{223.8}, \eqref{3.9} and $u_p(x_{p,j})\to\sqrt e$, we get
\begin{equation}\label{3.11}
 \left|\int_{I_d(x_{p,j})}G(y,x)u_p(y)^p\,d\sigma_y-C_{p,j}G(x_{p,j},x)\right|
 \leq \frac{C\varepsilon_{p,j}^{1-\gamma}}{p}.
\end{equation}
Note that $ 1 - \gamma > \alpha $, it follows that
\begin{equation*}
 \int_{I_d(x_{p,j})}G(y,x)u_p(y)^p\,d\sigma_y
 =C_{p,j}G(x_{p,j},x)+o\left(\frac{\varepsilon_{p,j}^\alpha}{p}\right)
\end{equation*}
uniformly on
$\overline\Omega\setminus\bigcup_{j=1}^k B_{3d/2}(x_{p,j})$.
In particular, from \eqref{223.5}, \eqref{223.6} and \eqref{3.11}, we have
\[
\left\|
u_p-\sum_{j=1}^k C_{p,j}G(x_{p,j},\cdot)
\right\|_{
C^0(\overline\Omega\setminus\bigcup_{j=1}^k B_{3d/2}(x_{p,j}))
}
\leq
C\sum_{j=1}^k\frac{\varepsilon_{p,j}^{1-\gamma}}p
+C\left(\frac Cp\right)^p.
\]

Away from the source points, we have
\[
\begin{cases}
\displaystyle
(-\Delta+1)
\left(u_p-\sum_{j=1}^k C_{p,j}G(x_{p,j},\cdot)\right)=0,
&
\displaystyle
\text{in }\Omega\setminus
\bigcup_{j=1}^k\overline{B_{3d/2}(x_{p,j})},
\\[6pt]
\displaystyle
\partial_\nu
\left(u_p-\sum_{j=1}^k C_{p,j}G(x_{p,j},\cdot)\right)=u_p^p,
&
\displaystyle
\text{on }\partial\Omega\setminus
\bigcup_{j=1}^k\overline{B_{3d/2}(x_{p,j})}.
\end{cases}
\]
By \eqref{221.8}, for $0<\zeta<1$, it holds
\[
 \|u_p\|_{C^1(\overline\Omega\setminus\bigcup_jB_{3d/2}(x_{p,j}))}\leq \frac{C}{p},
 \qquad
 \|u_p^p\|_{C^{0,\zeta}(\partial\Omega\setminus\bigcup_jB_{3d/2}(x_{p,j}))}
 \leq C\left(\frac{C_1}{p}\right)^{p-1}.
\]
Then, by the local Neumann estimates, we obtain
\begin{equation*}
 \begin{aligned}
 &\left\|u_p-\sum_{j=1}^kC_{p,j}G(x_{p,j},\cdot)\right\|_
 {C^1(\overline\Omega\setminus\bigcup_{j=1}^kB_{2d}(x_{p,j}))}\\
 &\quad\leq C\left\|u_p-\sum_{j=1}^kC_{p,j}G(x_{p,j},\cdot)\right\|_
 {C^0(\overline\Omega\setminus\bigcup_{j=1}^kB_{3d/2}(x_{p,j}))}+C\|u_p^p\|_{C^{0,\zeta}(\partial\Omega\setminus\bigcup_{j=1}^kB_{3d/2}(x_{p,j}))} \\
 & \quad \leq C\sum_{j=1}^k\frac{\varepsilon_{p,j}^{1-\gamma}}p+C\left(\frac{C_1}{p}\right)^{p-1}.
 \end{aligned}
\end{equation*}
Finally, by \eqref{sc:coarse-scale}, it is easy to check that
\[
 \varepsilon_{p,j}^{1-\gamma-\alpha}\to0,\qquad
 p(C_1/p)^{p-1}\varepsilon_{p,j}^{-\alpha}
 =\exp(-p\log p+O(p))\to0,
\]
which proves \eqref{3.4}.
\end{proof}

We now study the first correction to the limiting profile. Define
\begin{equation}\label{223.13}
v_{p,j}:=p\bigl(w_{p,j}-U\bigr),
\end{equation}
where $w_{p,j}$ is the rescaled function in \eqref{221.11} and $U$ is its limit function introduced in \eqref{221.7}.

\begin{lemma}\label{lem223.4}
For any fixed small $d_0>0$, the function $v_{p,j}$ satisfies
\begin{equation}\label{223.14}
\begin{cases}
\operatorname{div}(\mathsf A_{p,j}\nabla v_{p,j})
=F^{(v)}_{p,j}+\operatorname{div}\mathbf E^{(v)}_{p,j}\ &\mbox{in}\ B^+_{\frac{d_0}{\varepsilon_{p,j}}}(0),\\
\frac{\partial v_{p,j}}{\partial\nu_0}
=e^U v_{p,j}
+\bar g_{p,j}v_{p,j}
+g^*_{p,j}\ &\mbox{on}\ D_{\frac{d_0}{\varepsilon_{p,j}}}(0),\\
\end{cases}
\end{equation}
where
\begin{equation}\label{3.15}
F^{(v)}_{p,j}=p^2\varepsilon_{p,j}^2\mathfrak h_{p,j}(1+w_{p,j}/p),
\qquad \mathbf E^{(v)}_{p,j}=-p(\mathsf A_{p,j}-I)\nabla U.
\end{equation}
Writing $z=(t,0)$ on
$D_{\frac{d_0}{\varepsilon_{p,j}}}(0)$, the boundary terms satisfy
\begin{equation}\label{3.16}
\bar g_{p,j}(t)
:=\int_0^1\left[
e^{U(t,0)+s(w_{p,j}(t,0)-U(t,0))}-e^{U(t,0)}\right]ds
=
O\left(
\frac{|w_{p,j}(t,0)-U(t,0)|}
{1+|t|^{2-\delta}}
\right)
\end{equation}
and
\begin{equation}\label{3.17}
g^*_{p,j}(t)
:=
p e^{w_{p,j}(t,0)}
\left[
e^{\,p\log\left(1+\frac{w_{p,j}(t,0)}{p}\right)
-w_{p,j}(t,0)}
-1
\right]
=
O\left(
\frac{\bigl(\log(1+|t|)\bigr)^2}
{1+|t|^{2-\delta}}
\right)
\end{equation}
for any fixed small $\delta>0$. Moreover, for every fixed
$t\in\mathbb R$, we have
\begin{equation}\label{3.18}
g^*_{p,j}(t)
\longrightarrow
-\frac{U^2(t,0)}{2}e^{U(t,0)}
\qquad\text{as }p\to+\infty.
\end{equation}
\end{lemma}

\begin{proof}
By \eqref{geom:profile-equation} and $v_{p,j}=p(w_{p,j}-U)$, we have
\[
 \begin{aligned}
 \operatorname{div}(\mathsf A_{p,j}\nabla v_{p,j})
 &=p^2\varepsilon_{p,j}^2\mathfrak h_{p,j}(1+w_{p,j}/p)
 -p\operatorname{div}((\mathsf A_{p,j}-I)\nabla U) =F^{(v)}_{p,j}+\operatorname{div}\mathbf E^{(v)}_{p,j}.
 \end{aligned}
\]
Since $-p<w_{p,j}\leq0$ and $|\mathsf A_{p,j}-I|\leq C\varepsilon_{p,j}z_2$, we can obtain
\begin{equation}\label{eq:sc-v-interior}
 \begin{gathered}
 |F^{(v)}_{p,j}|\leq Cp^2\varepsilon_{p,j}^2,\qquad
 |\mathbf E^{(v)}_{p,j}|\leq Cp\varepsilon_{p,j}\frac{z_2}{1+|z|}
 \leq Cp\varepsilon_{p,j},\qquad
 \mathbf E^{(v)}_{p,j}|_{z_2=0}=0,\\
 \|F^{(v)}_{p,j}\|_{C^{0,\eta}(\overline{B_R^+})}
 +\|\mathbf E^{(v)}_{p,j}\|_{C^{0,\eta}(\overline{B_R^+})}
 \leq C_{R,\eta}(p^2\varepsilon_{p,j}^2+p\varepsilon_{p,j})=o(1).
 \end{gathered}
\end{equation}
On $D_{d_0/\varepsilon_{p,j}}(0)$, we have
\[
\partial_{\nu_0}w_{p,j}
=\left(1+\frac{w_{p,j}}p\right)^p,
\qquad
\partial_{\nu_0}U=e^U.
\]
Thus, by the definitions of $\bar g_{p,j}$ and $g^*_{p,j}$, it follows that
\begin{equation*}
\begin{aligned}
\partial_{\nu_0}v_{p,j}
&=p\left[
\left(1+\frac{w_{p,j}}p\right)^p-e^U
\right]
=p(e^{w_{p,j}}-e^U)+g^*_{p,j}\\
&=v_{p,j}\int_0^1e^{(1-s)U+s w_{p,j}}\,ds+g^*_{p,j}
=(e^U+\bar g_{p,j})v_{p,j}+g^*_{p,j},
\end{aligned}
\end{equation*}
which proves \eqref{223.14}.

Fix $\delta\in(0,1)$. By \eqref{eq:sc-decay-log} in Lemma~\ref{lem223.1} and the explicit formula \eqref{221.7} for $U$, one has
\[
\max\left\{e^{U(t,0)},e^{w_{p,j}(t,0)}\right\}
\leq\frac{C_\delta}{1+|t|^{2-\delta}},
\qquad |t|<\frac{d_0}{\varepsilon_{p,j}}.
\]
Then, we have
\[
\bar g_{p,j}(t)
=\left(w_{p,j}(t,0)-U(t,0)\right)\times\int_0^1(1-s)
e^{(1-s)U(t,0)+s w_{p,j}(t,0)}\,ds.
\]
Consequently,
\[
|\bar g_{p,j}(t)|
\leq
\frac{C_\delta|w_{p,j}(t,0)-U(t,0)|}
     {1+|t|^{2-\delta}},
\]
including the points where $v_{p,j}=0$. This proves
\eqref{3.16}.

For $p\geq2$, $0\leq a<p$, it is easy to check
\[
 0\leq p[1-e^{p\log(1-a/p)+a}]
 \leq\begin{cases}a^2,&a\leq p/2,\\p\leq2a^2,&a>p/2.
 \end{cases}
\]
Taking $a=-w_{p,j}(t,0)$, we obtain
\begin{equation}\label{sc:scalar-first}
 |g^*_{p,j}(t)|
 =p\left[e^{w_{p,j}(t,0)}-\left(1+\frac{w_{p,j}(t,0)}p\right)^p\right]
 \leq2w_{p,j}(t,0)^2e^{w_{p,j}(t,0)}.
\end{equation}
By Lemma~\ref{lem223.1}, there exists $R_\delta>1$ such that
\[
-w_{p,j}(t,0)
\geq(2-\delta)\log|t|-C_\delta
\geq2,
\qquad
R_\delta\leq|t|<\frac{d_0}{\varepsilon_{p,j}}.
\]
Thus,
\[
 (a^2e^{-a})'\leq0\ (a\geq2)\quad\Longrightarrow\quad
 |g^*_{p,j}(t)|\leq \frac{C_\delta\log^2(1+|t|)}{1+|t|^{2-\delta}}, \qquad R_\delta\leq|t|<\frac{d_0}{\varepsilon_{p,j}}.
\]
For $|t|\leq R_\delta$, by \eqref{221.12} and $w_{p,j}(0)=0$, it holds
\[
|w_{p,j}(t,0)|
=\left|\int_0^t\partial_{z_1}w_{p,j}(s,0)\,ds\right|
\leq C_\delta|t|.
\]
Therefore, by \eqref{sc:scalar-first} and $w_{p,j}\leq0$, we obtain
\[
|g^*_{p,j}(t)|
\leq C_\delta|t|^2
\leq
\frac{C_\delta\log^2(1+|t|)}
     {1+|t|^{2-\delta}},
\qquad |t|\leq R_\delta.
\]
This proves \eqref{3.17}.

Finally, for every fixed $t\in\mathbb R$, it is easy to see that
$w_{p,j}(t,0)\to U(t,0)$ and
\[
p\log\left(1+\frac{w_{p,j}(t,0)}p\right)
-w_{p,j}(t,0)
=-\frac{w_{p,j}(t,0)^2}{2p}+O(p^{-2}).
\]
Then, it follows that
\[
g^*_{p,j}(t)
=e^{w_{p,j}(t,0)}
\left[-\frac{w_{p,j}(t,0)^2}{2}+O(p^{-1})\right]
\longrightarrow
-\frac{U(t,0)^2}{2}e^{U(t,0)},
\]
which proves \eqref{3.18}.
\end{proof}

The equation in Lemma~\ref{lem223.4} fits the weighted estimate
proved in Section~\ref{two}. We first verify its assumptions inspired by the idea in \cite{chen,linY}.
\begin{proposition}\label{prop223.5}
Let $v_{p,j}$ be as defined in \eqref{223.13}. Then for any
fixed small $d_0>0$ and  fixed $\tau\in(0,1)$, there exists
 $C>0$ such that
\begin{equation}\label{eq:sc-v-weighted}
|v_{p,j}(z)|
\leq C(1+|z|)^{\tau},
\qquad
z\in
B^+_{\frac{d_0}{\varepsilon_{p,j}}}(0)
\cup
D_{\frac{d_0}{\varepsilon_{p,j}}}(0),
\quad j=1,\ldots,k .
\end{equation}
\end{proposition}

\begin{proof}
Fix $0<\tau<1$, $0<\delta<1-\tau$, and $\eta\in(0,1)$.
Since $x_{p,j}$ is a boundary maximum, we have
\[
w_{p,j}(0)=U(0)=0,
\qquad
\partial_1w_{p,j}(0)=\partial_1U(0)=0,
\]
and hence
\[
v_{p,j}(0)=\partial_1v_{p,j}(0)=0.
\]
It follows from \eqref{sc:coarse-scale} that
\[
\varepsilon_{p,j}=\exp\bigl(-p/2+o(p)\bigr),
\qquad
\log\left(2+\frac{d_0}{\varepsilon_{p,j}}\right)=O(p).
\]
Thus, on
$B^+_{d_0/\varepsilon_{p,j}}(0)
 \cup D_{d_0/\varepsilon_{p,j}}(0)$, we obtain
\[
|U(z)|\leq C\log(2+|z|)\leq C\log\left(2+\frac{d_0}{\varepsilon_{p,j}}\right) \leq Cp,
\]
\begin{equation}\label{eq:sc-v-poly}
|v_{p,j}(z)|\leq p\bigl(|w_{p,j}(z)|+|U(z)|\bigr)\leq Cp^2.
\end{equation}

By Lemma~\ref{lem223.4}, we have
\[
|F^{(v)}_{p,j}|\leq Cp^2\varepsilon_{p,j}^2,
\qquad
|\mathbf E^{(v)}_{p,j}|\leq Cp\varepsilon_{p,j},
\qquad
\mathbf E^{(v)}_{p,j}\big|_{z_2=0}=0,
\]
and, for every fixed $R>0$,
\[
\|F^{(v)}_{p,j}\|_{C^{0,\eta}(\overline{B_R^+})}
+\|\mathbf E^{(v)}_{p,j}\|_{C^{0,\eta}(\overline{B_R^+})}
\leq C_{R,\eta}
\bigl(p^2\varepsilon_{p,j}^2+p\varepsilon_{p,j}\bigr)
\longrightarrow0.
\]
Moreover, \eqref{eq:sc-decay-log} in Lemma~\ref{lem223.1} and \eqref{3.16} and \eqref{3.17} in Lemma~\ref{lem223.4},
with exponent $\delta/2$, imply that for $ |t|<\frac{d_0}{\varepsilon_{p,j}} $,
\begin{equation}\label{eq:sc-v-coeff}
0\leq e^{U(t,0)}+\bar g_{p,j}(t) =\int_0^1 e^{(1-s)U(t,0)+s w_{p,j}(t,0)}\,ds \leq C_\delta(1+|t|)^{-2+\delta/2},
\end{equation}
\begin{equation}\label{eq:sc-v-boundary}
|g^*_{p,j}(t)| \leq C_\delta\log^2(2+|t|) (1+|t|)^{-2+\delta/2}\leq C_\delta(1+|t|)^{-2+\delta}.
\end{equation}

For every fixed $R>0$, \eqref{221.12} gives
\[
\|w_{p,j}(\cdot,0)\|_{C^1([-R,R])}\leq C_R,
\qquad
1+\frac{w_{p,j}(t,0)}p\geq\frac12
\quad(|t|\leq R)
\]
for all sufficiently large $p$. Therefore, the integral formula for
$\bar g_{p,j}$ shows
\[
\|\bar g_{p,j}\|_{C^{0,\eta}([-R,R])}
\leq C_{R,\eta}
\|w_{p,j}(\cdot,0)-U(\cdot,0)\|_{C^1([-R,R])}
\longrightarrow0.
\]
Also, the identity
\[
g^*_{p,j}(t)
=p\left[
\left(1+\frac{w_{p,j}(t,0)}p\right)^p
-e^{w_{p,j}(t,0)}
\right]
\]
implies
\[
\begin{aligned}
\frac{d}{dt}g^*_{p,j}(t)
&=p\left[
\left(1+\frac{w_{p,j}(t,0)}p\right)^{p-1}
-e^{w_{p,j}(t,0)}
\right]\partial_1w_{p,j}(t,0)\\
&=
\frac{
g^*_{p,j}(t)-w_{p,j}(t,0)e^{w_{p,j}(t,0)}
}{
1+w_{p,j}(t,0)/p
}
\partial_1w_{p,j}(t,0).
\end{aligned}
\]
Consequently,
\[
\|g^*_{p,j}\|_{C^{0,\eta}([-R,R])}
\leq C_{R,\eta}\|g^*_{p,j}\|_{C^1([-R,R])}
\leq C_{R,\eta}.
\]

Estimates \eqref{eq:sc-v-interior} and \eqref{eq:sc-v-poly} give \eqref{eq:wt-poly}, and \eqref{eq:sc-v-coeff} and \eqref{eq:sc-v-boundary} give the decay in \eqref{eq:wt-decay}. Applying Lemma~\ref{geom:weighted} to \eqref{223.14} with $M=2$, we obtain
\[
|v_{p,j}(z)|\leq C_\tau(1+|z|)^\tau,
\qquad
z\in B^+_{d_0/\varepsilon_{p,j}}(0)
\cup D_{d_0/\varepsilon_{p,j}}(0),
\qquad j=1,\ldots,k.
\]
\end{proof}

The weighted bound controls $v_{p,j}$ on every fixed half-ball. We next use local elliptic estimates to pass to the limit in \eqref{223.14} and identify the limit through Lemma~\ref{lem:w0}.

\begin{proposition}\label{prop223.6}
Let $v_{p,j}$ be defined in \eqref{223.13}. Then
\[
\lim\limits_{p\to+\infty}v_{p,j}= W_0
\quad\text{in }\;
C_{\mathrm{loc}}^{2}(\mathbb{R}_{+}^{2})
\cap
C_{\mathrm{loc}}^{1}(\overline{\mathbb{R}_{+}^{2}}),
\]
where $W_0$ is the function given in Lemma~\ref{lem:w0}, satisfying
\begin{equation*}
\begin{cases}
\Delta W_0=0
\ \ &\text{in }\mathbb{R}_{+}^{2},\\
\frac{\partial W_0}{\partial\nu_0}-e^{U}W_0
=-\frac12 U^{2}e^{U}
\ \ &\text{on }\partial\mathbb{R}_{+}^{2}.
\end{cases}
\end{equation*}
Moreover, for any fixed $\tau\in(0,1)$, there exists $C>0$
such that
\[
|W_0(z)|
\leq C(1+|z|)^{\tau},
\qquad
z\in\overline{\mathbb{R}_{+}^{2}}.
\]
\end{proposition}

\begin{proof}
Fix $R>0$, $q>2$, and $0<\eta<1-2/q$.
By \eqref{221.12} and Taylor's formula, uniformly on $D_{2R}$, we have
\[
g^*_{p,j}
=-\frac12w_{p,j}^2e^{w_{p,j}}+O_R(p^{-1}).
\]
Moreover,
\[
\frac{d}{dt}g^*_{p,j}(t)
=
\frac{
g^*_{p,j}(t)-w_{p,j}(t,0)e^{w_{p,j}(t,0)}
}{
1+w_{p,j}(t,0)/p
}
\partial_1w_{p,j}(t,0).
\]
Since $w_{p,j}\to U$ in $C^1(D_{2R})$, these identities imply
\begin{equation}\label{eq:sc-v-data-limit}
\begin{aligned}
e^U+\bar g_{p,j}
&=\int_0^1e^{(1-s)U+s w_{p,j}}\,ds
\longrightarrow e^U
&&\text{in }C^1(D_{2R}),\\
g^*_{p,j}
&\longrightarrow-\frac12U^2e^U
&&\text{in }C^1(D_{2R}).
\end{aligned}
\end{equation}
Also, from \eqref{221.12}, \eqref{geom:scaled-map} and \eqref{3.15}, we have
\begin{equation}\label{eq:sc-v-source-limit}
\|\mathsf A_{p,j}-I\|_{C^{1,\eta}(\overline{B_{2R}^+})}
+\|F^{(v)}_{p,j}\|_{C^{0,\eta}(\overline{B_{2R}^+})}
+\|\mathbf E^{(v)}_{p,j}\|_{C^{1,\eta}(\overline{B_{2R}^+})}
\leq C_R
\bigl(\varepsilon_{p,j}
+p^2\varepsilon_{p,j}^2+p\varepsilon_{p,j}\bigr)
\longrightarrow0,
\end{equation}
with
\[
\mathsf A_{p,j}=I,
\qquad
\mathbf E^{(v)}_{p,j}=0
\qquad\text{on }D_{2R}.
\]
Thus, it follows from \eqref{eq:sc-v-weighted} in Proposition~\ref{prop223.5} and \eqref{eq:sc-v-data-limit} that
\[
\|v_{p,j}\|_{L^\infty(B_{2R}^+)}
+\|(e^U+\bar g_{p,j})v_{p,j}+g^*_{p,j}\|_{L^\infty(D_{2R})}
\leq C_R.
\]
Then, local Neumann estimates for \eqref{223.14} and Sobolev
embedding show
\[
\begin{aligned}
\|v_{p,j}\|_{W^{1,q}(B_{3R/2}^+)}
&\leq C_R\Bigl(
1+\|F^{(v)}_{p,j}\|_{L^\infty(B_{2R}^+)}
+\|\mathbf E^{(v)}_{p,j}\|_{L^\infty(B_{2R}^+)}
\Bigr)
\leq C_R,\\
\|v_{p,j}\|_{C^{0,\eta}(\overline{B_{3R/2}^+})}
&\leq C_R\|v_{p,j}\|_{W^{1,q}(B_{3R/2}^+)}
\leq C_R.
\end{aligned}
\]
Consequently,
\[
\|(e^U+\bar g_{p,j})v_{p,j}+g^*_{p,j}\|_{C^{0,\eta}(D_{3R/2})}\leq
C_R\left(
1+\|v_{p,j}\|_{C^{0,\eta}(\overline{B_{3R/2}^+})}
\right)
\leq C_R.
\]
The boundary Schauder estimates now imply
\[
\|v_{p,j}\|_{C^{1,\eta}(\overline{B_R^+})}
\leq C_R\Bigl(
1+\|F^{(v)}_{p,j}\|_{C^{0,\eta}(\overline{B_{3R/2}^+})}+\|\mathbf E^{(v)}_{p,j}\|_{C^{0,\eta}(\overline{B_{3R/2}^+})}
\Bigr)
\leq C_R.
\]
The interior Schauder estimates further give
\[
\|v_{p,j}\|_{C^{2,\eta}(K)}\leq C_K,
\qquad K\subset \subset\mathbb R^2_+.
\]

Thus every sequence $p_n\to\infty$ admits a subsequence such that
\[
v_{p_{n_\ell},j}\longrightarrow V
\quad\text{in }\;
C^2_{\mathrm{loc}}(\mathbb R^2_+)
\cap C^1_{\mathrm{loc}}(\overline{\mathbb R^2_+}).
\]
Passing to the limit in \eqref{223.14} using \eqref{eq:sc-v-data-limit} and \eqref{eq:sc-v-source-limit}, we obtain
\[
\begin{cases}
\Delta V=0,
&\text{in }\mathbb R^2_+,\\[2mm]
\displaystyle
\partial_{\nu_0}V-e^UV=-\frac12U^2e^U,
&\text{on }\partial\mathbb R^2_+.
\end{cases}
\]
Furthermore,
\[
V(0)=\lim_{\ell\to\infty}v_{p_{n_\ell},j}(0)=0, \qquad \partial_1V(0) =\lim_{\ell\to\infty} \partial_1v_{p_{n_\ell},j}(0)=0,
\]
\[
|V(z)|=\lim_{\ell\to\infty}|v_{p_{n_\ell},j}(z)| \leq C_\tau(1+|z|)^\tau, \qquad 0<\tau<1.
\]
Therefore, by Lemma~\ref{lem:w0}, we have $V=W_0$. Since the initial sequence was arbitrary, we also obtain
\[
v_{p,j}\longrightarrow W_0
\quad\text{in }\;
C^2_{\mathrm{loc}}(\mathbb R^2_+)
\cap C^1_{\mathrm{loc}}(\overline{\mathbb R^2_+}),
\]
and
\[
|W_0(z)|\leq C_\tau(1+|z|)^\tau,
\qquad
z\in\overline{\mathbb R^2_+},
\quad 0<\tau<1.
\]
\end{proof}

To control the error in this first correction, define
\begin{equation}\label{eq:223.48}
k_{p,j}:=p\bigl(v_{p,j}-W_0\bigr),
\end{equation}
Thus $w_{p,j}=U+W_0/p+k_{p,j}/p^2$. We will obtain a weighted
bound for $k_{p,j}$ by deriving its equation and applying
Lemma~\ref{geom:weighted} once more.

\begin{lemma}\label{lem3.8}
Let $d_0>0$ be fixed sufficiently small, and fix
$\tau,\delta>0$ with $2\tau+\delta<1$. Then
\begin{equation}\label{3.xx1}
\begin{cases}
\operatorname{div}(\mathsf A_{p,j}\nabla k_{p,j})
=F^{(k)}_{p,j}+\operatorname{div}\mathbf E^{(k)}_{p,j}
&\text{in }
B^+_{\frac{d_0}{\varepsilon_{p,j}}}(0),\\
\frac{\partial k_{p,j}}{\partial\nu_0}
=e^Uk_{p,j}+h^*_{p,j}
&\text{on }
D_{\frac{d_0}{\varepsilon_{p,j}}}(0),
\end{cases}
\end{equation}
where $F^{(k)}_{p,j}(z):=
p^3\varepsilon_{p,j}^2\mathfrak h_{p,j}(z)
\left(1+\frac{w_{p,j}(z)}p\right)$
satisfies
\begin{equation*}
\|F^{(k)}_{p,j}\|_
{L^\infty(B^+_{d_0/\varepsilon_{p,j}}(0))}
=o(1),
\end{equation*}
and
\[
 \mathbf E^{(k)}_{p,j}=-p^2(\mathsf A_{p,j}-I)\nabla U-p(\mathsf A_{p,j}-I)\nabla W_0,
 \qquad |\mathbf E^{(k)}_{p,j}|\leq Cp^2\varepsilon_{p,j}.
\]
This vector field vanishes on $D_{d_0/\varepsilon_{p,j}}$.
Writing $z=(t,0)$ on the coordinate boundary, we have
\begin{equation}\label{3.xx4}
h^*_{p,j}(t)
=
O\left(
\frac{\log(2+|t|)}
{1+|t|^{\,2-\delta-2\tau}}
\right).
\end{equation}
\end{lemma}

\begin{proof}
By $k_{p,j}=p(v_{p,j}-W_0)$ and \eqref{223.14}, we have
\[
 \operatorname{div}(\mathsf A_{p,j}\nabla k_{p,j})
 =pF^{(v)}_{p,j}+\operatorname{div}
 [p\mathbf E^{(v)}_{p,j}-p(\mathsf A_{p,j}-I)\nabla W_0]
 =F^{(k)}_{p,j}+\operatorname{div}\mathbf E^{(k)}_{p,j}.
\]
By \eqref{geom:W0-gradient} and \eqref{sc:coarse-scale}, it follows that
\[
 \begin{gathered}
 |F^{(k)}_{p,j}|\leq Cp^3\varepsilon_{p,j}^2=o(1),\qquad
 |\mathbf E^{(k)}_{p,j}|\leq Cp^2\varepsilon_{p,j},\qquad
 \mathbf E^{(k)}_{p,j}|_{D_{d_0/\varepsilon_{p,j}}}=0,\\
 \|F^{(k)}_{p,j}\|_{C^{0,\eta}(\overline{B_R^+})}
 +\|\mathbf E^{(k)}_{p,j}\|_{C^{0,\eta}(\overline{B_R^+})}
 \leq C_{R,\eta}(p^3\varepsilon_{p,j}^2+p^2\varepsilon_{p,j})=o(1).
 \end{gathered}
\]
And on $D_{d_0/\varepsilon_{p,j}}$, we have
$\partial_{\nu_0}k_{p,j}=e^Uk_{p,j}+h^*_{p,j}$, where
\begin{equation}\label{3.xx5}
 h^*_{p,j}=p\bar g_{p,j}v_{p,j}+p(g^*_{p,j}+\tfrac12U^2e^U).
\end{equation}

Note that for $p\geq4$ and $0\leq a<p$, the following estimate holds
\begin{equation}\label{sc:scalar-second}
 \left|p^2[(1-a/p)^p-e^{-a}]+\tfrac12pa^2e^{-a}\right|
 \leq C(a^3+a^4)e^{-a}.
\end{equation}
Indeed, for $a\leq p/2$, we have
\[
 \begin{gathered}
 0\leq-p\log(1-\frac{a}{p})-a\leq \frac{a^2}{p},\qquad
 0\leq-p\log(1-\frac{a}{p})-a- \frac{a^2}{2p} \leq \frac{2a^3}{3p^2},\\
 p^2\left|e^{p\log(1-\frac{a}{p})+a}-1+\frac{a^2}{2p}\right|
 \leq\frac{p^2}{2}[-p\log(1-\frac{a}{p})-a]^2
 +p^2\left[-p\log(1-\frac{a}{p})-a- \frac{a^2}{2p}\right]
 \leq \frac{a^4}{2}+ \frac{2a^3}{3}.
 \end{gathered}
\]
For $a>p/2$, the left-hand side of \eqref{sc:scalar-second} is at most
$(p^2+pa^2/2)e^{-a}\leq3a^3e^{-a}$.

By \eqref{eq:sc-decay-log} in Lemma~\ref{lem223.1}, with exponent $\delta/2$, it follows that
\[
 |s|^me^s\leq C_{m,\delta}(1+|t|)^{-2+\delta},
 \quad m=0,\ldots,4,\quad \text{for every }
 s\text{ between }w_{p,j}(t,0)\text{ and }U(t,0).
\]
Then, with $a=-w_{p,j}(t,0)$ and $v_{p,j}=p(w_{p,j}-U)$, one has
\begin{equation}\label{eq:sc-hstar-parts}
\begin{aligned}
 \left|pg^*_{p,j}(t)+\tfrac12p w_{p,j}(t,0)^2e^{w_{p,j}(t,0)}\right|
 &\leq C_\delta(1+|t|)^{-2+\delta},\\
 p\left|w_{p,j}(t,0)^2e^{w_{p,j}(t,0)}-U(t,0)^2e^{U(t,0)}\right|
 &\leq C_\delta|v_{p,j}(t,0)|(1+|t|)^{-2+\delta},\\
 p|\bar g_{p,j}(t)v_{p,j}(t,0)|
 &\leq C_\delta|v_{p,j}(t,0)|^2(1+|t|)^{-2+\delta}.
\end{aligned}
\end{equation}
Using the three estimates in \eqref{eq:sc-hstar-parts} together with \eqref{3.xx5} and the bound \eqref{eq:sc-v-weighted} from Proposition~\ref{prop223.5}, we obtain
\begin{equation}\label{sc:hstar-uniform}
 |h^*_{p,j}(t)|\leq C_\delta(1+|v_{p,j}(t,0)|+|v_{p,j}(t,0)|^2)(1+|t|)^{-2+\delta}\leq C_{\delta,\tau}(1+|t|)^{-2+\delta+2\tau},
\end{equation}
which proves \eqref{3.xx4}.
\end{proof}

The decay of $h^*_{p,j}$ is sufficient for the same weighted
argument, provided its exponent is chosen before the desired growth
exponent for $k_{p,j}$.
\begin{proposition}\label{pro223.9}
Let $k_{p,j}$ be defined in \eqref{eq:223.48}. Then for any sufficiently
small fixed $d_0,\,\tau_1>0$, there exists a constant
$C>0$ such that
\begin{equation}\label{223.53}
    |k_{p,j}(z)|
    \leq C(1+|z|)^{\tau_1},
    \qquad
    z\in
    B_{\frac{d_0}{\varepsilon_{p,j}}}^{+}(0)
    \cup
    D_{\frac{d_0}{\varepsilon_{p,j}}}(0).
\end{equation}
As a consequence
\[
    w_{p,j}
    =
    U+\frac{W_0}{p}
    +O\left(\frac{1}{p^2}\right)
    \qquad
    \text{in } C_{\mathrm{loc}}^2(\mathbb{R}_+^2).
\]
\end{proposition}

\begin{proof}
Fix $0<\tau_1<1$ and choose $\tau,\delta>0$ such that
\[
2\tau+\delta+\tau_1<1.
\]
By \eqref{222.3} and \eqref{sc:coarse-scale}, we have
\[
|W_0(z)|
\leq C\log(2+|z|)
\leq C\log\left(2+\frac{d_0}{\varepsilon_{p,j}}\right)
\leq Cp
\]
on $B^+_{d_0/\varepsilon_{p,j}}(0)
\cup D_{d_0/\varepsilon_{p,j}}(0)$. Consequently,
\[
|k_{p,j}|
\leq p\bigl(|v_{p,j}|+|W_0|\bigr)\leq Cp^3,
\]
\[
k_{p,j}(0)
=p\bigl(v_{p,j}(0)-W_0(0)\bigr)=0,\qquad
\partial_1k_{p,j}(0)
=p\bigl(\partial_1v_{p,j}(0)-\partial_1W_0(0)\bigr)=0.
\]
It follows from Lemma~\ref{lem3.8} and \eqref{sc:hstar-uniform} that
\begin{equation}\label{eq:sc-k-data}
|F^{(k)}_{p,j}|\leq Cp^3\varepsilon_{p,j}^2,
\qquad
|\mathbf E^{(k)}_{p,j}|\leq Cp^2\varepsilon_{p,j},
\qquad
\mathbf E^{(k)}_{p,j}\big|_{z_2=0}=0,
\end{equation}
and
\begin{equation}\label{eq:sc-k-boundary}
e^{U(t,0)}+|h^*_{p,j}(t)|
\leq C(1+|t|)^{-2+\delta+2\tau},
\qquad
|t|<\frac{d_0}{\varepsilon_{p,j}}.
\end{equation}
Moreover, the explicit formulas for the interior terms imply, for every fixed $R>0$ and $\eta\in(0,1)$,
\begin{equation}\label{eq:sc-k-local}
\|F^{(k)}_{p,j}\|_{C^{0,\eta}(\overline{B_R^+})}
+\|\mathbf E^{(k)}_{p,j}\|_{C^{1,\eta}(\overline{B_R^+})}\leq
C_{R,\eta}
\bigl(p^3\varepsilon_{p,j}^2+p^2\varepsilon_{p,j}\bigr)
\longrightarrow0.
\end{equation}

By \eqref{3.xx5} and $w_{p,j}=U+v_{p,j}/p$, we have
\[
\begin{aligned}
h^*_{p,j}
={}&p^2\left[
\left(1+\frac{U}{p}+\frac{v_{p,j}}{p^2}\right)^p-e^U
\right]
-p e^U\left(v_{p,j}-\frac{U^2}{2}\right).
\end{aligned}
\]
And Proposition~\ref{prop223.6} shows
\[
\|v_{p,j}\|_{C^1\left(\overline{B_R^+}\right)}\leq C_R.
\]
Therefore, by Taylor's formula, it holds
\[
p\log\left(1+\frac{U}{p}+\frac{v_{p,j}}{p^2}\right)
=U+\frac{v_{p,j}-U^2/2}{p}
+\frac{U^3/3-Uv_{p,j}}{p^2}
+O_R(p^{-3})
\qquad\text{in }C^1(D_R).
\]
Expanding the exponential, we obtain
\[
\left\|
h^*_{p,j}
-e^U\left[
-Uv_{p,j}+\frac{U^3}{3}
+\frac12\left(v_{p,j}-\frac{U^2}{2}\right)^2
\right]
\right\|_{C^1(D_R)}
\leq\frac{C_R}{p}.
\]
Hence
\begin{equation}\label{eq:sc-hstar-local}
\|h^*_{p,j}\|_{C^{0,\eta}(D_R)}
\leq C_{R,\eta}\|h^*_{p,j}\|_{C^1(D_R)}
\leq C_{R,\eta}.
\end{equation}

The required interior bounds follow from \eqref{eq:sc-k-data} and \eqref{eq:sc-k-local}, and the boundary bounds from \eqref{eq:sc-k-boundary} and \eqref{eq:sc-hstar-local}. Since $\delta+2\tau<1-\tau_1$,
Lemma~\ref{geom:weighted} applies to \eqref{3.xx1}
with $M=3$ and boundary coefficient $e^U$, showing
\[
|k_{p,j}(z)|
\leq C_{\tau_1}(1+|z|)^{\tau_1},
\qquad
z\in B^+_{d_0/\varepsilon_{p,j}}(0)
\cup D_{d_0/\varepsilon_{p,j}}(0).
\]
This proves \eqref{223.53}.

For $K\subset \subset K'\subset \subset \mathbb R^2_+$,
interior Schauder estimates now give
\[
\|k_{p,j}\|_{C^2(K)}
\leq C_K\Bigl(
\|k_{p,j}\|_{L^\infty(K')}
+\|F^{(k)}_{p,j}\|_{C^{0,\eta}(K')}
+\|\mathbf E^{(k)}_{p,j}\|_{C^{1,\eta}(K')}
\Bigr)
\leq C_K.
\]
Finally, from
$w_{p,j}=U+W_0/p+k_{p,j}/p^2$, we have
\[
\left\|w_{p,j}-U-\frac{W_0}{p}\right\|_{C^2(K)}
=\frac1{p^2}\|k_{p,j}\|_{C^2(K)}
\leq\frac{C_K}{p^2},
\qquad K\subset \subset\mathbb R^2_+,
\]
which proves the asserted expansion.
\end{proof}

We now integrate the profile expansion to compute the first correction to the boundary mass. We split the rescaled boundary interval into two parts, apply Taylor's formula uniformly on the inner interval, and estimate the remaining integral using Lemma~\ref{lem223.1}.

\begin{proposition}\label{prop223.10}
For every sufficiently small fixed $d>0$ and every fixed
$\delta\in(0,1)$, one has
\begin{equation}\label{223.54}
\int_{D_{\frac{d}{\varepsilon_{p,j}}}(0)}
\left(1+\frac{w_{p,j}(t,0)}{p}\right)^p\,dt
=
2\pi\left(1-\frac{1+2\log 2}{p}\right)
+O\left(\frac{1}{p^{2-\delta}}\right),
\qquad j=1,\ldots,k.
\end{equation}
\end{proposition}

\begin{proof}
Fix $\delta\in(0,1)$ and choose $L>0$ such that \( L(1-\delta)>2-\delta \).
By \eqref{sc:coarse-scale}, for all sufficiently large $p$, we have
\[
p^L<\frac d{\varepsilon_{p,j}}.
\]
Since
\[
0<1+\frac{w_{p,j}}p\leq1,
\qquad
\left(1+\frac{w_{p,j}}p\right)^p\leq e^{w_{p,j}},
\]
then Lemma~\ref{lem223.1} implies
\begin{equation}\label{223.55}
\int_{p^L<|t|<d/\varepsilon_{p,j}}
\left(1+\frac{w_{p,j}(t,0)}p\right)^p\,dt
\leq
C\int_{|t|>p^L}(1+|t|)^{-2+\delta}\,dt
\leq Cp^{-L(1-\delta)}
=O(p^{-2+\delta}).
\end{equation}
Next, choose $ 0<\tau<\min\{L^{-1},1/2\}$, and choose $0<\tau_1<1$ sufficiently small for
Proposition~\ref{pro223.9}.
On $|t|\leq p^L$, it follows from Proposition~\ref{prop223.5} that
\[
\frac{|v_{p,j}(t,0)|}{p}
\leq Cp^{L\tau-1}=o(1),
\qquad
|w_{p,j}(t,0)|
\leq |U(t,0)|+1
\leq C\log p.
\]
Consequently,
\begin{equation*}
\sup_{|t|\leq p^L}
\frac{|w_{p,j}(t,0)|^m}{p}
\leq C\frac{(\log p)^m}{p}
\longrightarrow0,
\qquad m=1,2,3.
\end{equation*}

Using $w_{p,j}=U+v_{p,j}/p$, Taylor's formula implies that, on the same interval,
\[
\left|
p\log\left(1+\frac{w_{p,j}}p\right)
-U-\frac{v_{p,j}-U^2/2}{p}
\right|
\leq
\frac{|w_{p,j}^2-U^2|}{2p}
+\frac{C|w_{p,j}|^3}{p^2}
\leq
\frac C{p^2}\bigl(1+|U|^3+|v_{p,j}|^2\bigr),
\]
and
\[
\left|
p\log\left(1+\frac{w_{p,j}}p\right)-U
\right|
\leq\frac C p\bigl(1+|U|^2+|v_{p,j}|\bigr)
=o(1)
\]
uniformly for $|t|\leq p^L$.
Thus, using
\[
|e^s-1-s|\leq C|s|^2\quad(|s|\leq1),
\qquad
v_{p,j}=W_0+\frac{k_{p,j}}p,
\]
we obtain
\begin{equation}\label{sc:mass-Taylor-majorant}
\left|
\left(1+\frac{w_{p,j}}p\right)^p
-e^U\left(1+\frac{W_0-U^2/2}{p}\right)
\right|
\leq
\frac{Ce^U}{p^2}
\bigl(1+|U|^4+|v_{p,j}|^2+|k_{p,j}|\bigr).
\end{equation}

By the bounds \eqref{eq:sc-v-weighted} and \eqref{223.53} in Proposition \ref{prop223.5} and Proposition \ref{pro223.9}, we have
\[
|v_{p,j}(t,0)|^2\leq C(1+|t|)^{2\tau},
\qquad
|k_{p,j}(t,0)|\leq C(1+|t|)^{\tau_1}.
\]
Since $2\tau<1$ and $\tau_1<1$, it holds
\begin{equation}\label{eq:sc-log-majorant}
\begin{aligned}
&\int_{|t|\leq p^L}
(1+|\log|t||)\,e^{U(t,0)}
\bigl(
1+|U(t,0)|^4
+|v_{p,j}(t,0)|^2
+|k_{p,j}(t,0)|
\bigr)\,dt\\
&\quad\leq
C\int_{\mathbb R}
\frac{1+|\log|t||}{(1+|t|)^2}
\Bigl(
1+\log^4(2+|t|)
+(1+|t|)^{2\tau}
+(1+|t|)^{\tau_1}
\Bigr)\,dt\leq C.
\end{aligned}
\end{equation}
Therefore, integrating \eqref{sc:mass-Taylor-majorant}, we obtain
\begin{equation}\label{eq:sc-inner-mass}
\begin{aligned}
&\int_{|t|\leq p^L}
\left(1+\frac{w_{p,j}(t,0)}p\right)^p\,dt\\
&\qquad=
\int_{|t|\leq p^L}e^{U(t,0)}\,dt
+
\frac1p\int_{|t|\leq p^L}
e^{U(t,0)}
\left(W_0(t,0)-\frac{U(t,0)^2}{2}\right)\,dt
+O(p^{-2}).
\end{aligned}
\end{equation}
Moreover,
\begin{equation}\label{eq:sc-U-mass}
e^{U(t,0)}=\frac4{t^2+4},
\qquad
\int_{\mathbb R}e^{U(t,0)}\,dt=2\pi,
\end{equation}
by Lemma~\ref{lem:w0}, we have
\begin{equation}\label{eq:sc-U-tail}
\int_{|t|>p^L}e^{U(t,0)}\,dt+
\frac1p\int_{|t|>p^L}
e^{U(t,0)}
\left(|W_0(t,0)|+\frac{U(t,0)^2}{2}\right)\,dt
=O(p^{-2+\delta}).
\end{equation}
Combining \eqref{eq:sc-inner-mass}, \eqref{eq:sc-U-mass} and \eqref{eq:sc-U-tail}, we obtain
\begin{equation}\label{223.57}
\int_{|t|\leq p^L}
\left(1+\frac{w_{p,j}(t,0)}p\right)^p\,dt
=
2\pi+\frac1p\int_{\mathbb R}
e^{U(t,0)}
\left(W_0(t,0)-\frac{U(t,0)^2}{2}\right)\,dt
+O(p^{-2+\delta}).
\end{equation}

Finally, the boundary equation for $W_0$ in \eqref{221.18}, the divergence theorem,
and \eqref{222.3} imply
\[
\int_{D_R(0)}
e^{U(t,0)}
\left(W_0(t,0)-\frac{U(t,0)^2}{2}\right)\,dt
=\int_{D_R(0)}\partial_{\nu_0}W_0\,dt
=-\int_{S_R(0)}\partial_{\nu_S}W_0\,d\sigma
=-\pi a_0+o(1).
\]
Since
\[
\int_{\mathbb R}
e^{U(t,0)}
\left(|W_0(t,0)|+\frac{U(t,0)^2}{2}\right)\,dt
\leq
C\int_{\mathbb R}
\frac{\log^2(2+|t|)}{1+t^2}\,dt
<\infty,
\]
letting $R\to\infty$ gives
\begin{equation}\label{223.58}
\int_{\mathbb R}
e^{U(t,0)}
\left(W_0(t,0)-\frac{U(t,0)^2}{2}\right)\,dt
=-\pi a_0.
\end{equation}
Combining \eqref{223.55}, \eqref{223.57},
\eqref{223.58} and $a_0=2+4\log2$ from \eqref{2.14}, we conclude that
\[
\int_{D_{d/\varepsilon_{p,j}}(0)}
\left(1+\frac{w_{p,j}(t,0)}p\right)^p\,dt
=2\pi\left(1-\frac{1+2\log2}{p}\right)
+O(p^{-2+\delta}),
\]
which proves \eqref{223.54}.
\end{proof}

\subsection{Proof of Theorem \ref{Th222}}\label{se3.2}$\,$  \vskip 0.2cm

\begin{proof}[{\bf{Proof of Theorem \ref{Th222}}}]
Fix $\delta\in(0,1)$. Theorem~\ref{TA1} and the Green representation show
\begin{equation}\label{223.62}
 u_p(x_{p,j})=\sum_{l=1}^k\int_{I_d(x_{p,l})}
 G(y,x_{p,j})u_p(y)^p\,d\sigma_y+O\left( \frac{C^p}{p^p}\right).
\end{equation}
By \eqref{geom:green-split} and \eqref{geom:bessel} in Lemma~\ref{geom:green} and the change of variables in \eqref{eq:sc-density}, we have
\begin{equation}\label{eq:sc-self-decomposition}
 \begin{aligned}
 &\int_{I_d(x_{p,j})}G(y,x_{p,j})u_p(y)^p\,d\sigma_y\\
 &\quad=\frac{u_p(x_{p,j})}{p}\int_{|t|<d/\varepsilon_{p,j}}
 \left[-\frac{\log\varepsilon_{p,j}+\log|t|}{\pi}
 +b_0(\varepsilon_{p,j}|t|)\right.\\
 &\hspace{49mm}\left.+\mathscr H_j(c_{p,j}+\varepsilon_{p,j}t,c_{p,j})\right]
 \left(1+\frac{w_{p,j}(t,0)}p\right)^pdt.
 \end{aligned}
\end{equation}
From \eqref{geom:robin}, \eqref{sc:coarse-scale} and \eqref{3.9}, we obtain
\[
 \begin{aligned}
 &\left|\int_{|t|<d/\varepsilon_{p,j}}
 [b_0(\varepsilon_{p,j}|t|)+\mathscr H_j(c_{p,j}+\varepsilon_{p,j}t,c_{p,j})-R(x_{p,j})]
 \left(1+\frac{w_{p,j}(t,0)}p\right)^pdt\right|\\
 &\quad\leq C\varepsilon_{p,j}\int_{|t|<d/\varepsilon_{p,j}}
 |t|\left(1+\frac{w_{p,j}(t,0)}p\right)^pdt
 \leq C\varepsilon_{p,j}^{1-\gamma}=o(p^{-1}),\qquad0<\gamma<1.
 \end{aligned}
\]
Thus, Proposition~\ref{prop223.10} now implies
\begin{equation}\label{eq:sc-self-regular}
 \begin{aligned}
 &\int_{|t|<d/\varepsilon_{p,j}}
 [b_0(\varepsilon_{p,j}|t|)+\mathscr H_j(c_{p,j}+\varepsilon_{p,j}t,c_{p,j})]
 \left(1+\frac{w_{p,j}(t,0)}p\right)^pdt\\
 &\quad=2\pi R(x_{p,j})\left(1-\frac{1+2\log2}{p}\right)+o(p^{-1}).
 \end{aligned}
\end{equation}

Choose \( L > 0 \) such that $L(1-\delta)>2-\delta$. Applying the logarithmically weighted bound \eqref{eq:sc-log-majorant} to
\eqref{sc:mass-Taylor-majorant} and using \eqref{eq:sc-decay-power} on the tail, we obtain
\begin{equation}\label{eq:sc-log-integral}
 \begin{aligned}
 &\int_{|t|<d/\varepsilon_{p,j}}\log|t|
 \left(1+\frac{w_{p,j}(t,0)}p\right)^pdt\\
 &\quad=\int_{\mathbb R}\frac{4\log|t|}{t^2+4}\,dt
 +O(p^{-1}+p^{-L(1-\delta)}\log p)
 =2\pi\log2+O(p^{-1+\delta}).
 \end{aligned}
\end{equation}
Here we use that $\displaystyle\int_0^\infty(1+s^2)^{-1}\log s\,ds=0$ under $s\mapsto1/s$.
Substituting \eqref{223.54}, \eqref{eq:sc-self-regular} and \eqref{eq:sc-log-integral} into \eqref{eq:sc-self-decomposition}, we find
\begin{equation}\label{eq:sc-self-expansion}
 \begin{aligned}
 &\int_{I_d(x_{p,j})}G(y,x_{p,j})u_p(y)^p\,d\sigma_y\\
 &\quad=\frac{u_p(x_{p,j})}{p}\left[2\pi R(x_{p,j})-2\log2+O(p^{-1+\delta})\right.\\
 &\hspace{38mm}\left.-2\log\varepsilon_{p,j}
 \left(1-\frac{1+2\log2}{p}+O(p^{-2+\delta})\right)\right].
 \end{aligned}
\end{equation}
For $l\ne j$, separation, \eqref{3.9} and \eqref{223.54} imply
\begin{equation}\label{eq:sc-distinct-expansion}
 \int_{I_d(x_{p,l})}G(y,x_{p,j})u_p(y)^p\,d\sigma_y
 =\frac{u_p(x_{p,l})}{p}[2\pi G(x_{p,l},x_{p,j})+O(p^{-1})].
\end{equation}
Since $u_p(x_{p,l})/u_p(x_{p,j})=O(1)$, substituting \eqref{eq:sc-self-expansion} and \eqref{eq:sc-distinct-expansion} into \eqref{223.62} gives
\[
 1=-\frac{2\log\varepsilon_{p,j}}p(1+O(p^{-1}))+O(p^{-1}),
\]
and hence
\begin{equation}\label{3.68}
 \log\varepsilon_{p,j}=-\frac{p}{2}+O(1).
\end{equation}
The identity $p\varepsilon_{p,j}u_p(x_{p,j})^{p-1}=1$ implies
\begin{equation*}
 \begin{gathered}
 \log u_p(x_{p,j})=\tfrac12-\frac{\log p}{p-1}+O(p^{-1}),\\
 \frac{u_p(x_{p,l})}{u_p(x_{p,j})}
 =\exp(\log u_p(x_{p,l})-\log u_p(x_{p,j}))=1+O(p^{-1}),
 \end{gathered}
\end{equation*}
and therefore
\begin{equation}\label{3.70}
 \int_{I_d(x_{p,l})}G(y,x_{p,j})u_p(y)^p\,d\sigma_y
 =\frac{u_p(x_{p,j})}{p}\big[2\pi G(x_{p,l},x_{p,j})+O(p^{-1})\big],\qquad l\ne j.
\end{equation}
Recall that $\Psi_{k,j}(x_p)=R(x_{p,j})+\displaystyle\sum_{l\ne j}G(x_{p,l},x_{p,j})$. Substituting \eqref{eq:sc-self-expansion} and \eqref{3.70} into \eqref{223.62}, we have
\begin{equation*}
 \begin{aligned}
 1={}&\frac{2\pi\Psi_{k,j}(x_p)-2\log2}{p}
 -\frac{2\log\varepsilon_{p,j}}p
 \left(1-\frac{1+2\log2}{p}+O(p^{-2+\delta})\right)
 +O(p^{-2+\delta}).
 \end{aligned}
\end{equation*}
Thus
\begin{equation*}
 \begin{aligned}
 \log\varepsilon_{p,j}
 &=-\frac p2 \frac{1-[2\pi\Psi_{k,j}(x_p)-2\log2]/p+O(p^{-2+\delta})}
 {1-(1+2\log2)/p+O(p^{-2+\delta})}\\
 &=-\frac{p}{2}+\pi\Psi_{k,j}(x_p)-2\log2-\frac{1}{2}+O(p^{-1+\delta}),
 \end{aligned}
\end{equation*}
\begin{equation*}
 \log u_p(x_{p,j})=-\frac{\log p+\log\varepsilon_{p,j}}{p-1}
 =\frac12-\frac{\log p}{p-1}
 +\frac{1+2\log2-\pi\Psi_{k,j}(x_p)}p+O(p^{-2+\delta}).
\end{equation*}
Exponentiating and using $(\log p)^2/p^2=O(p^{-2+\delta})$, it follows
\begin{equation}\label{eq:sc-peak-expansions}
 \begin{aligned}
 u_p(x_{p,j})
 &=\sqrt e\left[1-\frac{\log p}{p-1}
 +\frac{1+2\log2-\pi\Psi_{k,j}(x_p)}p\right]+O(p^{-2+\delta}),\\
 \varepsilon_{p,j}
 &=e^{-p/2}\left[e^{\pi\Psi_{k,j}(x_p)-2\log2-1/2}+O(p^{-1+\delta})\right],\\
 \frac{\varepsilon_{p,j}}{\varepsilon_{p,s}}
 &=e^{\pi(\Psi_{k,j}(x_p)-\Psi_{k,s}(x_p))}+O(p^{-1+\delta}).
 \end{aligned}
\end{equation}
These are \eqref{221.14}, \eqref{eq222222} and \eqref{221.16}. Then Lemma~\ref{lem:w0} and
Proposition~\ref{pro223.9} give \eqref{221.17} and \eqref{221.18}.
Finally, by the continuity of \( \Psi_{k,j} \), we have
\[
 \begin{gathered}
 \Psi_{k,j}(x_p)-\Psi_{k,j}(x_\infty)=o(1),\qquad
 p^{-1}[\Psi_{k,j}(x_p)-\Psi_{k,j}(x_\infty)]=o(p^{-1}),\\
 e^{\pi\Psi_{k,j}(x_p)}=e^{\pi\Psi_{k,j}(x_\infty)}+o(1).
 \end{gathered}
\]
Substitution implies the stated expansions at $x_\infty$.
\end{proof}

\subsection{Exterior expansion and the position identity} $\,$  \vskip 0.2cm

Since $\varepsilon_{p,j}$ decays exponentially in $p$, a slight decrease in its exponent allows an additional factor of $p^{-1}$ in the estimate. This gives the following direct consequence of Lemma~\ref{lem223.3}.

\begin{lemma}
For any fixed small $d>0$ and any $\alpha\in(0,1)$, there exists
a sufficiently small fixed constant $\delta>0$ such that
\begin{equation}\label{223.71}
u_p(x) = \sum_{j=1}^{k} C_{p,j} G(x_{p,j}, x)
+ O\!\left( \sum_{j=1}^{k} \frac{\varepsilon_{p,j}^{\alpha}}{p^{2-\delta}} \right)
\quad \text{in } C^{1}\!\left( \Omega \setminus \bigcup_{j=1}^{k} B_{2d}(x_{p,j}) \right),
\end{equation}
where $C_{p,j}$ are the constants defined in \eqref{223.2}.
\end{lemma}

\begin{proof}
Choose $\alpha<\beta<1$ and fix $0<\delta<1$.
By Lemma~\ref{lem223.3}, we have
\[
\left\|
u_p-\sum_{j=1}^k C_{p,j}G(x_{p,j},\cdot)
\right\|_{
C^1(\overline\Omega\setminus\bigcup_{j=1}^k B_{2d}(x_{p,j}))
}
=o\left(
\sum_{j=1}^k\frac{\varepsilon_{p,j}^{\beta}}p
\right).
\]
It follows from \eqref{sc:coarse-scale} that
\[
0\leq
\frac{
\displaystyle\sum_{j=1}^k\varepsilon_{p,j}^{\beta}/p
}{
\displaystyle\sum_{j=1}^k
\varepsilon_{p,j}^{\alpha}/p^{2-\delta}
}
\leq
\max_{1\leq j\leq k}
p^{1-\delta}\varepsilon_{p,j}^{\beta-\alpha}
\longrightarrow0,
\]
which proves \eqref{223.71}.
\end{proof}

We next differentiate the boundary Green representation in
arclength and integrate it against $u_p^p$. Symmetry cancels the
singular self-interaction. The remaining terms give the following
relation between the peak positions.
\begin{proposition}
For any fixed $\alpha\in(0,1)$ and $j=1,\ldots,k$, there exists a
 small fixed constant $\delta>0$ such that
\begin{equation}\label{223.75}
C_{p,j}\partial_{\tau_j}R(x_{p,j})
+2\sum_{\substack{m=1\\ m\neq j}}^k
C_{p,m}D_{\tau_j}G(x_{p,m},x_{p,j})
=
O\left(\frac{\varepsilon_p^\alpha}{p^{2-\delta}}\right),
\end{equation}
where $C_{p,j}$ are the constants defined in \eqref{223.2} and $\varepsilon_p:=\max\{\varepsilon_{p,1},\ldots,\varepsilon_{p,k}\}.$
\end{proposition}

\begin{proof}
Fix $\alpha<\beta<1$, $0<\gamma<1-\beta$ and $0<\delta<1$.
For $f\in C^1([a,b])$ and \( s \in ( a, b)\), we have
\[
 \sup_{\zeta>0}\left|\int_{\substack{a<t<b\\|s-t|>\zeta}}
 \frac{f(t)}{s-t}\,dt\right|
 \leq(b-a)\|f'\|_\infty+
 \|f\|_\infty\left|\log\frac{s-a}{b-s}\right|\in L^1(a,b).
\]
The dominated convergence justifies the integrated principal values in
\begin{equation}\label{detail:single-position-identity}
 \begin{aligned}
 \frac{[u_p(\gamma_j(s))^{p+1}]_{c_{p,j}-d}^{c_{p,j}+d}}{p+1}
 &=\int_{I_d(x_{p,j})}u_p(x)^p\partial_{\tau_j}u_p(x)\,d\sigma_x\\
 &=\int_{I_d(x_{p,j})}u_p(x)^p
 \left[\operatorname{p.v.}\int_{\partial\Omega}
 D_{\tau_j}G(y,x)u_p(y)^p\,d\sigma_y\right]d\sigma_x.
 \end{aligned}
\end{equation}
For every $\zeta>0$, antisymmetry gives
\[
 \iint_{\substack{|s-c_{p,j}|,|t-c_{p,j}|<d\\|s-t|>\zeta}}
 \partial_s[\pi^{-1}K_0(|s-t|)]
 u_p(\gamma_j(s))^pu_p(\gamma_j(t))^p\,ds\,dt=0.
\]
Therefore, with the physical kernel in \eqref{bdry}, we obtain
\begin{equation}\label{eq:sc-self-pv}
 \begin{aligned}
 &\int_{I_d(x_{p,j})}u_p(x)^p
 \left[\operatorname{p.v.}\int_{I_d(x_{p,j})}
 D_{\tau_j}G(y,x)u_p(y)^p\,d\sigma_y\right]d\sigma_x\\
 &\quad=\frac12\iint_{I_d(x_{p,j})^2}
 (D_{\tau_j,x}+D_{\tau_j,y})\mathscr{\widehat H}_j(y,x)
 u_p(y)^pu_p(x)^p\,d\sigma_y\,d\sigma_x.
 \end{aligned}
\end{equation}
By \eqref{eq:sc-decay-power} in Lemma~\ref{lem223.1}, together with \eqref{eq:sc-density} and \eqref{eq:sc-C-leading}, we have
\[
 \int_{I_d(x_{p,m})}|\gamma_m^{-1}(y)-c_{p,m}|^\beta
 u_p(y)^p\,d\sigma_y
 \leq\frac{C\varepsilon_{p,m}^\beta}{p}
 \int_{\mathbb R}(1+|t|)^{-2+\gamma+\beta}\,dt
 \leq\frac{C\varepsilon_p^\beta}{p},\qquad C_{p,m}\sim p^{-1}.
\]
The kernel regularity and \eqref{geom:robin} show
\begin{equation}\label{eq:sc-position-self}
 \frac12\iint_{I_d(x_{p,j})^2}
 (D_{\tau_j,x}+D_{\tau_j,y})\mathscr{\widehat H}_j(y,x)
 u_p(y)^pu_p(x)^p\,d\sigma_y\,d\sigma_x
 =\frac12C_{p,j}^2\partial_{\tau_j}R(x_{p,j})
 +O\left(\frac{\varepsilon_p^\beta}{p^2}\right),
\end{equation}
and for \( m \neq j\),
\begin{equation}\label{eq:sc-position-distinct}
 \int_{I_d(x_{p,j})}\int_{I_d(x_{p,m})}
 D_{\tau_j}G(y,x)u_p(y)^pu_p(x)^p\,d\sigma_y\,d\sigma_x
 =C_{p,j}C_{p,m}D_{\tau_j}G(x_{p,m},x_{p,j})
 +O\left(\frac{\varepsilon_p^\beta}{p^2}\right).
\end{equation}
By \eqref{221.8}, $u_p\leq C_d/p$ off the inner intervals.
Splitting at $I_{d/2}(x_{p,j})$ gives
\begin{equation}\label{eq:sc-position-exterior}
 \begin{aligned}
 &\left|\int_{I_d(x_{p,j})}
 \int_{\partial\Omega\setminus\bigcup_{m=1}^kI_d(x_{p,m})}
 D_{\tau_j}G(y,x)u_p(y)^pu_p(x)^p\,d\sigma_y\,d\sigma_x\right|\\
 &\quad\leq\frac Cp(C_d/p)^p
 +C(C_d/p)^{2p}\left(1+\int_0^d\int_0^d\frac{dr\,ds}{r+s}\right)
 \leq\frac Cp(C_d/p)^p+C(C_d/p)^{2p},
 \end{aligned}
\end{equation}
since $\displaystyle\int_0^d\int_0^d(r+s)^{-1}\,dr\,ds=2d\log2$.
Moreover, we have
\begin{equation}\label{eq:sc-position-endpoints}
 \left|\frac{[u_p(\gamma_j(s))^{p+1}]_{c_{p,j}-d}^{c_{p,j}+d}}{p+1}\right|
 \leq\frac2{p+1} \left(\frac{C_d}{p}\right)^{p+1},\qquad
 p^2 \left(\frac{C_d}{p}\right)^p\varepsilon_p^{-\beta}\to0
 \quad\text{by \eqref{3.68}}.
\end{equation}
Substituting \eqref{eq:sc-self-pv} and the estimates \eqref{eq:sc-position-self}, \eqref{eq:sc-position-distinct}, \eqref{eq:sc-position-exterior} and \eqref{eq:sc-position-endpoints} into \eqref{detail:single-position-identity}, we get
\[
 \tfrac12C_{p,j}^2\partial_{\tau_j}R(x_{p,j})
 +C_{p,j}\sum_{m\ne j}C_{p,m}D_{\tau_j}G(x_{p,m},x_{p,j})
 =O\left(\frac{\varepsilon_p^\beta}{p^2}\right).
\]
Since $C_{p,j}\sim p^{-1}$ and
$p^{1-\delta}\varepsilon_p^{\beta-\alpha}\to0$, it follows
\[
 C_{p,j}\partial_{\tau_j}R(x_{p,j})
 +2\sum_{m\ne j}C_{p,m}D_{\tau_j}G(x_{p,m},x_{p,j})
 =O\left(\frac{\varepsilon_p^\beta}{p}\right)
 =O\left(\frac{\varepsilon_p^\alpha}{p^{2-\delta}}\right).
\]
\end{proof}

\subsection{Proof of Corollary \ref{co3.1}} $\,$  \vskip 0.2cm

\begin{proof}[{\bf{Proof of Corollary \ref{co3.1}}}]
Fix $\alpha\in(0,1)$ and choose $\delta\in(0,1)$ so that
\eqref{223.75} holds for every $j$.
By \eqref{221.14}, \eqref{223.2} and \eqref{223.54}, we have
\[
 \begin{gathered}
 C_{p,j}=\frac{2\pi\sqrt e}{p}
 \left[1-\frac{\log p}{p-1}-\frac{\pi\Psi_{k,j}(x_p)}p
 +O(p^{-2+\delta})\right],\\
 C_{p,m}-C_{p,j}
 =-\frac{2\pi^2\sqrt e}{p^2}
 [\Psi_{k,m}(x_p)-\Psi_{k,j}(x_p)]+O(p^{-3+\delta}),\qquad
 C_{p,m}/C_{p,j}=1+O(p^{-1}).
 \end{gathered}
\]
Division of \eqref{223.75} by $C_{p,j}\sim p^{-1}$ shows
\[
 \begin{aligned}
 \partial_{\tau_j}\Psi_k(x_p)
 &=2\sum_{m\ne j}\left(1-\frac{C_{p,m}}{C_{p,j}}\right)
 D_{\tau_j}G(x_{p,m},x_{p,j})
 +O\left(\frac{\varepsilon_p^\alpha}{p^{1-\delta}}\right)
 =O(p^{-1}).
 \end{aligned}
\]
For $\widehat\Psi(s_1,\ldots,s_k)
=\Psi_k(\gamma_1(s_1),\ldots,\gamma_k(s_k))$, the non-degeneracy implies
\[
 \begin{gathered}
 \nabla\widehat\Psi(0)=0,\qquad\det D^2\widehat\Psi(0)\ne0,\\
 \nabla\widehat\Psi(c_{p,1},\ldots,c_{p,k})
 =\left[\int_0^1D^2\widehat\Psi(tc_{p,1},\ldots,tc_{p,k})\,dt\right]
 \begin{pmatrix}c_{p,1}\\ \vdots\\c_{p,k}\end{pmatrix}.
 \end{gathered}
\]
Since
\[
\int_0^1D^2\widehat\Psi(tc_{p,1},\ldots,tc_{p,k})\,dt \longrightarrow D^2\widehat\Psi(0),
\]
we then obtain
\[
 |x_p-x_\infty|\leq\left(\sum_{j=1}^k|c_{p,j}|^2
 \right)^{1/2}\leq2\|(D^2\widehat\Psi(0))^{-1}\| \cdot |\nabla\widehat\Psi(c_{p,1},\ldots,c_{p,k})|=O(p^{-1}),
\]
\[
 |\Psi_{k,j}(x_p)-\Psi_{k,j}(x_\infty)|\leq C\left(\sum_{m=1}^k|c_{p,m}|^2\right)^{1/2}=O(p^{-1}).
\]
Then, substitution in \eqref{221.14}, \eqref{eq222222} and \eqref{221.16} contributes respectively
$O(p^{-2})$, $e^{-p/2}O(p^{-1})$ and $O(p^{-1})$, within the stated remainders.
\end{proof}

\vskip 0.5cm

\section{Common boundary integral identities and estimates}\label{sec:common-boundary}

This section develops a common set of boundary integral identities and estimates for the subsequent proofs of non-degeneracy and local uniqueness. We begin with prescribed boundary centres, scales and profiles, treating centre displacements and logarithmic scale changes as free parameters. Using boundary coordinate changes, we compare the associated kernels and boundary measures on common reference domains and derive both finite difference and first variation estimates. We then obtain exact boundary identities for functions satisfying the interior equation, retaining the residual in the nonlinear boundary condition. Finally, we establish a uniform a priori estimate for the logarithmic integral equation on expanding intervals. The decay, normalization and residual conditions required by the common estimates will be verified separately in the two applications.

\subsection{Finite difference estimates}\label{4.1}$\,$ \vskip 0.2cm

\label{common:parameters-section}
Fix distinct boundary points $a_1,\ldots,a_k$ and the arclength charts $\gamma_j$ satisfying $\gamma_j(0)=a_j$. For each \(j\), prescribe centre coordinates $c_{p,j}^{(1)}\to0$ and positive scales $\varepsilon_{p,j}^{(1)}\sim e^{-p/2}$. Let $d_{p,j}$ and $\lambda_{p,j}$ be free increments tending to zero as \(p\to\infty\), and define
\[
 c_{p,j}^{(2)}=c_{p,j}^{(1)}+d_{p,j},\qquad
 \varepsilon_{p,j}^{(2)}=\varepsilon_{p,j}^{(1)}e^{\lambda_{p,j}}.
\]
The corresponding boundary points are
\[
x_{p,j}^{(\ell)}=\gamma_j(c_{p,j}^{(\ell)}),\quad \ell=1,2.
\]
Define the associated height parameters by
\[
 m_{p,j}^{(\ell)}=(p\varepsilon_{p,j}^{(\ell)})^{-1/(p-1)},
\]
so that
\begin{equation}\label{eq:common-scale-law}
 \qquad p\varepsilon_{p,j}^{(\ell)}(m_{p,j}^{(\ell)})^{p-1}=1.
\end{equation}
We prescribe these parameters independently of any solution of \eqref{Cmain}. Since \(\lambda_{p,j}\to0\), the scale assumptions imply
\begin{equation}\label{lu:scales-input}
 \varepsilon_p:=\max_{\ell,j}\varepsilon_{p,j}^{(\ell)}\sim e^{-p/2},\qquad
 c\varepsilon_p\leq\varepsilon_{p,j}^{(\ell)}\leq\varepsilon_p,\qquad
 \frac{\varepsilon_{p,j}^{(2)}}{\varepsilon_{p,j}^{(1)}}\longrightarrow1,
\end{equation}
where \(c>0\) is independent of \(p\), \(j\), and \(\ell\). The last limit compares the two scales with the same index \(j\). For scales associated with different indices \(j\), we use only the uniform comparability stated in \eqref{lu:scales-input}.

For each $p,j$ and $\ell=1,2$, let $w_{p,j}^{(\ell)}(\cdot,0)\in C^1([-L_{p,j},L_{p,j}])$, where $L_{p,j}$ is the common rescaled radius defined below. We retain the notation \((t,0)\) to indicate evaluation on the boundary, consistently with the later applications. Assume that $w_{p,j}^{(\ell)}(t,0)>-p$ for every $|t|\leq L_{p,j}$ and
\begin{equation}\label{eq:common-local}
w_{p,j}^{(\ell)}(t,0)\to U(t,0) \qquad \text{in } C^1
\end{equation}
on every fixed bounded interval as \(p\to\infty\). On the full common intervals, we also assume that
\begin{equation}\label{eq:common-decay}
 w_{p,j}^{(\ell)}(t,0)\leq C-\left(2-\frac{\gamma}{2}\right)\log(1+|t|),\qquad \gamma=1/8,
\end{equation}
where \(C\) is independent of \(p\).

When applying the uniform a priori estimate for the logarithmic integral equation in Section~\ref{lu:inv}, we additionally require
\begin{equation}\label{lu:normalization}
 w_{p,j}^{(\ell)}(0,0)=\partial_1w_{p,j}^{(\ell)}(0,0)=0.
\end{equation}
The difference \(g\) between two profiles satisfying \eqref{lu:normalization} then satisfies \(g(0)=g'(0)=0\). The same conditions hold for the first variation of a family of profiles that preserves this normalization. These conditions allow us to apply the estimate in Section~\ref{lu:inv} to control \(g\) by the residual in its integral equation. The geometric calculations, density estimates and exact boundary identities also hold for
unnormalized profiles.

In the fixed arclength coordinates, set
\begin{equation}\label{lu:parameters}
 \begin{gathered}
 d_{p,j}=c_{p,j}^{(2)}-c_{p,j}^{(1)},\qquad
 \lambda_{p,j}=\log\frac{\varepsilon_{p,j}^{(2)}}{\varepsilon_{p,j}^{(1)}},
 \qquad q_{p,j}=e^{\lambda_{p,j}},\\
 d_p=\sum_j|d_{p,j}|,\qquad
 \ell_p=\sum_j|\lambda_{p,j}|,\qquad
 D_p=d_p+\ell_p.
 \end{gathered}
\end{equation}

Under the preceding assumptions, the following parameter and geometric relations hold.

\begin{lemma}\label{common:parameter-comparison}

It holds $D_p\to0$. And the height parameters satisfy
\begin{equation}\label{lu:height-difference}
 m_{p,j}^{(2)}
 =m_{p,j}^{(1)}e^{-\lambda_{p,j}/(p-1)},\qquad
 |m_{p,j}^{(1)}-m_{p,j}^{(2)}|
 \leq \frac{C|\lambda_{p,j}|}{p},\qquad
 \left|
 \frac{m_{p,m}^{(1)}}{m_{p,j}^{(1)}}
 -\frac{m_{p,m}^{(2)}}{m_{p,j}^{(2)}}
 \right|
 \leq \frac{C\ell_p}{p}.
\end{equation}
\end{lemma}
\begin{proof}
It is easy to see that
\begin{equation}\label{eq:height-ratios}
 \begin{gathered}
 D_p=\sum_j(|d_{p,j}|+|\lambda_{p,j}|)\longrightarrow0,\qquad
 m_{p,j}^{(\ell)}=(p\varepsilon_{p,j}^{(\ell)})^{-1/(p-1)}\longrightarrow\sqrt e,\\
 \frac{m_{p,j}^{(2)}}{m_{p,j}^{(1)}}=e^{-\lambda_{p,j}/(p-1)},\qquad
 \frac{m_{p,m}^{(2)}}{m_{p,j}^{(2)}}
 =\frac{m_{p,m}^{(1)}}{m_{p,j}^{(1)}}
 e^{(\lambda_{p,j}-\lambda_{p,m})/(p-1)}.
 \end{gathered}
\end{equation}
The uniformly bounded heights and ratios, together with
$|e^r-1|\leq C|r|$ for $|r|\leq1$, imply \eqref{lu:height-difference}.
\end{proof}

Fix $\rho>0$ sufficiently small so that the boundary arcs of arclength radius $8\rho$ centred at the points $a_j$ are contained in disjoint charts on which all local kernel decompositions hold. For sufficiently large $p$, we have
\[
 |x_{p,j}^{(\ell)}-a_j|<\rho/8,
 \qquad
 \frac34\leq q_{p,j}\leq\frac43.
\]
Let $\chi$ be a smooth cut-off function satisfying $\chi(r)=1$ for $|r|\leq2\rho$ and $\chi(r)=0$ for $|r|\geq3\rho$. Define a map $T_p:\partial\Omega\to\partial\Omega$ by
\begin{equation}\label{lu:T}
 T_p\left(\gamma_j(c_{p,j}^{(1)}+r)\right)
 =
 \gamma_j\left(
 c_{p,j}^{(1)}+r
 +\chi(r)\left[d_{p,j}+(q_{p,j}-1)r\right]
 \right)
\end{equation}
in each chart, and set $T_p=\mathrm{id}$ elsewhere on $\partial\Omega$. This map allows us to compare the boundary integrals for the two sets of centres and their associated scales over a common domain.

Define
\[
 I_{p,j}^{(1)}=I_\rho(x_{p,j}^{(1)}),
 \qquad
 I_{p,j}^{(2)}=T_p(I_{p,j}^{(1)}),
 \qquad
 L_{p,j}=\frac{\rho}{\varepsilon_{p,j}^{(1)}}.
\]
For $\ell=1,2$, also define
\[
 y_{p,j}^{(\ell)}(t)
 =
 \gamma_j\left(
 c_{p,j}^{(\ell)}+\varepsilon_{p,j}^{(\ell)}t
 \right),
 \qquad |t|\leq L_{p,j}.
\]

\begin{lemma}\label{common:boundary-map}
For sufficiently large $p$, the map $T_p$ satisfies
\begin{equation}\label{eq:est}
    \|T_p-\mathrm{id}\|_{C^2(\partial\Omega)}
 \leq CD_p,
 \qquad
 \|J_{T_p}-1\|_{L^\infty(\partial\Omega)}
 \leq CD_p<\frac12,
\end{equation}
and is an orientation preserving diffeomorphism of $\partial\Omega$. Moreover,
\begin{equation}\label{lu:intervals}
 T_p\left(I_{p,j}^{(1)}\right)
 =
 I_{p,j}^{(2)}
 =
 I_{q_{p,j}\rho}(x_{p,j}^{(2)}).
\end{equation}
In particular, for $\ell=1,2$, the map $t\mapsto y_{p,j}^{(\ell)}(t)$ parameterizes $I_{p,j}^{(\ell)}$ over $(-L_{p,j},L_{p,j})$, and
\[
 T_p\left(y_{p,j}^{(1)}(t)\right)
 =
 y_{p,j}^{(2)}(t),
 \qquad |t|<L_{p,j}.
\]
\end{lemma}

\begin{proof}
Since $q_{p,j}=e^{\lambda_{p,j}}$ and $\lambda_{p,j}\to0$, we have
\[
 |q_{p,j}-1|
 =\left|\lambda_{p,j}\int_0^1e^{\vartheta\lambda_{p,j}}
 \,d\vartheta\right|
 \leq e^{|\lambda_{p,j}|}|\lambda_{p,j}|
 \leq C|\lambda_{p,j}|.
\]
The cutoff in \eqref{lu:T} satisfies
\[
 \begin{aligned}
 \partial_r\{\chi(r)[d_{p,j}+(q_{p,j}-1)r]\}
 &=\chi'(r)[d_{p,j}+(q_{p,j}-1)r]
   +\chi(r)(q_{p,j}-1),\\
 \partial_r^2\{\chi(r)[d_{p,j}+(q_{p,j}-1)r]\}
 &=\chi''(r)[d_{p,j}+(q_{p,j}-1)r]
   +2\chi'(r)(q_{p,j}-1).
 \end{aligned}
\]
Since $\chi=0$ for $|r|\geq3\rho$ and $\rho$ is fixed, it follows that
\[
 \max_{0\leq i\leq2}\sup_r
 \left|\partial_r^i
 \{\chi(r)[d_{p,j}+(q_{p,j}-1)r]\}\right|
 \leq C(|d_{p,j}|+|q_{p,j}-1|)
 \leq CD_p.
\]
Since $c_{p,j}^{(1)}\to0$ and $D_p\to0$, the perturbed coordinates
remain within the fixed chart ranges for large $p$.
The chain rule and the mean value theorem, using the fixed $C^3$
charts, give
\[
 \|T_p-\mathrm{id}\|_{C^2(\partial\Omega)}
 \leq C\max_j\max_{0\leq i\leq2}\sup_r
 \left|\partial_r^i
 \{\chi(r)[d_{p,j}+(q_{p,j}-1)r]\}\right|
 \leq CD_p.
\]
Moreover,
\[
 \frac{d}{dr}\left(
 c_{p,j}^{(1)}+r+\chi(r)[d_{p,j}+(q_{p,j}-1)r]
 \right)
 \geq1-CD_p>\frac12.
\]
Since $|\gamma_j'|=1$, the tangential Jacobian is
\[
 J_{T_p}(\gamma_j(c_{p,j}^{(1)}+r))=1+\chi'(r)[d_{p,j}+(q_{p,j}-1)r]+\chi(r)(q_{p,j}-1),
\]
then
\[
 \|J_{T_p}-1\|_{L^\infty(\partial\Omega)} \leq CD_p<\tfrac12.
\]
Each coordinate map is strictly increasing and equals the identity
near the chart endpoints, hence maps its coordinate interval
bijectively onto itself, with a $C^2$ inverse by the positive
derivative bound. The charts are disjoint, and the local maps agree
with the identity outside the cutoff supports. Thus $T_p$ is an
orientation preserving diffeomorphism of $\partial\Omega$,
and \eqref{eq:est} follows.

Finally, for $|t|<L_{p,j}=\rho/\varepsilon_{p,j}^{(1)}$, it holds
\[
 \begin{gathered}
 |\varepsilon_{p,j}^{(1)}t|<\rho,\qquad
 \chi(\varepsilon_{p,j}^{(1)}t)=1,\qquad
 c_{p,j}^{(1)}+d_{p,j}=c_{p,j}^{(2)},\qquad
 q_{p,j}\varepsilon_{p,j}^{(1)}
 =\varepsilon_{p,j}^{(2)},\\
 T_p(y_{p,j}^{(1)}(t))
 =\gamma_j\left(
 c_{p,j}^{(1)}+d_{p,j}
 +q_{p,j}\varepsilon_{p,j}^{(1)}t
 \right)
 =y_{p,j}^{(2)}(t),\qquad
 \varepsilon_{p,j}^{(2)}L_{p,j}=q_{p,j}\rho.
 \end{gathered}
\]
Consequently,
\[
 T_p(I_{p,j}^{(1)})
 =\{\gamma_j(c_{p,j}^{(2)}
   +\varepsilon_{p,j}^{(2)}t):|t|<L_{p,j}\}
 =I_{q_{p,j}\rho}(x_{p,j}^{(2)}),
\]
which proves \eqref{lu:intervals} and the common parametrization.
\end{proof}

We use the following interpolation throughout the parameter comparisons
\begin{equation}\label{lu:interpolation}
 \widehat c_{p,j,\vartheta}
 =c_{p,j}^{(1)}+\vartheta d_{p,j},\qquad
 \widehat x_{p,j,\vartheta}
 =\gamma_j(\widehat c_{p,j,\vartheta}),\qquad
 \widehat\varepsilon_{p,j,\vartheta}
 =\varepsilon_{p,j}^{(1)}e^{\vartheta\lambda_{p,j}},
 \qquad 0\leq\vartheta\leq1.
\end{equation}
Set
\[
 \widehat y_{p,j,\vartheta}(t)
 =\gamma_j\bigl(\widehat c_{p,j,\vartheta}
               +\widehat\varepsilon_{p,j,\vartheta}t\bigr),
 \qquad |t|\leq L_{p,j},
\]
and define $\widehat T_{p,\vartheta}$ by replacing $d_{p,j}$ and $q_{p,j}$ in \eqref{lu:T} with $\vartheta d_{p,j}$ and $e^{\vartheta\lambda_{p,j}}$, respectively.

\begin{lemma}\label{common:interpolation-separation}
We have
\begin{equation}\label{eq:interpolated-map}
 \widehat T_{p,0}=\mathrm{id},\qquad
 \widehat T_{p,1}=T_p,\qquad
 \|\partial_\vartheta\widehat T_{p,\vartheta}\|_{C^2(\partial\Omega)}
 \leq CD_p.
\end{equation}
The interpolated centres and boundary points remain within the fixed charts.

Moreover, for
$y\in\partial\Omega\setminus\bigcup_m I_{p,m}^{(1)}$
and $|s|\leq L_{p,j}/2$, we have
\[
 \bigl|\widehat T_{p,\vartheta}y
       -\widehat y_{p,j,\vartheta}(s)\bigr|
 \geq c\rho,
\]
uniformly in $\vartheta\in[0,1]$ and sufficiently large $p$.
\end{lemma}
\begin{proof}
Since $q_{p,j}=e^{\lambda_{p,j}}\to1$, we have, uniformly for
$0\leq\vartheta\leq1$,
\[
 \frac34\leq e^{\vartheta\lambda_{p,j}}\leq\frac43,
 \qquad
 |e^{\vartheta\lambda_{p,j}}-1|
 +|\lambda_{p,j}|e^{\vartheta\lambda_{p,j}}
 \leq C|\lambda_{p,j}|.
\]
The fixed cutoff, supported in $[-3\rho,3\rho]$, therefore it follows that
\[
 \begin{gathered}
 \max_{0\leq i\leq2}\sup_r
 \left|\partial_r^i
 \{\chi(r)[\vartheta d_{p,j}
 +(e^{\vartheta\lambda_{p,j}}-1)r]\}\right|
 \leq CD_p,\\
 \max_{0\leq i\leq2}\sup_r
 \left|\partial_r^i
 \{\chi(r)[d_{p,j}
 +\lambda_{p,j}e^{\vartheta\lambda_{p,j}}r]\}\right|
 \leq CD_p.
 \end{gathered}
\]
These bounds control the cutoff displacement and its
$\vartheta$-derivative. Since $c_{p,j}^{(1)}\to0$ and $D_p\to0$,
all map arguments remain within the fixed charts. Likewise,
\[
 |\widehat c_{p,j,\vartheta}
 +\widehat\varepsilon_{p,j,\vartheta}t-c_{p,j}^{(1)}|
 \leq |d_{p,j}|+\frac43\rho<2\rho,
 \qquad |t|\leq L_{p,j},
\]
which also controls the interpolated centres by taking $t=0$.
Differentiating the boundary map, we obtain
\[
 \partial_\vartheta\widehat T_{p,\vartheta}
   (\gamma_j(c_{p,j}^{(1)}+r))=
 \gamma_j'\!\left(
 c_{p,j}^{(1)}+r+
 \chi(r)[\vartheta d_{p,j}
 +(e^{\vartheta\lambda_{p,j}}-1)r]
 \right)
 \chi(r)[d_{p,j}
 +\lambda_{p,j}e^{\vartheta\lambda_{p,j}}r].
\]
Two $r$-derivatives involve only $\gamma_j'$, $\gamma_j''$ and
$\gamma_j'''$. The preceding cutoff estimates and the fixed $C^3$
chart bounds imply
\[
 \|\partial_\vartheta\widehat T_{p,\vartheta}\|_{C^2(\partial\Omega)}
 \leq CD_p,\qquad
 \widehat T_{p,0}=\mathrm{id},\qquad
 \widehat T_{p,1}=T_p.
\]
The derivative is zero outside the cutoff supports.
For $|s|\leq L_{p,j}/2$, using $|\gamma_j'|=1$, it holds
\begin{equation}\label{eq:interpolated-y-derivative}
 \begin{aligned}
 \partial_\vartheta\widehat y_{p,j,\vartheta}(s)
 &=
 \gamma_j'(\widehat c_{p,j,\vartheta}
 +\widehat\varepsilon_{p,j,\vartheta}s)
 (d_{p,j}
 +\lambda_{p,j}\widehat\varepsilon_{p,j,\vartheta}s),\\
 |\partial_\vartheta\widehat y_{p,j,\vartheta}(s)|
 &\leq |d_{p,j}|
 +\frac23\rho|\lambda_{p,j}|
 \leq CD_p.
 \end{aligned}
\end{equation}
To verify the initial separation, take $p$ large enough that
$|c_{p,j}^{(1)}|<\rho/4$. If
$y=\gamma_j(c_{p,j}^{(1)}+r)\in\gamma_j((-2\rho,2\rho))$,
then $y\notin I_{p,j}^{(1)}$ implies $|r|\geq\rho$.
The uniform bi-Lipschitz bound gives
\[
 |y-y_{p,j}^{(1)}(s)|
 \geq c|r-\varepsilon_{p,j}^{(1)}s|
 \geq c\bigl(\rho-\varepsilon_{p,j}^{(1)}|s|\bigr)
 \geq c\rho/2.
\]
Otherwise,
$y_{p,j}^{(1)}(s)\in\gamma_j([-3\rho/4,3\rho/4])$, and
\[
 \operatorname{dist}\!\left(
 \gamma_j([-3\rho/4,3\rho/4]),
 \partial\Omega\setminus\gamma_j((-2\rho,2\rho))
 \right)>0.
\]
Therefore, compactness and $k<\infty$ give
$|y-y_{p,j}^{(1)}(s)|\geq c\rho$ uniformly in both cases.
Finally, the derivative bounds in \eqref{eq:interpolated-map} and \eqref{eq:interpolated-y-derivative} give
\[
 \begin{aligned}
 |\widehat T_{p,\vartheta}y
   -\widehat y_{p,j,\vartheta}(s)|
 &\geq |y-y_{p,j}^{(1)}(s)|
 -\int_0^\vartheta
 \bigl(
 |\partial_\eta\widehat T_{p,\eta}y|
 +|\partial_\eta\widehat y_{p,j,\eta}(s)|
 \bigr)\,d\eta \geq c\rho-CD_p
 \geq\tfrac12c\rho
 \end{aligned}
\]
for all sufficiently large $p$, since $\rho$ is fixed and $D_p\to0$.
\end{proof}

For the remainder of this section, we fix $\gamma=1/8$ and $\tau=\alpha=1/4$. Define
\begin{equation}\label{lu:density-def}
 \begin{gathered}
 f_{p,j}^{(\ell)}(t)
 =\left(1+\frac{w_{p,j}^{(\ell)}(t,0)}p\right)^p,\,\,
 g_{p,j}(t)
 =w_{p,j}^{(1)}(t,0)-w_{p,j}^{(2)}(t,0),\,\,
 S_p=\max_j\sup_{|t|\leq L_{p,j}} \frac{|g_{p,j}(t)|}{(1+|t|)^\tau}.
 \end{gathered}
\end{equation}
And we set $f_{p,j}^{(1)}(t)-f_{p,j}^{(2)}(t)=a_{p,j}(t)g_{p,j}(t)$ with
\begin{equation}\label{lu:secant}
 \begin{gathered}
 a_{p,j}(t)=\int_0^1\left(1+\frac{\vartheta w_{p,j}^{(1)}(t,0)+(1-\vartheta)w_{p,j}^{(2)}(t,0)}p\right)^{p-1}\,d\vartheta.
 \end{gathered}
\end{equation}

\begin{lemma}\label{common:density-comparison}
From the assumed decay and local $C^1$ convergence of the profiles in \eqref{eq:common-decay} and \eqref{eq:common-local}, we can obtain
\begin{equation}\label{lu:decay}
 f_{p,j}^{(\ell)}(t)+a_{p,j}(t)  \leq C(1+|t|)^{-2+\gamma},\qquad
 a_{p,j}\longrightarrow e^{U(t,0)}\qquad\text{in }C^1_{\rm loc}(\mathbb R).
\end{equation}
\end{lemma}
\begin{proof}
We first verify the decay estimate in \eqref{lu:decay}.
Indeed, for $v>-p$, we have
\[
 \left(1+\frac vp\right)^p\leq e^v,
 \qquad
 \left(1+\frac vp\right)^{p-1}
 \leq e^{\frac{(p-1)v}{p}}.
\]
The decay assumption applies to both profiles and to every convex combination appearing in \eqref{lu:secant}. Together with
\[
 \left(1-\frac{1}{p}\right)\left(2-\frac{\gamma}{2}\right)\geq2-\gamma
\]
for sufficiently large $p$, these inequalities give the decay bound in \eqref{lu:decay}. The convergence follows from the local $C^1$ convergence of both profiles to $U$.
\end{proof}

\begin{lemma}\label{common:weighted-moments}
Under the profile assumptions of Lemma~\ref{common:density-comparison}, the following weighted estimates hold
\begin{equation}\label{lu:moments}
 \int_{-L_{p,j}}^{L_{p,j}} (1+|t|)^\alpha f_{p,j}^{(\ell)}(t)\,dt \leq C,
\end{equation}
\begin{equation}\label{lu:moment-differences}
 \int_{-L_{p,j}}^{L_{p,j}} \bigl((1+|t|)^\alpha+|\log|t||\bigr) |f_{p,j}^{(1)}(t)-f_{p,j}^{(2)}(t)|\,dt \leq CS_p.
\end{equation}
\end{lemma}
\begin{proof}
First, the decay estimate \eqref{lu:decay} implies
\[
 \int_{-L_{p,j}}^{L_{p,j}}(1+|t|)^\alpha
 f_{p,j}^{(\ell)}(t)\,dt
 \leq C\int_{\mathbb R}(1+|t|)^{-2+\gamma+\alpha}\,dt
 \leq C,
\]
because $\gamma+\alpha<1$. This proves \eqref{lu:moments}.

By \eqref{lu:secant}, \eqref{lu:decay} and the definition of $S_p$, we have
\[
 \left|f_{p,j}^{(1)}(t)-f_{p,j}^{(2)}(t)\right|
 \leq CS_p(1+|t|)^{-2+\gamma+\tau}.
\]
Since $\alpha+\gamma+\tau<1$, then
\[
 \int_{-L_{p,j}}^{L_{p,j}} (1+|t|)^\alpha|f_{p,j}^{(1)}-f_{p,j}^{(2)}|\,dt \leq CS_p\int_{\mathbb R} (1+|t|)^{-2+\gamma+\tau+\alpha}\,dt \leq CS_p,
\]
\[
\int_{-L_{p,j}}^{L_{p,j}} |\log|t||\,|f_{p,j}^{(1)}-f_{p,j}^{(2)}|\,dt \leq CS_p\left( \int_{-1}^1|\log|t||\,dt +\int_{|t|>1}\log|t|\, (1+|t|)^{-2+\gamma+\tau}\,dt \right)\leq CS_p,
\]
which shows \eqref{lu:moment-differences} holds.
\end{proof}

Since $\gamma_j$ is parameterized by arclength, we have
\[
 d\sigma_{y_{p,j}^{(\ell)}(t)}
 =\varepsilon_{p,j}^{(\ell)}\,dt.
\]
Moreover, the relation between the height and scale in \eqref{eq:common-scale-law} gives
\[
 \varepsilon_{p,j}^{(\ell)}(m_{p,j}^{(\ell)})^p
 =\frac{m_{p,j}^{(\ell)}}p.
\]
Therefore, we can define the abstract boundary measure on the common parameter interval by
\begin{equation}\label{lu:measure}
 d\mu_{p,j}^{(\ell)}(t) =m_{p,j}^{(\ell)}f_{p,j}^{(\ell)}(t)\,dt, \qquad
 \varepsilon_{p,j}^{(\ell)}(m_{p,j}^{(\ell)})^p f_{p,j}^{(\ell)}(t)\,dt =\frac1p\,d\mu_{p,j}^{(\ell)}(t).
\end{equation}

\begin{lemma}\label{common:measure-comparison}
For the measures in \eqref{lu:measure}, we have
\begin{equation}\label{lu:measure-difference}
 \int_{-L_{p,j}}^{L_{p,j}}
 (1+|t|)^\alpha
 |d\mu_{p,j}^{(1)}-d\mu_{p,j}^{(2)}|
 \leq C\left(S_p+\frac{\ell_p}{p}\right).
\end{equation}
\end{lemma}

\begin{proof}
Using \eqref{lu:secant}, the difference of these measures can be written as
\[
 d\mu_{p,j}^{(1)}-d\mu_{p,j}^{(2)} =\bigl[ m_{p,j}^{(1)}a_{p,j}g_{p,j} +(m_{p,j}^{(1)}-m_{p,j}^{(2)})f_{p,j}^{(2)} \bigr]\,dt.
\]
Therefore \eqref{lu:height-difference}, \eqref{lu:moments} and
\eqref{lu:moment-differences} imply
\[
 \begin{aligned}
 \int_{-L_{p,j}}^{L_{p,j}}(1+|t|)^\alpha
 |d\mu_{p,j}^{(1)}(t)-d\mu_{p,j}^{(2)}(t)|
 &\leq m_{p,j}^{(1)}\int_{-L_{p,j}}^{L_{p,j}}(1+|t|)^\alpha
 |f_{p,j}^{(1)}(t)-f_{p,j}^{(2)}(t)|dt\\
 &\quad+|m_{p,j}^{(1)}-m_{p,j}^{(2)}|
 \int_{-L_{p,j}}^{L_{p,j}}(1+|t|)^\alpha f_{p,j}^{(2)}(t)dt
 \leq C(S_p+\ell_p/p).
 \end{aligned}
\]
\end{proof}

We recall from Lemma~\ref{geom:green} the boundary Green
kernel decomposition and the estimates for its radial part.
For two boundary points $y=\gamma_j(t)$, $x=\gamma_j(s)$ in a fixed coordinate chart, write $d_{\partial\Omega}(y,x)=|s-t|$. Then
\begin{equation}\label{lu:green-split}
 G(y,x)=\Phi_0(d_{\partial\Omega}(y,x))+\mathscr {\widehat{H}}_j (y,x),\qquad \Phi_0(r)=\frac1\pi K_0(r)=-\frac1\pi\log r+b_0(r),
\end{equation}
where $\mathscr {\widehat{H}}_j$, defined in \eqref{bdry}, is symmetric and $C^{2,\beta}$ in arclength coordinates for every $\beta<1$, and
\begin{equation}\label{lu:bessel}
 b_0(r)=b_0(0)+O(r^2|\log r|),\qquad
 |b_0'(r)|+r|b_0''(r)|\leq Cr(1+|\log r|).
\end{equation}

\begin{lemma}
For all sufficiently large $p$, we have
\begin{equation}\label{lu:green-transform}
 \sup_{x\in\partial\Omega}\int_{\partial\Omega}|G(y,x)|\,d\sigma_y\leq C,
 \qquad |G(T_p y,T_p x)-G(y,x)|\leq CD_p\quad(x\ne y).
\end{equation}
\end{lemma}

\begin{proof}
Writing $T_p\circ\gamma_j(s)=\gamma_j(\vartheta(s))$, we have
\[
 \frac{\vartheta(s)-\vartheta(t)}{s-t}
 =\int_0^1\vartheta'(t+r(s-t))\,dr=1+O(D_p),\qquad
 \left|\log\frac{|\vartheta(s)-\vartheta(t)|}{|s-t|}\right|\leq CD_p.
\]
The $C^1$ bounds for $b_0$ and $\mathscr{\widehat H}_j$, and smoothness
away from the diagonal, give the second estimate in \eqref{lu:green-transform}, and the first follows from
\[
 \sup_x\int_{\partial\Omega}|G(y,x)|\,d\sigma_y
 \leq C+C\int_{-\rho}^{\rho}|\log|t||\,dt<\infty.
\]
\end{proof}

We next estimate the increments of regular kernels and their dependence on the centres and their scales. Let $K\in C^{1,\beta}$, with $0<\alpha<\beta<1$, on one of the compact product neighborhoods considered above. This includes $\mathscr {\widehat{H}}_j $ when both arguments lie in the same chart, and $G$ when they lie in distinct charts.

Define
\[
 \mathscr I_{p,jm}^{(\ell)}(s,t) =K\left(y_{p,m}^{(\ell)}(t),y_{p,j}^{(\ell)}(s)\right) -K\left(x_{p,m}^{(\ell)},x_{p,j}^{(\ell)}\right),
 \qquad |s|\leq L_{p,j},\quad |t|\leq L_{p,m}.
\]

We have the following result.

\begin{lemma}\label{common:kernel-increments}
There exists a constant $C>0$, depending only on the fixed coordinate neighborhoods, $\rho$, $\alpha$, $\beta$ and the corresponding $C^{1,\beta}$ bounds for $K$, such that, for all sufficiently large $p$, $\ell=1,2$ and all $s,t$ in the stated ranges,
\begin{equation}\label{lu:increment}
    |\mathscr I_{p,jm}^{(\ell)}(s,t)| \leq C\varepsilon_p^\alpha (|s|^\alpha+|t|^\alpha)
\end{equation}
and
\begin{equation}\label{lu:increment-difference}
 |\mathscr I_{p,jm}^{(1)}(s,t) -\mathscr I_{p,jm}^{(2)}(s,t)| \leq CD_p\varepsilon_p^\alpha (|s|^\alpha+|t|^\alpha).
\end{equation}
\end{lemma}

\begin{proof}
We express $K$ in the product of the two arclength charts and retain the same notation. Using the interpolation \eqref{lu:interpolation}, set
\[
 \boldsymbol c_\vartheta =(\widehat c_{p,m,\vartheta}, \widehat c_{p,j,\vartheta}), \qquad \boldsymbol v_\vartheta =(\widehat\varepsilon_{p,m,\vartheta}t,\widehat\varepsilon_{p,j,\vartheta}s),
\]
and write
\[
 \widehat{\mathscr I}_{p,jm,\vartheta} =K(\boldsymbol c_\vartheta+\boldsymbol v_\vartheta) -K(\boldsymbol c_\vartheta).
\]
For each fixed $\vartheta$, we have
\[
 \widehat{\mathscr I}_{p,jm,\vartheta} =\int_0^1 DK(\boldsymbol c_\vartheta+r\boldsymbol v_\vartheta) \boldsymbol v_\vartheta\,dr.
\]
Since $DK$ is bounded on the fixed coordinate neighborhood, it follows that
\begin{equation}\label{eq:common-increment-size}
 |\widehat{\mathscr I}_{p,jm,\vartheta}| \leq C|\boldsymbol v_\vartheta|.
\end{equation}
To compare the increments at the two endpoints, differentiate with respect to $\vartheta$. It is easy to check that
\[
 \partial_\vartheta\widehat{\mathscr I}_{p,jm,\vartheta}
 ={}
 \bigl[
 DK(\boldsymbol c_\vartheta+\boldsymbol v_\vartheta)
 -DK(\boldsymbol c_\vartheta)
 \bigr]\partial_\vartheta\boldsymbol c_\vartheta+DK(\boldsymbol c_\vartheta+\boldsymbol v_\vartheta)
   \partial_\vartheta\boldsymbol v_\vartheta.
\]
The definitions of the interpolated centres and scales imply
\[
 \partial_\vartheta\boldsymbol c_\vartheta
 =(d_{p,m},d_{p,j}),
 \qquad
 \partial_\vartheta\boldsymbol v_\vartheta
 =(\lambda_{p,m}\widehat\varepsilon_{p,m,\vartheta}t,
   \lambda_{p,j}\widehat\varepsilon_{p,j,\vartheta}s).
\]
Consequently,
\[
 |\partial_\vartheta\boldsymbol c_\vartheta|
 \leq CD_p,
 \qquad
 |\partial_\vartheta\boldsymbol v_\vartheta|
 \leq CD_p|\boldsymbol v_\vartheta|.
\]
Using the boundedness and $\beta$-H{\"o}lder continuity of $DK$, we obtain
\begin{equation}\label{eq:common-increment-derivative-bound}
 \left|\partial_\vartheta\widehat{\mathscr I}_{p,jm,\vartheta}\right|
 \leq [DK]_{C^{0,\beta}}
       |\boldsymbol v_\vartheta|^\beta
       |\partial_\vartheta\boldsymbol c_\vartheta|
       +\|DK\|_\infty
       |\partial_\vartheta\boldsymbol v_\vartheta|
 \leq CD_p
       \bigl(|\boldsymbol v_\vartheta|^\beta
             +|\boldsymbol v_\vartheta|\bigr).
\end{equation}
The common parameter ranges and geometric interpolation give
\[
 \widehat\varepsilon_{p,i,\vartheta}
 = (\varepsilon_{p,i}^{(1)})^{1-\vartheta}
   (\varepsilon_{p,i}^{(2)})^{\vartheta}\leq\varepsilon_p,
 \qquad
 |\boldsymbol v_\vartheta|\leq C\rho,
 \qquad
 |\boldsymbol v_\vartheta|
 \leq\varepsilon_p(|s|+|t|),
\]
uniformly in $\vartheta\in[0,1]$. Since $\alpha<\beta<1$, it implies that
\begin{equation}\label{eq:common-v-bound}
 |\boldsymbol v_\vartheta|^\beta
 +|\boldsymbol v_\vartheta|
 \leq C|\boldsymbol v_\vartheta|^\alpha
 \leq C\varepsilon_p^\alpha
       (|s|^\alpha+|t|^\alpha).
\end{equation}
At the endpoints of the interpolation, we have
\[
 \widehat{\mathscr I}_{p,jm,0}
 =\mathscr I_{p,jm}^{(1)},
 \qquad
 \widehat{\mathscr I}_{p,jm,1}
 =\mathscr I_{p,jm}^{(2)},
\]
and hence
\[
 \mathscr I_{p,jm}^{(2)}-\mathscr I_{p,jm}^{(1)}
 =\int_0^1
   \partial_\vartheta\widehat{\mathscr I}_{p,jm,\vartheta}
   \,d\vartheta.
\]
Using \eqref{eq:common-v-bound} in \eqref{eq:common-increment-size} at the endpoints gives
\eqref{lu:increment}. Integrating \eqref{eq:common-increment-derivative-bound} and using \eqref{eq:common-v-bound} gives \eqref{lu:increment-difference}.
\end{proof}

\subsection{First variations and exterior integral estimates}$\,$ \vskip 0.2cm

The preceding finite difference estimates were obtained from explicit derivative calculations. We now record the corresponding first variation formulas for the curve of boundary data used in Section~\ref{four}.

\label{common:first-variations-section}
For each fixed $p$, let $c_{p,j}(\theta)$, $\varepsilon_{p,j}(\theta)$ and $w_{p,j,\theta}(\cdot,0)$ be $C^1$ curves of centres, positive scales and boundary profiles, respectively. The profile curves take values in $C^1([-L_{p,j},L_{p,j}])$, and their initial data are $c_{p,j}^{(1)}$, $\varepsilon_{p,j}^{(1)}$ and $w_{p,j}^{(1)}(\cdot,0)$. Assume that
\[
 \left.\partial_\theta c_{p,j}(\theta)\right|_{\theta=0}
 ={\widehat{d}}_{p,j},
 \qquad
 \left.\partial_\theta\log\varepsilon_{p,j}(\theta)
 \right|_{\theta=0}
 ={\widehat{\lambda}}_{p,j}.
\]
Here ${\widehat{d}}_{p,j}$ and ${\widehat{\lambda}}_{p,j}$ are freely prescribed directions. For each fixed $p$ and choice of directions, we restrict $\theta$ to a sufficiently small neighborhood of zero. The kernel first variation estimates retain the factor
\[
 {\widehat{D}}_p= {\widehat{d}}_p + {\widehat{\ell}}_p :=\sum_j\left(\left|{\widehat{d}}_{p,j}\right|+\left|{\widehat{\lambda}}_{p,j}\right|\right).
\]
And we require only the initial profiles $w_{p,j,0}$
to satisfy the uniform decay and local convergence
assumptions of Subsection~\ref{4.1}.

Keeping the reference interval $[-L_{p,j},L_{p,j}]$ fixed, define
\[
 \begin{gathered}
 m_{p,j}(\theta)
 =(p\varepsilon_{p,j}(\theta))^{-1/(p-1)},\,\,
 f_{p,j,\theta}(t)
 =\left(1+\frac{w_{p,j,\theta}(t,0)}p\right)^p,\,\,
 d\mu_{p,j,\theta}(t)
 =m_{p,j}(\theta)f_{p,j,\theta}(t)\,dt.
 \end{gathered}
\]
For $\theta$ in a sufficiently small neighborhood of zero, define $T_{p,\theta}:\partial\Omega\to\partial\Omega$ in each boundary chart by
\begin{equation}\label{eq:bdmp}
    T_{p,\theta}\bigl(\gamma_j(c_{p,j}^{(1)}+r)\bigr) =\gamma_j\Biggl(c_{p,j}^{(1)}+r +\chi(r)\biggl[c_{p,j}(\theta)-c_{p,j}^{(1)}+\left(\frac{\varepsilon_{p,j}(\theta)}{\varepsilon_{p,j}^{(1)}}-1\right)r\biggr]\Biggr),
\end{equation}
and set $T_{p,\theta}=\mathrm{id}$ on the rest of $\partial\Omega$. Then $T_{p,0}=\mathrm{id}$, and its tangential velocity at $\theta=0$ has scalar component
\begin{equation}\label{eq:common-velocity}
 V_p\bigl(\gamma_j(c_{p,j}^{(1)}+r)\bigr)
 =\chi(r)\left({\widehat{d}}_{p,j}+\widehat{\lambda}_{p,j}r\right).
\end{equation}
Let $V_p=0$ outside the supports of the cut-off functions.

We have the following lemma.

\begin{lemma}
For each fixed $p$ and sufficiently small $|\theta|$, $T_{p,\theta}$ is an orientation preserving boundary diffeomorphism, with
\[
 T_{p,0}=\mathrm{id},
 \qquad J_{T_{p,0}}=1,
\]
and
\[
 \|T_{p,\theta}-\mathrm{id}\|_{C^2(\partial\Omega)}
 +
 \|J_{T_{p,\theta}}-1\|_{L^\infty(\partial\Omega)}
 \longrightarrow0
 \qquad\text{as }\theta\to0.
\]
For $|t|\leq L_{p,j}$,
\[
 T_{p,\theta}(y_{p,j}^{(1)}(t))
 =
 \gamma_j\left(
 c_{p,j}(\theta)+\varepsilon_{p,j}(\theta)t
 \right),\qquad
 J_{T_{p,\theta}}(y_{p,j}^{(1)}(t))
 =
 \frac{\varepsilon_{p,j}(\theta)}
      {\varepsilon_{p,j}^{(1)}}.
\]
Moreover,
\[
 \left.\partial_\theta T_{p,\theta}(x)\right|_{\theta=0}
 =V_p(x)\tau_x,
 \qquad
 \left.\partial_\theta J_{T_{p,\theta}}(x)
 \right|_{\theta=0}
 =\partial_{\tau_x}V_p(x),
\]
and
\begin{equation}\label{eq:common-velocity-bound}
\|V_p\|_{C^2(\partial\Omega)}
 \leq C\widehat D_p.
\end{equation}
The constant $C$ is independent of $p$ and the directions, the parameter neighborhood may depend on $p$ and the curves.
\end{lemma}

\begin{proof}
For fixed $p$, we have
\[
 c_{p,j}(\theta)-c_{p,j}^{(1)}\to0,\qquad
 \log\frac{\varepsilon_{p,j}(\theta)}{\varepsilon_{p,j}^{(1)}}\to0
 \quad(\theta\to0).
\]
Lemma~\ref{common:boundary-map} applied to these increments implies the
diffeomorphism and convergence assertions. On $|t|\leq L_{p,j}$,
\[
 \chi(\varepsilon_{p,j}^{(1)}t)=1,\qquad
 \chi'(\varepsilon_{p,j}^{(1)}t)=0,
\]
so \eqref{eq:bdmp} and its arclength derivative give the local identities.
Differentiating at zero implies
\[
 \begin{gathered}
 \left.\partial_\theta T_{p,\theta}(x)\right|_{\theta=0}=V_p(x)\tau_x,
 \qquad
 \left.\partial_\theta J_{T_{p,\theta}}(x)\right|_{\theta=0}
 =\partial_{\tau_x}V_p(x),\\
 V_p(\gamma_j(c_{p,j}^{(1)}+r))
 =\chi(r)(\widehat d_{p,j}+\widehat\lambda_{p,j}r),\qquad
 \|V_p\|_{C^2(\partial\Omega)}
 \leq C\sum_j(|\widehat d_{p,j}|+|\widehat\lambda_{p,j}|)=C\widehat D_p.
 \end{gathered}
\]
\end{proof}

\begin{lemma}\label{common:first-variation-estimates}
Under the assumptions on the curves and their initial profiles, differentiating  the relation between the height and scale, we have
\[
 \left.\partial_\theta m_{p,j}(\theta)\right|_{\theta=0}=-\frac{m_{p,j}^{(1)}\widehat{\lambda}_{p,j}}{p-1}.
\]
By the weighted decay estimates, it follows that
\begin{align}\label{common:moment-variation}
 \left.\partial_\theta f_{p,j,\theta}(t)\right|_{\theta=0} &= \left(1+\frac{w_{p,j}^{(1)}(t,0)}p\right)^{p-1} \left.\partial_\theta w_{p,j,\theta}(t,0) \right|_{\theta=0}, \nonumber\\
 \left.\partial_\theta[d\mu_{p,j,\theta}(t)] \right|_{\theta=0} &= m_{p,j}^{(1)} \left\{ \left(1+\frac{w_{p,j}^{(1)}(t,0)}p\right)^{p-1} \left.\partial_\theta w_{p,j,\theta}(t,0) \right|_{\theta=0} -\frac{\widehat{\lambda}_{p,j}}{p-1}f_{p,j}^{(1)}(t) \right\}\,dt, \\
  \int_{-L_{p,j}}^{L_{p,j}}
 \bigl((1+|t|)^\alpha&+|\log|t||\bigr) \left| \left.\partial_\theta[d\mu_{p,j,\theta}(t)] \right|_{\theta=0} \right| \leq C\left\{ \frac{|\widehat{\lambda}_{p,j}|}{p} +\sup_{|t|\leq L_{p,j}} \frac{ \left| \left.\partial_\theta w_{p,j,\theta}(t,0) \right|_{\theta=0} \right|} {(1+|t|)^\tau} \right\}. \nonumber
\end{align}
\end{lemma}

\begin{proof}
By the definitions of \( m_{p,j} (\theta)\) and \( f_{p,j,\theta} (t) \), differentiation at $\theta=0$ gives
\[
 \frac{p-1}{m_{p,j}^{(1)}}\left.\partial_\theta m_{p,j}(\theta)\right|_{\theta=0}
 =-\widehat\lambda_{p,j},\,\,\,
 \left.\partial_\theta f_{p,j,\theta}(t)\right|_{\theta=0}
 =\left(1+\frac{w_{p,j}^{(1)}(t,0)}p\right)^{p-1}
 \left.\partial_\theta w_{p,j,\theta}(t,0)\right|_{\theta=0},
\]
Then, it follows from \( d \mu_{p,j,\theta} (t) = m_{p,j} (\theta) f_{p,j,\theta} (t) dt \) that
\[
\left.\partial_\theta[d\mu_{p,j,\theta}(t)]\right|_{\theta=0}
 =m_{p,j}^{(1)}\left[
 \left(1+\frac{w_{p,j}^{(1)}(t,0)}p\right)^{p-1}
 \left.\partial_\theta w_{p,j,\theta}(t,0)\right|_{\theta=0}
 -\frac{\widehat\lambda_{p,j}}{p-1}f_{p,j}^{(1)}(t)\right]dt.
\]
The initial decay assumptions in \eqref{eq:common-decay} and $m_{p,j}^{(1)}\leq C$ imply
\[
 \begin{aligned}
 \left|\left.\partial_\theta[d\mu_{p,j,\theta}(t)]\right|_{\theta=0}\right|
 \leq C(1+|t|)^{-2+\gamma+\tau}
 \left\{\frac{|\widehat\lambda_{p,j}|}p+
 \sup_{|s|\leq L_{p,j}}
 \frac{|\left.\partial_\theta w_{p,j,\theta}(s,0)\right|_{\theta=0}|}
 {(1+|s|)^\tau}\right\}dt.
 \end{aligned}
\]
Since $\alpha+\gamma+\tau<1$,
\[
 \int_{\mathbb R}
 \bigl((1+|t|)^\alpha+|\log|t||\bigr)(1+|t|)^{-2+\gamma+\tau}dt<\infty.
\]
Integration proves \eqref{common:moment-variation}.
\end{proof}

For fixed $p$, the continuous function $1+w_{p,j,0}(\cdot,0)/p$ has a positive minimum on $[-L_{p,j},L_{p,j}]$. By continuity of the profile curve in the uniform norm and finiteness of $k$, we can choose
$\delta_p>0$ such that
\[
 \begin{gathered}
 \inf_{\substack{|\theta|\leq\delta_p\\|t|\leq L_{p,j}}}
 \left(1+\frac{w_{p,j,\theta}(t,0)}p\right)>0,\qquad
 \int_{-L_{p,j}}^{L_{p,j}}(1+|\log|t||)dt<\infty,\\
 \sup_{\substack{|\theta|\leq\delta_p\\|t|\leq L_{p,j}}}
 \left(|\partial_\theta f_{p,j,\theta}(t)|+
 |\partial_\theta[m_{p,j}(\theta)f_{p,j,\theta}(t)]|\right)\leq C_p.
 \end{gathered}
\]
The fundamental theorem of calculus and dominated convergence imply
\[
 \begin{aligned}
 \left.\partial_\theta\int_{-L_{p,j}}^{L_{p,j}}f_{p,j,\theta}(t)dt\right|_{\theta=0}
 &=\int_{-L_{p,j}}^{L_{p,j}}
 \left.\partial_\theta f_{p,j,\theta}(t)\right|_{\theta=0}dt,\\
 \left.\partial_\theta\int_{-L_{p,j}}^{L_{p,j}}\log|t|f_{p,j,\theta}(t)dt\right|_{\theta=0}
 &=\int_{-L_{p,j}}^{L_{p,j}}\log|t|
 \left.\partial_\theta f_{p,j,\theta}(t)\right|_{\theta=0}dt.
 \end{aligned}
\]
The same argument applies to the moments of $d\mu_{p,j,\theta}$, here $\delta_p$ and $C_p$ may depend on $p$.

\begin{lemma}
For the boundary map \eqref{eq:bdmp} and its tangential velocity $V_p$ defined above, the following formulas hold for distinct boundary points. The corresponding kernel identities and estimates are
\begin{equation}\label{common:kernel-variation}
 \begin{aligned}
 \left.\partial_\theta
 [G(T_{p,\theta}y,T_{p,\theta}x)]\right|_{\theta=0}
 =
 V_p(y)&\partial_{\tau_y}G(y,x)
 +V_p(x)D_{\tau_x}G(y,x),\\
 \left|
 \left.\partial_\theta
 [G(T_{p,\theta}y,T_{p,\theta}x)]\right|_{\theta=0}
 \right|
 &\leq C\widehat{D}_p
 \qquad(x\ne y),
 \end{aligned}
\end{equation}
\end{lemma}

\begin{proof}
The definition of the tangential velocity gives, in each arclength chart,
\begin{equation}\label{eq:velocity-c1}
 \begin{gathered}
 V_p(\gamma_j(c_{p,j}^{(1)}+r))
 =\chi(r)(\widehat d_{p,j}+\widehat\lambda_{p,j}r),\qquad
 \partial_\tau V_p(\gamma_j(c_{p,j}^{(1)}+r))
 =\chi'(r)(\widehat d_{p,j}+\widehat\lambda_{p,j}r)
   +\chi(r)\widehat\lambda_{p,j},\\
 \|V_p\|_{C^1(\partial\Omega)}
 \leq C\sum_{j=1}^k
 (|\widehat d_{p,j}|+|\widehat\lambda_{p,j}|)
 =C\widehat D_p.
 \end{gathered}
\end{equation}
Here $V_p=0$ outside the cutoff supports, and the constant depends only
on the fixed charts and cutoff. Since $T_{p,0}=\mathrm{id}$ and
$\left.\partial_\theta T_{p,\theta}(z)\right|_{\theta=0}
=V_p(z)\tau_z$, the chain rule proves the first identity in
\eqref{common:kernel-variation} for every $x\ne y$.

For $y=\gamma_j(s)$ and $x=\gamma_j(t)$ in a common chart,
$s\ne t$, differentiating \eqref{lu:green-split} shows
\begin{equation}\label{eq:kernel-variation-chart}
 \begin{aligned}
 \left.\partial_\theta
 G(T_{p,\theta}y,T_{p,\theta}x)\right|_{\theta=0}
 &=-\frac{V_p(\gamma_j(s))-V_p(\gamma_j(t))}
 {\pi(s-t)}+b_0'(|s-t|)\operatorname{sgn}(s-t)
 [V_p(\gamma_j(s))-V_p(\gamma_j(t))]\\
 &\quad+V_p(y)\partial_{\tau_y}\mathscr{\widehat H}_j(y,x)
 +V_p(x)D_{\tau_x}\mathscr{\widehat H}_j(y,x).
 \end{aligned}
\end{equation}
The two logarithmic derivatives combine into a velocity difference.
Since $|\gamma_j'|=1$, it follows from the fundamental theorem of calculus that
\begin{equation}\label{eq:velocity-quotient}
 \begin{aligned}
 \frac{V_p(\gamma_j(s))-V_p(\gamma_j(t))}{s-t}
 &=\int_0^1
 \partial_\tau V_p(\gamma_j(t+\eta(s-t)))\,d\eta,\\
 \left|
 \frac{V_p(\gamma_j(s))-V_p(\gamma_j(t))}{s-t}
 \right|
 &\leq\|\partial_\tau V_p\|_{L^\infty(\partial\Omega)}
 \leq C\widehat D_p.
 \end{aligned}
\end{equation}
On the fixed charts, \eqref{lu:bessel} and the regularity of
$\mathscr{\widehat H}_j$ imply
\begin{equation}\label{eq:regular-part-bounds}
 |b_0'(|s-t|)|
 +|\partial_{\tau_y}\mathscr{\widehat H}_j(y,x)|
 +|D_{\tau_x}\mathscr{\widehat H}_j(y,x)|
 \leq C.
\end{equation}
Applying \eqref{eq:velocity-c1}, \eqref{eq:velocity-quotient} and \eqref{eq:regular-part-bounds} to \eqref{eq:kernel-variation-chart}, we obtain
\[
 \left|
 \left.\partial_\theta
 G(T_{p,\theta}y,T_{p,\theta}x)\right|_{\theta=0}
 \right|
 \leq
 \frac1\pi\|\partial_\tau V_p\|_{L^\infty(\partial\Omega)}
 +C\bigl(|V_p(y)|+|V_p(x)|\bigr)
 \leq C\|V_p\|_{C^1(\partial\Omega)}
 \leq C\widehat D_p.
\]

To cover all distinct boundary pairs, note that $c_{p,j}^{(1)}\to0$
and the cutoffs are fixed. Their supports therefore lie a uniform
positive distance inside the fixed charts for large $p$.
Thus there exists $\delta>0$, independent of $p$ and the chosen
directions, such that $|x-y|<\delta$ and
$|V_p(x)|+|V_p(y)|>0$ imply that $x,y$ lie in a common chart.
These pairs are covered by the preceding estimate.
For $|x-y|\geq\delta$, smoothness of $G$ away from the diagonal gives
\[
 |\partial_{\tau_y}G(y,x)|+|D_{\tau_x}G(y,x)|\leq C,
 \qquad
 \left|
 \left.\partial_\theta
 G(T_{p,\theta}y,T_{p,\theta}x)\right|_{\theta=0}
 \right|
 \leq C\widehat D_p.
\]
If $V_p(x)=V_p(y)=0$, the variation vanishes by the chain rule.
This proves the uniform estimate in \eqref{common:kernel-variation}.
\end{proof}

Let $K$ be a regular kernel of class $C^{1,\beta}$, with $0<\alpha<\beta<1$, on a fixed neighborhood of the relevant compact product of boundary charts. We express $K$ in the corresponding arclength coordinates and retain the same notation. The derivatives $\partial_1K$ and $\partial_2K$ refer to its first and second arclength variables.

For
\[
 |s|\leq L_{p,j},
 \qquad
 |t|\leq L_{p,m},
\]
define
\[
 \mathscr I_{p,jm,\theta}(s,t)
 =
 K\left(
 c_{p,m}(\theta)+\varepsilon_{p,m}(\theta)t,\,
 c_{p,j}(\theta)+\varepsilon_{p,j}(\theta)s
 \right)-
 K\left(c_{p,m}(\theta),c_{p,j}(\theta)\right).
\]
For each fixed $p$ and choice of directions, restrict $\theta$ to a sufficiently small neighborhood of zero so that all these coordinate pairs remain in the domain of $K$.

\begin{lemma}\label{common:increment-first-variation}
There exists a constant $C$, independent of $p$, $s$, $t$
and the prescribed directions, such that
\begin{equation}\label{common:increment-variation}
 \left|
 \left.\partial_\theta
 \mathscr I_{p,jm,\theta}(s,t)
 \right|_{\theta=0}
 \right|
 \leq
 C\widehat D_p\varepsilon_p^\alpha
 \left(|s|^\alpha+|t|^\alpha\right)
\end{equation}
for $|s|\leq L_{p,j}$ and $|t|\leq L_{p,m}$.
\end{lemma}

\begin{proof}
Since
$\left.\partial_\theta\varepsilon_{p,j}(\theta)\right|_{\theta=0}
=\varepsilon_{p,j}^{(1)}\widehat\lambda_{p,j}$, the chain rule gives
\[
 \begin{aligned}
 \left.\partial_\theta\mathscr I_{p,jm,\theta}(s,t)\right|_{\theta=0}
 &=\bigl[\partial_1K(c_{p,m}^{(1)}+\varepsilon_{p,m}^{(1)}t,
 c_{p,j}^{(1)}+\varepsilon_{p,j}^{(1)}s)
 -\partial_1K(c_{p,m}^{(1)},c_{p,j}^{(1)})\bigr]\widehat d_{p,m}\\
 &\quad+\bigl[\partial_2K(c_{p,m}^{(1)}+\varepsilon_{p,m}^{(1)}t,
 c_{p,j}^{(1)}+\varepsilon_{p,j}^{(1)}s)
 -\partial_2K(c_{p,m}^{(1)},c_{p,j}^{(1)})\bigr]\widehat d_{p,j}\\
 &\quad+\partial_1K(c_{p,m}^{(1)}+\varepsilon_{p,m}^{(1)}t,
 c_{p,j}^{(1)}+\varepsilon_{p,j}^{(1)}s)
 \varepsilon_{p,m}^{(1)}\widehat\lambda_{p,m}t\\
 &\quad+\partial_2K(c_{p,m}^{(1)}+\varepsilon_{p,m}^{(1)}t,
 c_{p,j}^{(1)}+\varepsilon_{p,j}^{(1)}s)
 \varepsilon_{p,j}^{(1)}\widehat\lambda_{p,j}s.
 \end{aligned}
\]
The $C^{1,\beta}$ bounds for $K$ imply
\[
 \begin{aligned}
 \left|\left.\partial_\theta\mathscr I_{p,jm,\theta}(s,t)\right|_{\theta=0}\right|
 &\leq C\widehat D_p\left[
 (\varepsilon_{p,m}^{(1)}|t|+\varepsilon_{p,j}^{(1)}|s|)^\beta
 +\varepsilon_{p,m}^{(1)}|t|+\varepsilon_{p,j}^{(1)}|s|\right]\leq C\widehat D_p\varepsilon_p^\alpha(|s|^\alpha+|t|^\alpha),
 \end{aligned}
\]
using $\varepsilon_{p,m}^{(1)}|t|+\varepsilon_{p,j}^{(1)}|s|\leq2\rho$
and $0<\alpha<\beta<1$.
\end{proof}

All these estimates follow from explicit derivative formulas. With the initial centres and their scales fixed, the first variations of the boundary map and the kernel increments depend only on the centre and logarithmic scale directions $\widehat d_{p,j}$ and $\widehat\lambda_{p,j}$. The first variation of the source measure also depends on the profile direction.

We next establish a uniform weighted integral estimate for observation points outside the inner arc, including those lying on the outer part of the source arc. Fix $b>1$ and $x\in\partial\Omega\setminus I_{\rho/2}(x_{p,j}^{(1)})$.
\begin{lemma}
The following weighted bound holds
\begin{equation}\label{common:exterior-kernel}
 \sup_{x\in\partial\Omega\setminus
                I_{\rho/2}(x_{p,j}^{(1)})}
 \int_{-L_{p,j}}^{L_{p,j}}
 |G(y_{p,j}^{(1)}(t),x)|(1+|t|)^{-b}\,dt
 \leq C_b.
\end{equation}
\end{lemma}

\begin{proof}
Split the integration interval at
\[
 |t|=\frac{L_{p,j}}4
     =\frac{\rho}{4\varepsilon_{p,j}^{(1)}}.
\]
On the inner part, the source point belongs to $I_{\rho/4}(x_{p,j}^{(1)})$. Thus it is uniformly separated from $x$. The boundedness of the kernel gives
\begin{equation}\label{eq:exterior-kernel-inner}
 \int_{|t|\leq L_{p,j}/4}
 |G(y_{p,j}^{(1)}(t),x)|(1+|t|)^{-b}\,dt
 \leq C\int_{\mathbb R}(1+|t|)^{-b}\,dt
 \leq C_b.
\end{equation}
On the outer part, we have
\[
 (1+|t|)^{-b}
 \leq C_b(\varepsilon_{p,j}^{(1)})^b.
\]
Using $d\sigma_y=\varepsilon_{p,j}^{(1)}\,dt$ and the uniform integral bound in \eqref{lu:green-transform}, we can obtain
\begin{equation}\label{eq:exterior-kernel-outer}
 \int_{L_{p,j}/4<|t|\leq L_{p,j}}
 |G(y_{p,j}^{(1)}(t),x)|(1+|t|)^{-b}\,dt
 \leq
 C_b(\varepsilon_{p,j}^{(1)})^{b-1}
 \int_{I_{p,j}^{(1)}}|G(y,x)|\,d\sigma_y
 \leq C_b.
\end{equation}
Combining \eqref{eq:exterior-kernel-inner} and \eqref{eq:exterior-kernel-outer} gives \eqref{common:exterior-kernel}.
\end{proof}

\subsection{Exact identities with a boundary residual}$\,$ \vskip 0.2cm

We now assume that a given positive smooth function $v_p^{(\ell)}$ satisfies
\[
 (-\Delta+1)v_p^{(\ell)}=0
 \qquad\text{in }\Omega,
\]
and that its boundary trace is compatible with the following prescribed profiles
\[
 v_p^{(\ell)}(y_{p,j}^{(\ell)}(t))
 =m_{p,j}^{(\ell)}
  \left(1+\frac{w_{p,j}^{(\ell)}(t,0)}p\right),
 \qquad |t|\leq L_{p,j},
\]
where we also set
\[
p\varepsilon_{p,j}^{(\ell)}
\bigl(m_{p,j}^{(\ell)}\bigr)^{p-1}=1,\qquad
f_{p,j}^{(\ell)}(t)
=
\left(1+\frac{w_{p,j}^{(\ell)}(t,0)}p\right)^p,
\qquad
d\mu_{p,j}^{(\ell)}(t)
=
m_{p,j}^{(\ell)}f_{p,j}^{(\ell)}(t)\,dt.
\]
Note that the centres need not be boundary maxima, and we do not impose the nonlinear boundary condition. Define the boundary residual by
\[
 \mathcal Q_p^{(\ell)}
 =\partial_\nu v_p^{(\ell)}-(v_p^{(\ell)})^p
 \qquad\text{on }\partial\Omega.
\]

The first two lemmas give exact identities for each fixed $p$. We also state the peak, tangential and position identities before estimating the remainder terms. The uniform assumptions on the profiles are used in these estimates. These identities also hold for each member of a smooth family of functions satisfying the same interior equation and boundary trace relations, with the boundary residual included. When taking first variations, we keep the reference intervals fixed and use a change of variables to rewrite integrals over moving boundary arcs as integrals over fixed sets.

\begin{lemma}\label{common:boundary-identities}
For each fixed $p$ and $\ell=1,2$, we have
\begin{equation}\label{common:residual-representation}
 v_p^{(\ell)}(x)
 =
 \int_{\partial\Omega}
 G(y,x)
 \bigl[v_p^{(\ell)}(y)^p+\mathcal Q_p^{(\ell)}(y)\bigr]
 \,d\sigma_y.
\end{equation}
Moreover, on each local arc,
\begin{equation}\label{eq:common-source}
 \bigl(v_p^{(\ell)}(y_{p,j}^{(\ell)}(t))\bigr)^p
 \,d\sigma_{y_{p,j}^{(\ell)}(t)}
 =
 \frac1p\,d\mu_{p,j}^{(\ell)}(t).
\end{equation}
\end{lemma}

\begin{proof}
Applying the Green representation for $-\Delta+1$ and substituting $\partial_\nu v_p^{(\ell)}=(v_p^{(\ell)})^p+\mathcal Q_p^{(\ell)}$, we obtain \eqref{common:residual-representation}. On each local arc, the trace relation implies the nonlinear density in terms of $m_{p,j}^{(\ell)}$ and $f_{p,j}^{(\ell)}$. Since the arclength element is $\varepsilon_{p,j}^{(\ell)}\,dt$, the height scale relation in \eqref{lu:measure} gives the stated source measure identity.
\end{proof}

Set
\[
 \mathcal E_p^{(\ell)}
 =\partial\Omega\setminus\bigcup_m I_{p,m}^{(\ell)}.
\]

\begin{lemma}
For each fixed $p$, each $\ell=1,2$ and every $|s|\leq L_{p,j}$, the following centred identity holds
\begin{equation}\label{common:centered-identity}
 \begin{aligned}
 w_{p,j}^{(\ell)}(s,0)-w_{p,j}^{(\ell)}(0,0)
 &=
 \sum_m\frac{m_{p,m}^{(\ell)}}{m_{p,j}^{(\ell)}}
 \int_{-L_{p,m}}^{L_{p,m}}
 \bigl[
 G(y_{p,m}^{(\ell)}(t),y_{p,j}^{(\ell)}(s))
 -G(y_{p,m}^{(\ell)}(t),x_{p,j}^{(\ell)})
 \bigr]f_{p,m}^{(\ell)}(t)\,dt\\
 &\quad+
 \frac p{m_{p,j}^{(\ell)}}
 \int_{\mathcal E_p^{(\ell)}}
 \bigl[
 G(y,y_{p,j}^{(\ell)}(s))-G(y,x_{p,j}^{(\ell)})
 \bigr]v_p^{(\ell)}(y)^p\,d\sigma_y\\
 &\quad+
 \frac p{m_{p,j}^{(\ell)}}
 \int_{\partial\Omega}
 \bigl[
 G(y,y_{p,j}^{(\ell)}(s))-G(y,x_{p,j}^{(\ell)})
 \bigr]\mathcal Q_p^{(\ell)}(y)\,d\sigma_y.
 \end{aligned}
\end{equation}
\end{lemma}

\begin{proof}
Fix $p$, $\ell\in\{1,2\}$ and $|s|\leq L_{p,j}$. Since $x_{p,j}^{(\ell)}=y_{p,j}^{(\ell)}(0)$, the boundary trace relation gives
\[
 v_p^{(\ell)}(y_{p,j}^{(\ell)}(s))
 =
 m_{p,j}^{(\ell)}
 \left(1+\frac{w_{p,j}^{(\ell)}(s,0)}p\right), \qquad
 v_p^{(\ell)}(x_{p,j}^{(\ell)})
 =
 m_{p,j}^{(\ell)}
 \left(1+\frac{w_{p,j}^{(\ell)}(0,0)}p\right).
\]
Subtracting these identities, we obtain
\[
 w_{p,j}^{(\ell)}(s,0)-w_{p,j}^{(\ell)}(0,0)
 =
 \frac{p}{m_{p,j}^{(\ell)}}
 \left[
 v_p^{(\ell)}(y_{p,j}^{(\ell)}(s))
 -v_p^{(\ell)}(x_{p,j}^{(\ell)})
 \right].
\]

For fixed $p$, the boundary densities are smooth and bounded, and the singularities of $G$ are logarithmic. Since
\[
 \int_0^1|\log r|\,dr=1,
\]
the boundary integrals below are absolutely convergent. Subtracting \eqref{common:residual-representation} at $x_{p,j}^{(\ell)}$ from the same identity at $y_{p,j}^{(\ell)}(s)$, and using the preceding trace identity, we find that
\begin{equation}\label{eq:green-subtraction}
 \begin{aligned}
 w_{p,j}^{(\ell)}(s,0)-w_{p,j}^{(\ell)}(0,0)
 &=
 \frac{p}{m_{p,j}^{(\ell)}}
 \int_{\partial\Omega}
 \left[
 G(y,y_{p,j}^{(\ell)}(s))
 -G(y,x_{p,j}^{(\ell)})
 \right]
 v_p^{(\ell)}(y)^p\,d\sigma_y\\
 &\quad+
 \frac{p}{m_{p,j}^{(\ell)}}
 \int_{\partial\Omega}
 \left[
 G(y,y_{p,j}^{(\ell)}(s))
 -G(y,x_{p,j}^{(\ell)})
 \right]
 \mathcal Q_p^{(\ell)}(y)\,d\sigma_y.
 \end{aligned}
\end{equation}
The local arcs are pairwise disjoint, and $\mathcal E_p^{(\ell)}$ is their complement. Therefore,
\begin{equation}\label{eq:common-boundary-split}
 \begin{aligned}
 \int_{\partial\Omega}
 \left[
 G(y,y_{p,j}^{(\ell)}(s))
 -G(y,x_{p,j}^{(\ell)})
 \right]
 v_p^{(\ell)}(y)^p\,d\sigma_y
 &=
 \sum_m
 \int_{I_{p,m}^{(\ell)}}
 \left[
 G(y,y_{p,j}^{(\ell)}(s))
 -G(y,x_{p,j}^{(\ell)})
 \right]
 v_p^{(\ell)}(y)^p\,d\sigma_y\\
 &\quad+
 \int_{\mathcal E_p^{(\ell)}}
 \left[
 G(y,y_{p,j}^{(\ell)}(s))
 -G(y,x_{p,j}^{(\ell)})
 \right]
 v_p^{(\ell)}(y)^p\,d\sigma_y.
 \end{aligned}
\end{equation}
On each local arc, use the parametrization
\[
 y=y_{p,m}^{(\ell)}(t),
 \qquad
 -L_{p,m}<t<L_{p,m}.
\]
By Lemma~\ref{common:boundary-identities} and \eqref{lu:measure}, it follows
\[
 \bigl(v_p^{(\ell)}(y_{p,m}^{(\ell)}(t))\bigr)^p
 \,d\sigma_{y_{p,m}^{(\ell)}(t)}
=
 \frac1p\,d\mu_{p,m}^{(\ell)}(t)
 =
 \frac{m_{p,m}^{(\ell)}}p
 f_{p,m}^{(\ell)}(t)\,dt.
\]
Hence, for each $m$, we have
\begin{equation}\label{eq:common-local-sources}
 \begin{aligned}
 &\frac{p}{m_{p,j}^{(\ell)}}
 \int_{I_{p,m}^{(\ell)}}
 \left[
 G(y,y_{p,j}^{(\ell)}(s))
 -G(y,x_{p,j}^{(\ell)})
 \right]
 v_p^{(\ell)}(y)^p\,d\sigma_y\\
 &\quad=
 \frac{m_{p,m}^{(\ell)}}{m_{p,j}^{(\ell)}}
 \int_{-L_{p,m}}^{L_{p,m}}
 \left[
 G(y_{p,m}^{(\ell)}(t),y_{p,j}^{(\ell)}(s))
 -G(y_{p,m}^{(\ell)}(t),x_{p,j}^{(\ell)})
 \right]
 f_{p,m}^{(\ell)}(t)\,dt.
 \end{aligned}
\end{equation}
Substituting \eqref{eq:common-local-sources} into \eqref{eq:common-boundary-split} and using \eqref{eq:green-subtraction}, we get \eqref{common:centered-identity}.
\end{proof}

Define
\[
 M_{p,j}^{(\ell)} =\int_{-L_{p,j}}^{L_{p,j}}f_{p,j}^{(\ell)}(t)\,dt, \qquad \mathcal B_{p,j}^{(\ell)} =\int_{-L_{p,j}}^{L_{p,j}} \log|t|\,f_{p,j}^{(\ell)}(t)\,dt, \qquad b_{p,j}^{(\ell)} =m_{p,j}^{(\ell)}M_{p,j}^{(\ell)}.
\]
The regular kernel increments are
\[
 \mathscr E_{p,jj}^{(\ell)}(t) = b_0(\varepsilon_{p,j}^{(\ell)}|t|)-b_0(0) + \mathscr {\widehat{H}}_j (y_{p,j}^{(\ell)}(t),x_{p,j}^{(\ell)}) -\mathscr {\widehat{H}}_j (x_{p,j}^{(\ell)},x_{p,j}^{(\ell)}),
 \]
 \[
 \mathscr E_{p,jm}^{(\ell)}(t) = G(y_{p,m}^{(\ell)}(t),x_{p,j}^{(\ell)}) -G(x_{p,m}^{(\ell)},x_{p,j}^{(\ell)}), \qquad m\ne j.
\]
Collect their integrated contributions and the exterior nonlinear source term into the remainder, we have
\begin{equation}\label{eq:common-peak-remainder}
 e_{p,j}^{(\ell)} = \sum_m\frac{m_{p,m}^{(\ell)}}{m_{p,j}^{(\ell)}} \int_{-L_{p,m}}^{L_{p,m}} \mathscr E_{p,jm}^{(\ell)}(t)f_{p,m}^{(\ell)}(t)\,dt +\frac p{m_{p,j}^{(\ell)}} \int_{\mathcal E_p^{(\ell)}} G(y,x_{p,j}^{(\ell)})v_p^{(\ell)}(y)^p\,d\sigma_y.
\end{equation}

\begin{lemma}\label{common:peak-identities}
For each fixed $p$ and $\ell=1,2$, the following peak identity holds
\begin{equation}\label{common:peak-identity}
 \begin{aligned}
 p+w_{p,j}^{(\ell)}(0,0)
 ={}&
 -\frac{M_{p,j}^{(\ell)}}\pi
       \log\varepsilon_{p,j}^{(\ell)}
 -\frac{\mathcal B_{p,j}^{(\ell)}}\pi
 +M_{p,j}^{(\ell)}R(x_{p,j}^{(\ell)})\\
 &+\sum_{m\ne j}
 \frac{m_{p,m}^{(\ell)}}{m_{p,j}^{(\ell)}}
 M_{p,m}^{(\ell)}
 G(x_{p,m}^{(\ell)},x_{p,j}^{(\ell)})
 +e_{p,j}^{(\ell)}\\
 &+\frac p{m_{p,j}^{(\ell)}}
 \int_{\partial\Omega}
 G(y,x_{p,j}^{(\ell)})
 \mathcal Q_p^{(\ell)}(y)\,d\sigma_y.
 \end{aligned}
\end{equation}
\end{lemma}

\begin{proof}
Evaluate \eqref{common:residual-representation} at $x_{p,j}^{(\ell)}$ and multiply by $\frac{p}{m_{p,j}^{(\ell)}}$. Using \eqref{lu:green-split}, \eqref{eq:common-source} and the following diagonal identity
\[
 R(x_{p,j}^{(\ell)}) =b_0(0)+\mathscr {\widehat{H}}_j (x_{p,j}^{(\ell)},x_{p,j}^{(\ell)}),
\]
we can obtain \eqref{common:peak-identity}.
\end{proof}

Let
\[
 z_{p,j}^{(\ell),\pm} =y_{p,j}^{(\ell)}(\pm L_{p,j})
\]
be the endpoints of the arc, oriented according to $\gamma_j$. For each fixed $p$ and $\ell=1,2$, integrating $\partial_\tau(v_p^{(\ell)})^{p+1} =(p+1)(v_p^{(\ell)})^p\partial_\tau v_p^{(\ell)}$ along the arc, we have the following tangential identity
\begin{equation}\label{common:tangential-identity}
 \int_{I_{p,j}^{(\ell)}}
 v_p^{(\ell)}(x)^p
 \partial_\tau v_p^{(\ell)}(x)\,d\sigma_x
 =
 \frac{
 v_p^{(\ell)}(z_{p,j}^{(\ell),+})^{p+1}
 -v_p^{(\ell)}(z_{p,j}^{(\ell),-})^{p+1}}
 {p+1}.
\end{equation}

\begin{lemma}\label{common:integrated-green-identity}
For each fixed $p$ and $\ell=1,2$, the following integrated identity holds
\[
 \begin{aligned}
 \int_{I_{p,j}^{(\ell)}}
 v_p^{(\ell)}(x)^p
 \partial_\tau v_p^{(\ell)}(x)\,d\sigma_x
 &=
 \frac12
 \iint_{(\gamma_j^{-1}(I_{p,j}^{(\ell)}))^2}
 (\partial_s+\partial_t)\mathscr H_j(s,t)
 v_p^{(\ell)}(\gamma_j(s))^p
 v_p^{(\ell)}(\gamma_j(t))^p\,dt\,ds\\
 &\quad+
 \int_{I_{p,j}^{(\ell)}}
 \int_{\partial\Omega\setminus I_{p,j}^{(\ell)}}
 D_{\tau_x}G(y,x)
 v_p^{(\ell)}(y)^p v_p^{(\ell)}(x)^p
 \,d\sigma_y\,d\sigma_x\\
 &\quad+
 \int_{I_{p,j}^{(\ell)}}
 v_p^{(\ell)}(x)^p
 \left[
 \partial_{\tau_x}
 \int_{\partial\Omega}
 G(y,x)\mathcal Q_p^{(\ell)}(y)\,d\sigma_y
 \right]d\sigma_x.
 \end{aligned}
\]
\end{lemma}

\begin{proof}
For fixed $p,j,\ell$, tangential differentiation of
\eqref{common:residual-representation} gives
\begin{equation}\label{eq:common-pv}
 \partial_\tau v_p^{(\ell)}(x)
 =\operatorname{p.v.}\int_{\partial\Omega}D_{\tau_x}G(y,x)
 v_p^{(\ell)}(y)^p\,d\sigma_y
 +\partial_{\tau_x}\int_{\partial\Omega}G(y,x)\mathcal Q_p^{(\ell)}(y)d\sigma_y.
\end{equation}
The radial part cancels on every symmetric truncation
\begin{equation}\label{eq:common-radial-cancel}
 \begin{aligned}
 &\iint_{\substack{\gamma_j(s),\gamma_j(t)\in I_{p,j}^{(\ell)}\\|s-t|>\zeta}}
 \partial_s\Phi_0(|s-t|)
 v_p^{(\ell)}(\gamma_j(s))^pv_p^{(\ell)}(\gamma_j(t))^pdt\,ds\\
 &\quad=\frac12\iint_{\substack{\gamma_j(s),\gamma_j(t)\in I_{p,j}^{(\ell)}\\|s-t|>\zeta}}
 (\partial_s+\partial_t)\Phi_0(|s-t|)
 v_p^{(\ell)}(\gamma_j(s))^pv_p^{(\ell)}(\gamma_j(t))^pdt\,ds=0.
 \end{aligned}
\end{equation}
The passage $\zeta\downarrow0$ is justified by
\[
 |v_p^{(\ell)}(\gamma_j(t))^p-v_p^{(\ell)}(\gamma_j(s))^p|
 \leq C_p|t-s|,\qquad |\partial_s\Phi_0(|s-t|)|\leq C|s-t|^{-1}.
\]
Consequently,
\begin{equation}\label{eq:common-truncation-bound}
\begin{aligned}
    & \sup_{\zeta>0}\left|\int_{\substack{t\in\gamma_j^{-1}(I_{p,j}^{(\ell)})\\|s-t|>\zeta}}
 \partial_s\Phi_0(|s-t|)v_p^{(\ell)}(\gamma_j(t))^pdt\right|\\
 & \qquad\leq C_p\left[1+
 \left|\log(s-c_{p,j}^{(\ell)}+\varepsilon_{p,j}^{(\ell)}L_{p,j})\right|
 +\left|\log(c_{p,j}^{(\ell)}+\varepsilon_{p,j}^{(\ell)}L_{p,j}-s)\right|\right]
 \in L^1(\gamma_j^{-1}(I_{p,j}^{(\ell)})).
\end{aligned}
\end{equation}
The last bound follows by subtracting the diagonal density and integrating
the constant density kernel. Symmetry also gives
\begin{equation}\label{eq:common-symmetrization}
 \begin{aligned}
 &\iint_{(\gamma_j^{-1}(I_{p,j}^{(\ell)}))^2}\partial_s\mathscr H_j(s,t)
 v_p^{(\ell)}(\gamma_j(s))^pv_p^{(\ell)}(\gamma_j(t))^pdt\,ds\\
 &\quad=\frac12\iint_{(\gamma_j^{-1}(I_{p,j}^{(\ell)}))^2}
 (\partial_s+\partial_t)\mathscr H_j(s,t)
 v_p^{(\ell)}(\gamma_j(s))^pv_p^{(\ell)}(\gamma_j(t))^pdt\,ds.
 \end{aligned}
\end{equation}
At either shared endpoint, let $r,s>0$ be the two arclength distances.
Then
\[
 |D_{\tau_x}G(y,x)v_p^{(\ell)}(y)^pv_p^{(\ell)}(x)^p|
 \leq\frac{C_p}{r+s},\qquad
 \int_0^\delta\int_0^\delta\frac{dr\,ds}{r+s}=2\delta\log2<\infty.
\]
Thus the cross-arc integrals converge absolutely. Multiplication of the
identity \eqref{eq:common-pv} by $v_p^{(\ell)}(x)^p$ and integration on $I_{p,j}^{(\ell)}$
complete the proof by \eqref{eq:common-radial-cancel}, \eqref{eq:common-truncation-bound} and \eqref{eq:common-symmetrization}.
\end{proof}

To separate the contributions evaluated at the prescribed centres, define the regular position increments by
\[
 \mathscr {\widetilde{I}}_{p,jj}^{(\ell)}(s,t) = \frac12\Bigl[ (\partial_{\tau_j,x}+\partial_{\tau_j,y}) \mathscr {\widehat{H}}_j (y_{p,j}^{(\ell)}(t),y_{p,j}^{(\ell)}(s)) -D_{\tau_j}R(x_{p,j}^{(\ell)}) \Bigr],
\]
\[
 \mathscr {\widetilde{I}}_{p,jm}^{(\ell)}(s,t) = D_{\tau_j}G (y_{p,m}^{(\ell)}(t),y_{p,j}^{(\ell)}(s)) -D_{\tau_j}G (x_{p,m}^{(\ell)},x_{p,j}^{(\ell)}), \qquad m\ne j.
\]

\begin{lemma}
For each fixed $p$ and $\ell=1,2$, the following position identity holds
\begin{equation}\label{common:position-identity}
 \frac12(b_{p,j}^{(\ell)})^2
 D_{\tau_j}R(x_{p,j}^{(\ell)})
 +b_{p,j}^{(\ell)}
 \sum_{m\ne j}b_{p,m}^{(\ell)}
 D_{\tau_j}G(x_{p,m}^{(\ell)},x_{p,j}^{(\ell)})
 =\widehat{\mathcal R}_{p,j}^{(\ell)},
\end{equation}
where the remainder is defined exactly by
\begin{equation}\label{eq:common-position-remainder}
 \begin{aligned}
 \widehat{\mathcal R}_{p,j}^{(\ell)}
 ={}&
 \frac{p^2}{p+1}
 \Bigl[
 v_p^{(\ell)}(z_{p,j}^{(\ell),+})^{p+1}
 -v_p^{(\ell)}(z_{p,j}^{(\ell),-})^{p+1}
 \Bigr]\\
 &-\sum_m
 \int_{-L_{p,j}}^{L_{p,j}}
 \int_{-L_{p,m}}^{L_{p,m}}
 \mathscr {\widetilde{I}}_{p,jm}^{(\ell)}(s,t)
 \,d\mu_{p,m}^{(\ell)}(t)\,d\mu_{p,j}^{(\ell)}(s)\\
 &-p^2
 \int_{I_{p,j}^{(\ell)}}
 \int_{\mathcal E_p^{(\ell)}}
 D_{\tau_j}G(y,x)
 v_p^{(\ell)}(y)^p v_p^{(\ell)}(x)^p
 \,d\sigma_y\,d\sigma_x\\
 &-p^2
 \int_{I_{p,j}^{(\ell)}}
 v_p^{(\ell)}(x)^p
 \left[
 \partial_{\tau_x}
 \int_{\partial\Omega}
 G(y,x)\mathcal Q_p^{(\ell)}(y)\,d\sigma_y
 \right]d\sigma_x.
 \end{aligned}
\end{equation}
\end{lemma}

\begin{proof}
The proof is a direct computation. In $p^2$ times Lemma~\ref{common:integrated-green-identity}, we use
\[
 \begin{gathered}
 v_p^{(\ell)}(y_{p,m}^{(\ell)}(t))^pd\sigma_{y_{p,m}^{(\ell)}(t)}
 =p^{-1}d\mu_{p,m}^{(\ell)}(t),\,\,\,
 \int_{-L_{p,m}}^{L_{p,m}}d\mu_{p,m}^{(\ell)}(t)=b_{p,m}^{(\ell)},\,\,\,
 \partial\Omega\setminus I_{p,j}^{(\ell)}
 =\mathcal E_p^{(\ell)}\cup\bigcup_{m\ne j}I_{p,m}^{(\ell)}.
 \end{gathered}
\]
The local kernels decompose exactly as
\[
 \tfrac12(\partial_{\tau_j,x}+\partial_{\tau_j,y})
 \mathscr{\widehat H}_j(y_{p,j}^{(\ell)}(t),y_{p,j}^{(\ell)}(s))
 =\tfrac12D_{\tau_j}R(x_{p,j}^{(\ell)})
 +\mathscr{\widetilde I}_{p,jj}^{(\ell)}(s,t),
\]
\[
 D_{\tau_j}G(y_{p,m}^{(\ell)}(t),y_{p,j}^{(\ell)}(s))
 =D_{\tau_j}G(x_{p,m}^{(\ell)},x_{p,j}^{(\ell)})
 +\mathscr{\widetilde I}_{p,jm}^{(\ell)}(s,t),\quad m\ne j.
\]
Integration of the constant parts gives
\[
 \tfrac12(b_{p,j}^{(\ell)})^2D_{\tau_j}R(x_{p,j}^{(\ell)})
 +b_{p,j}^{(\ell)}\sum_{m\ne j}b_{p,m}^{(\ell)}
 D_{\tau_j}G(x_{p,m}^{(\ell)},x_{p,j}^{(\ell)}).
\]
Equation~\eqref{common:tangential-identity} supplies the endpoint term.
After transposition, the increment, exterior and residual terms
imply exactly $\widehat{\mathcal R}_{p,j}^{(\ell)}$.
\end{proof}

\begin{lemma}
For each fixed $p$ and $\ell=1,2$. Assume that
\[
 \mathcal Q_p^{(\ell)}=0,
 \qquad
 v_p^{(\ell)}(x)\leq\sigma_p
 \quad\text{for }\
 x\in\partial\Omega\setminus
 \bigcup_m y_{p,m}^{(\ell)}
 \bigl([-L_{p,m}/2,L_{p,m}/2]\bigr).
\]
Then $\widehat{\mathcal R}_{p,j}^{(\ell)}$ satisfies
\begin{equation}\label{common:position-bound}
 \left|\widehat{\mathcal R}_{p,j}^{(\ell)}\right| +\left|
 \frac{2\widehat{\mathcal R}_{p,j}^{(\ell)}} {b_{p,j}^{(\ell)}} \right| = \left(1+\frac{2}{b_{p,j}^{(\ell)}}\right) \left|\widehat{\mathcal R}_{p,j}^{(\ell)}\right|\leq C(\varepsilon_p^\alpha+\eta_p).
\end{equation}
\end{lemma}

\begin{proof}
By \eqref{eq:common-local} and \eqref{lu:decay}, dominated convergence applies after zero extension.
Using \eqref{eq:height-ratios}, \eqref{lu:moments} and the increment bound \eqref{lu:increment} in Lemma~\ref{common:kernel-increments}, we have
\begin{equation}\label{eq:common-position-moments}
 \begin{gathered}
 M_{p,j}^{(\ell)}\to2\pi,\quad m_{p,j}^{(\ell)}\to\sqrt e,
 \quad b_{p,j}^{(\ell)}\to2\pi\sqrt e,\quad
 \int_{-L_{p,j}}^{L_{p,j}}(1+|t|)^\alpha d\mu_{p,j}^{(\ell)}(t)\leq C,\\
 \sum_m\int_{-L_{p,j}}^{L_{p,j}}\int_{-L_{p,m}}^{L_{p,m}}
 |\mathscr{\widetilde I}_{p,jm}^{(\ell)}(s,t)|
 d\mu_{p,m}^{(\ell)}(t)d\mu_{p,j}^{(\ell)}(s)\leq C\varepsilon_p^\alpha.
 \end{gathered}
\end{equation}
Separation of the inner half-arc from $\mathcal E_p^{(\ell)}$ implies
\begin{equation}\label{eq:common-position-inner}
 p\int_{-L_{p,j}/2}^{L_{p,j}/2}\int_{\mathcal E_p^{(\ell)}}
 |D_{\tau_j}G(y,y_{p,j}^{(\ell)}(s))|
 v_p^{(\ell)}(y)^p\,d\sigma_y d\mu_{p,j}^{(\ell)}(s)
 \leq Cp\sigma_p^p
 \int_{-L_{p,j}/2}^{L_{p,j}/2}d\mu_{p,j}^{(\ell)}(s)
 \leq Cp\sigma_p^p.
\end{equation}
On the outer half-arc, $v_p^{(\ell)}(x)^p,v_p^{(\ell)}(y)^p\leq\sigma_p^p$, and
near either shared endpoint, $|D_{\tau_j}G(y,x)|\leq C/(r+s)$, so
\[
 \int_{I_{p,j}^{(\ell)}}\int_{\mathcal E_p^{(\ell)}}
 |D_{\tau_j}G(y,x)|d\sigma_y d\sigma_x
 \leq C+C\int_0^c\int_0^c\frac{dr\,ds}{r+s}\leq C.
\]
Consequently,
\begin{equation}\label{eq:common-position-outer}
 p^2\int_{I_{p,j}^{(\ell)}\setminus
 y_{p,j}^{(\ell)}([-L_{p,j}/2,L_{p,j}/2])}\int_{\mathcal E_p^{(\ell)}}
 |D_{\tau_j}G(y,x)|v_p^{(\ell)}(y)^pv_p^{(\ell)}(x)^p
 d\sigma_y d\sigma_x\leq Cp^2\sigma_p^{2p},
\end{equation}
\begin{equation}\label{eq:common-position-endpoints}
 \frac{p^2}{p+1}
 |v_p^{(\ell)}(z_{p,j}^{(\ell),+})^{p+1}-v_p^{(\ell)}(z_{p,j}^{(\ell),-})^{p+1}|
 \leq2p\sigma_p^{p+1}.
\end{equation}
Since $\mathcal Q_p^{(\ell)}=0$ and
$p\sigma_p^p+p^2\sigma_p^{2p}+p\sigma_p^{p+1}\leq3\eta_p$, inserting \eqref{eq:common-position-moments}, \eqref{eq:common-position-inner}, \eqref{eq:common-position-outer} and \eqref{eq:common-position-endpoints} into \eqref{eq:common-position-remainder} gives
\[
 \left(1+\frac2{b_{p,j}^{(\ell)}}\right)
 |\widehat{\mathcal R}_{p,j}^{(\ell)}|
 \leq C(\varepsilon_p^\alpha+\eta_p).
\]
\end{proof}

We next compute the first variations of the residual terms. For each fixed $p$, let $\mathcal Q_{p,\theta}$ be a smooth curve of smooth boundary functions satisfying
\begin{equation}\label{eq:common-residual-zero}
 \mathcal Q_{p,0}\equiv0,
 \qquad
 \left.\partial_\theta\mathcal Q_{p,\theta}
 \right|_{\theta=0}\equiv0
 \qquad\text{on }\partial\Omega.
\end{equation}
Let $T_{p,\theta}$ be a smooth family of boundary maps with $T_{p,0}=\mathrm{id}$. After restricting $\theta$ to a sufficiently small neighborhood of zero, these maps are orientation preserving boundary diffeomorphisms. Their initial tangential velocity and Jacobian satisfy
\begin{equation}\label{eq:common-general-motion}
 \left.\partial_\theta T_{p,\theta}(x)\right|_{\theta=0}
 =V_p(x)\tau_x,
 \qquad
 J_{T_{p,0}}(x)=1,
 \qquad
 \left.\partial_\theta J_{T_{p,\theta}}(x)
 \right|_{\theta=0}
 =\partial_\tau V_p(x).
\end{equation}

\begin{lemma}\label{common:residual-cancellation}
For each fixed $p$ and every $y\in\partial\Omega$, we have
\begin{equation*}
 \mathcal Q_{p,0}(T_{p,0}y)J_{T_{p,0}}(y)=0,\qquad
 \left.\partial_\theta
 \left[
 \mathcal Q_{p,\theta}(T_{p,\theta}y)
 J_{T_{p,\theta}}(y)
 \right]\right|_{\theta=0}=0.
\end{equation*}
\end{lemma}

\begin{proof}
Since $\mathcal Q_{p,0}=0$, $\left.\partial_\theta\mathcal Q_{p,\theta}\right|_{\theta=0}=0$
and $T_{p,0}=\mathrm{id}$, it follows from a direct computation that
\[
 \mathcal Q_{p,0}(T_{p,0}y)J_{T_{p,0}}(y) =\mathcal Q_{p,0}(y)=0,
\]
\[
 \left.\partial_\theta[(\mathcal Q_{p,\theta}\circ T_{p,\theta})(y)
 J_{T_{p,\theta}}(y)]\right|_{\theta=0}
 =\left.\partial_\theta\mathcal Q_{p,\theta}(y)\right|_{\theta=0}
 +V_p(y)\partial_{\tau_y}\mathcal Q_{p,0}(y)
 +\mathcal Q_{p,0}(y)\partial_{\tau_y}V_p(y)=0.
\]
\end{proof}

\begin{lemma}\label{common:residual-potential-variation}
For each fixed $p$ and every $x\in\partial\Omega$, we have
\begin{equation}\label{common:residual-potential-identity}
 \int_{\partial\Omega}
 G(z,x)\mathcal Q_{p,0}(z)\,d\sigma_z=0,\qquad
 \left.\partial_\theta
 \left[
 \int_{\partial\Omega}
 G(T_{p,\theta}y,T_{p,\theta}x)
 \mathcal Q_{p,\theta}(T_{p,\theta}y)
 J_{T_{p,\theta}}(y)\,d\sigma_y
 \right]\right|_{\theta=0}=0.
\end{equation}
\end{lemma}

\begin{proof}
Since $T_{p,\theta}$ is a boundary diffeomorphism, the change
of variables $z=T_{p,\theta}y$ gives
\[
 \int_{\partial\Omega}G(T_{p,\theta}y,T_{p,\theta}x)
 \mathcal Q_{p,\theta}(T_{p,\theta}y)J_{T_{p,\theta}}(y)d\sigma_y
 =\int_{\partial\Omega}G(z,T_{p,\theta}x)
 \mathcal Q_{p,\theta}(z)d\sigma_z.
\]
And for fixed $p$, linear Neumann regularity gives differentiable dependence
of these potentials in $C^2(\partial\Omega)$. Hence \eqref{eq:common-residual-zero} and \eqref{eq:common-general-motion} give
\[
 \int_{\partial\Omega}G(z,x)\mathcal Q_{p,0}(z)d\sigma_z=0,
\]
and
\[
 \begin{aligned}
 &\left.\partial_\theta
 \left[\int_{\partial\Omega}G(z,T_{p,\theta}x)\mathcal Q_{p,\theta}(z)d\sigma_z\right]
 \right|_{\theta=0}\\
 &\quad=\int_{\partial\Omega}G(z,x)
 \left.\partial_\theta\mathcal Q_{p,\theta}(z)\right|_{\theta=0}d\sigma_z
 +V_p(x)\partial_{\tau_x}\int_{\partial\Omega}G(z,x)\mathcal Q_{p,0}(z)d\sigma_z=0.
 \end{aligned}
\]
Together with the change of variables identity, this proves \eqref{common:residual-potential-identity}.
\end{proof}

\begin{lemma}\label{common:residual-tangential-variation}
For each fixed $p$ and every $x\in\partial\Omega$, we have
\begin{equation*}
 \partial_{\tau_x}
 \left[
 \int_{\partial\Omega}
 G(y,x)\mathcal Q_{p,0}(y)\,d\sigma_y
 \right]=0,\qquad
 \left.\partial_\theta
 \left[
 \left.
 \partial_{\tau_z}
 \left(
 \int_{\partial\Omega}
 G(y,z)\mathcal Q_{p,\theta}(y)\,d\sigma_y
 \right)
 \right|_{z=T_{p,\theta}x}
 \right]\right|_{\theta=0}=0.
\end{equation*}
\end{lemma}

\begin{proof}
For fixed $p$, linear Neumann regularity permits differentiation in
$C^2(\partial\Omega)$. Since the initial residual and its first variation
vanish identically, we have
\[
 \partial_{\tau_x} \left[\int_{\partial\Omega}G(y,x)\mathcal Q_{p,0}(y)d\sigma_y\right]=0,
 \qquad
 \partial_{\tau_x}^2 \left[\int_{\partial\Omega}G(y,x)\mathcal Q_{p,0}(y)d\sigma_y\right]=0,
\]
\[
 \partial_{\tau_x} \left[\int_{\partial\Omega}G(y,x)
 \left.\partial_\theta\mathcal Q_{p,\theta}(y)\right|_{\theta=0}d\sigma_y \right] =0.
\]
Therefore the derivative at the moving point is
\[
 \begin{aligned}
 &\left.\partial_\theta\left[
 \left.\partial_{\tau_z}\int_{\partial\Omega}G(y,z)\mathcal Q_{p,\theta}(y)d\sigma_y
 \right|_{z=T_{p,\theta}x}\right]\right|_{\theta=0}\\
 &\quad=\partial_{\tau_x} \left[\int_{\partial\Omega}G(y,x)
 \left.\partial_\theta\mathcal Q_{p,\theta}(y)\right|_{\theta=0}d\sigma_y\right]
 +V_p(x)\partial_{\tau_x}^2 \left[\int_{\partial\Omega}G(y,x)\mathcal Q_{p,0}(y)d\sigma_y\right]=0.
 \end{aligned}
\]
\end{proof}

\subsection{A uniform estimate for the logarithmic integral equation}\label{lu:inv} $\,$  \vskip 0.2cm

The proofs of non-degeneracy in Section~\ref{four} and local uniqueness in Section~\ref{five} lead to logarithmic integral equations of the same form. In this subsection, we establish a uniform a priori estimate on expanding intervals. This estimate controls a function by its residual in the equation, provided that both the function and its derivative vanish at the origin. Recall that $\gamma=1/8$ and $\tau=1/4$.

\begin{lemma}\label{lu:inverse-estimate}
Let $L_p\to\infty$, and let $a_p:[-L_p,L_p]\to[0,\infty)$ be
measurable functions satisfying
\begin{equation}\label{eq:common-coefficient}
0\leq a_p(t)\leq C(1+|t|)^{-2+\gamma},\qquad |t|\leq L_p,
\qquad
a_p\longrightarrow e^{U(\cdot,0)}
\quad\hbox{locally uniformly on }\mathbb R.
\end{equation}
For $g\in C^1([-L_p,L_p])$, set
\[
(\mathcal K_pg)(s)=\frac1\pi\int_{-L_p}^{L_p}
\log\frac{|t|}{|s-t|}\,a_p(t)g(t)\,dt,
\qquad
\|g\|_{\tau,p}=
\sup_{|s|\leq L_p}\frac{|g(s)|}{(1+|s|)^\tau}.
\]
There is a constant $C$, independent of $p$ and $g$, such that, for all
sufficiently large $p$,
\begin{equation}\label{lu:inverse-bound}
\|g\|_{\tau,p}\leq C\bigl(
\|r\|_{\tau,p}+\|r\|_{C^1([-1,1])}\bigr),
\qquad r=g-\mathcal K_pg,
\end{equation}
provided that $g(0)=g'(0)=0$ and $r\in C^1([-1,1])$.
\end{lemma}

\begin{proof}
Since $\gamma+\tau<1$, splitting at $|t|=2(2+|s|)$ gives
\begin{equation}\label{eq:common-log-integral}
 \int_{\mathbb R}
 \left|\log\frac{|t|}{|s-t|}\right|
 (1+|t|)^{-2+\gamma+\tau}\,dt
 \leq C\log(2+|s|),
\end{equation}
using logarithmic integrability on the inner region and
$|\log|1-s/t||\leq C|s|/|t|$ on the outer region. Consequently,
\begin{equation}\label{lu:K-log-growth}
 |(\mathcal K_pg)(s)|
 \leq C\|g\|_{\tau,p}\log(2+|s|),
 \qquad |s|\leq L_p.
\end{equation}
The constants are independent of $p$ and $L_p$.

If \eqref{lu:inverse-bound} fails, homogeneity implies a sequence,
indexed again by $p$, such that
\begin{equation}\label{lu:inverse-normalization}
 \begin{gathered}
 \|g_p\|_{\tau,p}=1,\qquad
 \|r_p\|_{\tau,p}+\|r_p\|_{C^1([-1,1])}\longrightarrow0,\\
 g_p=\mathcal K_pg_p+r_p,\qquad
 g_p(0)=g_p'(0)=0.
 \end{gathered}
\end{equation}
Extend $\mathfrak f_p=a_pg_p$ by zero outside $[-L_p,L_p]$. Then
\begin{equation}\label{eq:common-dominated-density}
 |\mathfrak f_p(t)|
 \leq C(1+|t|)^{-2+\gamma+\tau},
 \qquad t\in\mathbb R.
\end{equation}
Fix $R\geq1$ and take $p$ sufficiently large that $L_p\geq R$.
For $|s|,|s+h|\leq R$ and $0<|h|<1/4$, splitting at distance
$2|h|$ from the singularities and at $|t|=2R+2$, we obtain
\begin{equation}\label{eq:common-modulus}
 \begin{aligned}
 |(\mathcal K_pg_p)(s+h)-(\mathcal K_pg_p)(s)|
 &\leq
 C_R\left[
 \int_0^{3|h|}(1+|\log r|)\,dr
 +|h|\int_{2|h|}^{4R+4}\frac{dr}{r}
 +|h|\int_{2R+2}^{\infty}r^{-3+\gamma+\tau}\,dr
 \right]\\
 &\leq C_R|h|(1+|\log|h||).
 \end{aligned}
\end{equation}
Thus the Arzel\`a--Ascoli theorem and a diagonal argument give,
along a subsequence,
\begin{equation}\label{eq:common-limit-operator}
 \mathcal K_pg_p\longrightarrow g
 \qquad\text{locally uniformly on }\mathbb R.
\end{equation}
Since
\[
 \sup_{|s|\leq R}|r_p(s)|
 \leq(1+R)^\tau\|r_p\|_{\tau,p}\longrightarrow0,
\]
we also have
\begin{equation}\label{eq:common-limit-profile}
 g_p\longrightarrow g
 \quad\text{locally uniformly on }\mathbb R,
 \qquad |g(s)|\leq(1+|s|)^\tau.
\end{equation}
Moreover, \eqref{lu:K-log-growth} and
\eqref{lu:inverse-normalization} imply
\[
 \sup_{R\leq|s|\leq L_p}
 \frac{|g_p(s)|}{(1+|s|)^\tau}
 \leq
 C\sup_{r\geq R}\frac{\log(2+r)}{(1+r)^\tau}
 +\|r_p\|_{\tau,p}.
\]
For fixed sufficiently large $R$ and all sufficiently large $p$,
the right-hand side is less than $3/4$. Hence
\[
 \sup_{|s|\leq R}\frac{|g_p(s)|}{(1+|s|)^\tau}=1,
 \qquad
 \sup_{|s|\leq R}\frac{|g(s)|}{(1+|s|)^\tau}=1,
\]
and therefore $g\not\equiv0$.

Set $\mathfrak f(t)=e^{U(t,0)}g(t)$. For fixed $s\ne0$, choose
\[
 0<\delta<\min\left\{\frac12,\frac{|s|}{4}\right\},
 \qquad R>2|s|+2.
\]
The density bounds give
\[
 \begin{aligned}
 &\int_{\{|t|<\delta\}\cup\{|t-s|<\delta\}}
 \left|\log\frac{|t|}{|s-t|}\right|
 \bigl(|\mathfrak f_p(t)|+|\mathfrak f(t)|\bigr)\,dt
 \leq C_s\delta(1+|\log\delta|),\\
 &\int_{|t|>R}
 \left|\log\frac{|t|}{|s-t|}\right|
 \bigl(|\mathfrak f_p(t)|+|\mathfrak f(t)|\bigr)\,dt
 \leq C_sR^{-2+\gamma+\tau},
 \end{aligned}
\]
uniformly in $p$. On the remaining compact set,
$\mathfrak f_p\to\mathfrak f$ uniformly. Passing first
$p\to\infty$, then $R\to\infty$ and $\delta\downarrow0$, we have
\begin{equation}\label{eq:common-limit-integral}
 g(s)=\frac1\pi\int_{\mathbb R}
 \log\frac{|t|}{|s-t|}\mathfrak f(t)\,dt,
 \qquad g(0)=0.
\end{equation}
At $s=0$, the identity follows directly from the vanishing kernel
and the normalization $g_p(0)=0$.

Fix $\beta\in(0,1)$. The modulus estimate \eqref{eq:common-modulus} and the uniform
$C^1([-1,1])$ bound for $r_p$ in \eqref{lu:inverse-normalization} show
\[
 |g_p(t)|\leq C_\beta|t|^\beta,
 \qquad
 |\mathfrak f_p(t)|+|\mathfrak f(t)|
 \leq C_\beta|t|^\beta,
 \qquad |t|\leq\frac12.
\]
Consequently, for $0<\delta<1/2$ and $R>2$,
\begin{equation}\label{lu:derivative-uniform-integrability}
 \int_{|t|<\delta}
 \frac{|\mathfrak f_p(t)|+|\mathfrak f(t)|}{|t|}\,dt
 \leq C_\beta\delta^\beta,\qquad
 \int_{|t|>R}
 \frac{|\mathfrak f_p(t)|+|\mathfrak f(t)|}{|t|}\,dt
 \leq CR^{-2+\gamma+\tau}.
\end{equation}
In particular, $\mathfrak f_p(t)/t$ and $\mathfrak f(t)/t$
are absolutely integrable.

For $0<|h|<1/4$, set
\[
 Q_h(t)=\frac1h\log\frac{|t|}{|h-t|}.
\]
Then
\[
 \begin{gathered}
 \int_{|t|\leq2|h|}
 \bigl(|Q_h(t)|+|t|^{-1}\bigr)|\mathfrak f_p(t)|\,dt
 \leq C_\beta|h|^\beta,\\
 |Q_h(t)-t^{-1}|
 \leq C|h|t^{-2},
 \qquad |t|>2|h|,\\
 \int_{|t|>2|h|}
 |Q_h(t)-t^{-1}|\,|\mathfrak f_p(t)|\,dt
 \leq C_\beta|h|\int_{2|h|}^{1/2}r^{\beta-2}\,dr+C|h|
 \leq C_\beta|h|^\beta.
 \end{gathered}
\]
Consequently,
\begin{equation}\label{lu:derivative-difference-quotient}
 \left|
 \frac{(\mathcal K_pg_p)(h)-(\mathcal K_pg_p)(0)}h
 -\frac1\pi\int_{\mathbb R}\frac{\mathfrak f_p(t)}t\,dt
 \right|
 \leq C_\beta|h|^\beta,
 \qquad 0<|h|<\frac14,
\end{equation}
where $C_\beta$ is independent of $p$ and $h$.

Local uniform convergence in \eqref{eq:common-coefficient} and \eqref{eq:common-limit-profile} and
\eqref{lu:derivative-uniform-integrability} imply
\[
 \int_{\mathbb R}\frac{\mathfrak f_p(t)}t\,dt
 \longrightarrow
 \int_{\mathbb R}\frac{\mathfrak f(t)}t\,dt.
\]
For each fixed $p$, letting $h\to0$ in
\eqref{lu:derivative-difference-quotient}, we have
\[
 0=g_p'(0)
 =\frac1\pi\int_{\mathbb R}\frac{\mathfrak f_p(t)}t\,dt
 +r_p'(0).
\]
Thus
\[
 \frac1\pi\int_{\mathbb R}\frac{\mathfrak f(t)}t\,dt
 =-\lim_{p\to\infty}r_p'(0)=0.
\]
On the other hand, for fixed $0<|h|<1/4$, passing $p\to\infty$
in \eqref{lu:derivative-difference-quotient}, we get
\[
 \left|
 \frac{g(h)-g(0)}h
 -\frac1\pi\int_{\mathbb R}\frac{\mathfrak f(t)}t\,dt
 \right|
 \leq C_\beta|h|^\beta.
\]
Letting $h\to0$, we obtain
\begin{equation}\label{eq:common-origin-derivative}
 g'(0)=\frac1\pi\int_{\mathbb R}\frac{\mathfrak f(t)}t\,dt=0.
\end{equation}
This argument uses no derivatives of the measurable coefficients $a_p$.

Define
\[
 \phi(z)=\frac1\pi\int_{\mathbb R}
 \log\frac{|t|}{|z-(t,0)|}\mathfrak f(t)\,dt,
 \qquad z=(x,y)\in\mathbb R^2_+.
\]
The estimates \eqref{eq:common-dominated-density} and \eqref{eq:common-modulus}, together with \eqref{eq:common-limit-operator} and \eqref{eq:common-limit-profile}, imply
\[
 g,\mathfrak f\in C^{0,\beta}_{\rm loc}(\mathbb R),
 \qquad
 |\mathfrak f(t)|\leq C(1+|t|)^{-2+\gamma+\tau},
 \qquad
 \mathfrak f\in L^1(\mathbb R)\cap L^\infty(\mathbb R).
\]
The defining integral is absolutely convergent, and, for $y>0$,
\[
 \begin{gathered}
 \Delta\phi=0,\qquad
 |\phi(x,y)-g(x)|
 \leq y\|\mathfrak f\|_{L^\infty(\mathbb R)},\\
 -\partial_y\phi(x,y)
 =\frac1\pi\int_{\mathbb R}
 \frac{y\mathfrak f(t)}{(x-t)^2+y^2}\,dt,\\
 \partial_x\phi(x,y)
 =\frac1\pi\int_{|r|<1}
 \frac{r[\mathfrak f(x+r)-\mathfrak f(x)]}{r^2+y^2}\,dr
 +\frac1\pi\int_{|r|\geq1}
 \frac{r\mathfrak f(x+r)}{r^2+y^2}\,dr.
 \end{gathered}
\]
For $|x|\leq R$ and $0<|r|<1$, we have
\[
 \left|
 \frac{r[\mathfrak f(x+r)-\mathfrak f(x)]}{r^2+y^2}
 \right|
 \leq C_{R,\beta}|r|^{\beta-1},
\]
while the second integrand is uniformly integrable at infinity
for $x$ in compact intervals. Therefore, the dominated convergence and the
Poisson kernel imply, for every fixed $R>0$,
\[
 \begin{aligned}
 \sup_{|x|\leq R}
 |-\partial_y\phi(x,y)-\mathfrak f(x)|
 &\longrightarrow0,\\
 \sup_{|x|\leq R}
 \left|
 \partial_x\phi(x,y)
 -\frac1\pi\operatorname{p.v.}
 \int_{\mathbb R}\frac{\mathfrak f(t)}{t-x}\,dt
 \right|
 &\longrightarrow0
 \qquad(y\downarrow0).
 \end{aligned}
\]
Both limiting functions are continuous. Hence, with $\nu=-e_2$,
\[
 \phi\in C^2(\mathbb R^2_+)
 \cap C^1(\overline{\mathbb R^2_+}),
 \qquad
 \phi(x,0)=g(x),
 \qquad
 \partial_\nu\phi(x,0)=e^{U(x,0)}\phi(x,0).
\]
The logarithmic integral estimate in \eqref{eq:common-log-integral} also shows
\[
 |\phi(z)|
 \leq C\log(2+|z|)
 \leq C(1+|z|)^\tau,
 \qquad \tau=\frac14<1.
\]
Since $U=U_2$, by Lemma~\ref{JM222.1} with $\mu=2$, we have
\[
 \begin{gathered}
 \phi=c_0z_{0,2}+c_1z_{1,2},\\
 z_{0,2}(z)=
 \frac{|z|^2-4}{2[z_1^2+(z_2+2)^2]},
 \qquad
 z_{1,2}(z)=
 \frac{-2z_1}{z_1^2+(z_2+2)^2}.
 \end{gathered}
\]
Finally, evaluating the trace and its derivative at zero and using \eqref{eq:common-limit-integral} and \eqref{eq:common-origin-derivative}, we obtain
\[
 0=g(0)=-\frac{c_0}{2},
 \qquad
 0=g'(0)=-\frac{c_1}{2}
 \quad\Longrightarrow\quad
 c_0=c_1=0,\qquad \phi\equiv0,\quad g\equiv0,
\]
contradicting $g\not\equiv0$.
\end{proof}

\vskip 0.5cm

\section{Non-degeneracy by first variations of boundary integral identities}\label{four}

We now apply the common boundary identities and estimates of Section~\ref{sec:common-boundary} to the linearized problem in Theorem~\ref{Th221}. We fix a family of nonlinear solutions and consider a solution of the corresponding linearized equation. The free directions for the centres and logarithmic scales are chosen to be the first variations of the associated peak parameters. The perturbed functions satisfy the interior equation, and their nonlinear boundary residual is retained in the common identities.

\subsection{Choice of parameters for the linearized problem}\label{nd:parameters-section}$\,$  \vskip 0.2cm

Fix a sufficiently large $p$, and let $\xi_p\in H^1(\Omega)$ be a weak solution of \eqref{Nfeituihua}. A boundary zero of $u_p$ would give $\partial_\nu u_p<0$ by the Hopf boundary point lemma, whereas $\partial_\nu u_p=u_p^p=0$ there. Thus $u_p>0$ on $\overline\Omega$, and elliptic boundary regularity for \eqref{Cmain} implies $u_p\in C^\infty(\overline\Omega)$. The Robin coefficient $p u_p^{p-1}$ is therefore smooth, so boundary regularity for the linearized equation gives $\xi_p\in C^\infty(\overline\Omega)$ for each fixed $p$. We specify the curves and directions in Subsection~\ref{common:first-variations-section}, and verify the hypotheses of Lemma ~\ref{common:first-variation-estimates} and Lemma \ref{common:boundary-identities}. All differentiations are taken at fixed $p$. The constants in the resulting estimates are uniform for sufficiently large $p$ and independent of $\xi_p$.

Choose $\rho>0$ so that the boundary charts and kernel decomposition of Section~\ref{sec:common-boundary} are valid and all coordinate intervals of radius $4\rho$ lie within the range of Lemma~\ref{lem223.1}. By Theorem~\ref{TA1}, we can choose $C_0$ independently of $p$ such that
\begin{equation}\label{nd:small-exterior}
 u_p(x)\leq \sigma_p,
 \qquad
 x\in\partial\Omega\setminus\bigcup_j I_{\rho/2}(x_{p,j}).
\end{equation}
Define
\begin{equation*}
 u_{p,\theta}=u_p+\theta\xi_p,
 \qquad
 \mathcal Q_{p,\theta}
 =\partial_\nu u_{p,\theta}-u_{p,\theta}^p.
\end{equation*}
For each fixed $p$, restrict $\theta$ by
$|\theta|\|\xi_p\|_{L^\infty(\overline\Omega)}
\leq\frac12\min_{\overline\Omega}u_p$.
Then $u_{p,\theta}>0$ and $(-\Delta+1)u_{p,\theta}=0$ in $\Omega$.
The boundary equations for $u_p$ and $\xi_p$ and Taylor's formula imply
\begin{equation*}
 \mathcal Q_{p,\theta}
 =-p(p-1)\theta^2\xi_p^2
 \int_0^1(1-t)(u_p+t\theta\xi_p)^{p-2}\,dt.
\end{equation*}
Consequently,
\begin{equation*}
 \mathcal Q_{p,0}=0,
 \qquad
 \left.\partial_\theta\mathcal Q_{p,\theta}\right|_{\theta=0}
 =\partial_\nu\xi_p-pu_p^{p-1}\xi_p=0
 \quad\text{on }\partial\Omega.
\end{equation*}
For every fixed nonnegative integer $m$, the same formula gives
$\|\mathcal Q_{p,\theta}\|_{C^m(\partial\Omega)}
\leq C_{p,\xi_p,m}|\theta|^2$.
Thus the representation \eqref{common:residual-representation} applies and reads
\begin{equation}\label{nd:exact-representation}
 u_{p,\theta}(x)
 =\int_{\partial\Omega}G(y,x)
 \{u_{p,\theta}(y)^p+\mathcal Q_{p,\theta}(y)\}\,d\sigma_y.
\end{equation}
For every smooth boundary map family with $T_{p,0}=\mathrm{id}$,
it follows from Lemma~\ref{common:residual-cancellation} that
\begin{equation*}
 \left.\partial_\theta
 [\mathcal Q_{p,\theta}(T_{p,\theta}y)
 J_{T_{p,\theta}}(y)]\right|_{\theta=0}=0.
\end{equation*}
The residual potentials also have zero first variation when their observation points move, by Lemma~\ref{common:residual-potential-variation}.

We next construct the required centre curves. By the local $C^1$ bounds for $w_{p,j}$ and the bound
\[
 \sup_{p\geq2M+2}
 \left\|s\mapsto\left(1+\frac sp\right)^p
 \right\|_{C^2([-M,M])}\leq C_M
 \qquad(M>0),
\]
we obtain uniform H\"older bounds for the boundary data in
\eqref{geom:profile-equation}. The coefficients and the interior right-hand side have the corresponding bounds on fixed half balls. Boundary Schauder estimates first give uniform $C^{1,\eta}$ bounds for $w_{p,j}$, for some $\eta\in(0,1)$, and hence $C^{1,\eta}$ bounds for the nonlinear boundary data. A second application, on a smaller half ball, gives
$\|w_{p,j}\|_{C^{2,\eta}(\overline{B_R^+})}\leq C_R$
for every fixed $R>0$. Together with the known convergence to $U$, this implies
\[
 \partial_1^2w_{p,j}(0,0)\longrightarrow-\frac12,
 \qquad
 \partial_s^2(u_p\circ\gamma_j)(c_{p,j})
 =\frac{m_{p,j}}{p\varepsilon_{p,j}^2}
 \partial_1^2w_{p,j}(0,0)<0.
\]
Since $\partial_s(u_p\circ\gamma_j)(c_{p,j})=0$, the implicit function theorem gives a smooth curve $c_{p,j}(\theta)$ satisfying
\[
 c_{p,j}(0)=c_{p,j},
 \qquad
 \partial_s(u_{p,\theta}\circ\gamma_j)(c_{p,j}(\theta))=0.
\]
By continuity, these critical points remain strict local maxima for sufficiently small $|\theta|$. This neighborhood may depend on $p$ and $\xi_p$.

Use these curves in the setting of Subsection~\ref{common:first-variations-section}, with
\[
 \begin{gathered}
 x_{p,j}(\theta)=\gamma_j(c_{p,j}(\theta)),
 \qquad
 m_{p,j}(\theta)=u_{p,\theta}(x_{p,j}(\theta)),
 \qquad
 \varepsilon_{p,j}(\theta)
 =(p\,m_{p,j}(\theta)^{p-1})^{-1},\\
 c_{p,j}^{(1)}=c_{p,j},\qquad
 \varepsilon_{p,j}^{(1)}=\varepsilon_{p,j},\qquad
 m_{p,j}^{(1)}=m_{p,j}.
 \end{gathered}
\]
Differentiating the critical point equation gives the centre direction. The height derivative equals $\xi_p(x_{p,j})$, because the tangential derivative of $u_p$ vanishes there. The height--scale relation then determines the logarithmic scale direction
\begin{equation}\label{nd:parameter-derivatives}
 \begin{aligned}
 \widehat d_{p,j}
 &=\left.\partial_\theta c_{p,j}(\theta)\right|_{\theta=0}
 =-\frac{\partial_s(\xi_p\circ\gamma_j)(c_{p,j})}
 {\partial_s^2(u_p\circ\gamma_j)(c_{p,j})},\\
 \widehat\lambda_{p,j}
 &=\left.\partial_\theta\log\varepsilon_{p,j}(\theta)
 \right|_{\theta=0}
 =-(p-1)\frac{\xi_p(x_{p,j})}{m_{p,j}},\\
 \widehat\eta_{p,j}
 &=\frac1{m_{p,j}}
 \left.\partial_\theta m_{p,j}(\theta)\right|_{\theta=0}
 =\frac{\xi_p(x_{p,j})}{m_{p,j}}
 =-\frac{\widehat\lambda_{p,j}}{p-1}.
 \end{aligned}
\end{equation}
For the estimates below, set
\begin{equation}\label{defDSA1}
    \widehat d_p=\sum_j|\widehat d_{p,j}|,\qquad
 {\widehat{\ell}}_p=\sum_j|\widehat\lambda_{p,j}|,\qquad
 \widehat D_p=\widehat d_p+{\widehat{\ell}}_p,\qquad
 \varepsilon_p=\max_j\varepsilon_{p,j}.
\end{equation}
We apply \eqref{common:moment-variation} and \eqref{common:kernel-variation} with the directions defined in \eqref{nd:parameter-derivatives}.

Take $T_{p,\theta}$ to be exactly the map \eqref{eq:bdmp} for the above curves, and let $V_p$ be its tangential velocity as defined immediately after \eqref{eq:bdmp}. The fixed smooth cut-offs in that construction give
$\|V_p\|_{C^2(\partial\Omega)}\leq C\widehat D_p$.
Define the reference sets and profiles by
\[
 \begin{gathered}
 L_{p,j}=\frac{\rho}{\varepsilon_{p,j}},\qquad
 I_{p,j}=I_\rho(x_{p,j}),\qquad
 \mathcal E_p=\partial\Omega\setminus\bigcup_j I_{p,j},\\
 y_{p,j,\theta}(t)
 =\gamma_j(c_{p,j}(\theta)+\varepsilon_{p,j}(\theta)t),\\
 w_{p,j,\theta}(z)
 =\frac p{m_{p,j}(\theta)}
 u_{p,\theta}\!\left(
 \mathcal F_j(c_{p,j}(\theta)+\varepsilon_{p,j}(\theta)z_1,
             \varepsilon_{p,j}(\theta)z_2)\right)-p.
 \end{gathered}
\]
For fixed $p$, these profiles depend smoothly on $\theta$ in
$C^1([-L_{p,j},L_{p,j}])$, after reducing its neighborhood if needed. Their initial values are $w_{p,j}$, and their definition gives precisely the boundary trace required in Lemma~\ref{common:boundary-identities}. The map construction implies
$T_{p,\theta}(y_{p,j,0}(t))=y_{p,j,\theta}(t)$
on the fixed reference interval. Thus the moving arcs are covered by the change of variables already used in Section~\ref{sec:common-boundary}.

The profile direction to be inserted in \eqref{common:moment-variation} is
\begin{equation}\label{nd:profile-variation}
 \begin{aligned}
 \widehat g_{p,j}(t)
 :=&\left.\partial_\theta w_{p,j,\theta}(t,0)
 \right|_{\theta=0}\\
 =&\frac p{m_{p,j}}\xi_p(y_{p,j,0}(t))
 +\left(\frac{\widehat d_{p,j}}{\varepsilon_{p,j}}
       +\widehat\lambda_{p,j}t\right)\partial_1w_{p,j}(t,0)
 -(p+w_{p,j}(t,0))\widehat\eta_{p,j}.
 \end{aligned}
\end{equation}
This identity follows by differentiating the displayed definition of $w_{p,j,\theta}$. The choice of its centre and height shows
$w_{p,j,\theta}(0,0)=\partial_1w_{p,j,\theta}(0,0)=0$
for all sufficiently small $\theta$. Differentiating these two identities, we have
$\widehat g_{p,j}(0)=(\widehat g_{p,j})'(0)=0$.
With $\tau=\alpha=1/4$, set
\begin{equation}\label{defDSA}
    \zeta_p=\xi_p+V_p\partial_\tau u_p,\qquad
 \widehat S_p
 =\max_j\sup_{|t|\leq L_{p,j}}
 \frac{|\widehat g_{p,j}(t)|}{(1+|t|)^\tau},\qquad
 \widehat A_p
 =\sup_{\partial\Omega\setminus\bigcup_j I_{\rho/2}(x_{p,j})}
 |\zeta_p|.
\end{equation}
Here the tangential orientation is the one defining $V_p$, so
$\zeta_p(y)=\left.\partial_\theta[u_{p,\theta}(T_{p,\theta}y)]
\right|_{\theta=0}$.
No bound on $\widehat d_{p,j}/\varepsilon_{p,j}$ is assumed.

We verify the uniform assumptions only at $\theta=0$, as required by Lemma~\ref{common:first-variation-estimates}. By Theorem  ~\ref{TA1} and Theorem  \ref{Th222}, in particular \eqref{221.10} and \eqref{eq:sc-peak-expansions}, we have
\begin{equation}\label{nd:initial-scales}
 m_{p,j}\longrightarrow\sqrt e,\qquad
 c_{p,j}\longrightarrow0,\qquad
 \varepsilon_p\sim e^{-p/2},\qquad
 c\varepsilon_p\leq\varepsilon_{p,j}\leq\varepsilon_p.
\end{equation}
Thus \eqref{lu:scales-input} holds for the initial scales, and
$|\log\varepsilon_{p,j}|\leq Cp$.
Positivity, \eqref{221.12}, and Lemma~\ref{lem223.1} with loss $\gamma/2$, where $\gamma=1/8$, imply
\[
 \begin{gathered}
 -p<w_{p,j}(t,0)
 \leq C-\left(2-\frac\gamma2\right)\log(1+|t|),
 \qquad |t|\leq L_{p,j},\\
 w_{p,j}(\cdot,0)\longrightarrow U(\cdot,0)
 \quad\text{in }C^1_{\rm loc}(\mathbb R).
 \end{gathered}
\]
Lemma ~\ref{common:density-comparison} and Lemma~\ref{common:weighted-moments}, applied with both initial profiles equal to $w_{p,j}$, therefore give \eqref{lu:decay} and \eqref{lu:moments}. In this case its coefficient $a_{p,j}$ is
\[
 \widehat a_{p,j}(t)
 :=\left(1+\frac{w_{p,j}(t,0)}p\right)^{p-1}.
\]
In particular, this coefficient satisfies the decay and local convergence assumptions of Lemma~\ref{lu:inverse-estimate}.

Use $f_{p,j,\theta}$ and $d\mu_{p,j,\theta}$ as defined in
Subsection~\ref{common:first-variations-section}, and define their moments by
\[
 M_{p,j,\theta}
 =\int_{-L_{p,j}}^{L_{p,j}}f_{p,j,\theta}(t)\,dt,\qquad
 b_{p,j,\theta}=m_{p,j}(\theta)M_{p,j,\theta},\qquad
 \mathcal B_{p,j,\theta}
 =\int_{-L_{p,j}}^{L_{p,j}}\log|t|\,f_{p,j,\theta}(t)\,dt.
\]
The decay bound and local convergence in \eqref{lu:decay} imply, by dominated convergence,
\begin{equation}\label{nd:mass-limit}
 M_{p,j,0}\longrightarrow2\pi,\qquad
 b_{p,j,0}\longrightarrow b_*:=2\pi\sqrt e.
\end{equation}
All hypotheses of the common first-variation estimates are now verified.
For later reference, their specialization to the chosen directions is
\begin{equation}\label{nd:density-variation}
 \begin{aligned}
 \left.\partial_\theta f_{p,j,\theta}(t)\right|_{\theta=0}
 &=\widehat a_{p,j}(t)\widehat g_{p,j}(t),\\
 \left.\partial_\theta[d\mu_{p,j,\theta}(t)]\right|_{\theta=0}
 &=m_{p,j}[\widehat\eta_{p,j}f_{p,j,0}(t)
          +\widehat a_{p,j}(t)\widehat g_{p,j}(t)]\,dt,\\
 \int_{-L_{p,j}}^{L_{p,j}}(1+|t|)^\alpha
 \left|\left.\partial_\theta[d\mu_{p,j,\theta}(t)]
 \right|_{\theta=0}\right|
 &\leq C\left(\widehat S_p+\frac{{\widehat{\ell}}_p}{p}\right).
 \end{aligned}
\end{equation}
This is \eqref{common:moment-variation}, with the parameter values
\eqref{nd:parameter-derivatives} and \eqref{nd:profile-variation}.
The same formula, its logarithmic weighted estimate, and
\eqref{lu:moments} imply
\begin{equation}\label{nd:moment-variation}
 \left|\left.\partial_\theta M_{p,j,\theta}\right|_{\theta=0}\right|
 +\left|\left.\partial_\theta\mathcal B_{p,j,\theta}
 \right|_{\theta=0}\right|
 \leq C\widehat S_p,\qquad
 \left|\left.\partial_\theta b_{p,j,\theta}\right|_{\theta=0}\right|
 \leq C\left(\widehat S_p+\frac{{\widehat{\ell}}_p}{p}\right).
\end{equation}
For the first bound, use the density derivative in
\eqref{common:moment-variation} with weights $1$ and $|\log|t||$, and its integrability is established in Lemma~\ref{common:first-variation-estimates}. The second bound follows from
$b_{p,j,\theta}=m_{p,j}(\theta)M_{p,j,\theta}$.
Likewise, by \eqref{nd:parameter-derivatives}, we obtain
\begin{equation}\label{nd:height-ratio-variation}
 \left.\partial_\theta
 \left(\frac{m_{p,m}(\theta)}{m_{p,j}(\theta)}\right)
 \right|_{\theta=0}
 =\frac{m_{p,m}}{m_{p,j}}
   \frac{\widehat\lambda_{p,j}-\widehat\lambda_{p,m}}{p-1},\qquad
 \left|\left.\partial_\theta
 \left(\frac{m_{p,m}(\theta)}{m_{p,j}(\theta)}\right)
 \right|_{\theta=0}\right|
 \leq C\frac{{\widehat{\ell}}_p}{p}.
\end{equation}

Finally, define
$\varrho_{p,\theta}(y)=
u_{p,\theta}(T_{p,\theta}y)^pJ_{T_{p,\theta}}(y)$.
On the complement of the inner arcs, the bounds from \eqref{nd:small-exterior}, \eqref{defDSA} and \eqref{eq:common-velocity-bound}, namely
$u_p\leq\sigma_p$, $|\zeta_p|\leq\widehat A_p$ and
$|\partial_\tau V_p|\leq C\widehat D_p$, together with
$\left.\partial_\theta J_{T_{p,\theta}}\right|_{\theta=0}
=\partial_\tau V_p$, give
\begin{equation}\label{nd:exterior-density}
 \left.\partial_\theta\varrho_{p,\theta}(y)\right|_{\theta=0}
 =p u_p(y)^{p-1}\zeta_p(y)
   +u_p(y)^p\partial_\tau V_p(y),\qquad
 \left|\left.\partial_\theta\varrho_{p,\theta}(y)
 \right|_{\theta=0}\right|
 \leq\beta_p\widehat A_p+C\widehat D_p\sigma_p^p.
\end{equation}
In particular, this holds on $\mathcal E_p$. Together with \eqref{common:kernel-variation} and \eqref{common:exterior-kernel},
it provides the exterior input used below. The exterior, profile, scale and centre estimates will then be combined in Subsection~\ref{nd:conclusion-section}. All boundary integrals are written on fixed reference sets before differentiation.

\subsection{Exterior variation estimate} $\,$  \vskip 0.2cm

\begin{lemma}
For all sufficiently large $p $, there is a constant $C$ independent of $p$ and $\xi_p$ such that
\begin{equation}\label{nd:exterior}
 p\widehat{A}_p\leq C\left(\widehat{S}_p+\widehat{D}_p\right).
\end{equation}
\end{lemma}

\begin{proof}
By \eqref{common:kernel-variation}, for $x\ne y$, we have
\[
 \begin{gathered}
 \left.\partial_\theta
 G(T_{p,\theta}y,T_{p,\theta}x)
 \right|_{\theta=0}
 =
 V_p(y)\partial_{\tau_y}G(y,x)
 +V_p(x)D_{\tau_x}G(y,x),\\
 \sup_{\substack{x,y\in\partial\Omega\\x\ne y}}
 \left|
 \left.\partial_\theta
 G(T_{p,\theta}y,T_{p,\theta}x)
 \right|_{\theta=0}
 \right|
 \leq C\widehat{D}_p.
 \end{gathered}
\]
For fixed $p$ and direction, after the boundary change of variables,
the integrand's difference quotients are bounded by $C_p(1+|\log|x-y||)\in L^1(d\sigma_y)$.
Differentiating \eqref{nd:exact-representation} and using
\eqref{common:residual-potential-identity} to eliminate the
residual term gives
\begin{equation}\label{nd:exterior-exact}
 \zeta_p(x)
 =
 \int_{\partial\Omega}G(y,x)
 \left.\partial_\theta\varrho_{p,\theta}(y)
 \right|_{\theta=0}\,d\sigma_y
 +
 \int_{\partial\Omega}
 \left.\partial_\theta
 G(T_{p,\theta}y,T_{p,\theta}x)
 \right|_{\theta=0}
 u_p(y)^p\,d\sigma_y.
\end{equation}
By \eqref{lu:decay}, \eqref{nd:density-variation} and the definition
of $\widehat S_p$, we have
\[
 \left|
 \left.\partial_\theta d\mu_{p,j,\theta}(t)
 \right|_{\theta=0}
 \right|
 \leq
 C\left(\widehat{S}_p+\frac{{\widehat{\ell}}_p}{p}\right)
 (1+|t|)^{-2+\gamma+\tau}\,dt.
\]
For $x\in\partial\Omega\setminus\bigcup_m I_{\rho/2}(x_{p,m})$,
the change of variables in \eqref{lu:measure} and the weighted kernel
bound \eqref{common:exterior-kernel} with $b=2-\gamma-\tau>1$ now give
\begin{equation}\label{nd:arc-integral}
 \left|
 \int_{I_{p,j}}G(y,x)
 \left.\partial_\theta\varrho_{p,\theta}(y)
 \right|_{\theta=0}\,d\sigma_y
 \right|
 \leq
 \frac Cp
 \left(\widehat{S}_p+\frac{{\widehat{\ell}}_p}{p}\right).
\end{equation}
By \eqref{lu:green-transform} and \eqref{nd:exterior-density}, we have
\begin{equation}\label{nd:exterior-integral}
 \left|
 \int_{\mathcal E_p }G(y,x)
 \left.\partial_\theta\varrho_{p,\theta}(y)
 \right|_{\theta=0}\,d\sigma_y
 \right|
 \leq
 \left(\beta_p\widehat{A}_p
       +C\widehat{D}_p\sigma_p^p\right)
 \int_{\mathcal E_p }|G(y,x)|\,d\sigma_y
 \leq
 C\beta_p\widehat{A}_p
 +C\widehat{D}_p\sigma_p^p.
\end{equation}
By \eqref{common:kernel-variation}, the kernel variation term satisfies
\begin{equation}\label{nd:kernel-integral}
 \left|
 \int_{\partial\Omega}
 \left.\partial_\theta
 G(T_{p,\theta}y,T_{p,\theta}x)
 \right|_{\theta=0}
 u_p(y)^p\,d\sigma_y
 \right|
 \leq
 C\widehat{D}_p
 \int_{\partial\Omega}u_p(y)^p\,d\sigma_y
 \leq\frac{C\widehat{D}_p}{p}.
\end{equation}

Inserting \eqref{nd:arc-integral}, \eqref{nd:exterior-integral} and \eqref{nd:kernel-integral} into \eqref{nd:exterior-exact} and taking the exterior supremum, we obtain
\[
 \begin{aligned}
 \widehat{A}_p
 &\leq
 \frac Cp\left(\widehat{S}_p+\frac{{\widehat{\ell}}_p}{p}\right)
 +\frac{C\widehat{D}_p}{p}
 +C\beta_p\widehat{A}_p
 +C\widehat{D}_p\sigma_p^p \leq
 \frac Cp(\widehat{S}_p+\widehat{D}_p)
 +C\beta_p\widehat{A}_p
 +C\widehat{D}_p\sigma_p^p.
 \end{aligned}
\]
Since $\beta_p\to0$ and $p\sigma_p^p\to0$, absorption gives \eqref{nd:exterior}.
\end{proof}

\subsection{Profile variation on the full expanding intervals} $\,$  \vskip 0.2cm

\begin{proposition}
For all sufficiently large $p$, there is a constant $C$ independent of $p$ and $\xi_p$ such that
\begin{equation}\label{nd:profile}
 \widehat{S}_p\leq Cp\varepsilon_p^{1/4}\widehat{D}_p.
\end{equation}
\end{proposition}

\begin{proof}
\emph{The integral equation.} On the fixed reference intervals, set
\[
 \begin{aligned}
 B_{p,j,\theta}(t,s)
 ={}&b_0(\varepsilon_{p,j}(\theta)|s-t|)
 -b_0(\varepsilon_{p,j}(\theta)|t|)+\mathscr{\widehat H}_j
 (y_{p,j,\theta}(t),y_{p,j,\theta}(s))
 -\mathscr{\widehat H}_j(y_{p,j,\theta}(t),x_{p,j}(\theta)),\\
 C_{p,jm,\theta}(t,s)
 ={}&G(y_{p,m,\theta}(t),y_{p,j,\theta}(s))
 -G(y_{p,m,\theta}(t),x_{p,j}(\theta)),\qquad m\ne j,\\
 N_{p,j,\theta}(y,s)
 ={}&G(T_{p,\theta}y,y_{p,j,\theta}(s))
 -G(T_{p,\theta}y,x_{p,j}(\theta)),\qquad y\in\mathcal E_p.
 \end{aligned}
\]
At $s=\pm L_{p,j}$, the exterior kernel
$N_{p,j,\theta}(y,s)$ and its first variation
are understood for almost every $y\in\mathcal E_p$. For $m=j$, the logarithmic difference is independent of $\theta$, since
\[
 -\frac1\pi\log(\varepsilon_{p,j}(\theta)|s-t|)
 +\frac1\pi\log(\varepsilon_{p,j}(\theta)|t|)
 =\frac1\pi\log\frac{|t|}{|s-t|}.
\]
By \eqref{common:residual-potential-identity}, the residual contribution
has zero first variation. Differentiating \eqref{common:centered-identity}
therefore gives
\begin{equation}\label{nd:profile-equation}
 \widehat g_{p,j}=\mathcal{\widehat K}_{p,j}\widehat g_{p,j}
 +\widehat r_{p,j},\qquad
 (\mathcal{\widehat K}_{p,j}g)(s)
 =\frac1\pi\int_{-L_{p,j}}^{L_{p,j}}
 \log\frac{|t|}{|s-t|}\widehat a_{p,j}(t)g(t)\,dt,
\end{equation}
where
\begin{align}
 \widehat r_{p,j}(s)
 ={}&\int_{-L_{p,j}}^{L_{p,j}}
 \Bigl[\left.\partial_\theta B_{p,j,\theta}(t,s)\right|_{\theta=0}
 f_{p,j,0}(t)+B_{p,j,0}(t,s)\widehat a_{p,j}(t)\widehat g_{p,j}(t)\Bigr]dt
 \notag\\
 &+\sum_{m\ne j}
 \left.\partial_\theta
 \left(\frac{m_{p,m}(\theta)}{m_{p,j}(\theta)}\right)
 \right|_{\theta=0}
 \int_{-L_{p,m}}^{L_{p,m}}C_{p,jm,0}(t,s)f_{p,m,0}(t)\,dt
 \notag\\
 &+\sum_{m\ne j}\frac{m_{p,m}}{m_{p,j}}
 \int_{-L_{p,m}}^{L_{p,m}}
 \Bigl[\left.\partial_\theta C_{p,jm,\theta}(t,s)\right|_{\theta=0}
 f_{p,m,0}(t)+C_{p,jm,0}(t,s)\widehat a_{p,m}(t)\widehat g_{p,m}(t)\Bigr]dt
 \notag\\
 &+\frac p{m_{p,j}}\int_{\mathcal E_p}
 \Bigl[\left.\partial_\theta N_{p,j,\theta}(y,s)\right|_{\theta=0}u_p(y)^p
 \notag\\
 &\hspace{4em}+N_{p,j,0}(y,s)
 \left.\partial_\theta\varrho_{p,\theta}(y)\right|_{\theta=0}
 -\widehat\eta_{p,j}N_{p,j,0}(y,s)u_p(y)^p\Bigr]d\sigma_y.
 \label{nd:profile-remainder}
\end{align}

\emph{The inner estimate.} For $s\ne t$ and
$0<r=\varepsilon|s-t|\leq2\rho$, it follows from \eqref{geom:bessel} that
\[
 \begin{aligned}
 \partial_s b_0(\varepsilon|s-t|)
 &=\varepsilon\operatorname{sgn}(s-t)b_0'(r),\\
 \partial_{\log\varepsilon}\partial_s b_0(\varepsilon|s-t|)
 &=\varepsilon\operatorname{sgn}(s-t)[b_0'(r)+rb_0''(r)],\\
 |b_0'(r)|+r|b_0''(r)|&\leq Cr(1+|\log r|).
 \end{aligned}
\]
The derivatives extend by zero at $s=t$. On the respective source
intervals, for $|s|\leq L_{p,j}/2$, we have
\[
 \varepsilon_{p,m}|t|\leq\rho,\qquad
 \varepsilon_{p,j}|s|\leq\rho/2,\qquad
 |\widehat d_{p,m}+\widehat\lambda_{p,m}\varepsilon_{p,m}t|
 +|\widehat d_{p,j}+\widehat\lambda_{p,j}\varepsilon_{p,j}s|
 \leq C\widehat D_p.
\]
For a regular kernel $\mathscr K$ in arclength coordinates and source
coordinate $s_{p,\theta}$, the chain rule gives
\[
 \begin{aligned}
 \left.\partial_\theta\Bigl[
 \varepsilon_{p,j}(\theta)\partial_2\mathscr K
 (s_{p,\theta},c_{p,j}(\theta)+\varepsilon_{p,j}(\theta)s)
 \Bigr]\right|_{\theta=0}
 &=\varepsilon_{p,j}\widehat\lambda_{p,j}\partial_2\mathscr K
 (s_{p,0},c_{p,j}+\varepsilon_{p,j}s)\\
 &\quad+\varepsilon_{p,j}\partial_{12}\mathscr K
 (s_{p,0},c_{p,j}+\varepsilon_{p,j}s)
 \left.\partial_\theta s_{p,\theta}\right|_{\theta=0}\\
 &\quad+\varepsilon_{p,j}\partial_{22}\mathscr K
 (s_{p,0},c_{p,j}+\varepsilon_{p,j}s)
 (\widehat d_{p,j}+\varepsilon_{p,j}\widehat\lambda_{p,j}s).
 \end{aligned}
\]
Here $|\left.\partial_\theta s_{p,\theta}\right|_{\theta=0}|
\leq C\widehat D_p$, also for exterior sources by
$\|V_p\|_{C^1(\partial\Omega)}\leq C\widehat D_p$. Therefore, bounded first and second derivatives and exterior separation imply
\[
 \begin{aligned}
 |\partial_s B_{p,j,0}(t,s)|
 +|\partial_s C_{p,jm,0}(t,s)|
 +|\partial_s N_{p,j,0}(y,s)|&\leq C\varepsilon_p,\\
 \left|\left.\partial_\theta\partial_s B_{p,j,\theta}(t,s)
 \right|_{\theta=0}\right|
 +\left|\left.\partial_\theta\partial_s C_{p,jm,\theta}(t,s)
 \right|_{\theta=0}\right|
 +\left|\left.\partial_\theta\partial_s N_{p,j,\theta}(y,s)
 \right|_{\theta=0}\right|
 &\leq C\varepsilon_p\widehat D_p.
 \end{aligned}
\]
Since $B_{p,j,\theta}(t,0)=C_{p,jm,\theta}(t,0)=N_{p,j,\theta}(y,0)=0$,
integration from $0$ to $s$ shows
\[
 \begin{aligned}
 |B_{p,j,0}(t,s)|+|C_{p,jm,0}(t,s)|+|N_{p,j,0}(y,s)|
 &\leq C\varepsilon_p|s|,\\
 \left|\left.\partial_\theta B_{p,j,\theta}(t,s)
 \right|_{\theta=0}\right|
 +\left|\left.\partial_\theta C_{p,jm,\theta}(t,s)
 \right|_{\theta=0}\right|
 +\left|\left.\partial_\theta N_{p,j,\theta}(y,s)
 \right|_{\theta=0}\right|
 &\leq C\varepsilon_p|s|\widehat D_p.
 \end{aligned}
\]
For large $p$, $L_{p,j}\geq2$. These bounds and
\eqref{nd:density-variation} justify differentiation under the integrals
in \eqref{nd:profile-remainder}. Using also
\eqref{nd:height-ratio-variation}, \eqref{nd:exterior-density},
$\beta_p\leq1$ and $p\sigma_p^p\leq C$, we obtain
\begin{equation}\label{nd:profile-inner}
 \begin{aligned}
 |\widehat r_{p,j}(s)|
 &\leq C\varepsilon_p|s|(\widehat S_p+\widehat D_p+p\widehat A_p),
 \qquad |s|\leq L_{p,j}/2,\\
 \|\widehat r_{p,j}\|_{C^1([-1,1])}
 &\leq C\varepsilon_p(\widehat S_p+\widehat D_p+p\widehat A_p).
 \end{aligned}
\end{equation}

\emph{The outer estimate and absorption.}
For $L_{p,j}/2\leq|s|\leq L_{p,j}$, $\chi(\varepsilon_{p,j}s)=1$. By \eqref{eq:common-velocity}, \eqref{lu:K-log-growth}, \eqref{nd:small-exterior}, \eqref{nd:profile-variation} and \eqref{defDSA}, it holds
\[
 \begin{gathered}
 \widehat g_{p,j}(s)
 =\frac p{m_{p,j}}\zeta_p(y_{p,j,0}(s))
 -\frac p{m_{p,j}}u_p(y_{p,j,0}(s))\widehat\eta_{p,j},\\
 |\widehat g_{p,j}(s)|\leq Cp\widehat A_p+C{\widehat{\ell}}_p/p,
 \qquad
 |(\mathcal{\widehat K}_{p,j}\widehat g_{p,j})(s)|
 \leq C\widehat S_p\log(2+|s|).
 \end{gathered}
\]
Since $L_{p,j}\sim\varepsilon_p^{-1}$ and $\log(2+L_{p,j})\leq Cp$,
\eqref{nd:profile-equation} implies
\[
 \begin{gathered}
 \sup_{L_{p,j}/2\leq|s|\leq L_{p,j}}
 \frac{|\widehat r_{p,j}(s)|}{(1+|s|)^\tau}
 \leq C\varepsilon_p^\tau
 (p\widehat A_p+{\widehat{\ell}}_p/p+p\widehat S_p),\\
 \sup_{|s|\leq L_{p,j}/2}
 \frac{\varepsilon_p|s|}{(1+|s|)^\tau}
 \leq C\varepsilon_p L_{p,j}^{1-\tau}\leq C\varepsilon_p^\tau.
 \end{gathered}
\]
Together with \eqref{nd:exterior} and \eqref{nd:profile-inner}, this shows
\[
 \|\widehat r_{p,j}\|_{\tau,p}
 +\|\widehat r_{p,j}\|_{C^1([-1,1])}
 \leq Cp\varepsilon_p^\tau(\widehat S_p+\widehat D_p).
\]
From Subsection~\ref{nd:parameters-section}, we have
\[
 0\leq\widehat a_{p,j}(t)\leq C(1+|t|)^{-2+\gamma},\qquad
 \widehat a_{p,j}\longrightarrow e^{U(\cdot,0)}
 \quad\text{locally uniformly},\qquad
 \widehat g_{p,j}(0)=(\widehat g_{p,j})'(0)=0.
\]
Thus Lemma~\ref{lu:inverse-estimate} applied to
\eqref{nd:profile-equation} gives
\[
 \widehat S_p\leq Cp\varepsilon_p^\tau(\widehat S_p+\widehat D_p).
\]
With $\tau=1/4$ and $p\varepsilon_p^\tau\to0$, absorption proves \eqref{nd:profile}.
\end{proof}

\subsection{First variations of the peak equations and the scale estimate} $\,$  \vskip 0.2cm

\begin{proposition}
For all sufficiently large $p $, there is a constant $C$ independent of $p$ and $\xi_p$ such that
\begin{equation}\label{nd:scale}
 {\widehat{\ell}}_p\leq C\left(\widehat{d}_p+p\widehat{S}_p+{\widehat{\ell}}_p/p\right)+C\left(\varepsilon_p^{1/4}+\eta_p\right)\left(\widehat{D}_p+\widehat{S}_p\right).
\end{equation}
\end{proposition}

\begin{proof}
Apply the exact peak identity \eqref{common:peak-identity} in Lemma~\ref{common:peak-identities} at $x_{p,j}(\theta)$. Define
\[
 \begin{aligned}
 \mathscr E_{p,jj,\theta}(t)
 ={}&
 b_0(\varepsilon_{p,j}(\theta)|t|)-b_0(0)+\mathscr {\widehat{H}}_j
 (y_{p,j,\theta}(t),x_{p,j}(\theta))
 -\mathscr {\widehat{H}}_j
 (x_{p,j}(\theta),x_{p,j}(\theta)),\\
 \mathscr E_{p,jm,\theta}(t)
 ={}&
 G(y_{p,m,\theta}(t),x_{p,j}(\theta))
 -G(x_{p,m}(\theta),x_{p,j}(\theta)),
 \qquad m\ne j.
 \end{aligned}
\]
For $|t|\leq L_{p,m}=\rho/\varepsilon_{p,m}$,
the arclength displacement of the source point satisfies
\[
 \varepsilon_{p,m}|t|\leq\rho,
 \qquad
 \varepsilon_{p,m}|t|\leq\varepsilon_p|t|.
\]
Thus, it follows from Lemma~\ref{common:increment-first-variation}
and \eqref{lu:bessel} that
\begin{equation}\label{nd:peak-increments}
 |\mathscr E_{p,jm,0}(t)|
 \leq C\varepsilon_p^\alpha|t|^\alpha,\qquad
 \left|
 \left.\partial_\theta\mathscr E_{p,jm,\theta}(t)
 \right|_{\theta=0}
 \right|
 \leq C\widehat D_p\varepsilon_p^\alpha|t|^\alpha.
\end{equation}
By \eqref{lu:moments} and \eqref{common:moment-variation}, we have
\begin{equation}\label{nd:peak-integral}
 \left|
 \left.\partial_\theta
 \left[
 \int_{-L_{p,m}}^{L_{p,m}}
 \mathscr E_{p,jm,\theta}(t)f_{p,m,\theta}(t)\,dt
 \right]\right|_{\theta=0}
 \right|
 \leq C\varepsilon_p^\alpha
 \left(\widehat D_p+\widehat S_p\right).
\end{equation}
For the exterior contribution, set
\[
 {\widehat{e}}_{p,j,\theta}
 =
 \frac p{m_{p,j}(\theta)}
 \int_{\mathcal E_p }
 G(T_{p,\theta}y,x_{p,j}(\theta))
 \varrho_{p,\theta}(y)\,d\sigma_y.
\]
Separation from the moving centre and \eqref{nd:exterior-density} give
\[
 \left|
 \left.\partial_\theta {\widehat{e}}_{p,j,\theta}
 \right|_{\theta=0}
 \right|
 \leq
 C\left(
 p\beta_p\widehat{A}_p
 +p\sigma_p^p\widehat{D}_p
 +\sigma_p^p{\widehat{\ell}}_p
 \right).
\]
Note that
\begin{equation}\label{nd:small-factors}
 \beta_p+p\sigma_p^p+\sigma_p^p
 =
 \eta_p\left(
 \frac{\sigma_p}{p^3}
 +\frac{\sigma_p^2}{p^3}
 +\frac{\sigma_p^2}{p^4}
 \right)
 \leq C\eta_p.
\end{equation}
Thus, by \eqref{nd:exterior}, we obtain
\begin{equation}\label{nd:peak-exterior}
 \left|
 \left.\partial_\theta {\widehat{e}}_{p,j,\theta}
 \right|_{\theta=0}
 \right|
 \leq C\eta_p\left(\widehat{S}_p+\widehat{D}_p\right).
\end{equation}
Set
\[
 e_{p,j,\theta}
 =
 \sum_m\frac{m_{p,m}(\theta)}{m_{p,j}(\theta)}
 \int_{-L_{p,m}}^{L_{p,m}}
 \mathscr E_{p,jm,\theta}(t)f_{p,m,\theta}(t)\,dt
 +{\widehat{e}}_{p,j,\theta}.
\]
By \eqref{nd:height-ratio-variation} and the bounds \eqref{nd:peak-increments}, \eqref{nd:peak-integral} and \eqref{nd:peak-exterior}, one has
\begin{equation}\label{nd:peak-remainder-bound}
 \left|
 \left.\partial_\theta e_{p,j,\theta}
 \right|_{\theta=0}
 \right|
 \leq
 C\varepsilon_p^\alpha
 \left(
 \widehat{S}_p+\widehat{D}_p+\frac{{\widehat{\ell}}_p}{p}
 \right)
 +C\eta_p\left(\widehat{S}_p+\widehat{D}_p\right)
 \leq
 C\left(\varepsilon_p^\alpha+\eta_p\right)
 \left(\widehat{S}_p+\widehat{D}_p\right).
\end{equation}
Since $w_{p,j,\theta}(0,0)=0$ and the residual potential has zero first variation by \eqref{common:residual-potential-identity},
it follows from \eqref{common:peak-identity} that
\begin{align*}
 0={}&
 -\frac{\log\varepsilon_{p,j}}{\pi}
 \left.\partial_\theta M_{p,j,\theta}\right|_{\theta=0}
 -\frac{M_{p,j,0}}{\pi}\widehat\lambda_{p,j}
 -\frac1\pi
 \left.\partial_\theta\mathcal B_{p,j,\theta}
 \right|_{\theta=0}
 \\
 &+
 R(x_{p,j})
 \left.\partial_\theta M_{p,j,\theta}\right|_{\theta=0}
 +M_{p,j,0}D_{\tau_j}R(x_{p,j})\widehat{d}_{p,j}
 \\
 &+
 \sum_{m\ne j}
 \left.\partial_\theta
 \left(\frac{m_{p,m}(\theta)}{m_{p,j}(\theta)}\right)
 \right|_{\theta=0}
 M_{p,m,0}G(x_{p,m},x_{p,j})
 \\
 &+
 \sum_{m\ne j}\frac{m_{p,m}}{m_{p,j}}
 \left.\partial_\theta M_{p,m,\theta}\right|_{\theta=0}
 G(x_{p,m},x_{p,j})
 \\
 &+
 \sum_{m\ne j}\frac{m_{p,m}}{m_{p,j}}M_{p,m,0}
 \Bigl[
 \partial_{\tau_m}G(x_{p,m},x_{p,j})\widehat{d}_{p,m}
 +D_{\tau_j}G(x_{p,m},x_{p,j})\widehat{d}_{p,j}
 \Bigr] +
 \left.\partial_\theta e_{p,j,\theta}\right|_{\theta=0}.
\end{align*}
Using $M_{p,j,0}/\pi\to2$ from \eqref{nd:mass-limit}, $|\log\varepsilon_{p,j}|\leq Cp$ from \eqref{nd:initial-scales} and
the bounds in \eqref{nd:moment-variation}, \eqref{nd:height-ratio-variation} and \eqref{nd:peak-remainder-bound}, we sum over $j$ to obtain \eqref{nd:scale}, with $\alpha=1/4$.
\end{proof}

\subsection{Tangential identities and the centre variation estimate} $\,$  \vskip 0.2cm

\begin{proposition}
Assume that $\det D_\tau^2\Psi_k(x_\infty)\ne0$. For all sufficiently large $p$, there is a constant $C$ independent of $p$ and $\xi_p$ such that
\begin{equation}\label{nd:center}
 \widehat{d}_p\leq C\left(\widehat{S}_p+{\widehat{\ell}}_p/p\right) +C\left(\varepsilon_p^{1/4}+\eta_p\right)\left(\widehat{D}_p+\widehat{S}_p\right).
\end{equation}
\end{proposition}

\begin{proof}
For sufficiently small $\theta$, apply \eqref{common:position-identity} to the following moving family
\begin{equation}\label{nd:moving-position}
 \frac12b_{p,j,\theta}^2D_{\tau_j}R(x_{p,j}(\theta))
 +b_{p,j,\theta}\sum_{m\ne j}b_{p,m,\theta}
 D_{\tau_j}G(x_{p,m}(\theta),x_{p,j}(\theta))
 =\widetilde{\mathcal R}_{p,j,\theta}.
\end{equation}
Set
\[
 I_{p,j}(\theta)=T_{p,\theta}(I_{p,j}),\qquad
 z_{p,j}^{\pm}(\theta)=y_{p,j,\theta}(\pm L_{p,j}).
\]
By symmetry, it follows that for every $\zeta>0$,
\[
 \begin{aligned}
 &\iint_{\substack{\gamma_j(s),\gamma_j(t)\in I_{p,j}(\theta)\\|s-t|>\zeta}}
 \partial_s\Phi_0(|s-t|)
 u_{p,\theta}(\gamma_j(s))^pu_{p,\theta}(\gamma_j(t))^p\,dt\,ds\\
 &\quad=\frac12
 \iint_{\substack{\gamma_j(s),\gamma_j(t)\in I_{p,j}(\theta)\\|s-t|>\zeta}}
 (\partial_s+\partial_t)\Phi_0(|s-t|)
 u_{p,\theta}(\gamma_j(s))^pu_{p,\theta}(\gamma_j(t))^p\,dt\,ds=0.
 \end{aligned}
\]
The principal value limit is justified by
Lemma~\ref{common:integrated-green-identity}, so the radial term
and its first variation vanish.
The residual term has zero first variation by
Lemma~\ref{common:residual-tangential-variation}.
It remains to estimate the regular increments, exterior and endpoint terms in \eqref{eq:common-position-remainder}.

For $\alpha<\beta<1$, set
\[
 \mathscr T_j(s,t)=\tfrac12(\partial_s+\partial_t)\mathscr H_j(s,t)
 \in C^{1,\beta},\qquad
 \mathscr T_j(c,c)=\tfrac12D_{\tau_j}R(\gamma_j(c)),
\]
and, on $|s|\leq L_{p,j}$, $|t|\leq L_{p,m}$, define
\[
 \begin{aligned}
 \mathscr I_{p,jj,\theta}(s,t)
 &=\mathscr T_j(c_{p,j}(\theta)+\varepsilon_{p,j}(\theta)s,
 c_{p,j}(\theta)+\varepsilon_{p,j}(\theta)t)
 -\mathscr T_j(c_{p,j}(\theta),c_{p,j}(\theta)),\\
 \mathscr I_{p,jm,\theta}(s,t)
 &=D_{\tau_j}G(y_{p,m,\theta}(t),y_{p,j,\theta}(s))
 -D_{\tau_j}G(x_{p,m}(\theta),x_{p,j}(\theta)),\quad m\ne j.
 \end{aligned}
\]
By \eqref{lu:measure}, \eqref{lu:increment}, \eqref{common:increment-variation} and \eqref{nd:density-variation}, the following estimates hold
\[
 |\mathscr I_{p,jm,0}(s,t)|
 \leq C\varepsilon_p^\alpha(|s|^\alpha+|t|^\alpha),\qquad
 \left|\left.\partial_\theta\mathscr I_{p,jm,\theta}(s,t)\right|_{\theta=0}\right|
 \leq C\widehat D_p\varepsilon_p^\alpha(|s|^\alpha+|t|^\alpha),
\]
\[
 \int_{-L_{p,m}}^{L_{p,m}}(1+|t|)^\alpha\,d\mu_{p,m,0}(t)\leq C,\qquad
 \int_{-L_{p,m}}^{L_{p,m}}(1+|t|)^\alpha
 \left|\left.\partial_\theta[d\mu_{p,m,\theta}(t)]\right|_{\theta=0}\right|
 \leq C\left(\widehat S_p+\frac{{\widehat{\ell}}_p}{p}\right).
\]
Thus the product rule on the fixed intervals gives
\begin{equation}\label{nd:position-double}
 \left|\left.\partial_\theta
 \int_{-L_{p,j}}^{L_{p,j}}\int_{-L_{p,m}}^{L_{p,m}}
 \mathscr I_{p,jm,\theta}(s,t)
 \,d\mu_{p,m,\theta}(t)\,d\mu_{p,j,\theta}(s)
 \right|_{\theta=0}\right|
 \leq C\varepsilon_p^\alpha(\widehat D_p+\widehat S_p).
\end{equation}

For the exterior term, set
$\mathcal O_{p,j}=I_{p,j}\setminus I_{\rho/2}(x_{p,j})$ and
$\mathscr K_{p,j,\theta}(x,y)=D_{\tau_j}G(T_{p,\theta}y,T_{p,\theta}x)$.
After changing variables by $T_{p,\theta}$ in both arguments, with the Jacobians included in $\varrho_{p,\theta}$, the two contributions are,
\begin{equation}\label{nd:exterior-split}
 \begin{aligned}
 \mathcal T_{p,j,\theta,1}
 &=p^2\int_{I_{\rho/2}(x_{p,j})}\int_{\mathcal E_p}
 \mathscr K_{p,j,\theta}(x,y)\varrho_{p,\theta}(x)
 \varrho_{p,\theta}(y)\,d\sigma_y\,d\sigma_x,\\
 \mathcal T_{p,j,\theta,2}
 &=p^2\int_{\mathcal O_{p,j}}\int_{\mathcal E_p}
 \mathscr K_{p,j,\theta}(x,y)\varrho_{p,\theta}(x)
 \varrho_{p,\theta}(y)\,d\sigma_y\,d\sigma_x.
 \end{aligned}
\end{equation}
On $I_{\rho/2}(x_{p,j})\times\mathcal E_p$, separation implies
\begin{equation}\label{nd:separated-kernel}
 |\mathscr K_{p,j,0}(x,y)|\leq C,\qquad
 \left|\left.\partial_\theta\mathscr K_{p,j,\theta}(x,y)
 \right|_{\theta=0}\right|\leq C\widehat D_p.
\end{equation}
Near a common endpoint, the singular part transforms as
\[
 -\frac1{\pi(s-t)}\longmapsto
 -\frac{\varepsilon_{p,j}}
 {\pi\varepsilon_{p,j}(\theta)(s-t)},\qquad
 \left.\partial_\theta
 \frac{\varepsilon_{p,j}}{\varepsilon_{p,j}(\theta)}\right|_{\theta=0}
 =-\widehat\lambda_{p,j}.
\]
Hence, with $\mathcal W(x,y)=1+|x-y|^{-1}$, we have
\begin{equation}\label{nd:endpoint-kernel}
 |\mathscr K_{p,j,0}(x,y)|\leq C\mathcal W(x,y),\qquad
 \left|\left.\partial_\theta\mathscr K_{p,j,\theta}(x,y)\right|_{\theta=0}\right|
 \leq C\widehat D_p\mathcal W(x,y).
\end{equation}
For arclength distances $r,s>0$ on opposite sides of an endpoint,
$|x-y|\geq c(r+s)$. Since all other pairs are separated, we have
\begin{equation}\label{nd:endpoint-integral}
 \int_0^c\int_0^c\frac{dr\,ds}{r+s}=2c\log2,
 \qquad
 \int_{\mathcal O_{p,j}}\int_{\mathcal E_p}
 \mathcal W(x,y)\,d\sigma_y\,d\sigma_x\leq C.
\end{equation}
By \eqref{nd:density-variation} and \eqref{nd:exterior-density}, one has
\begin{equation}\label{nd:position-densities}
 \begin{gathered}
 \int_{I_{\rho/2}(x_{p,j})}\varrho_{p,0}\,d\sigma\leq C/p,
 \qquad
 \int_{I_{\rho/2}(x_{p,j})}
 \left|\left.\partial_\theta\varrho_{p,\theta}\right|_{\theta=0}\right|\,d\sigma
 \leq\frac Cp\left(\widehat S_p+\frac{{\widehat{\ell}}_p}{p}\right),\\
 \varrho_{p,0}\leq\sigma_p^p,\qquad
 \left|\left.\partial_\theta\varrho_{p,\theta}\right|_{\theta=0}\right|
 \leq\beta_p\widehat A_p+C\widehat D_p\sigma_p^p
 \quad\text{on }\mathcal O_{p,j}\cup\mathcal E_p.
 \end{gathered}
\end{equation}
For fixed $p$, shrinking the $\theta$-neighborhood if necessary,
the difference quotients admit the same integrable spatial majorants,
with constants allowed to depend on $p$ and the directions.
Differentiating \eqref{nd:exterior-split} on the fixed domains and using \eqref{nd:separated-kernel}, \eqref{nd:endpoint-kernel}, \eqref{nd:endpoint-integral} and \eqref{nd:position-densities}, we obtain
\begin{equation}\label{nd:position-exterior}
 \begin{aligned}
 \left|\left.\partial_\theta\mathcal T_{p,j,\theta,1} \right|_{\theta=0}\right|
 &\leq Cp\left[\sigma_p^p
 \left(\widehat S_p+\frac{{\widehat{\ell}}_p}{p}\right)
 +\beta_p\widehat A_p+\widehat D_p\sigma_p^p\right],\\
 \left|\left.\partial_\theta\mathcal T_{p,j,\theta,2} \right|_{\theta=0}\right|
 &\leq Cp^2\left(\sigma_p^p\beta_p\widehat A_p
 +\widehat D_p\sigma_p^{2p}\right).
 \end{aligned}
\end{equation}
At $z_{p,j}^{\pm}(\theta)=y_{p,j,\theta}(\pm L_{p,j})
=T_{p,\theta}z_{p,j}^{\pm}(0)$, the endpoint variation satisfies
\begin{equation}\label{nd:position-endpoint}
 \left|\left.\partial_\theta
 \left[\frac{p^2}{p+1}
 u_{p,\theta}(z_{p,j}^{\pm}(\theta))^{p+1}\right]\right|_{\theta=0}\right|
 =p^2u_p(z_{p,j}^{\pm}(0))^p|\zeta_p(z_{p,j}^{\pm}(0))|
 \leq Cp^2\sigma_p^p\widehat A_p.
\end{equation}
By \eqref{nd:exterior}, we know \( p\widehat A_p\leq C(\widehat S_p+\widehat D_p) \).
Note that
\begin{equation}\label{nd:position-factors}
\beta_p+p\sigma_p^p+p\sigma_p^p\beta_p+p^2\sigma_p^{2p}
 \leq C\eta_p.
\end{equation}
Combining \eqref{nd:position-double}, \eqref{nd:position-exterior} and \eqref{nd:position-endpoint} with \eqref{nd:position-factors} and using \eqref{common:position-bound}
at $\theta=0$, we obtain
\[
 |\widetilde{\mathcal R}_{p,j,0}|
 \leq C(\varepsilon_p^\alpha+\eta_p),\qquad
 \left|\left.\partial_\theta\widetilde{\mathcal R}_{p,j,\theta}\right|_{\theta=0}\right|
 \leq C(\varepsilon_p^\alpha+\eta_p)(\widehat D_p+\widehat S_p).
\]
The mass convergence in \eqref{nd:mass-limit} and \eqref{nd:moment-variation} give
\begin{equation}\label{nd:position-mass}
 b_{p,j,0}\longrightarrow b_*>0,\qquad
 \left|\left.\partial_\theta b_{p,j,\theta}\right|_{\theta=0}\right|
 \leq C\left(\widehat S_p+\frac{{\widehat{\ell}}_p}{p}\right).
\end{equation}
For $\mathcal R_{p,j,\theta}=2\widetilde{\mathcal R}_{p,j,\theta}/b_{p,j,\theta}$,
the quotient rule implies
\[
 \left.\partial_\theta\mathcal R_{p,j,\theta}\right|_{\theta=0}
 =\frac2{b_{p,j,0}}
 \left.\partial_\theta\widetilde{\mathcal R}_{p,j,\theta}\right|_{\theta=0}
 -\frac{2\widetilde{\mathcal R}_{p,j,0}}{b_{p,j,0}^2}
 \left.\partial_\theta b_{p,j,\theta}\right|_{\theta=0}.
\]
Consequently,
\begin{equation}\label{nd:position-remainder}
 \left|\left.\partial_\theta\mathcal R_{p,j,\theta}\right|_{\theta=0}\right|
 \leq C(\varepsilon_p^\alpha+\eta_p)(\widehat D_p+\widehat S_p).
\end{equation}

Dividing \eqref{nd:moving-position} by $b_{p,j,\theta}/2$ gives the normalized position identity
\[
 b_{p,j,\theta}D_{\tau_j}R(x_{p,j}(\theta))
 +2\sum_{m\ne j}b_{p,m,\theta}
 D_{\tau_j}G(x_{p,m}(\theta),x_{p,j}(\theta))
 =\mathcal R_{p,j,\theta}.
\]
Differentiating at $\theta=0$, we obtain
\begin{equation}\label{nd:position-linear-system}
 \begin{aligned}
 &\left.\partial_\theta b_{p,j,\theta}\right|_{\theta=0}D_{\tau_j}R(x_{p,j})
 +b_{p,j,0}D_{\tau_j}^2R(x_{p,j})\widehat d_{p,j}\\
 &\quad+2\sum_{m\ne j}\left.\partial_\theta b_{p,m,\theta}\right|_{\theta=0}
 D_{\tau_j}G(x_{p,m},x_{p,j})\\
 &\quad+2\sum_{m\ne j}b_{p,m,0}
 \bigl[\partial_{\tau_m}D_{\tau_j}G(x_{p,m},x_{p,j})\widehat d_{p,m}
 +D_{\tau_j}^2G(x_{p,m},x_{p,j})\widehat d_{p,j}\bigr]
 =\left.\partial_\theta\mathcal R_{p,j,\theta}\right|_{\theta=0}.
 \end{aligned}
\end{equation}
Set
\[
 \begin{gathered}
 \widehat\Psi(c)=\Psi_k(\gamma_1(c_1),\ldots,\gamma_k(c_k)),\qquad
 \mathsf{\widehat H}_p=D^2\widehat\Psi(c_{p,1},\ldots,c_{p,k}),\\
 \boldsymbol{\widehat d}_p=(\widehat d_{p,1},\ldots,\widehat d_{p,k})^T,
 \qquad \widehat\omega_p=\max_j|b_{p,j,0}-b_*|\longrightarrow0.
 \end{gathered}
\]
By the definition of $\Psi_k$, we have
\[
 \partial_{c_j}\widehat\Psi(c)
 =D_{\tau_j}R(\gamma_j(c_j))
 +2\sum_{m\ne j}D_{\tau_j}G(\gamma_m(c_m),\gamma_j(c_j)).
\]
Thus \eqref{nd:position-linear-system}, the mass variation bound in \eqref{nd:position-mass}
and \eqref{nd:position-remainder} imply
\[
 b_*|\mathsf{\widehat H}_p\boldsymbol{\widehat d}_p|
 \leq C\left(\widehat S_p+\frac{{\widehat{\ell}}_p}{p}\right)
 +C\widehat\omega_p\widehat d_p
 +C(\varepsilon_p^\alpha+\eta_p)(\widehat D_p+\widehat S_p).
\]
Since $\mathsf{\widehat H}_p\to D_\tau^2\Psi_k(x_\infty)$ and
$\det D_\tau^2\Psi_k(x_\infty)\ne0$, for sufficiently large $p$, it follows that
\[
 \left\|(D_\tau^2\Psi_k(x_\infty))^{-1}
 [\mathsf{\widehat H}_p-D_\tau^2\Psi_k(x_\infty)]\right\|\leq\frac12, \qquad
 \|\mathsf{\widehat H}_p^{-1}\|
 \leq2\|(D_\tau^2\Psi_k(x_\infty))^{-1}\|\leq C.
\]
Consequently,
\[
 \widehat d_p\leq C\left(\widehat S_p+\frac{{\widehat{\ell}}_p}{p}\right)
 +C\widehat\omega_p\widehat d_p
 +C(\varepsilon_p^\alpha+\eta_p)(\widehat D_p+\widehat S_p).
\]
Taking $p$ sufficiently large that $C\widehat\omega_p\leq1/2$
and absorbing the middle term, we obtain
\[
 \widehat d_p\leq C\left(\widehat S_p+\frac{{\widehat{\ell}}_p}{p}\right)
 +C(\varepsilon_p^\alpha+\eta_p)(\widehat D_p+\widehat S_p),
\]
which is \eqref{nd:center}, since $\alpha=1/4$.
\end{proof}

\subsection{Proof of non-degeneracy}\label{nd:conclusion-section} $\,$  \vskip 0.2cm

\begin{proof}[{\bf{Proof of Theorem~\ref{Th221}}}]
We conclude the proof by combining the four estimates \eqref{nd:exterior}, \eqref{nd:profile}, \eqref{nd:scale} and \eqref{nd:center}. First, by \eqref{nd:initial-scales} and the definition of $\eta_p$, we have
\[
 p^2\varepsilon_p^{1/4}\longrightarrow0,
 \qquad
 \eta_p\longrightarrow0.
\]
Hence, by \eqref{nd:profile}, for all sufficiently large $p$, it follows
\begin{equation}\label{nd:closing-profile}
 \widehat{S}_p
 \leq Cp\varepsilon_p^{1/4}\widehat{D}_p
 \leq\widehat{D}_p,
 \qquad
 p\widehat{S}_p
 \leq Cp^2\varepsilon_p^{1/4}\widehat{D}_p.
\end{equation}
Substituting these bounds into \eqref{nd:scale}, we obtain
\[
 {\widehat{\ell}}_p
 \leq
 C\left(
 \widehat{d}_p+p\widehat{S}_p+\frac{{\widehat{\ell}}_p}{p}
 \right)
 +C(\varepsilon_p^{1/4}+\eta_p)
 \left(\widehat{D}_p+\widehat{S}_p\right)
 \leq
 C\widehat{d}_p+\frac Cp {\widehat{\ell}}_p
 +C\left(p^2\varepsilon_p^{1/4}+\eta_p\right)\widehat{D}_p.
\]
For $p$ sufficiently large that $C/p\leq1/2$, absorption implies
\begin{equation}\label{nd:closing-scale}
 {\widehat{\ell}}_p
 \leq C\widehat{d}_p
 +C\left(p^2\varepsilon_p^{1/4}+\eta_p\right)\widehat{D}_p.
\end{equation}
Similarly, inserting \eqref{nd:closing-profile} into \eqref{nd:center} gives
\begin{equation}\label{nd:closing-center}
 \widehat{d}_p
 \leq
 C\left(\widehat{S}_p+\frac{{\widehat{\ell}}_p}{p}\right)
 +C\left(\varepsilon_p^{1/4}+\eta_p\right)
 \left(\widehat{D}_p+\widehat{S}_p\right)
 \leq
 C\frac{{\widehat{\ell}}_p}{p}
 +C\left(p\varepsilon_p^{1/4}+\eta_p\right)\widehat{D}_p.
\end{equation}
Combining \eqref{nd:closing-scale} and \eqref{nd:closing-center} and using ${\widehat{\ell}}_p\leq\widehat{D}_p$, we find
\[
 \widehat{D}_p
 =\widehat{d}_p+{\widehat{\ell}}_p
 \leq
 C\widehat{d}_p
 +C\left(p^2\varepsilon_p^{1/4}+\eta_p\right)\widehat{D}_p
 \leq
 C\left(p^{-1}+p^2\varepsilon_p^{1/4}+\eta_p\right)
 \widehat{D}_p.
\]
Since
\[
 C\left(p^{-1}+p^2\varepsilon_p^{1/4}+\eta_p\right)
 \longrightarrow0,
\]
we may choose $p$ sufficiently large that
\[
 0\leq\widehat{D}_p\leq\frac12\widehat{D}_p.
\]
It follows that
\[
 \widehat{D}_p=0,
 \qquad
 \widehat{d}_{p,j}=\widehat\lambda_{p,j}=0
 \quad\text{for every }j.
\]
Equations \eqref{nd:exterior} and \eqref{nd:profile} now imply
\[
 \widehat{S}_p=\widehat{A}_p=0.
\]
Moreover, \eqref{eq:common-velocity} and \eqref{nd:parameter-derivatives} show
\[
 V_p\equiv0
 \quad\text{on }\partial\Omega,
 \qquad
 \left.\partial_\theta m_{p,j}(\theta)\right|_{\theta=0}
 =
 -\frac{m_{p,j}}{p-1}\widehat\lambda_{p,j}
 =0.
\]
Thus, \eqref{nd:profile-variation} reduces to
\[
 0
 =
 \left.\partial_\theta w_{p,j,\theta}(t,0)
 \right|_{\theta=0}
 =
 \frac p{m_{p,j}}\xi_p(y_{p,j,0}(t)),
 \qquad |t|\leq L_{p,j}.
\]
Since $m_{p,j}>0$, we obtain
\[
 \xi_p=0\quad\text{on }\bigcup_j I_{p,j}.
\]
On the complement of these arcs, we have
\[
 \zeta_p=\xi_p+V_p\partial_\tau u_p=\xi_p,
 \qquad
 |\zeta_p|\leq\widehat{A}_p=0.
\]
Consequently,
\[
 \xi_p=0\quad\text{on }\partial\Omega.
\]

Finally, multiplying the interior equation by $\xi_p$ and integrating by parts, we get
\[
 0=\int_\Omega\xi_p(-\Delta\xi_p+\xi_p)\,dx
 =\int_\Omega\left(|\nabla\xi_p|^2+\xi_p^2\right)\,dx
 -\int_{\partial\Omega}\xi_p\partial_\nu\xi_p\,d\sigma
 =\int_\Omega\left(|\nabla\xi_p|^2+\xi_p^2\right)\,dx.
\]
Therefore $\xi_p\equiv0$ in $\Omega$.

All constants in the estimates above are independent of $\xi_p$ and uniform along the prescribed solution family. The lower threshold for $p$ can therefore be chosen independently of $\xi_p$, and the conclusion holds for all sufficiently large $p$.
\end{proof}

\vskip 0.5cm

\section{Local uniqueness by finite differences of boundary integral identities}\label{five}

We now prove Theorem~\ref{ThLocalUnique} in this section. We first choose the
parameters of Section~\ref{sec:common-boundary} for the two solution
families and verify the assumptions of the common estimates.
We then compare the solutions away from the peaks, the normalized
profiles, the scales, and the centres. These estimates will give
the equality of the two solutions.

\subsection{Choice of parameters for two solution families}
\label{lu:parameters-section}$\,$ \vskip 0.2cm

Let $u_p^{(1)}$ and $u_p^{(2)}$ satisfy the assumptions of
Theorem~\ref{ThLocalUnique}. All limits are taken along their common
unbounded set of exponents. Choose the local boundary maximum points
as in Theorem~\ref{TA1}. After relabelling,
\[
 x_{p,j}^{(\ell)}\longrightarrow x_{\infty,j},
 \qquad \ell=1,2,\quad j=1,\ldots,k.
\]
In the fixed arclength charts $\gamma_j$, with $\gamma_j(0)=x_{\infty,j}$,
set
\[
 \begin{gathered}
 x_{p,j}^{(\ell)}=\gamma_j(c_{p,j}^{(\ell)}),\qquad
 m_{p,j}^{(\ell)}=u_p^{(\ell)}(x_{p,j}^{(\ell)}),\qquad
 \varepsilon_{p,j}^{(\ell)}
 =\left(p(m_{p,j}^{(\ell)})^{p-1}\right)^{-1},\\
 w_{p,j}^{(\ell)}(z)
 =\frac{p}{m_{p,j}^{(\ell)}}
 u_p^{(\ell)}\!\left(
 \mathcal F_j(c_{p,j}^{(\ell)}+\varepsilon_{p,j}^{(\ell)}z_1,
             \varepsilon_{p,j}^{(\ell)}z_2)\right)-p,\\
 d_{p,j}=c_{p,j}^{(2)}-c_{p,j}^{(1)},\qquad
 \lambda_{p,j}
 =\log\frac{\varepsilon_{p,j}^{(2)}}{\varepsilon_{p,j}^{(1)}}.
 \end{gathered}
\]
Thus the two sets of centres and their associated scales in
Subsection~\ref{common:parameters-section} are those of
$u_p^{(1)}$ and $u_p^{(2)}$. We use $q_{p,j}$, $d_p$, $\ell_p$
and $D_p$ from \eqref{lu:parameters}, the map $T_p$ from
\eqref{lu:T}, and the arcs and lengths from \eqref{lu:intervals}.
The quantities $f_{p,j}^{(\ell)}$, $g_{p,j}$, $S_p$ and $a_{p,j}$
are those in \eqref{lu:density-def} and \eqref{lu:secant}.

By Theorem~\ref{TA1} and Theorem \ref{Th222}, in particular \eqref{221.10} and \eqref{eq:sc-peak-expansions}, for
$x_{\infty}=(x_{\infty,1},\ldots,x_{\infty,k})$,
\[
 \begin{gathered}
 m_{p,j}^{(\ell)}\longrightarrow\sqrt e,\qquad
 c_{p,j}^{(\ell)}\longrightarrow0,\\
 e^{p/2}\varepsilon_{p,j}^{(\ell)}
 \longrightarrow
 \exp\!\left(\pi\Psi_{k,j}(x_{\infty})-2\log2-\frac12\right)>0.
 \end{gathered}
\]
Consequently,
\begin{equation}\label{lu:scale-data}
 \begin{gathered}
 \varepsilon_p\sim e^{-p/2},\qquad
 c\varepsilon_p\leq\varepsilon_{p,j}^{(\ell)}
 \leq\varepsilon_p,\qquad
 q_{p,j}=\frac{\varepsilon_{p,j}^{(2)}}
                  {\varepsilon_{p,j}^{(1)}}\longrightarrow1,\\
 d_{p,j}\longrightarrow0,\qquad
 \lambda_{p,j}\longrightarrow0,\qquad
 D_p=\sum_{j=1}^k(|d_{p,j}|+|\lambda_{p,j}|)\longrightarrow0, \qquad
 p\varepsilon_{p,j}^{(\ell)}(m_{p,j}^{(\ell)})^{p-1}=1.
 \end{gathered}
\end{equation}
These relations verify \eqref{lu:scales-input} and the assumptions
of Lemma~\ref{common:parameter-comparison}. In particular,
\eqref{lu:height-difference} applies. By
Lemma~\ref{common:boundary-map}, $T_p$ is an orientation preserving
boundary diffeomorphism for large $p$, with
\[
 \begin{gathered}
 \|T_p-\mathrm{id}\|_{C^2(\partial\Omega)}
 +\|J_{T_p}-1\|_{L^\infty(\partial\Omega)}\leq CD_p,\\
 T_p\bigl(y_{p,j}^{(1)}(t)\bigr)=y_{p,j}^{(2)}(t),\qquad
 J_{T_p}\bigl(y_{p,j}^{(1)}(t)\bigr)=q_{p,j},
 \qquad |t|\leq L_{p,j}.
 \end{gathered}
\]
The last identity also follows directly from \eqref{lu:T}, since
$\chi=1$ on the reference arcs.

The choice of the maximum points and heights, positivity, and
\eqref{221.12} give
\[
 \begin{gathered}
 w_{p,j}^{(\ell)}(0,0)
 =\partial_1w_{p,j}^{(\ell)}(0,0)=0,\qquad
 w_{p,j}^{(\ell)}(t,0)>-p,\\
 w_{p,j}^{(\ell)}(\cdot,0)\longrightarrow U(\cdot,0)
 \quad\text{in }C^1_{\mathrm{loc}}(\mathbb R).
 \end{gathered}
\]
Keep $\gamma=1/8$ and $\tau=\alpha=1/4$ as in
Subsection~\ref{common:parameters-section}. Choose $\rho>0$ so
that the required chart neighborhoods are disjoint and
Lemma~\ref{lem223.1} applies to both families on arcs of arclength
radius $2\rho$. Since
\[
 \varepsilon_{p,j}^{(1)}L_{p,j}=\rho,\qquad
 \varepsilon_{p,j}^{(2)}L_{p,j}=q_{p,j}\rho<2\rho
 \quad\text{for large }p,
\]
Lemma~\ref{lem223.1}, with loss $\gamma/2$, and local convergence
on bounded intervals imply
\[
 w_{p,j}^{(\ell)}(t,0)
 \leq C-\left(2-\frac\gamma2\right)\log(1+|t|),
 \qquad |t|\leq L_{p,j}.
\]
The assumptions of Lemma~\ref{common:density-comparison},
Lemma \ref{common:weighted-moments} and Lemma \ref{common:measure-comparison}
are therefore satisfied. We will use \eqref{lu:decay},
\eqref{lu:moments}, \eqref{lu:moment-differences} and
\eqref{lu:measure-difference}.
The coefficient $a_{p,j}$ therefore satisfies the assumptions
of Lemma~\ref{lu:inverse-estimate}.

Finally, take $v_p^{(\ell)}=u_p^{(\ell)}$ in
Lemma~\ref{common:boundary-identities}. The equations and trace
relations are
\[
 \begin{gathered}
 (-\Delta+1)u_p^{(\ell)}=0\quad\text{in }\Omega,\\
 u_p^{(\ell)}\bigl(y_{p,j}^{(\ell)}(t)\bigr)
 =m_{p,j}^{(\ell)}
   \left(1+\frac{w_{p,j}^{(\ell)}(t,0)}p\right),\\
 \mathcal Q_p^{(\ell)}
 =\partial_\nu u_p^{(\ell)}-(u_p^{(\ell)})^p
 =0\quad\text{on }\partial\Omega.
 \end{gathered}
\]
Thus Lemma~\ref{common:boundary-identities} and the identities
\eqref{common:residual-representation},
\eqref{common:centered-identity}, \eqref{common:peak-identity},
\eqref{common:tangential-identity} and
\eqref{common:position-identity} apply with zero residual.
The local source measures are given by \eqref{lu:measure}.

\subsection{Exterior comparison}$\,$ \vskip 0.2cm

Define
\begin{equation}\label{lu:exterior-def}
 A_p=
 \sup_{x\in\partial\Omega\setminus
              \bigcup_j I_{\rho/2}(x_{p,j}^{(1)})}
 \left|u_p^{(1)}(x)-u_p^{(2)}(T_p x)\right|.
\end{equation}
Since $x_{p,j}^{(1)}\to x_{\infty,j}$ and $T_p\to\mathrm{id}$ uniformly,
the exterior set in \eqref{lu:exterior-def} and its image stay
a fixed positive distance from $\{x_{\infty,1},\ldots,x_{\infty,k}\}$.
By Theorem~\ref{TA1},
\begin{equation}\label{lu:small-exterior}
 \max\{u_p^{(1)}(x),u_p^{(2)}(T_p x)\}\leq \sigma_p
 \quad\text{on }
 \partial\Omega\setminus\bigcup_j I_{\rho/2}(x_{p,j}^{(1)}).
\end{equation}

We also use the exterior sets
\[
 \mathcal E_p^{(\ell)}
 =\partial\Omega\setminus\bigcup_j I_{p,j}^{(\ell)},
 \qquad \mathcal E_p^{(2)}=T_p(\mathcal E_p^{(1)}).
\]

\begin{lemma}
For all sufficiently large $p$, it holds
\begin{equation}\label{lu:exterior-bound}
 pA_p\leq C(S_p+D_p).
\end{equation}
\end{lemma}

\begin{proof}
By \eqref{common:residual-representation} and
Lemma~\ref{common:boundary-map}, we have
\begin{equation}\label{lu:exterior-split}
\begin{aligned}
 u_p^{(1)}(x)-u_p^{(2)}(T_p x)&=\int_{\partial\Omega}G(y,x)
    [u_p^{(1)}(y)^p-J_{T_p}(y)u_p^{(2)}(T_p y)^p]\,d\sigma_y\\
 &\quad+\int_{\partial\Omega}
    [G(y,x)-G(T_p y,T_p x)]
    J_{T_p}(y)u_p^{(2)}(T_p y)^p\,d\sigma_y.
\end{aligned}
\end{equation}
Theorem~\ref{TA1} and \eqref{lu:green-transform} give
\begin{equation}\label{lu:exterior-kernel-term}
 \left|\int_{\partial\Omega}
 [G(y,x)-G(T_p y,T_p x)]
 J_{T_p}(y)u_p^{(2)}(T_p y)^p\,d\sigma_y\right|
 \leq CD_p\int_{\partial\Omega}u_p^{(2)}(z)^p\,d\sigma_z
 \leq\frac{CD_p}{p}.
\end{equation}
On each peak arc, \eqref{lu:height-difference}, \eqref{lu:secant},
\eqref{lu:decay} and \eqref{lu:measure} imply
\[
 \begin{aligned}
 \left|m_{p,j}^{(1)}f_{p,j}^{(1)}(t)
           -m_{p,j}^{(2)}f_{p,j}^{(2)}(t)\right|
 &\leq m_{p,j}^{(1)}a_{p,j}(t)|g_{p,j}(t)|
       +|m_{p,j}^{(1)}-m_{p,j}^{(2)}|f_{p,j}^{(2)}(t) \\
 &\leq C\left(S_p+\frac{\ell_p}{p}\right)
                   (1+|t|)^{-2+\gamma+\tau}.
 \end{aligned}
\]
For $x$ in the set defining $A_p$, the bound
\eqref{common:exterior-kernel} can be written as
\[
 \int_{-L_{p,j}}^{L_{p,j}}
 |G(y_{p,j}^{(1)}(t),x)|(1+|t|)^{-2+\gamma+\tau}\,dt
 \leq C.
\]
Therefore,
\begin{equation}\label{lu:exterior-arc-term}
 \left|\sum_{j=1}^k\int_{I_{p,j}^{(1)}}G(y,x)
 [u_p^{(1)}(y)^p-J_{T_p}(y)u_p^{(2)}(T_p y)^p]\,d\sigma_y\right|
 \leq\frac Cp\left(S_p+\frac{\ell_p}{p}\right).
\end{equation}
The scalar mean value formula and \eqref{lu:exterior-def}, together with \eqref{lu:small-exterior} and the Jacobian bound in \eqref{eq:est}, imply
\begin{equation}\label{lu:outer-density-difference}
 |u_p^{(1)}(y)^p-J_{T_p}(y)u_p^{(2)}(T_p y)^p|
 \leq\beta_pA_p+CD_p\sigma_p^p,
 \qquad y\in\mathcal E_p^{(1)}.
\end{equation}
Applying \eqref{lu:exterior-kernel-term}, \eqref{lu:exterior-arc-term} and \eqref{lu:outer-density-difference} in \eqref{lu:exterior-split} and using \eqref{lu:green-transform} once more, we obtain
\[
 A_p\leq\frac Cp\left(S_p+\frac{\ell_p}{p}+D_p\right)
          +C\beta_pA_p+CD_p\sigma_p^p
 \leq\frac Cp(S_p+D_p)+C\beta_pA_p.
\]
For large $p$, $C\beta_p\leq1/2$, and hence
\[
 \frac12 A_p\leq(1-C\beta_p)A_p
 \leq\frac Cp(S_p+D_p).
\]
This proves \eqref{lu:exterior-bound}.
\end{proof}

\subsection{Comparison of the profiles on the full expanding intervals} $\,$ \vskip 0.2cm

We use the common intervals \eqref{lu:intervals} and the exterior
sets defined above. Define
\[
\begin{aligned}
B_{p,j}^{(\ell)}(t,s)
={}&b_0(\varepsilon_{p,j}^{(\ell)}|s-t|)
      -b_0(\varepsilon_{p,j}^{(\ell)}|t|)
 +\mathscr{\widehat H}_j
       (y_{p,j}^{(\ell)}(t),y_{p,j}^{(\ell)}(s))
      -\mathscr{\widehat H}_j
       (y_{p,j}^{(\ell)}(t),x_{p,j}^{(\ell)}),\\
C_{p,jm}^{(\ell)}(t,s)
={}&G(y_{p,m}^{(\ell)}(t),y_{p,j}^{(\ell)}(s))
      -G(y_{p,m}^{(\ell)}(t),x_{p,j}^{(\ell)}),\qquad m\ne j,\\
N_{p,j}^{(\ell)}(y,s)
={}&G(y,y_{p,j}^{(\ell)}(s))-G(y,x_{p,j}^{(\ell)}),
 \qquad y\in\mathcal E_p^{(\ell)}.
\end{aligned}
\]
At $s=\pm L_{p,j}$, the exterior kernel
$N_{p,j}^{(\ell)}(y,s)$ is likewise understood
for almost every $y\in\mathcal E_p^{(\ell)}$. Set
\begin{align}
\mathcal R_{p,j}^{(\ell)}(s)
=&\int_{-L_{p,j}}^{L_{p,j}}
 B_{p,j}^{(\ell)}(t,s)f_{p,j}^{(\ell)}(t)\,dt\nonumber+\sum_{m\ne j}\frac{m_{p,m}^{(\ell)}}{m_{p,j}^{(\ell)}}
 \int_{-L_{p,m}}^{L_{p,m}}
 C_{p,jm}^{(\ell)}(t,s)f_{p,m}^{(\ell)}(t)\,dt\nonumber\\
 &+\frac{p}{m_{p,j}^{(\ell)}}
 \int_{\mathcal E_p^{(\ell)}}
 N_{p,j}^{(\ell)}(y,s)u_p^{(\ell)}(y)^p\,d\sigma_y.
 \label{lu:profile-remainder-exact}
\end{align}

\begin{proposition}
For all sufficiently large $p$,
\begin{equation}\label{lu:profile-final}
 S_p\leq Cp\varepsilon_p^{1/4}D_p.
\end{equation}
Consequently, $pS_p\leq\delta_pD_p$ for some $\delta_p\to0$.
\end{proposition}

\begin{proof}
\emph{The integral equation.}
By \eqref{common:centered-identity}, $w_{p,j}^{(\ell)}(0,0)=0$
and $\mathcal Q_p^{(\ell)}=0$ imply
\begin{equation*}
 w_{p,j}^{(\ell)}(s,0)=\frac p{m_{p,j}^{(\ell)}}
 \int_{\partial\Omega}
 [G(y,y_{p,j}^{(\ell)}(s))-G(y,x_{p,j}^{(\ell)})]
 u_p^{(\ell)}(y)^p\,d\sigma_y.
\end{equation*}
The change of variables \eqref{lu:measure} and \eqref{lu:green-split}
cancel the two $\log\varepsilon_{p,j}^{(\ell)}$ terms. Thus
\[
 w_{p,j}^{(\ell)}(s,0)=\frac1\pi\int_{-L_{p,j}}^{L_{p,j}}
 \log\frac{|t|}{|s-t|}f_{p,j}^{(\ell)}(t)\,dt
 +\mathcal R_{p,j}^{(\ell)}(s),\qquad |s|\leq L_{p,j}.
\]
Using \eqref{lu:secant}, we obtain
\begin{equation}\label{lu:profile-integral-equation}
 \begin{gathered}
 g_{p,j}=\mathcal K_{p,j}g_{p,j}+\mathfrak r_{p,j},\qquad
 \mathfrak r_{p,j}=\mathcal R_{p,j}^{(1)}-\mathcal R_{p,j}^{(2)},\\
 (\mathcal K_{p,j}g)(s)=\frac1\pi\int_{-L_{p,j}}^{L_{p,j}}
 \log\frac{|t|}{|s-t|}a_{p,j}(t)g(t)\,dt.
 \end{gathered}
\end{equation}
The common logarithmic kernel requires no bound on $d_{p,j}/\varepsilon_p$.

\emph{The inner remainder and its derivative.}
For $|s|\leq L_{p,j}/2$, $|t|\leq L_{p,j}$ and $\vartheta\in[0,1]$,
\eqref{lu:interpolation} gives
\[
 \begin{gathered}
 \partial_\vartheta\widehat c_{p,j,\vartheta}=d_{p,j},\qquad
 \partial_\vartheta\widehat\varepsilon_{p,j,\vartheta}
 =\lambda_{p,j}\widehat\varepsilon_{p,j,\vartheta},\\
 \widehat\varepsilon_{p,j,\vartheta}\leq C\varepsilon_p,
 \qquad \widehat\varepsilon_{p,j,\vartheta}(|s|+|t|)\leq C\rho.
 \end{gathered}
\]
For the regular self kernel, it follows from the fundamental theorem of calculus that
\[
 \begin{aligned}
 &\mathscr H_j(\widehat c_{p,j,\vartheta}+\widehat\varepsilon_{p,j,\vartheta}t,
 \widehat c_{p,j,\vartheta}+\widehat\varepsilon_{p,j,\vartheta}s)
 -\mathscr H_j(\widehat c_{p,j,\vartheta}+\widehat\varepsilon_{p,j,\vartheta}t,
 \widehat c_{p,j,\vartheta})\\
 &\quad=\widehat\varepsilon_{p,j,\vartheta}s\int_0^1
 \partial_2\mathscr H_j(\widehat c_{p,j,\vartheta}+\widehat\varepsilon_{p,j,\vartheta}t,
 \widehat c_{p,j,\vartheta}+v\widehat\varepsilon_{p,j,\vartheta}s)\,dv.
 \end{aligned}
\]
Its absolute value and $\vartheta$-derivative are bounded by
$C\varepsilon_p|s|$ and $C\varepsilon_p|s|D_p$, respectively,
using the $C^2$ bounds for $\mathscr H_j$ and the preceding velocities.
For $v\ne0$ with $\widehat\varepsilon_{p,j,\vartheta}|v|\leq C\rho$,
\eqref{lu:bessel} implies
\begin{equation}\label{lu:radial-derivative}
 |\partial_v b_0(\widehat\varepsilon_{p,j,\vartheta}|v|)|
 \leq C\varepsilon_p,
\end{equation}
\begin{equation}\label{lu:radial-mixed}
 |\partial_\vartheta\partial_v b_0(\widehat\varepsilon_{p,j,\vartheta}|v|)|
 =|\lambda_{p,j}|\widehat\varepsilon_{p,j,\vartheta}
 \left|b_0'(\widehat\varepsilon_{p,j,\vartheta}|v|)
 +\widehat\varepsilon_{p,j,\vartheta}|v|
 b_0''(\widehat\varepsilon_{p,j,\vartheta}|v|)\right|
 \leq C\varepsilon_p|\lambda_{p,j}|.
\end{equation}
Both derivatives extend continuously by zero at $v=0$.
Integrating from $-t$ to $s-t$, and then in $\vartheta\in[0,1]$, we obtain
\begin{equation}\label{lu:self-bounds}
 |B_{p,j}^{(\ell)}(t,s)|\leq C\varepsilon_p|s|,\qquad
 |B_{p,j}^{(1)}(t,s)-B_{p,j}^{(2)}(t,s)|
 \leq C\varepsilon_p|s|D_p.
\end{equation}
For $m\ne j$, the charts are disjoint. Moreover, by
Lemma~\ref{common:interpolation-separation}, it holds
\[
 |\widehat T_{p,\vartheta}y-\widehat y_{p,j,\vartheta}(vs)|
 \geq c\rho,
 \qquad y\in\mathcal E_p^{(1)},\quad v,\vartheta\in[0,1].
\]
The same calculation therefore shows, for $|t|\leq L_{p,m}$,
\begin{equation}\label{lu:cross-bounds}
 \begin{aligned}
 |C_{p,jm}^{(\ell)}(t,s)|
 +|N_{p,j}^{(1)}(y,s)|+|N_{p,j}^{(2)}(T_py,s)|
 &\leq C\varepsilon_p|s|,\\
 |C_{p,jm}^{(1)}(t,s)-C_{p,jm}^{(2)}(t,s)|
 +|N_{p,j}^{(1)}(y,s)-N_{p,j}^{(2)}(T_py,s)|
 &\leq C\varepsilon_p|s|D_p.
 \end{aligned}
\end{equation}
Note that the moment bounds \eqref{lu:moments} and \eqref{lu:moment-differences} imply
\begin{equation}\label{lu:profile-moments}
 \int_{-L_{p,m}}^{L_{p,m}}f_{p,m}^{(1)}(t)\,dt\leq C,\qquad
 \int_{-L_{p,m}}^{L_{p,m}}
 |f_{p,m}^{(1)}(t)-f_{p,m}^{(2)}(t)|\,dt\leq CS_p.
\end{equation}
Using the change of variables $y=T_p(z)$, we rewrite the
integral over $\mathcal E_p^{(2)}$ in
\eqref{lu:profile-remainder-exact} as an integral over
$\mathcal E_p^{(1)}$. Combining the bounds \eqref{lu:self-bounds} and \eqref{lu:cross-bounds} for $B_{p,j}^{(\ell)}$,
$C_{p,jm}^{(\ell)}$, $N_{p,j}^{(\ell)}$ and their differences
with the estimates in \eqref{lu:height-difference},
\eqref{lu:outer-density-difference} and \eqref{lu:profile-moments}, we obtain
\begin{equation}\label{lu:remainder-inner}
 \begin{aligned}
 |\mathfrak r_{p,j}(s)|
 &\leq C\varepsilon_p|s|
 [D_p+S_p+\ell_p/p+\ell_p\sigma_p^p
       +pD_p\sigma_p^p+p\beta_p A_p]\\
 &\leq C\varepsilon_p|s|(D_p+S_p+pA_p),
 \qquad |s|\leq L_{p,j}/2.
 \end{aligned}
\end{equation}
Take $p$ sufficiently large that $L_{p,j}\geq2$. For $|s|\leq1$, it follows from differentiation that
\[
 \begin{gathered}
 \partial_s\mathscr H_j
 (\widehat c_{p,j,\vartheta}+\widehat\varepsilon_{p,j,\vartheta}t,
 \widehat c_{p,j,\vartheta}+\widehat\varepsilon_{p,j,\vartheta}s)
 =\widehat\varepsilon_{p,j,\vartheta}\partial_2\mathscr H_j
 (\widehat c_{p,j,\vartheta}+\widehat\varepsilon_{p,j,\vartheta}t,
 \widehat c_{p,j,\vartheta}+\widehat\varepsilon_{p,j,\vartheta}s),\\
 \partial_s C_{p,jm}^{(\ell)}(t,s)
 =\varepsilon_{p,j}^{(\ell)}D_{\tau_j}G
 (y_{p,m}^{(\ell)}(t),y_{p,j}^{(\ell)}(s)),\qquad
 \partial_s N_{p,j}^{(\ell)}(y,s)
 =\varepsilon_{p,j}^{(\ell)}D_{\tau_j}G(y,y_{p,j}^{(\ell)}(s)),\\
 |\partial_\vartheta\widehat y_{p,m,\vartheta}(t)|
 \leq |d_{p,m}|+|\lambda_{p,m}|
 \widehat\varepsilon_{p,m,\vartheta}|t|\leq CD_p,
 \qquad |\partial_\vartheta\widehat T_{p,\vartheta}y|\leq CD_p.
 \end{gathered}
\]
By the radial estimates \eqref{lu:radial-derivative} and \eqref{lu:radial-mixed} and the $C^2$ bounds, these formulas give the same estimates
for the $s$-derivatives, with $|s|$ replaced by $1$, on the respective source intervals.
In particular,
\[
 \begin{aligned}
 &|\partial_s(B_{p,j}^{(1)}-B_{p,j}^{(2)})(t,s)|\leq C\varepsilon_pD_p,
 \qquad |\partial_s(C_{p,jm}^{(1)}-C_{p,jm}^{(2)})(t,s)|
 \leq C\varepsilon_pD_p,\\
 &|\partial_sN_{p,j}^{(1)}(y,s)-\partial_sN_{p,j}^{(2)}(T_py,s)|
 \leq C\varepsilon_pD_p,\qquad |s|\leq1.
 \end{aligned}
\]
Differentiating \eqref{lu:profile-remainder-exact} using these derivative bounds, \eqref{lu:outer-density-difference} and \eqref{lu:profile-moments}, we have
\[
 |\mathfrak r_{p,j}'(s)|\leq C\varepsilon_p
 [D_p+S_p+\ell_p/p+\ell_p\sigma_p^p+pD_p\sigma_p^p+p\beta_p A_p]
 \leq C\varepsilon_p(D_p+S_p+pA_p).
\]
Since $\mathfrak r_{p,j}(0)=0$, we obtain
\begin{equation}\label{lu:remainder-c1}
 \|\mathfrak r_{p,j}\|_{C^1([-1,1])}
 \leq C\varepsilon_p(D_p+S_p+pA_p).
\end{equation}

\emph{The outer remainder and the uniform estimate.}
For $L_{p,j}/2\leq|s|\leq L_{p,j}$,
$y_{p,j}^{(1)}(s)\notin\bigcup_m I_{\rho/2}(x_{p,m}^{(1)})$
and $T_p y_{p,j}^{(1)}(s)=y_{p,j}^{(2)}(s)$. Hence \eqref{lu:height-difference}, \eqref{lu:exterior-def} and \eqref{lu:small-exterior} imply
\begin{equation*}
 |g_{p,j}(s)|
 =p\left|\frac{u_p^{(1)}(y_{p,j}^{(1)}(s))}{m_{p,j}^{(1)}}
 -\frac{u_p^{(2)}(y_{p,j}^{(2)}(s))}{m_{p,j}^{(2)}}\right|
 \leq CpA_p+C\ell_p/p.
\end{equation*}
By \eqref{lu:scales-input} and \eqref{lu:K-log-growth}, we have
\[
 \begin{gathered}
 |\mathcal K_{p,j}g_{p,j}(s)|\leq CS_p\log(2+|s|),\qquad
 L_{p,j}\sim\varepsilon_p^{-1},\qquad \log(2+L_{p,j})\leq Cp,\\
 (1+|s|)^{-\tau}\leq C\varepsilon_p^\tau
 \qquad(L_{p,j}/2\leq|s|\leq L_{p,j}).
 \end{gathered}
\]
Consequently, \eqref{lu:profile-integral-equation} gives, including the endpoints,
\begin{equation}\label{lu:remainder-outer}
 \sup_{L_{p,j}/2\leq|s|\leq L_{p,j}}
 \frac{|\mathfrak r_{p,j}(s)|}{(1+|s|)^\tau}
 \leq C\varepsilon_p^\tau(pA_p+\ell_p/p+pS_p).
\end{equation}
Since
\[
 \sup_{|s|\leq L_{p,j}/2}
 \frac{\varepsilon_p|s|}{(1+|s|)^\tau}
 \leq\varepsilon_p(1+L_{p,j})^{1-\tau}
 \leq C\varepsilon_p^\tau,\qquad
 pA_p\leq C(S_p+D_p),
\]
the inner, $C^1$ and outer estimates \eqref{lu:remainder-inner}, \eqref{lu:remainder-c1} and \eqref{lu:remainder-outer} show
\begin{equation*}
 \|\mathfrak r_{p,j}\|_{\tau,p}
 +\|\mathfrak r_{p,j}\|_{C^1([-1,1])}
 \leq Cp\varepsilon_p^\tau(S_p+D_p).
 \vspace{0.3em}
\end{equation*}
The coefficient hypotheses of Lemma~\ref{lu:inverse-estimate} hold by
Subsection~\ref{lu:parameters-section}, and \eqref{lu:normalization}
implies $g_{p,j}(0)=g_{p,j}'(0)=0$. Applying that lemma, we obtain
\[
 S_p=\max_j\|g_{p,j}\|_{\tau,p}
 \leq C\max_j\bigl(\|\mathfrak r_{p,j}\|_{\tau,p}
 +\|\mathfrak r_{p,j}\|_{C^1([-1,1])}\bigr)
 \leq Cp\varepsilon_p^\tau(S_p+D_p).
\]
For large $p$, $Cp\varepsilon_p^\tau\leq1/2$. Since $\tau=1/4$,
\[
 S_p\leq2Cp\varepsilon_p^{1/4}D_p,\qquad
 pS_p\leq2Cp^2\varepsilon_p^{1/4}D_p,\qquad
 2Cp^2\varepsilon_p^{1/4}\longrightarrow0.
\]
\end{proof}

\subsection{Comparison of the peak equations} $\,$ \vskip 0.2cm

We use the moments $M_{p,j}^{(\ell)}$,
$\mathcal B_{p,j}^{(\ell)}$ and $b_{p,j}^{(\ell)}$, and the
kernel increments $\mathscr E_{p,jm}^{(\ell)}$, introduced before
Lemma~\ref{common:peak-identities}. All integrals for the two
families are taken over the common intervals
\eqref{lu:intervals}.
By \eqref{lu:decay} and local convergence,
\[
 \begin{gathered}
 f_{p,j}^{(\ell)}(t)\longrightarrow e^{U(t,0)},\,\,\,
 0\leq f_{p,j}^{(\ell)}(t)\leq C(1+|t|)^{-2+\gamma},
 \,\,\, L_{p,j}\longrightarrow\infty,\,\,\,
 \int_{\mathbb R}e^{U(t,0)}\,dt=2\pi.
 \end{gathered}
\]
Consequently, dominated convergence gives
\begin{equation}\label{lu:mass-limits}
 M_{p,j}^{(\ell)}\longrightarrow2\pi,\qquad
 b_{p,j}^{(\ell)}\longrightarrow b_*:=2\pi\sqrt e.
\end{equation}
Moreover, \eqref{lu:height-difference} and \eqref{lu:moment-differences} imply
\[
 \begin{aligned}
 &|M_{p,j}^{(1)}-M_{p,j}^{(2)}|
   +|\mathcal B_{p,j}^{(1)}-\mathcal B_{p,j}^{(2)}|
\leq
 \int_{-L_{p,j}}^{L_{p,j}}
 (1+|\log|t||)\,
 |f_{p,j}^{(1)}(t)-f_{p,j}^{(2)}(t)|\,dt
 \leq CS_p,\\
 &|b_{p,j}^{(1)}-b_{p,j}^{(2)}|
 \leq
 |m_{p,j}^{(1)}-m_{p,j}^{(2)}|M_{p,j}^{(1)}
 +m_{p,j}^{(2)}|M_{p,j}^{(1)}-M_{p,j}^{(2)}|
 \leq C\left(S_p+\frac{|\lambda_{p,j}|}{p}\right).
 \end{aligned}
\]
Thus
\begin{equation}\label{lu:mass-differences}
 |M_{p,j}^{(1)}-M_{p,j}^{(2)}|
 +|\mathcal B_{p,j}^{(1)}-\mathcal B_{p,j}^{(2)}|
 \leq CS_p, \qquad
 |b_{p,j}^{(1)}-b_{p,j}^{(2)}|
 \leq C\left(S_p+\frac{\ell_p}{p}\right).
\end{equation}

Retain the exterior sets $\mathcal E_p^{(\ell)}$ and the
parameters $\sigma_p$, $\beta_p$ and $\eta_p$ chosen above.
By \eqref{lu:outer-density-difference}, we have
\begin{equation}\label{lu:exterior-density-difference}
 \left|u_p^{(1)}(y)^p
       -u_p^{(2)}(T_p y)^pJ_{T_p}(y)\right|
 \leq\beta_p A_p+CD_p\sigma_p^p,
 \qquad y\in\mathcal E_p^{(1)}.
\end{equation}
The same bound holds on the exterior set in
\eqref{lu:exterior-def}. We also have
\begin{equation}\label{lu:exterior-smallness}
 pA_p\leq C(S_p+D_p),\qquad
 \eta_p=o(\varepsilon_p^N)\quad\text{for every fixed }N>0.
\end{equation}

For the present solutions, the increments in
Lemma~\ref{common:peak-identities} are
\[
 \begin{aligned}
 \mathscr E_{p,jj}^{(\ell)}(t)
 ={}&b_0(\varepsilon_{p,j}^{(\ell)}|t|)-b_0(0)
 +\mathscr{\widehat H}_j
   (y_{p,j}^{(\ell)}(t),x_{p,j}^{(\ell)})
  -\mathscr{\widehat H}_j
   (x_{p,j}^{(\ell)},x_{p,j}^{(\ell)}),\\
 \mathscr E_{p,jm}^{(\ell)}(t)
 ={}&G(y_{p,m}^{(\ell)}(t),x_{p,j}^{(\ell)})
       -G(x_{p,m}^{(\ell)},x_{p,j}^{(\ell)}),
       \qquad m\ne j.
 \end{aligned}
\]
Write the exterior contribution as
\[
 {\widetilde{e}}_{p,j}^{(\ell) }
 =\frac{p}{m_{p,j}^{(\ell)}}
   \int_{\mathcal E_p^{(\ell)}}
   G(y,x_{p,j}^{(\ell)})u_p^{(\ell)}(y)^p\,d\sigma_y.
\]
The remainder in \eqref{eq:common-peak-remainder} is then
\begin{equation}\label{lu:peak-remainder}
 e_{p,j}^{(\ell)}
 =
 \int_{-L_{p,j}}^{L_{p,j}}
 \mathscr E_{p,jj}^{(\ell)}(t)f_{p,j}^{(\ell)}(t)\,dt
 +\sum_{m\ne j}\frac{m_{p,m}^{(\ell)}}{m_{p,j}^{(\ell)}}
 \int_{-L_{p,m}}^{L_{p,m}}
 \mathscr E_{p,jm}^{(\ell)}(t)f_{p,m}^{(\ell)}(t)\,dt
 +{\widetilde{e}}_{p,j}^{(\ell)}.
\end{equation}

\begin{lemma}
For $j=1,\ldots,k$ and $\ell=1,2$, it holds
\begin{equation} \label{lu:peak-equation}
 p=-\frac{M_{p,j}^{(\ell)}}{\pi}
              \log\varepsilon_{p,j}^{(\ell)}
       -\frac{\mathcal B_{p,j}^{(\ell)}}{\pi}
       +M_{p,j}^{(\ell)}R(x_{p,j}^{(\ell)})
 +\sum_{m\ne j}
   \frac{m_{p,m}^{(\ell)}}{m_{p,j}^{(\ell)}}
   M_{p,m}^{(\ell)}
   G(x_{p,m}^{(\ell)},x_{p,j}^{(\ell)})
   +e_{p,j}^{(\ell)}.
\end{equation}
With $\alpha=1/4$, the remainders satisfy
\begin{equation}\label{lu:peak-remainder-difference}
 |e_{p,j}^{(\ell)}|
 \leq C(\varepsilon_p^\alpha+\eta_p),\qquad
 |e_{p,j}^{(1)}-e_{p,j}^{(2)}|
 \leq C(\varepsilon_p^\alpha+\eta_p)(D_p+S_p).
\end{equation}
\end{lemma}

\begin{proof}
Since $w_{p,j}^{(\ell)}(0,0)=0$ and
$\mathcal Q_p^{(\ell)}\equiv0$, the common identity
\eqref{common:peak-identity} gives \eqref{lu:peak-equation}.
In particular, by \eqref{lu:measure} and \eqref{lu:green-split}, one has
\[
 \begin{gathered}
 u_p^{(\ell)}(y_{p,m}^{(\ell)}(t))^p
 \,d\sigma_{y_{p,m}^{(\ell)}(t)}
 =\frac{m_{p,m}^{(\ell)}}p f_{p,m}^{(\ell)}(t)\,dt,\\
 -\frac1\pi\int_{-L_{p,j}}^{L_{p,j}}
 \log(\varepsilon_{p,j}^{(\ell)}|t|)
 f_{p,j}^{(\ell)}(t)\,dt
 =
 -\frac{M_{p,j}^{(\ell)}}\pi
       \log\varepsilon_{p,j}^{(\ell)}
 -\frac{\mathcal B_{p,j}^{(\ell)}}\pi,\\
 b_0(0)+\mathscr{\widehat H}_j
 (x_{p,j}^{(\ell)},x_{p,j}^{(\ell)})
 =R(x_{p,j}^{(\ell)}).
 \end{gathered}
\]

For the regular kernels, apply \eqref{lu:increment} and
\eqref{lu:increment-difference} of Lemma~\ref{common:kernel-increments} with $s=0$.
For the radial term, it follows from \eqref{lu:interpolation} and \eqref{lu:bessel} that
\[
 |b_0(\varepsilon_{p,j}^{(\ell)}|t|)-b_0(0)|
 \leq C(\varepsilon_{p,j}^{(\ell)}|t|)^\alpha,
\]
\[
 \left|
 \partial_\vartheta
 \bigl[b_0(\widehat\varepsilon_{p,j,\vartheta}|t|)-b_0(0)\bigr]
 \right|
 =
 |\lambda_{p,j}|\widehat\varepsilon_{p,j,\vartheta}|t|\,
 |b_0'(\widehat\varepsilon_{p,j,\vartheta}|t|)|
 \leq CD_p\varepsilon_p^\alpha|t|^\alpha.
\]
Hence, for every $m=1,\ldots,k$, we have
\begin{equation*}
 |\mathscr E_{p,jm}^{(\ell)}(t)|
 \leq C\varepsilon_p^\alpha|t|^\alpha,\qquad
 |\mathscr E_{p,jm}^{(1)}(t)-\mathscr E_{p,jm}^{(2)}(t)|
 \leq CD_p\varepsilon_p^\alpha|t|^\alpha.
\end{equation*}
Using \eqref{lu:moments} and \eqref{lu:moment-differences},
we obtain
\begin{equation}\label{lu:local-integral}
 \left|
 \int_{-L_{p,m}}^{L_{p,m}}
 \mathscr E_{p,jm}^{(\ell)}(t)f_{p,m}^{(\ell)}(t)\,dt
 \right|
 \leq C\varepsilon_p^\alpha
 \int_{-L_{p,m}}^{L_{p,m}}
 |t|^\alpha f_{p,m}^{(\ell)}(t)\,dt
 \leq C\varepsilon_p^\alpha.
\end{equation}
The exact difference is
\[
 \begin{aligned}
 \int_{-L_{p,m}}^{L_{p,m}}
 \bigl[
 \mathscr E_{p,jm}^{(1)}(t)f_{p,m}^{(1)}(t)
 -\mathscr E_{p,jm}^{(2)}(t)f_{p,m}^{(2)}(t)
 \bigr]\,dt
 &=
 \int_{-L_{p,m}}^{L_{p,m}}
 [\mathscr E_{p,jm}^{(1)}(t)-\mathscr E_{p,jm}^{(2)}(t)]
 f_{p,m}^{(1)}(t)\,dt\\
 &\quad+
 \int_{-L_{p,m}}^{L_{p,m}}
 \mathscr E_{p,jm}^{(2)}(t)
 [f_{p,m}^{(1)}(t)-f_{p,m}^{(2)}(t)]\,dt.
 \end{aligned}
\]
Therefore,
\[
 \begin{aligned}
 &\left|
 \int_{-L_{p,m}}^{L_{p,m}}
 \bigl[
 \mathscr E_{p,jm}^{(1)}(t)f_{p,m}^{(1)}(t)
 -\mathscr E_{p,jm}^{(2)}(t)f_{p,m}^{(2)}(t)
 \bigr]\,dt
 \right|\\
 &\quad\leq C\varepsilon_p^\alpha
 \left[
 D_p\int_{-L_{p,m}}^{L_{p,m}}
 |t|^\alpha f_{p,m}^{(1)}(t)\,dt
 +
 \int_{-L_{p,m}}^{L_{p,m}}
 |t|^\alpha|f_{p,m}^{(1)}(t)-f_{p,m}^{(2)}(t)|\,dt
 \right]\leq C\varepsilon_p^\alpha(D_p+S_p).
 \end{aligned}
\]
The height factors satisfy \eqref{lu:height-difference}, thus
\[
 \begin{aligned}
 &\frac{m_{p,m}^{(1)}}{m_{p,j}^{(1)}}
 \int_{-L_{p,m}}^{L_{p,m}}
 \mathscr E_{p,jm}^{(1)}(t)f_{p,m}^{(1)}(t)\,dt
 -
 \frac{m_{p,m}^{(2)}}{m_{p,j}^{(2)}}
 \int_{-L_{p,m}}^{L_{p,m}}
 \mathscr E_{p,jm}^{(2)}(t)f_{p,m}^{(2)}(t)\,dt\\
 &\qquad=
 \left(
 \frac{m_{p,m}^{(1)}}{m_{p,j}^{(1)}}
 -\frac{m_{p,m}^{(2)}}{m_{p,j}^{(2)}}
 \right)
 \int_{-L_{p,m}}^{L_{p,m}}
 \mathscr E_{p,jm}^{(1)}(t)f_{p,m}^{(1)}(t)\,dt\\
 &\quad\qquad+
 \frac{m_{p,m}^{(2)}}{m_{p,j}^{(2)}}
 \int_{-L_{p,m}}^{L_{p,m}}
 \bigl[
 \mathscr E_{p,jm}^{(1)}(t)f_{p,m}^{(1)}(t)
 -\mathscr E_{p,jm}^{(2)}(t)f_{p,m}^{(2)}(t)
 \bigr]\,dt.
 \end{aligned}
\]
It follows that
\begin{equation}\label{lu:weighted-difference}
 \left|
 \frac{m_{p,m}^{(1)}}{m_{p,j}^{(1)}}
 \int_{-L_{p,m}}^{L_{p,m}}
 \mathscr E_{p,jm}^{(1)}(t)f_{p,m}^{(1)}(t)\,dt
 -
 \frac{m_{p,m}^{(2)}}{m_{p,j}^{(2)}}
 \int_{-L_{p,m}}^{L_{p,m}}
 \mathscr E_{p,jm}^{(2)}(t)f_{p,m}^{(2)}(t)\,dt
 \right|
 \leq C\varepsilon_p^\alpha(D_p+S_p).
\end{equation}

For $y\in\mathcal E_p^{(1)}$, Lemma~\ref{common:interpolation-separation}
and \eqref{lu:green-transform} give
\[
 |G(y,x_{p,j}^{(1)})|
 +|G(T_p y,x_{p,j}^{(2)})|\leq C,\qquad
 |G(y,x_{p,j}^{(1)})-G(T_p y,x_{p,j}^{(2)})|
 \leq CD_p.
\]
Since $\mathcal E_p^{(2)}=T_p(\mathcal E_p^{(1)})$, we have
\[
 {\widetilde{e}}_{p,j}^{(2)}
 =\frac{p}{m_{p,j}^{(2)}}
 \int_{\mathcal E_p^{(1)}}
 G(T_p y,x_{p,j}^{(2)})
 u_p^{(2)}(T_p y)^pJ_{T_p}(y)\,d\sigma_y.
\]
Thus
$
 |{\widetilde{e}}_{p,j}^{(\ell) }|\leq Cp\sigma_p^p$
and
\[
 \begin{aligned}
 |{\widetilde{e}}_{p,j}^{(1) }-{\widetilde{e}}_{p,j}^{(2) }|
 &\leq
 \left|\frac{p}{m_{p,j}^{(1)}}-\frac{p}{m_{p,j}^{(2)}}\right|
 \int_{\mathcal E_p^{(1)}}
 |G(y,x_{p,j}^{(1)})|u_p^{(1)}(y)^p\,d\sigma_y\\
 &\quad+
 \frac{p}{m_{p,j}^{(2)}}
 \int_{\mathcal E_p^{(1)}}
 |G(y,x_{p,j}^{(1)})-G(T_p y,x_{p,j}^{(2)})|
 u_p^{(1)}(y)^p\,d\sigma_y\\
 &\quad+
 \frac{p}{m_{p,j}^{(2)}}
 \int_{\mathcal E_p^{(1)}}|G(T_p y,x_{p,j}^{(2)})|\,
 |u_p^{(1)}(y)^p-u_p^{(2)}(T_p y)^pJ_{T_p}(y)|\,d\sigma_y\\
 &\leq
 C\left(\ell_p\sigma_p^p+pD_p\sigma_p^p+p\beta_p A_p\right).
 \end{aligned}
\]
By the algebraic estimate \eqref{nd:small-factors} and the exterior bound \eqref{lu:exterior-bound}, one has
\[
 \beta_p+p\sigma_p^p+\sigma_p^p\leq C\eta_p,\qquad
 p\beta_p A_p\leq C\beta_p(S_p+D_p),
\]
then we have
\begin{equation}\label{lu:peak-exterior}
 |{\widetilde{e}}_{p,j}^{(\ell) }|\leq C\eta_p,\qquad
 |{\widetilde{e}}_{p,j}^{(1) }-{\widetilde{e}}_{p,j}^{(2) }|
 \leq C\eta_p(S_p+D_p).
\end{equation}
Combining \eqref{lu:peak-exterior} with \eqref{lu:local-integral} and \eqref{lu:weighted-difference} in \eqref{lu:peak-remainder} proves
\eqref{lu:peak-remainder-difference}.
\end{proof}

Set
\[
 P_{p,j}^{(\ell)}
 =M_{p,j}^{(\ell)}R(x_{p,j}^{(\ell)})
 +\sum_{m\ne j}
 \frac{m_{p,m}^{(\ell)}}{m_{p,j}^{(\ell)}}
 M_{p,m}^{(\ell)}
 G(x_{p,m}^{(\ell)},x_{p,j}^{(\ell)}).
\]

\begin{proposition}
For all sufficiently large $p$, it holds
\begin{equation}\label{lu:scale-comparison-raw}
 \ell_p\leq
 C\left(d_p+pS_p+\frac{\ell_p}{p}\right)
 +C(\varepsilon_p^\alpha+\eta_p)(D_p+S_p).
\end{equation}
Consequently, there is a sequence $\delta_p\to0$ such that
\begin{equation}\label{lu:scale-comparison-final}
 \ell_p\leq Cd_p+\delta_pD_p.
\end{equation}
\end{proposition}

\begin{proof}
By the definition of $\lambda_{p,j}$, we have
\[
 M_{p,j}^{(1)}\log\varepsilon_{p,j}^{(1)}
  -M_{p,j}^{(2)}\log\varepsilon_{p,j}^{(2)}
 =-M_{p,j}^{(1)}\lambda_{p,j}
 +(M_{p,j}^{(1)}-M_{p,j}^{(2)}) \log\varepsilon_{p,j}^{(2)}.
\]
Subtracting the two equations in \eqref{lu:peak-equation},
we obtain
\begin{equation}\label{lu:scale-subtraction}
 \frac{M_{p,j}^{(1)}}\pi\lambda_{p,j}
 =
 \frac{M_{p,j}^{(1)}-M_{p,j}^{(2)}}\pi
       \log\varepsilon_{p,j}^{(2)}
 +\frac{\mathcal B_{p,j}^{(1)}-\mathcal B_{p,j}^{(2)}}\pi -(P_{p,j}^{(1)}-P_{p,j}^{(2)})
  -(e_{p,j}^{(1)}-e_{p,j}^{(2)}).
\end{equation}
For $m\ne j$, the exact decomposition is
\[
 \begin{aligned}
 &\frac{m_{p,m}^{(1)}}{m_{p,j}^{(1)}}M_{p,m}^{(1)}
 G(x_{p,m}^{(1)},x_{p,j}^{(1)})
 -
 \frac{m_{p,m}^{(2)}}{m_{p,j}^{(2)}}M_{p,m}^{(2)}
 G(x_{p,m}^{(2)},x_{p,j}^{(2)})\\
 &\qquad=
 \left(\frac{m_{p,m}^{(1)}}{m_{p,j}^{(1)}}
       -\frac{m_{p,m}^{(2)}}{m_{p,j}^{(2)}}\right)
 M_{p,m}^{(1)}G(x_{p,m}^{(1)},x_{p,j}^{(1)})+
 \frac{m_{p,m}^{(2)}}{m_{p,j}^{(2)}}
 (M_{p,m}^{(1)}-M_{p,m}^{(2)})
 G(x_{p,m}^{(1)},x_{p,j}^{(1)})\\
 &\quad\qquad+
 \frac{m_{p,m}^{(2)}}{m_{p,j}^{(2)}}M_{p,m}^{(2)}
 \bigl[
 G(x_{p,m}^{(1)},x_{p,j}^{(1)})
 -G(x_{p,m}^{(2)},x_{p,j}^{(2)})
 \bigr].
 \end{aligned}
\]
By \eqref{lu:height-difference}, \eqref{lu:mass-differences}
and the separation of the peak charts, we have
\[
 \begin{gathered}
 \left|\frac{m_{p,m}^{(1)}}{m_{p,j}^{(1)}}
       -\frac{m_{p,m}^{(2)}}{m_{p,j}^{(2)}}\right|
 \leq\frac{C\ell_p}{p},\qquad
 |M_{p,m}^{(1)}-M_{p,m}^{(2)}|\leq CS_p,\\
 |G(x_{p,m}^{(1)},x_{p,j}^{(1)})
   -G(x_{p,m}^{(2)},x_{p,j}^{(2)})|
 \leq C(|d_{p,m}|+|d_{p,j}|).
 \end{gathered}
\]
The Robin term satisfies
\[
 |M_{p,j}^{(1)}R(x_{p,j}^{(1)})
   -M_{p,j}^{(2)}R(x_{p,j}^{(2)})|
 \leq
 |M_{p,j}^{(1)}-M_{p,j}^{(2)}|\,|R(x_{p,j}^{(1)})|
 +M_{p,j}^{(2)}
 |R(x_{p,j}^{(1)})-R(x_{p,j}^{(2)})|
 \leq C(S_p+|d_{p,j}|).
\]
It follows that
\[
 |P_{p,j}^{(1)}-P_{p,j}^{(2)}|
 \leq C\left(S_p+d_p+\frac{\ell_p}{p}\right).
\]
Since
\[
 \frac{M_{p,j}^{(1)}}\pi\longrightarrow2,\qquad
 M_{p,j}^{(1)}\geq\pi,\qquad
 |\log\varepsilon_{p,j}^{(2)}|\leq Cp
\]
for large $p$, equations \eqref{lu:mass-differences},
\eqref{lu:peak-remainder-difference} and
\eqref{lu:scale-subtraction} imply
\[
 \begin{aligned}
 |\lambda_{p,j}|
 &\leq
 Cp|M_{p,j}^{(1)}-M_{p,j}^{(2)}|
 +C|\mathcal B_{p,j}^{(1)}-\mathcal B_{p,j}^{(2)}|+
 C|P_{p,j}^{(1)}-P_{p,j}^{(2)}|
 +C|e_{p,j}^{(1)}-e_{p,j}^{(2)}|\\
 &\leq C\left(d_p+pS_p+\frac{\ell_p}{p}\right)
 +C(\varepsilon_p^\alpha+\eta_p)(D_p+S_p).
 \end{aligned}
\]
Summing over $j$ gives \eqref{lu:scale-comparison-raw}.
Finally, by \eqref{lu:profile-final}, it holds
\[
 pS_p\leq Cp^2\varepsilon_p^{1/4}D_p,\qquad (\varepsilon_p^\alpha+\eta_p)(D_p+S_p) \leq C(\varepsilon_p^\alpha+\eta_p)(1+p\varepsilon_p^{1/4})D_p.
\]
Therefore,
\[
 \left(1-\frac Cp\right)\ell_p
 \leq Cd_p+
 C\left[
 p^2\varepsilon_p^{1/4}
 +(\varepsilon_p^\alpha+\eta_p)
    (1+p\varepsilon_p^{1/4})
 \right]D_p.
\]
The bracket tends to zero, and $C/p\leq1/2$ for large $p$.
This proves \eqref{lu:scale-comparison-final}.
\end{proof}

\subsection{Tangential identities and centre comparison} $\,$ \vskip 0.2cm

We use the tangential identities \eqref{common:tangential-identity} and \eqref{common:position-identity} of Section~\ref{sec:common-boundary} with
$\mathcal Q_p^{(\ell)}=0$. All tangential derivatives are taken in the
fixed arclength charts
\[
 D_{\tau_j}G(y,\gamma_j(s))=\partial_sG(y,\gamma_j(s)),\qquad
 D_{\tau_j}R(\gamma_j(s))=\partial_s(R\circ\gamma_j)(s).
\]
Let $z_{p,j}^{(\ell),\pm}=y_{p,j}^{(\ell)}(\pm L_{p,j})$.
For the local kernel increments, set
\[
\begin{aligned}
 \mathscr I_{p,jj}^{(\ell) }(s,t)
 ={}&\frac12\Bigl[
 (\partial_{\tau_j,x}+\partial_{\tau_j,y})
 \mathscr{\widehat H}_j
 (y_{p,j}^{(\ell)}(t),y_{p,j}^{(\ell)}(s))
 -D_{\tau_j}R(x_{p,j}^{(\ell)})\Bigr],\\
 \mathscr I_{p,jm}^{(\ell) }(s,t)
 ={}&D_{\tau_j}G(y_{p,m}^{(\ell)}(t),y_{p,j}^{(\ell)}(s))
 -D_{\tau_j}G(x_{p,m}^{(\ell)},x_{p,j}^{(\ell)}),\qquad m\ne j.
\end{aligned}
\]
Define
\[
 \mathcal T_{p,j}^{(\ell)}
 =p^2\int_{I_{p,j}^{(\ell)}}\int_{\mathcal E_p^{(\ell)}}
 u_p^{(\ell)}(x)^pD_{\tau_j}G(y,x)u_p^{(\ell)}(y)^p
 \,d\sigma_y\,d\sigma_x
\]
and
\begin{equation}\label{lu:position-remainder}
\begin{aligned}
 \overline{\mathcal R}_{p,j}^{(\ell)}
 ={}&\frac{p^2}{p+1}
 \Bigl[u_p^{(\ell)}(z_{p,j}^{(\ell),+})^{p+1}
       -u_p^{(\ell)}(z_{p,j}^{(\ell),-})^{p+1}\Bigr]\\
 &-\sum_{m=1}^k
 \int_{-L_{p,j}}^{L_{p,j}}\int_{-L_{p,m}}^{L_{p,m}}
 \mathscr I_{p,jm}^{(\ell) }(s,t)
 \,d\mu_{p,m}^{(\ell)}(t)\,d\mu_{p,j}^{(\ell)}(s)
 -\mathcal T_{p,j}^{(\ell)},\\
 \mathcal {\widetilde{R}}_{p,j}^{(\ell) }
 ={}&\frac{2\overline{\mathcal R}_{p,j}^{(\ell) }}
 {b_{p,j}^{(\ell)}}.
\end{aligned}
\end{equation}

\begin{lemma}
For each $j$, $\ell=1,2$, and all sufficiently large $p$, it holds
\begin{equation}\label{lu:weighted-position-equation}
 b_{p,j}^{(\ell)}D_{\tau_j}R(x_{p,j}^{(\ell)})
 +2\sum_{m\ne j}b_{p,m}^{(\ell)}
 D_{\tau_j}G(x_{p,m}^{(\ell)},x_{p,j}^{(\ell)})
 =\mathcal {\widetilde{R}}_{p,j}^{(\ell) }.
\end{equation}
Moreover,
\begin{equation}\label{lu:position-remainder-difference}
 |\mathcal {\widetilde{R}}_{p,j}^{(\ell)}|
 \leq C(\varepsilon_p^\alpha+\eta_p),\qquad
 |\mathcal {\widetilde{R}}_{p,j}^{(1) }-\mathcal {\widetilde{R}}_{p,j}^{(2) }|
 \leq C(\varepsilon_p^\alpha+\eta_p)(D_p+S_p).
\end{equation}
\end{lemma}

\begin{proof}
\emph{The exact identity.}
By \eqref{common:residual-representation} and \eqref{common:tangential-identity}, since $\mathcal Q_p^{(\ell)}=0$, we have
\begin{align*}
 \int_{I_{p,j}^{(\ell)}}u_p^{(\ell)}(x)^p
 \partial_{\tau_j}u_p^{(\ell)}(x)\,d\sigma_x
 &=\frac{u_p^{(\ell)}(z_{p,j}^{(\ell),+})^{p+1}
 -u_p^{(\ell)}(z_{p,j}^{(\ell),-})^{p+1}}{p+1}\\
 &=\int_{I_{p,j}^{(\ell)}}u_p^{(\ell)}(x)^p
 \left[\operatorname{p.v.}\int_{\partial\Omega}
 D_{\tau_j}G(y,x)u_p^{(\ell)}(y)^p\,d\sigma_y\right]d\sigma_x.
\end{align*}
For fixed $p,j,\ell$, let $(a,b)=\gamma_j^{-1}(I_{p,j}^{(\ell)})$.
The $C^1$ density shows, for $a<s<b$,
\[
 \sup_{\zeta>0}\left|
 \int_{(a,b)\setminus[s-\zeta,s+\zeta]}
 \frac{u_p^{(\ell)}(\gamma_j(t))^p}{s-t}\,dt\right|
 \leq C_p[1+|\log(s-a)|+|\log(b-s)|]\in L^1(a,b).
\]
Thus dominated convergence and
$(\partial_s+\partial_t)\Phi_0(|s-t|)=0$ on $s\ne t$ give,
by symmetric truncation as in Lemma~\ref{common:integrated-green-identity},
\begin{equation*}
 \begin{aligned}
 &\int_{I_{p,j}^{(\ell)}}u_p^{(\ell)}(x)^p
 \left[\operatorname{p.v.}\int_{I_{p,j}^{(\ell)}}
 D_{\tau_j}G(y,x)u_p^{(\ell)}(y)^p\,d\sigma_y\right]d\sigma_x\\
 &=\frac12\iint_{(I_{p,j}^{(\ell)})^2}
 (\partial_{\tau_j,x}+\partial_{\tau_j,y})\mathscr{\widehat H}_j(y,x)
 u_p^{(\ell)}(x)^pu_p^{(\ell)}(y)^p\,d\sigma_y\,d\sigma_x.
 \end{aligned}
\end{equation*}
Using $R(x)=b_0(0)+\mathscr{\widehat H}_j(x,x)$,
$u_p^{(\ell)}(y_{p,m}^{(\ell)}(t))^p
\,d\sigma_{y_{p,m}^{(\ell)}(t)}=p^{-1}d\mu_{p,m}^{(\ell)}(t)$
and $\displaystyle\int_{-L_{p,m}}^{L_{p,m}}d\mu_{p,m}^{(\ell)}(t)=b_{p,m}^{(\ell)}$, the exact identity
\eqref{common:position-identity} becomes
\begin{equation}\label{lu:position-equation-before-division}
 \frac12(b_{p,j}^{(\ell)})^2D_{\tau_j}R(x_{p,j}^{(\ell)})
 +b_{p,j}^{(\ell)}\sum_{m\ne j}b_{p,m}^{(\ell)}
 D_{\tau_j}G(x_{p,m}^{(\ell)},x_{p,j}^{(\ell)})
 =\overline{\mathcal R}_{p,j}^{(\ell)}.
\end{equation}

\emph{The local kernel terms.}
On $|s|\leq L_{p,j}$, $|t|\leq L_{p,m}$, the $C^{1,\beta}$
regularity of the kernels, with $\alpha<\beta<1$, and by \eqref{lu:measure-difference} and \eqref{lu:increment}--\eqref{lu:increment-difference}, we have the following estimates
\[
 \begin{gathered}
 |\mathscr I_{p,jm}^{(\ell)}(s,t)|
 \leq C\varepsilon_p^\alpha(|s|^\alpha+|t|^\alpha),\qquad
 |\mathscr I_{p,jm}^{(1)}(s,t)-\mathscr I_{p,jm}^{(2)}(s,t)|
 \leq CD_p\varepsilon_p^\alpha(|s|^\alpha+|t|^\alpha),\\
 \int_{-L_{p,m}}^{L_{p,m}}(1+|t|)^\alpha\,d\mu_{p,m}^{(\ell)}(t)\leq C,
 \qquad
 \int_{-L_{p,m}}^{L_{p,m}}(1+|t|)^\alpha
 |d\mu_{p,m}^{(1)}(t)-d\mu_{p,m}^{(2)}(t)|
 \leq C(S_p+\ell_p/p).
 \end{gathered}
\]
Expanding the product difference and
using $|s|^\alpha+|t|^\alpha\leq2(1+|s|)^\alpha(1+|t|)^\alpha$, we obtain
\begin{equation}\label{lu:local-position}
 \left|\int_{-L_{p,j}}^{L_{p,j}}\int_{-L_{p,m}}^{L_{p,m}}
 \mathscr I_{p,jm}^{(\ell)}(s,t)
 \,d\mu_{p,m}^{(\ell)}(t)\,d\mu_{p,j}^{(\ell)}(s)\right|
 \leq C\varepsilon_p^\alpha,
\end{equation}
\begin{equation}\label{lu:local-position-difference}
 \left|\int_{-L_{p,j}}^{L_{p,j}}\int_{-L_{p,m}}^{L_{p,m}}
 \left[\mathscr I_{p,jm}^{(1)}(s,t)\,d\mu_{p,m}^{(1)}(t)\,d\mu_{p,j}^{(1)}(s)
 -\mathscr I_{p,jm}^{(2)}(s,t)\,d\mu_{p,m}^{(2)}(t)\,d\mu_{p,j}^{(2)}(s)\right]\right|
 \leq C\varepsilon_p^\alpha(D_p+S_p).
\end{equation}

\emph{The exterior contribution.}
Set
\[
 \mathcal C_{p,j}^{(1)}=I_{\rho/2}(x_{p,j}^{(1)}),\quad
 \mathcal O_{p,j}^{(1)}=I_{p,j}^{(1)}\setminus\mathcal C_{p,j}^{(1)},\quad
 \mathcal C_{p,j}^{(2)}=T_p\mathcal C_{p,j}^{(1)},\quad
 \mathcal O_{p,j}^{(2)}=T_p\mathcal O_{p,j}^{(1)}.
\]
\begin{equation}\label{lu:position-split}
\begin{gathered}
    \mathcal T_{p,j,1}^{(\ell) }
 =p^2\int_{\mathcal C_{p,j}^{(\ell)}}\int_{\mathcal E_p^{(\ell)}}
 u_p^{(\ell)}(x)^pD_{\tau_j}G(y,x)u_p^{(\ell)}(y)^p
 \,d\sigma_y\,d\sigma_x,\\
 \mathcal T_{p,j,2}^{(\ell) }
 =p^2\int_{\mathcal O_{p,j}^{(\ell)}}\int_{\mathcal E_p^{(\ell)}}
 u_p^{(\ell)}(x)^pD_{\tau_j}G(y,x)u_p^{(\ell)}(y)^p
 \,d\sigma_y\,d\sigma_x,\\
 \mathcal T_{p,j}^{(\ell)}
 =\mathcal T_{p,j,1}^{(\ell) }
 +\mathcal T_{p,j,2}^{(\ell) }.
\end{gathered}
\end{equation}
Define
\[
 \begin{gathered}
 \mathscr{\widetilde K}_{p,j}^{(1)}(x,y)=D_{\tau_j}G(y,x),\qquad
 \mathscr{\widetilde K}_{p,j}^{(2)}(x,y)=D_{\tau_j}G(T_py,T_px),\\
 \varrho_p^{(1)}(z)=u_p^{(1)}(z)^p,\qquad
 \varrho_p^{(2)}(z)=u_p^{(2)}(T_pz)^pJ_{T_p}(z).
 \end{gathered}
\]
The second kernel uses the physical derivative:
$\partial_{\tau_j,x}[G(T_py,T_px)]
=J_{T_p}(x)\mathscr{\widetilde K}_{p,j}^{(2)}(x,y)$.
On $\mathcal C_{p,j}^{(1)}\times\mathcal E_p^{(1)}$,
Lemma~\ref{common:interpolation-separation} gives
$|\mathscr{\widetilde K}_{p,j}^{(\ell)}|\leq C$ and
$|\mathscr{\widetilde K}_{p,j}^{(1)}-\mathscr{\widetilde K}_{p,j}^{(2)}|\leq CD_p$.
Together with \eqref{lu:measure-difference} and \eqref{lu:exterior-density-difference}, this implies
\begin{equation}\label{lu:position-separated}
 |\mathcal T_{p,j,1}^{(\ell) }|\leq Cp\sigma_p^p,\qquad
 |\mathcal T_{p,j,1}^{(1) }-\mathcal T_{p,j,1}^{(2) }|
 \leq Cp\left[\sigma_p^p(S_p+\ell_p/p)+\beta_pA_p+D_p\sigma_p^p\right].
\end{equation}
For $\mathcal{\widetilde Q}_{p,j}
=\mathcal O_{p,j}^{(1)}\times\mathcal E_p^{(1)}$, opposite arclength
distances $r,s>0$ at a common endpoint satisfy $|x-y|\geq c(r+s)$.
Since $\int_0^c\int_0^c(r+s)^{-1}\,dr\,ds=2c\log2$ and other pairs are separated, we have
\begin{equation*}
 \iint_{\mathcal{\widetilde Q}_{p,j}}
 (1+|x-y|^{-1})\,d\sigma_y\,d\sigma_x\leq C.
\end{equation*}
For $x=\gamma_j(s)$, $y=\gamma_j(t)$ near an endpoint, the affine map
changes $-1/[\pi(s-t)]$ to $-1/[\pi q_{p,j}(s-t)]$. For $r=|s-t|>0$,
\eqref{lu:bessel} implies
\[
 |q_{p,j}^{-1}-1|\leq C|\lambda_{p,j}|,\qquad
 |b_0'(q_{p,j}r)-b_0'(r)|
 \leq |\lambda_{p,j}|\sup_{0\leq\vartheta\leq1}
 e^{\vartheta\lambda_{p,j}}r
 |b_0''(e^{\vartheta\lambda_{p,j}}r)|\leq C|\lambda_{p,j}|.
\]
The regular part and the separated pairs therefore imply
\begin{equation*}
 \begin{aligned}
 |\mathscr{\widetilde K}_{p,j}^{(1)}(x,y)|
 +|\mathscr{\widetilde K}_{p,j}^{(2)}(x,y)|&\leq C(1+|x-y|^{-1}),\\
 |\mathscr{\widetilde K}_{p,j}^{(1)}(x,y)
 -\mathscr{\widetilde K}_{p,j}^{(2)}(x,y)|&\leq CD_p(1+|x-y|^{-1}).
 \end{aligned}
\end{equation*}
By \eqref{lu:small-exterior} and \eqref{lu:exterior-density-difference}, on $\mathcal O_{p,j}^{(1)}\cup\mathcal E_p^{(1)}$,
$|\varrho_p^{(\ell)}|\leq C\sigma_p^p$ and
$|\varrho_p^{(1)}-\varrho_p^{(2)}|
\leq\beta_pA_p+CD_p\sigma_p^p$. Both Jacobians are included in
\[
 \mathcal T_{p,j,2}^{(\ell) }
 =p^2\iint_{\mathcal{\widetilde Q}_{p,j}}
 \mathscr{\widetilde K}_{p,j}^{(\ell)}(x,y)
 \varrho_p^{(\ell)}(x)\varrho_p^{(\ell)}(y)\,d\sigma_y\,d\sigma_x.
\]
Expanding its product difference, we have
\begin{equation}\label{lu:position-near}
 |\mathcal T_{p,j,2}^{(\ell) }|\leq Cp^2\sigma_p^{2p},\qquad
 |\mathcal T_{p,j,2}^{(1) }-\mathcal T_{p,j,2}^{(2) }|
 \leq Cp^2(\sigma_p^p\beta_pA_p+D_p\sigma_p^{2p}).
\end{equation}
We insert \eqref{lu:position-separated} and \eqref{lu:position-near} into \eqref{lu:position-split}. By \eqref{nd:position-factors} and \eqref{lu:exterior-bound}, we have $pA_p\leq C(S_p+D_p)$ and
$p\sigma_p^p+p^2\sigma_p^{2p}+\beta_p+p\sigma_p^p\beta_p\leq C\eta_p$. Thus we obtain
\begin{equation}\label{lu:position-exterior}
 |\mathcal T_{p,j}^{(\ell)}|\leq C\eta_p,\qquad
 |\mathcal T_{p,j}^{(1)}-\mathcal T_{p,j}^{(2)}|
 \leq C\eta_p(S_p+D_p).
\end{equation}

\emph{The endpoints and normalization.}
Lemma~\ref{common:boundary-map} implies
$z_{p,j}^{(2),\pm}=T_p z_{p,j}^{(1),\pm}$. Since the reference
endpoints lie in the exterior set of \eqref{lu:exterior-def},
the bound following that definition implies
$u_p^{(\ell)}(z_{p,j}^{(\ell),\pm})\leq\sigma_p$ for $\ell=1,2$.
The mean value formula gives
\begin{equation}\label{lu:endpoint-size}
 \frac{p^2}{p+1}
 |u_p^{(\ell)}(z_{p,j}^{(\ell),+})^{p+1}
 -u_p^{(\ell)}(z_{p,j}^{(\ell),-})^{p+1}|
 \leq Cp\sigma_p^{p+1}\leq C\eta_p,
\end{equation}
\begin{equation}\label{lu:endpoint-difference}
 \frac{p^2}{p+1}\sum_{\pm}
 |u_p^{(1)}(z_{p,j}^{(1),\pm})^{p+1}
 -u_p^{(2)}(z_{p,j}^{(2),\pm})^{p+1}|
 \leq Cp^2\sigma_p^pA_p\leq C\eta_p(S_p+D_p).
\end{equation}
Combining the local estimates \eqref{lu:local-position} and \eqref{lu:local-position-difference}, the exterior estimate \eqref{lu:position-exterior} and the endpoint estimates \eqref{lu:endpoint-size} and \eqref{lu:endpoint-difference} in \eqref{lu:position-remainder}, we obtain
\[
 |\overline{\mathcal R}_{p,j}^{(\ell)}|
 \leq C(\varepsilon_p^\alpha+\eta_p),\qquad
 |\overline{\mathcal R}_{p,j}^{(1)}-\overline{\mathcal R}_{p,j}^{(2)}|
 \leq C(\varepsilon_p^\alpha+\eta_p)(D_p+S_p).
\]
By \eqref{lu:mass-limits} and \eqref{lu:mass-differences},
$b_{p,j}^{(\ell)}\geq b_*/2>0$ and
$|b_{p,j}^{(1)}-b_{p,j}^{(2)}|\leq C(S_p+\ell_p/p)$.
For $\mathcal{\widetilde R}_{p,j}^{(\ell)}
=2\overline{\mathcal R}_{p,j}^{(\ell)}/b_{p,j}^{(\ell)}$, we have
\[
 \begin{aligned}
 \mathcal{\widetilde R}_{p,j}^{(1)}-\mathcal{\widetilde R}_{p,j}^{(2)}
 &=\frac{2(\overline{\mathcal R}_{p,j}^{(1)}-\overline{\mathcal R}_{p,j}^{(2)})}
 {b_{p,j}^{(1)}}
 +\frac{2\overline{\mathcal R}_{p,j}^{(2)}(b_{p,j}^{(2)}-b_{p,j}^{(1)})}
 {b_{p,j}^{(1)}b_{p,j}^{(2)}},\\
 |\mathcal{\widetilde R}_{p,j}^{(1)}-\mathcal{\widetilde R}_{p,j}^{(2)}|
 &\leq C(\varepsilon_p^\alpha+\eta_p)(D_p+S_p+\ell_p/p).
 \end{aligned}
\]
Since $\ell_p\leq D_p$, \eqref{lu:position-remainder-difference} follows.
Dividing \eqref{lu:position-equation-before-division} by
$b_{p,j}^{(\ell)}/2$ proves \eqref{lu:weighted-position-equation}.
\end{proof}

\begin{proposition}
Assume that $\det D_\tau^2\Psi_k(x_\infty)\ne0$, then
\begin{equation}\label{lu:centre-comparison-raw}
 d_p\leq C(S_p+\ell_p/p)
       +C(\varepsilon_p^\alpha+\eta_p)(D_p+S_p).
\end{equation}
Consequently, for some $\widetilde\delta_p\to0$,
\begin{equation}\label{lu:centre-comparison-final}
 d_p\leq C\ell_p/p+\widetilde\delta_pD_p.
\end{equation}
\end{proposition}

\begin{proof}
By symmetry of $G$ and the definition of $\Psi_k$, it follows
\[
 (\nabla_\tau\Psi_k(x_1,\ldots,x_k))_j
 =D_{\tau_j}R(x_j)+2\sum_{m\ne j}D_{\tau_j}G(x_m,x_j).
\]
Subtract \eqref{lu:weighted-position-equation} for the two solutions.
For the Robin term,
\begin{equation}\label{lu:position-robin-split}
\begin{aligned}
 b_{p,j}^{(1)}D_{\tau_j}R(x_{p,j}^{(1)})
       -b_{p,j}^{(2)}D_{\tau_j}R(x_{p,j}^{(2)})
 &=b_*[D_{\tau_j}R(x_{p,j}^{(1)})-D_{\tau_j}R(x_{p,j}^{(2)})]+(b_{p,j}^{(1)}-b_{p,j}^{(2)})D_{\tau_j}R(x_{p,j}^{(1)})\\
 &\quad+(b_{p,j}^{(2)}-b_*)
       [D_{\tau_j}R(x_{p,j}^{(1)})-D_{\tau_j}R(x_{p,j}^{(2)})].
\end{aligned}
\end{equation}
For $m\ne j$, we have
\begin{equation}\label{lu:position-green-split}
\begin{aligned}
 &b_{p,m}^{(1)}D_{\tau_j}G(x_{p,m}^{(1)},x_{p,j}^{(1)})
       -b_{p,m}^{(2)}D_{\tau_j}G(x_{p,m}^{(2)},x_{p,j}^{(2)})\\
 &\quad=b_*[D_{\tau_j}G(x_{p,m}^{(1)},x_{p,j}^{(1)})
       -D_{\tau_j}G(x_{p,m}^{(2)},x_{p,j}^{(2)})]+(b_{p,m}^{(1)}-b_{p,m}^{(2)})
       D_{\tau_j}G(x_{p,m}^{(1)},x_{p,j}^{(1)})\\
 &\qquad+(b_{p,m}^{(2)}-b_*)
       [D_{\tau_j}G(x_{p,m}^{(1)},x_{p,j}^{(1)})
       -D_{\tau_j}G(x_{p,m}^{(2)},x_{p,j}^{(2)})].
\end{aligned}
\end{equation}
The local regularity of $R$ and the separation of distinct peak charts
imply
\[
\begin{aligned}
 |D_{\tau_j}R(x_{p,j}^{(1)})-D_{\tau_j}R(x_{p,j}^{(2)})|
 &\leq C|d_{p,j}|,\\
 |D_{\tau_j}G(x_{p,m}^{(1)},x_{p,j}^{(1)})
       -D_{\tau_j}G(x_{p,m}^{(2)},x_{p,j}^{(2)})|
 &\leq C(|d_{p,m}|+|d_{p,j}|).
\end{aligned}
\]
Since $\max_m|b_{p,m}^{(2)}-b_*|\to0$, choose
$\omega_p =C\max_m|b_{p,m}^{(2)}-b_*|\to0$, where $C$
absorbs the fixed constants in these estimates. Then, by \eqref{lu:mass-differences},
\eqref{lu:position-remainder-difference}, \eqref{lu:position-robin-split} and \eqref{lu:position-green-split}, we get
\begin{equation}\label{lu:gradient-bound}
\begin{aligned}
 &b_*\left|\nabla_\tau\Psi_k(x_{p,1}^{(1)},\ldots,x_{p,k}^{(1)})
       -\nabla_\tau\Psi_k(x_{p,1}^{(2)},\ldots,x_{p,k}^{(2)})\right|\\
 &\qquad\leq C(S_p+\ell_p/p)+\omega_p d_p
       +C(\varepsilon_p^\alpha+\eta_p)(D_p+S_p).
\end{aligned}
\end{equation}

In the fixed arclength coordinates, define
\[
 \widehat\Psi(c_1,\ldots,c_k)
 =\Psi_k(\gamma_1(c_1),\ldots,\gamma_k(c_k)),\qquad
 \mathsf H_{p }
 =\int_0^1D^2\widehat\Psi
 (\widehat c_{p,1,\vartheta},\ldots,\widehat c_{p,k,\vartheta})
 \,d\vartheta.
\]
The interpolation \eqref{lu:interpolation} gives
\begin{equation}\label{lu:hessian-identity}
 \nabla_\tau\Psi_k(x_{p,1}^{(2)},\ldots,x_{p,k}^{(2)})
       -\nabla_\tau\Psi_k(x_{p,1}^{(1)},\ldots,x_{p,k}^{(1)})
 =\mathsf H_{p}
 \begin{pmatrix}d_{p,1}\\\vdots\\d_{p,k}\end{pmatrix},\qquad
 \mathsf H_{p }\longrightarrow D_\tau^2\Psi_k(x_{\infty}).
\end{equation}
Since $D_\tau^2\Psi_k(x_{\infty})$ is invertible, for all sufficiently large $p$,
\begin{equation}\label{lu:hessian-inverse}
 \left\|(D_\tau^2\Psi_k(x_{\infty}))^{-1}
       (\mathsf H_{p}-D_\tau^2\Psi_k(x_{\infty}))\right\|
 \leq\frac12,
 \qquad
 \|\mathsf H_{p }^{-1}\|
 \leq2\|(D_\tau^2\Psi_k(x_{\infty}))^{-1}\|.
\end{equation}
Combining \eqref{lu:gradient-bound}, \eqref{lu:hessian-identity} and \eqref{lu:hessian-inverse}, we obtain
\[
\begin{aligned}
 d_p&\leq C\left|\nabla_\tau\Psi_k(x_{p,1}^{(1)},\ldots,x_{p,k}^{(1)})
       -\nabla_\tau\Psi_k(x_{p,1}^{(2)},\ldots,x_{p,k}^{(2)})\right|,\\
 (1-C\omega_p )d_p
 &\leq C(S_p+\ell_p/p)
       +C(\varepsilon_p^\alpha+\eta_p)(D_p+S_p).
\end{aligned}
\]
Taking $p$ large enough that $C\omega_p \leq1/2$ proves
\eqref{lu:centre-comparison-raw}. Finally, \eqref{lu:profile-final} implies
\[
 d_p\leq C\ell_p/p+
 C\Bigl[p\varepsilon_p^{1/4}
 +(\varepsilon_p^\alpha+\eta_p)(1+p\varepsilon_p^{1/4})\Bigr]D_p,
\]
\[
 p\varepsilon_p^{1/4}
 +(\varepsilon_p^\alpha+\eta_p)(1+p\varepsilon_p^{1/4})
 \longrightarrow0,
\]
which proves \eqref{lu:centre-comparison-final}.
\end{proof}

\subsection{Proof of local uniqueness}$\,$ \vskip 0.2cm

\begin{proof}[{\bf{Proof of Theorem~\ref{ThLocalUnique}}}]
By \eqref{lu:profile-final}, we have
\[
 S_p\leq Cp\varepsilon_p^{1/4}D_p.
\]
Substituting this estimate into \eqref{lu:scale-comparison-raw}
and \eqref{lu:centre-comparison-raw}, and absorbing
$C\ell_p/p$ in the first inequality, we obtain
\[
 \ell_p\leq Cd_p+
 C(p^2\varepsilon_p^{1/4}+\eta_p)D_p,\qquad
 d_p\leq C\ell_p/p+
 C(p\varepsilon_p^{1/4}+\eta_p)D_p.
\]
Since $\ell_p\leq D_p$, we have
\[
 D_p=d_p+\ell_p\leq (1+C)d_p+
 C(p^2\varepsilon_p^{1/4}+\eta_p)D_p\leq C\bigl(p^{-1}+p^2\varepsilon_p^{1/4}+\eta_p\bigr)D_p.
\]
Moreover, by \eqref{lu:scale-data} and \eqref{lu:exterior-smallness},
\[
 \varepsilon_p\sim e^{-p/2},\qquad
 \eta_p\longrightarrow0
 \quad\Longrightarrow\quad
 C\bigl(p^{-1}+p^2\varepsilon_p^{1/4}+\eta_p\bigr)
 \leq\frac12
 \quad\text{for large }p.
\]
It follows that
\[
 0\leq D_p\leq\frac12D_p,\qquad D_p=0.
\]
Then by \eqref{lu:exterior-bound} and \eqref{lu:profile-final}, one has
\[
 S_p=0,\qquad A_p=0.
\]
By \eqref{lu:parameters}, \eqref{lu:height-difference}
and \eqref{lu:T}, we have
\[
 c_{p,j}^{(1)}=c_{p,j}^{(2)},\qquad
 \varepsilon_{p,j}^{(1)}=\varepsilon_{p,j}^{(2)},\qquad
 m_{p,j}^{(1)}=m_{p,j}^{(2)},\qquad
 T_p=\mathrm{id},\qquad
 g_{p,j}(t)=0\quad (|t|\leq L_{p,j}).
\]
Consequently,
\[
 u_p^{(1)}(y_{p,j}^{(1)}(t))-u_p^{(2)}(y_{p,j}^{(1)}(t))=\frac{m_{p,j}^{(1)}}p\,g_{p,j}(t)=0, \qquad |t|\leq L_{p,j},
\]
\[
 \sup_{x \in \partial\Omega\setminus \bigcup_j I_{\rho/2}(x_{p,j}^{(1)})} |u_p^{(1)}(x)-u_p^{(2)}(T_p x)|=A_p=0.
\]
These boundary sets cover $\partial\Omega$. Thus
\[
 \begin{cases}
 (-\Delta+1)(u_p^{(1)}-u_p^{(2)})=0&\text{in }\Omega,\\
 u_p^{(1)}-u_p^{(2)}=0&\text{on }\partial\Omega,
 \end{cases}
\]
and integration by parts gives
\[
 0=\int_\Omega
 (u_p^{(1)}-u_p^{(2)})
 (-\Delta+1)(u_p^{(1)}-u_p^{(2)})\,dx
 =\int_\Omega
 \left(
 |\nabla(u_p^{(1)}-u_p^{(2)})|^2+
 |u_p^{(1)}-u_p^{(2)}|^2
 \right)\,dx.
\]
Hence $u_p^{(1)}=u_p^{(2)}$ in $\Omega$ for all sufficiently large \(p\).
\end{proof}

\vskip 0.5cm

\section{Least energy solutions and an exact multiplicity result}\label{least:section}

In this section, we conclude the proof of Theorem~\ref{ThLeastEnergy}, Corollary~\ref{cor:annulus-uniqueness} and Theorem~\ref{ThFourSolutions}.

\subsection{Energy expansion for \texorpdfstring{$k$}{k}-peak solutions and concentration of least energy solutions}$\,$ \vskip 0.2cm

\begin{proposition}\label{least:energy}
Under the hypotheses of Theorem~\ref{Th222}, along the subsequence
with concentration points $x_\infty=(x_{\infty,1},\ldots,x_{\infty,k})$,
\begin{equation}\label{least:energy-expansion}
 p\int_\Omega (|\nabla u_p|^2+u_p^2)\,dx
 =2\pi e k+
 \frac{2\pi e k(1-2\log p)-4\pi^2 e\,\Psi_k(x_\infty)}{p}
 +o(p^{-1}).
\end{equation}
\end{proposition}

\begin{proof}
For fixed sufficiently small $d>0$, by \eqref{Cmain}, \eqref{221.8}
and \eqref{221.11}, we have
\begin{equation}\label{least:energy-splitting}
\begin{aligned}
 \int_\Omega (|\nabla u_p|^2+u_p^2)\,dx
 &=\int_{\partial\Omega}u_p^{p+1}\,d\sigma,\\
 p\int_{\partial\Omega\setminus\bigcup_{j=1}^k I_d(x_{p,j})}
 u_p^{p+1}\,d\sigma
 &\le p|\partial\Omega|(C/p)^{p+1}=o(p^{-1}),\\
 p\int_{I_d(x_{p,j})}u_p^{p+1}\,d\sigma
 &=u_p(x_{p,j})^2\int_{-d/\varepsilon_{p,j}}^{d/\varepsilon_{p,j}}
     \left(1+\frac{w_{p,j}(t,0)}p\right)^{p+1}dt .
\end{aligned}
\end{equation}
By Lemma~\ref{lem223.1} with $\gamma=1/4$, for $|t|<d/\varepsilon_{p,j}$, it follows
\[
 |w_{p,j}(t,0)|\left(1+\frac{w_{p,j}(t,0)}{p}\right)^p
 \le |w_{p,j}(t,0)|e^{w_{p,j}(t,0)}
 \le \frac4e\,e^{3w_{p,j}(t,0)/4}
 \le C(1+|t|)^{-21/16}.
\]
Dominated convergence, \eqref{221.12}, and $t=2\tan\theta$ imply
\[
 \lim_{p\to\infty}\int_{-d/\varepsilon_{p,j}}^{d/\varepsilon_{p,j}}
 w_{p,j}(t,0)\left(1+\frac{w_{p,j}(t,0)}p\right)^pdt
 =4\int_{-\pi/2}^{\pi/2}\log(\cos\theta)\,d\theta
 =-4\pi\log 2 .
\]
Thus \eqref{223.54} gives
\[
 \int_{-d/\varepsilon_{p,j}}^{d/\varepsilon_{p,j}}
 \left(1+\frac{w_{p,j}(t,0)}p\right)^{p+1}dt
 =2\pi\left(1-\frac{1+4\log 2}{p}\right)+o(p^{-1}).
\]
By \eqref{221.14} and $x_p\to x_\infty$, we obtain
\[
\begin{aligned}
 u_p(x_{p,j})^2
 &=e\left(1+\frac{2-2\log p+4\log 2
     -2\pi\Psi_{k,j}(x_\infty)}{p}\right)+o(p^{-1}),\\
 p\int_{I_d(x_{p,j})}u_p^{p+1}\,d\sigma
 &=2\pi e\left(1+\frac{1-2\log p-2\pi\Psi_{k,j}(x_\infty)}{p}\right)
 +o(p^{-1}).
\end{aligned}
\]
Summing over $j$ and using \eqref{221.6} and \eqref{least:energy-splitting} implies \eqref{least:energy-expansion}.
\end{proof}

We then show that the limit point of the peak position of least energy solutions is a global maximizer of the boundary Robin function \(R\). The dual comparison below uses only the leading concentration
asymptotics. We use the finer expansion in Proposition~\ref{least:energy}
later to compare the energies of solutions concentrating at different
critical points.

\begin{proof}[{\bf{Proof of Theorem~\ref{ThLeastEnergy}}}]
Let $u_p$ be a least energy solution. Its variational
characterization \cite{takahash} and the equation give
\begin{equation}\label{least:trace-quotient}
 \frac{\|v\|_{L^{p+1}(\partial\Omega)}}{\|v\|_{H^1(\Omega)}}
 \leq \frac{\|u_p\|_{L^{p+1}(\partial\Omega)}}{\|u_p\|_{H^1(\Omega)}}
 \quad(0\ne v\in H^1(\Omega)),\qquad
 \|u_p\|_{H^1(\Omega)}^2=\int_{\partial\Omega}u_p^{p+1}\,d\sigma .
\end{equation}
For $g\in L^{(p+1)/p}(\partial\Omega)$, take
$v(x)=\int_{\partial\Omega}G(y,x)g(y)\,d\sigma_y$. Then
\begin{align*}
 \iint_{(\partial\Omega)^2}G(y,x)g(y)g(x)\,d\sigma_y\,d\sigma_x
 &=\|v\|_{H^1(\Omega)}^2=\int_{\partial\Omega}gv\,d\sigma\\
 &\leq \|g\|_{L^{(p+1)/p}(\partial\Omega)}
 \frac{\|u_p\|_{L^{p+1}(\partial\Omega)}}{\|u_p\|_{H^1(\Omega)}}
 \|v\|_{H^1(\Omega)} .
\end{align*}
Equality holds when $g=u_p^p$ and $v=u_p$. In particular, if
\[
 \|g\|_{L^{(p+1)/p}(\partial\Omega)}
 \leq \|u_p^p\|_{L^{(p+1)/p}(\partial\Omega)},
\]
then
\begin{equation}\label{least:dual-bound}
 0\leq \iint_{(\partial\Omega)^2}
 G(y,x)g(y)g(x)\,d\sigma_y\,d\sigma_x
 \leq \|u_p\|_{H^1(\Omega)}^2.
\end{equation}

Fix an arbitrary sequence $p_n\to\infty$ and choose
$x_{p_n,1}\in\partial\Omega$ such that
$u_{p_n}(x_{p_n,1})=\max_{\overline\Omega}u_{p_n}$.
Pass to a subsequence as in Theorem~\ref{TA1}.
By \cite{takahash}, Theorem~\ref{TA1} and Theorem~1.1 of
\cite{demf}, we have
\begin{equation}\label{least:one-peak}
 \begin{gathered}
 2\pi e=\lim_{p\to\infty}p\|u_p\|_{H^1(\Omega)}^2=2k\pi e,\qquad k=1,
 \qquad x_{p,1}\to a\in\partial\Omega,\\
 p u_p^p\,d\sigma\rightharpoonup 2\pi\sqrt e\,\delta_a,\qquad
 \sup_{\partial\Omega\setminus I_d(a)}u_p=O_d(p^{-1})
 \quad \text{for } d>0  \text{ fixed and small}.
 \end{gathered}
\end{equation}
Fix $b\in\partial\Omega$, $b\ne a$, and arclength charts
$\gamma_1(0)=a$, $\gamma_2(0)=b$ on $[-d,d]$, with $d>0$
sufficiently small for \eqref{geom:green-split} in both charts. Put
\begin{equation}\label{least:transferred-source}
 g_p(x)=
 \begin{cases}
 u_p(\gamma_1(t))^p,&x=\gamma_2(t),\ |t|<d,\\
 0,&x\notin I_d(b).
 \end{cases}
\end{equation}
Arclength parametrization gives
\[
 \int_{\partial\Omega}|g_p|^{(p+1)/p}\,d\sigma
 =\int_{I_d(a)}u_p^{p+1}\,d\sigma
 \leq\int_{\partial\Omega}u_p^{p+1}\,d\sigma .
\]
By \eqref{least:dual-bound}, \eqref{least:one-peak} and the Green representation of $u_p$, it follows
\begin{equation}\label{least:kernel-bound}
\begin{aligned}
 &\iint_{(\partial\Omega)^2}G(y,x)g_p(y)g_p(x)\,d\sigma_y\,d\sigma_x
 -\iint_{I_d(a)^2}G(y,x)u_p(y)^pu_p(x)^p\,d\sigma_y\,d\sigma_x\\
 &\quad\leq \|u_p\|_{H^1(\Omega)}^2
 -\iint_{I_d(a)^2}G(y,x)u_p(y)^pu_p(x)^p\,d\sigma_y\,d\sigma_x\\
 &\quad=2\int_{\partial\Omega\setminus I_d(a)}u_p^{p+1}\,d\sigma
 -\iint_{(\partial\Omega\setminus I_d(a))^2}
     G(y,x)u_p(y)^pu_p(x)^p\,d\sigma_y\,d\sigma_x\\
 &\quad\leq 2|\partial\Omega|(C_d/p)^{p+1}=o(p^{-2}).
\end{aligned}
\end{equation}
For $|s|,|t|\leq d$, $s\ne t$, it follows from \eqref{geom:green-split} and
\eqref{geom:robin} that
\[
 \begin{aligned}
 &G(\gamma_2(t),\gamma_2(s))-G(\gamma_1(t),\gamma_1(s))
 =\mathscr H_2(t,s)-\mathscr H_1(t,s),\\
 &\mathscr H_2(0,0)-\mathscr H_1(0,0)=R(b)-R(a).
 \end{aligned}
\]
Using \eqref{least:one-peak} twice on $[-d,d]^2$ and
$\mathscr H_2-\mathscr H_1\in C([-d,d]^2)$, we deduce from \eqref{least:transferred-source} and \eqref{least:kernel-bound} that
\begin{align*}
 4\pi^2 e\,[R(b)-R(a)]
 &=\lim_{p\to\infty}p^2\int_{-d}^d\!\int_{-d}^d
 [\mathscr H_2(t,s)-\mathscr H_1(t,s)]
 u_p(\gamma_1(t))^p u_p(\gamma_1(s))^p\,dt\,ds\\
 &=\lim_{p\to\infty}p^2
 \left[\begin{aligned}
 &\iint_{(\partial\Omega)^2}G(y,x)g_p(y)g_p(x)\,d\sigma_y\,d\sigma_x\\
 &\quad-\iint_{I_d(a)^2}G(y,x)u_p(y)^pu_p(x)^p\,d\sigma_y\,d\sigma_x
 \end{aligned}\right]\leq 0 .
\end{align*}
Thus $R(a)=\max_{\partial\Omega} R$. Taking $x_{\infty,1}=a$, we obtain along the chosen subsequence
\[
 x_{p_n,1}\to x_{\infty,1}\in\partial\Omega,\qquad
 R(x_{\infty,1})=\max_{x\in\partial\Omega}R(x).
\]

Assume $\operatorname*{arg\,max}_{\partial\Omega}R=\{a_*\}$ and
$D_\tau^2R(a_*)<0$. Let $u_n$ be least energy solutions at
$p_n\to\infty$. Since $\Delta u_n=u_n>0$, by compactness and the preceding
identity, we have
\[
 \operatorname*{arg\,max}_{\overline\Omega}u_n\subset\partial\Omega,
 \qquad
 \max_{x\in\operatorname*{arg\,max}_{\overline\Omega}u_n}|x-a_*|\to0 .
\]

Let $u_n,v_n$ be least energy solutions at the same exponents $p_n$,
with respective maximum points $x_n,y_n$. The peak convergence proved above gives
\[
 (x_n,y_n)\to(a_*,a_*).
\]
Since $\Psi_1=R$ and $D_\tau^2R(a_*)<0$, Theorem~\ref{ThLocalUnique}
implies $u_n=v_n$ for all sufficiently large $n$. For $\xi\in H^1(\Omega)$,
consider the linearized problem
\[
 \begin{cases}
 (-\Delta+1)\xi=0 & \text{in }\Omega,\\
 \partial_\nu\xi=p_nu_n^{p_n-1}\xi & \text{on }\partial\Omega.
 \end{cases}
\]
By Theorem~\ref{Th221}, its only solution is $\xi\equiv0$ for all sufficiently large $n$.

Finally, suppose that $R$ is a Morse function with pairwise distinct critical values.
Then
\[
 \operatorname*{arg\,max}_{\partial\Omega}R=\{a_*\},\qquad
 D_\tau R(a_*)=0,\qquad D_\tau^2R(a_*)<0 .
\]
For a direct energy proof of uniqueness, suppose $u_n\ne v_n$ are
least energy solutions at the same $p_n\to\infty$. Pass to a common
subsequence with peak limits $a,b$. By the energy identity in \eqref{least:trace-quotient} and
\eqref{least:energy-expansion} with $k=1$, we obtain
\begin{align*}
 0&=E_{p_n}(u_n)-E_{p_n}(v_n)
   =\frac{p_n-1}{2(p_n+1)}
     \bigl(\|u_n\|_{H^1(\Omega)}^2-\|v_n\|_{H^1(\Omega)}^2\bigr),\\
 0&=\lim_{n\to\infty}p_n^2
     \bigl(\|u_n\|_{H^1(\Omega)}^2-\|v_n\|_{H^1(\Omega)}^2\bigr)
   =-4\pi^2e\,[R(a)-R(b)] .
\end{align*}
Theorem~\ref{TA1} shows $D_\tau R(a)=D_\tau R(b)=0$, and the preceding energy comparison gives $R(a)=R(b)$.
The critical values are pairwise distinct, so $a=b$.
Since $D_\tau^2R(a)\ne0$, it follows from Theorem~\ref{ThLocalUnique} that
$u_n=v_n$ for large $n$ on this subsequence, a contradiction.
\end{proof}

\subsection{Uniqueness of the least energy solution on the eccentric annulus}$\,$ \vskip 0.2cm

\begin{proof}[{\bf{Proof of Corollary~\ref{cor:annulus-uniqueness}}}]
Fix \(s,h\) as in Example~\ref{intro:example-domain1}. By~\eqref{eq:only},
\[
 \operatorname*{arg\,max}_{\partial \Omega_{h,s}} R_{\Omega_{h,s}}=\{-h e_1\},
 \qquad D_\tau^2 R_{\Omega_{h,s}} (-h e_1)<0.
\]
It follows from Theorem~\ref{ThLeastEnergy} that the least
energy solution \(u_p\) is unique and non-degenerate for
all \(p\ge p_0(h,s)\). Let \(x_p\) be any maximum point
of \(u_p\), we can know that every limit point of
\(x_p\) as \(p\to\infty\) is a global maximizer of \(R_\Omega\).
Since \(-h e_1\) is the unique such point, we conclude
that \(x_p\to(-h,0)\) as \(p\to\infty\).
\end{proof}

\subsection{Four low energy solutions on an ellipse}$\,$ \vskip 0.2cm

\begin{proof}[{\bf{Proof of Theorem~\ref{ThFourSolutions}}}]
Let \(E,\Omega_h,P_h,Q_h\) be as in the statement. By the
calculation in Appendix~\ref{AAA}, in particular
\eqref{geom:ellipse-critical}, for all sufficiently small \(h>0\)
the only critical points of \(R_{\Omega_h}\) are
\(\pm P_h,\pm Q_h\). They are non-degenerate, and
\begin{equation}\label{least:ellipse-values}
 R_{\Omega_h}(P_h)=R_{\Omega_h}(-P_h)
 >R_{\Omega_h}(Q_h)=R_{\Omega_h}(-Q_h).
\end{equation}
Fix such an \(h\). Write
\[
 \iota_1(x_1,x_2)=(x_1,-x_2),\qquad
 \iota_2(x_1,x_2)=(-x_1,x_2).
\]
Choose either \((\iota,a)=(\iota_1,P_h)\) or
\((\iota,a)=(\iota_2,Q_h)\). In both cases,
\[
 \iota(\Omega_h)=\Omega_h,\qquad
 \{x\in\partial\Omega_h:\iota(x)=x\}=\{a,-a\}.
\]
By compactness of the trace into $L^{p+1}(\partial\Omega_h)$, take
$v_p=|v_p|=v_p\circ\iota$ with
\begin{equation}\label{least:symmetric-minimum}
 \int_{\partial\Omega_h}v_p^{p+1}\,d\sigma=1,\qquad
 \|v_p\|_{H^1(\Omega_h)}^2
 =\min_{\substack{v\in H^1(\Omega_h),\,v=v\circ\iota\\
                  \|v\|_{L^{p+1}(\partial\Omega_h)}=1}}
                  \|v\|_{H^1(\Omega_h)}^2 .
\end{equation}
For any $\phi\in H^1(\Omega_h)$, invariance and the Euler equation give
\[
 \begin{aligned}
 \int_{\Omega_h}(\nabla v_p\cdot\nabla\phi+v_p\phi)\,dx
 &=\int_{\Omega_h}\left(\nabla v_p\cdot\nabla
       \frac{\phi+\phi\circ\iota}{2}
              +v_p\frac{\phi+\phi\circ\iota}{2}\right)\,dx\\
 &=\|v_p\|_{H^1(\Omega_h)}^2
     \int_{\partial\Omega_h}v_p^p\frac{\phi+\phi\circ\iota}{2}\,d\sigma
 =\|v_p\|_{H^1(\Omega_h)}^2\int_{\partial\Omega_h}v_p^p\phi\,d\sigma .
 \end{aligned}
\]
Thus $u_p=\|v_p\|_{H^1(\Omega_h)}^{2/(p-1)}v_p$ solves \eqref{Cmain},
with $u_p>0$ by the strong maximum principle.

For fixed sufficiently small $\rho>0$, use the $\iota$-invariant test function
\[
 \varphi_p(x)=\min\left\{\frac{p+1}{2},
                    \left(\log\frac{\rho}{|x-a|}\right)_+\right\}.
\]
By smoothness of $\partial\Omega_h$, as $r\downarrow0$, it follows
\[
 \mathcal H^1(\Omega_h\cap\partial B_r(a))=\pi r+O(r^2),\qquad
 \mathcal H^1(\partial\Omega_h\cap B_r(a))=2r+O(r^2).
\]
Consequently,
\begin{equation}\label{least:test-gradient}
 \int_{\Omega_h}|\nabla\varphi_p|^2\,dx
 =\int_{\rho e^{-(p+1)/2}}^\rho\frac{\pi r+O(r^2)}{r^2}\,dr
   =\frac{\pi(p+1)}2+O(1),
\end{equation}
\begin{equation}\label{least:test-L2}
 \int_{\Omega_h}\varphi_p^2\,dx
 \le 2\pi\int_0^\rho r\log^2(\rho/r)\,dr=O(1),
\end{equation}
\begin{equation}\label{least:test-trace}
 \int_{\partial\Omega_h}\varphi_p^{p+1}\,d\sigma
 \ge \rho e^{-(p+1)/2}\left(\frac{p+1}{2}\right)^{p+1}
 \qquad \text{for } p \text{ sufficiently large}.
\end{equation}
Using \eqref{least:test-gradient}, \eqref{least:test-L2} and \eqref{least:test-trace} to bound the minimum in \eqref{least:symmetric-minimum}, we obtain
\begin{equation}\label{least:symmetric-energy}
 \begin{aligned}
 \limsup_{p\to\infty}p\|v_p\|_{H^1(\Omega_h)}^2
 &\le\limsup_{p\to\infty}
 \frac{p\|\varphi_p\|_{H^1(\Omega_h)}^2}
      {\|\varphi_p\|_{L^{p+1}(\partial\Omega_h)}^2}\le 2\pi e,\\
 p\|u_p\|_{H^1(\Omega_h)}^2
 &=p^{-2/(p-1)}
   \bigl(p\|v_p\|_{H^1(\Omega_h)}^2\bigr)^{(p+1)/(p-1)}
 \le 2\pi e+o(1).
 \end{aligned}
\end{equation}
Given any sequence of exponents tending to infinity, the preceding
bound allows us to pass to a subsequence along which the rescaled
energy converges. Theorem~\ref{TA1} and reflection symmetry then
give, on a further subsequence,
\[
 2k\pi e=\lim_{p\to\infty}p\|u_p\|_{H^1(\Omega_h)}^2
 \le 2\pi e,\qquad k=1,\qquad
 \{x_{\infty,1}\}=\{\iota(x_{\infty,1})\}
 \quad\Longrightarrow\quad x_{\infty,1}\in\{a,-a\}.
\]
Since \(-\Omega_h=\Omega_h\), we may replace \(u_p(x)\) by
\(u_p(-x)\) to arrange that a maximum point \(x_p\) satisfies
\(x_p\cdot a\ge0\). By~\eqref{221.8} and~\eqref{221.10}, every
subsequential limit of these maximum points is a concentration
point. The inequality \(x_p\cdot a\ge0\) excludes \(-a\), so
\(x_p\to a\). Applying this argument to the two choices of
\((\iota,a)\), we obtain families \(u_p^{(1)},u_p^{(2)}\) with
\begin{equation}\label{least:two-limits}
 x_p^{(1)}\longrightarrow P_h,\qquad
 x_p^{(2)}\longrightarrow Q_h .
\end{equation}
Their images under central inversion concentrate at \(-P_h\) and
\(-Q_h\), respectively. Since the four limiting points are distinct,
the four solutions
\begin{equation}\label{least:four-families}
 u_p^{(1)}(\cdot),\quad u_p^{(1)}(-\cdot),\quad
 u_p^{(2)}(\cdot),\quad u_p^{(2)}(-\cdot)
\end{equation}
are distinct for all sufficiently large \(p\). All four satisfy
\eqref{least:window} by \eqref{least:symmetric-energy}.

Suppose that there were five distinct solutions in this range
for each $p_n$ along a sequence $p_n\to\infty$. Since their
rescaled energies are bounded, we may first pass to a subsequence
along which all five energies converge. Applying Theorem~\ref{TA1}
successively to these five families gives, on a common subsequence,
\[
 2k_j\pi e=\lim_{n\to\infty}p_n\|u_n^{(j)}\|_{H^1(\Omega_h)}^2
 \le 3\pi e,\qquad
 k_j=1,\qquad
 x_{\infty}^{(j)}\in\{\pm P_h,\pm Q_h\},
 \qquad 1\le j\le5 .
\]
Since \(\#\{x_\infty^{(j)}:1\le j\le5\}\le4\), there exist \(i\ne j\) such that
\[
 x_{\infty}^{(i)}=x_{\infty}^{(j)},\qquad
 D_\tau^2R_{\Omega_h}(x_{\infty}^{(i)})\ne0 .
\]
By Theorem~\ref{ThLocalUnique}, $u_n^{(i)}=u_n^{(j)}$ for all
sufficiently large $n$, contradicting the choice of five distinct solutions.
For each of the four families, \(D_\tau^2R_{\Omega_h}(x_{\infty,1})\ne0\).
Theorem~\ref{Th221} gives \(\ker E_p''(u_p)=\{0\}\) for all sufficiently large \(p\).

Finally, by \eqref{least:energy-expansion}, \eqref{least:ellipse-values} and \eqref{least:two-limits}, we have
\begin{equation}\label{least:ellipse-gap}
 \lim_{p\to\infty}p^2
 \bigl(\|u_p^{(2)}\|_{H^1(\Omega_h)}^2
       -\|u_p^{(1)}\|_{H^1(\Omega_h)}^2\bigr)
 =4\pi^2e\bigl(R_{\Omega_h}(P_h)-R_{\Omega_h}(Q_h)\bigr)>0 .
\end{equation}
For any least energy solution $v$ and any solution $u$, it holds
\[
 E_p(u)=\frac{p-1}{2(p+1)}\|u\|_{H^1(\Omega_h)}^2,\qquad
 E_p(u(-\,\cdot))=E_p(u),\qquad
 p\|v\|_{H^1(\Omega_h)}^2\le p\|u_p^{(1)}\|_{H^1(\Omega_h)}^2<3\pi e .
\]
Comparing the four solutions in \eqref{least:four-families} by means of \eqref{least:ellipse-gap}, we conclude that the least energy solutions are precisely
$u_p^{(1)}(\,\cdot\,)$ and $u_p^{(1)}(-\,\cdot\,)$.
\end{proof}

\vskip 0.5cm

\appendix
\renewcommand{\theequation}{A.\arabic{equation}}

\setcounter{equation}{0}

\section{Boundary Green and Robin functions on the three explicit domains}\label{AAA}

\setcounter{equation}{0}

\subsection{Scaling and dependence on the domain}$ \, $ \vskip 0.2cm

For a smooth bounded domain \(D\subset\mathbb R^2\) and \(y\in\partial D\), the mean-zero Neumann kernel satisfies
\begin{equation}\label{geom:mean-zero-kernel}
 \Delta_x N_D(x,y)=\frac1{|D|},\qquad
 \partial_{\nu_x}N_D(x,y)=\delta_y,\qquad
 \int_D N_D(x,y)\,dx=0.
\end{equation}
Green's identity gives \(N_D(x,y)=N_D(y,x)\) for distinct boundary points. Set
\[
 H_{N,D}(x,y)=N_D(x,y)+\frac1\pi\log|x-y|,\qquad R_{N,D}(y)=H_{N,D}(y,y).
\]
On the inner arc of \(D\setminus\overline{B_\rho(y)}\), \(\pi^{-1}\log|x-y|\) has flux
\(-\mathcal H^1(D\cap\partial B_\rho(y))/(\pi\rho)\to-1\) as \(\rho\downarrow0\).
The singular flux therefore cancels \(\delta_y\), and
\begin{equation}\label{geom:regular-data}
\begin{aligned}
 \Delta_x H_{N,D}(x,y)&=\frac1{|D|},\qquad
 \int_D H_{N,D}(x,y)\,dx=\frac1\pi\int_D\log|x-y|\,dx,\\
 \partial_{\nu_x}H_{N,D}(x,y)
 &=\frac{(x-y)\cdot\nu(x)}{\pi|x-y|^2},\qquad x\in\partial D\setminus\{y\}.
\end{aligned}
\end{equation}
For a regular boundary parametrization \(\gamma\), Taylor's formula and
\(\gamma'(t)\cdot\nu(\gamma(t))=0\) give
\[
 \frac{(\gamma(t)-\gamma(u))\cdot\nu(\gamma(t))}{|\gamma(t)-\gamma(u)|^2}
 =-\frac{\displaystyle\int_0^1(1-v)\gamma''(t+v(u-t))\cdot\nu(\gamma(t))\,dv}
 {\left|\displaystyle\int_0^1\gamma'(t+v(u-t))\,dv\right|^2}.
\]
Since the denominator on the right tends to \(|\gamma'(t)|^2>0\), the quotient extends smoothly to \(u=t\).

Let \(\Phi_\eta:\overline{D_*}\to\overline D\) be a smooth family of diffeomorphisms
with \(y=\Phi_\eta(Y)\) for fixed \(Y\in\partial D_*\). Locally in \(\eta\), for \(X\ne Y\) and \(|\alpha|\ge1\),
\[
 \begin{aligned}
 c|X-Y|&\le|\Phi_\eta(X)-\Phi_\eta(Y)|\le C|X-Y|,\\
 |\partial_\eta^\alpha(\Phi_\eta(X)-\Phi_\eta(Y))|&\le C_\alpha|X-Y|
 \end{aligned}
 \quad\Longrightarrow\quad
 \big|\partial_\eta^\alpha\log|\Phi_\eta(X)-\Phi_\eta(Y)|\big|\le C_\alpha.
\]
Thus the logarithm depends smoothly on \(\eta\) in \(L^p(D_*)\), \(2<p<\infty\). We use the Neumann estimate
\begin{equation}\label{geom:neumann-estimate}
 \|v\|_{W^{2,p}(D)}
 \le C\left(\|\Delta v\|_{L^p(D)}
 +\|\partial_\nu v\|_{W^{1-1/p,p}(\partial D)}
 +\left|\int_D v\,dx\right|\right).
\end{equation}
After pullback to \(D_*\), the coefficients and data are smooth in \(\eta\). Applying this estimate to successive difference
quotients shows that \(H_{N,D}(\Phi_\eta(\cdot),\Phi_\eta(Y))\) varies smoothly in \(W^{2,p}(D_*)\).

Rescaling~\eqref{221.3} gives \(h^2\displaystyle\int_D G_{hD}(hy,hx)\,dx
=\displaystyle\int_{\partial D}\partial_{\nu_x}G_{hD}(hy,hx)\,d\sigma(x)=1\).
Since both kernels have flux \(\delta_y\), subtracting the mean and \(N_D(x,y)\), we have
\begin{align*}
 (\Delta_x-h^2)\left(G_{hD}(hy,hx)-\frac1{h^2|D|}-N_D(x,y)\right)&=h^2N_D(x,y),\\
 \partial_{\nu_x}\left(G_{hD}(hy,hx)-\frac1{h^2|D|}-N_D(x,y)\right)&=0,\\
 \int_D\left(G_{hD}(hy,hx)-\frac1{h^2|D|}-N_D(x,y)\right)\,dx&=0.
\end{align*}
For small \(h\), we absorb the \(h^2\) term at each step of the induction on \(|\alpha|\). Thus
\[
 \sum\nolimits_{|\alpha|\le2}\left\|\partial_\eta^\alpha
 \left(G_{hD}(h\Phi_\eta(Y),h\Phi_\eta(\cdot))-\frac1{h^2|D|}
 -N_D(\Phi_\eta(\cdot),\Phi_\eta(Y))\right)\right\|_{W^{2,p}(D_*)}
 \le Ch^2.
\]
Sobolev embedding allows evaluation at fixed \(X\). We vary \(y\) along \(\partial D\) when \(X=Y\) and \(x,y\)
independently off the diagonal. Since \(\log|hx-hy|=\log h+\log|x-y|\), we obtain
\begin{equation}\label{geom:small-domain}
 \begin{aligned}
 R_{hD}(hy)&=\frac1{h^2|D|}+\frac{\log h}{\pi}
     +R_{N,D}(y)+O_{C^2(\partial D)}(h^2),\\
 G_{hD}(hy,hx)&=\frac1{h^2|D|}+N_D(x,y)+O_{C^2(K)}(h^2),
 \quad K\subset \subset \{(x,y)\in(\partial D)^2:x\ne y\}.
 \end{aligned}
\end{equation}

\subsection{The eccentric annulus}$ \, $ \vskip 0.2cm

\begin{proof}[{\bf{Proof of Example~\ref{intro:example-domain1}}}]
Only \(-h e_1\) attains the lower bound
\[
 \operatorname{dist}\bigl(h e(\phi),\partial B_{ha}(-hs e_1)\bigr)
 =h\bigl(\sqrt{1+2s\cos\phi+s^2}-a\bigr)\ge h(1-s-a).
\]
For \(s=0\), separation of variables gives
\begin{equation}\label{annulus:fourier-series}
\begin{aligned}
 N_{D_0}(r e(\theta),e(\phi))&=\frac{r^2-2a^2\log r}{4|D_0|}+c_1
 +\frac1\pi\displaystyle\sum_{n=1}^\infty
 \frac{(r^n+a^{2n}r^{-n})\cos n(\theta-\phi)}{n(1-a^{2n})},\\
 N_{D_0}(r e(\theta),a e(\phi))&=\frac{r^2-2\log r}{4|D_0|}+c_a
 +\frac1\pi\displaystyle\sum_{n=1}^\infty
 \frac{a^n(r^n+r^{-n})\cos n(\theta-\phi)}{n(1-a^{2n})}.
\end{aligned}
\end{equation}
It follows from the zero-mean conditions that
\[
 c_1-c_a=-\frac1{2\pi|D_0|}\int_{D_0}\log|x|\,dx=\frac1{4\pi}+\frac{a^2\log a}{2\pi(1-a^2)}.
\]
The traces at \(r=1\) and \(r=a\), respectively, have identical nonconstant modes.
Since corresponding chords have ratio \(a=1/\sqrt3\), we have
\begin{equation}\label{annulus:unscaled-gap}
 R_{N,D_0}(e(\phi))-R_{N,D_0}(a e(\phi))
 =\frac{1-a^2+2\log a}{4|D_0|}+c_1-c_a-\frac{\log a}{\pi}=\frac1{2\pi}.
\end{equation}
Fix \(e(\phi)\). Since neither \(|D_s|\) nor the singular part varies with \(s\), differentiating \eqref{geom:mean-zero-kernel} gives
\begin{equation}\label{annulus:outer-variation}
 \Delta_x\partial_s N_{D_s}(x,e(\phi))\big|_{s=0}=0\quad(x\in D_0),\qquad
 \partial_{\nu_x}\partial_s N_{D_s}(x,e(\phi))\big|_{s=0}=0\quad(|x|=1).
\end{equation}
At \(r=a\), by the Neumann condition and the equation, we have
\[
 \partial_r N_{D_0}(r e(\theta),e(\phi))\big|_{r=a}=0,\qquad
 \partial_r^2 N_{D_0}(r e(\theta),e(\phi))\big|_{r=a}
 =\frac1{|D_0|}-\frac{\partial_\theta^2 N_{D_0}(a e(\theta),e(\phi))}{a^2}.
\]
Differentiating \(-e(\theta)\cdot\nabla_x N_{D_s}(a e(\theta)-s e_1,e(\phi))=0\) in \(s\)
and using these identities, we obtain
\begin{equation}\label{annulus:inner-variation}
\begin{aligned}
 \partial_{\nu_x}\partial_s N_{D_s}(x,e(\phi))\big|_{s=0,\,x=a e(\theta)}
 &=-e(\theta)\cdot D_x^2 N_{D_0}(a e(\theta),e(\phi))e_1\\
 &=-\frac{\cos\theta}{|D_0|}
 +\frac1{a^2}\partial_\theta\bigl(\cos\theta\,\partial_\theta N_{D_0}(a e(\theta),e(\phi))\bigr).
\end{aligned}
\end{equation}
The normal velocity is \(\cos\theta\), so differentiating the zero-mean condition, one has
\begin{equation}\label{annulus:mean-variation}
 \int_{D_0}\partial_s N_{D_s}(x,e(\phi))\big|_{s=0}\,dx
 =-a\int_0^{2\pi}N_{D_0}(a e(\theta),e(\phi))\cos\theta\,d\theta.
\end{equation}
Green's identity with \eqref{annulus:outer-variation}, \eqref{annulus:inner-variation} and \eqref{annulus:mean-variation} and integration by parts in \(\theta\) then give
\begin{equation}\label{annulus:robin-variation}
\begin{aligned}
 &\partial_s R_{N,D_s}(e(\phi))\big|_{s=0}
 =\frac1{|D_0|}\int_{D_0}\partial_s N_{D_s}(x,e(\phi))\big|_{s=0}\,dx\\
 &\hspace{5em}+\int_{\partial B_a(0)}N_{D_0}(x,e(\phi))
 \partial_{\nu_x}\partial_s N_{D_s}(x,e(\phi))\big|_{s=0}\,d\sigma(x)\\
 &\quad=-\frac{2a}{|D_0|}\int_0^{2\pi}N_{D_0}(a e(\theta),e(\phi))\cos\theta\,d\theta
 -\frac1a\int_0^{2\pi}\bigl|\partial_\theta N_{D_0}(a e(\theta),e(\phi))\bigr|^2\cos\theta\,d\theta.
\end{aligned}
\end{equation}
At \(r=a\), the first Fourier mode in \eqref{annulus:fourier-series} shows
\begin{equation}\label{annulus:first-mode}
 \int_0^{2\pi}N_{D_0}(a e(\theta),e(\phi))\cos\theta\,d\theta=\frac{2a\cos\phi}{1-a^2}.
\end{equation}
By orthogonality, only adjacent modes contribute to the second integral. Thus
\begin{equation}\label{annulus:adjacent-modes}
\begin{aligned}
 &\int_0^{2\pi}\bigl|\partial_\theta N_{D_0}(a e(\theta),e(\phi))\bigr|^2\cos\theta\,d\theta
 =\frac{4a\cos\phi}{\pi}\sum_{n=1}^\infty
 \frac{a^{2n}}{(1-a^{2n})(1-a^{2n+2})}\\
 &\qquad=\frac{4a\cos\phi}{\pi(1-a^2)}\sum_{n=1}^\infty
 \left(\frac1{1-a^{2n}}-\frac1{1-a^{2n+2}}\right)=\frac{4a^3\cos\phi}{\pi(1-a^2)^2}.
\end{aligned}
\end{equation}
Substituting \eqref{annulus:first-mode} and \eqref{annulus:adjacent-modes} into \eqref{annulus:robin-variation}, we find
\[
 \partial_s R_{N,D_s}(e(\phi))\big|_{s=0}
 =-\frac{8a^2}{\pi(1-a^2)^2}\cos\phi=-\frac6\pi\cos\phi.
\]
By Taylor's formula in \(s\) and~\eqref{geom:small-domain}, it follows
\begin{equation}\label{annulus:circle-expansion}
 R_{\Omega_{h,s}}(h e(\phi))=\frac1{h^2|D_s|}+\frac{\log h}{\pi}+R_{N,D_0}(e_1)
 -\frac{6s}{\pi}\cos\phi+O_{C^2}(s^2)+O_{C^2,s}(h^2).
\end{equation}
By \eqref{geom:small-domain}, \eqref{annulus:unscaled-gap} and continuity, for small \(s>0\) and then sufficiently small \(h>0\),
\[
 \min_{\partial B_h(0)}R_{\Omega_{h,s}}
 -\max_{\partial B_{ha}(-hs e_1)}R_{\Omega_{h,s}}=\frac1{2\pi}+O(s)+O_s(h^2)\ge\frac1{4\pi}.
\]
It remains to consider the outer circle. With the \(C^2\) error in~\eqref{annulus:circle-expansion} bounded by \(s/\pi\),
\begin{align*}
 \frac{\pi}{3}\le|\phi-\pi|\le\pi &\ \Longrightarrow\
 R_{\Omega_{h,s}}(-h e_1)-R_{\Omega_{h,s}}(h e(\phi))
 \ge\frac{6s}{\pi}(1+\cos\phi)-\frac{2s}{\pi}\ge\frac{s}{\pi},\\
 |\phi-\pi|\le\frac{\pi}{3} &\ \Longrightarrow\
 \partial_\phi^2 R_{\Omega_{h,s}}(h e(\phi)) \le\frac{6s}{\pi}\cos\phi+\frac{s}{\pi}\le-\frac{2s}{\pi}.
\end{align*}
By reflection symmetry, \(\partial_\phi R_{\Omega_{h,s}}(h e(\phi))\big|_{\phi=\pi}=0\).
Strict concavity then gives
\begin{equation}\label{eq:only}
     \operatorname*{arg\,max}_{\partial\Omega_{h,s}} R_{\Omega_{h,s}}=\{-h e_1\},\qquad
 D_\tau^2 R_{\Omega_{h,s}}(-h e_1)
 =\frac1{h^2}\partial_\phi^2 R_{\Omega_{h,s}}(h e(\phi))\big|_{\phi=\pi}<0 .
\end{equation}
\end{proof}

\subsection{Radial perturbations of the disk} $\,$ \vskip 0.2cm

\begin{proof}[{\bf{Proof of Example~\ref{intro:example-domain}}}]
Reflection across \(\mathbb R e(\vartheta_{k,j})\) preserves the domain,
reverses the tangent at \(a_j\) and permutes the other points. Hence
\[
 D_{\tau_j}\Psi_{k,\Omega_{h,\varepsilon,k}}(a_1,\ldots,a_k)
 =-D_{\tau_j}\Psi_{k,\Omega_{h,\varepsilon,k}}(a_1,\ldots,a_k)=0.
\]
From the boundary parametrization we obtain
\[
 |D_{\varepsilon,k}|=\pi(1+\varepsilon^2/2),\qquad
 \nu(X_\varepsilon(\theta))=e(\theta)+k\varepsilon\sin(k\theta)e'(\theta)+O_{C^5}(\varepsilon^2).
\]
Since \(\Delta_x|x|^2=4\), the equation for the regular part in \eqref{geom:regular-data} implies
\[
 \Delta_x\left(H_{N,D_{\varepsilon,k}}(x,X_\varepsilon(\varphi))
 -\frac{|x|^2}{4|D_{\varepsilon,k}|}\right)=0\qquad(x\in D_{\varepsilon,k}).
\]
Cancelling \((\theta-\varphi)^2\) near the diagonal gives the uniform boundary expansion
\begin{align*}
 &2\pi\left.\partial_{\nu_x}\left(H_{N,D_{\varepsilon,k}}(x,X_\varepsilon(\varphi))
 -\frac{|x|^2}{4|D_{\varepsilon,k}|}\right)\right|_{x=X_\varepsilon(\theta)}\\*
 &\quad=\frac{2(X_\varepsilon(\theta)-X_\varepsilon(\varphi))\cdot\nu(X_\varepsilon(\theta))}
 {|X_\varepsilon(\theta)-X_\varepsilon(\varphi)|^2}
 -\frac{\pi X_\varepsilon(\theta)\cdot\nu(X_\varepsilon(\theta))}{|D_{\varepsilon,k}|}\\*
 &\quad=\varepsilon\left[
 \frac{\cos(k\theta)-\cos(k\varphi)+k\sin(k\theta)\sin(\theta-\varphi)}
 {1-\cos(\theta-\varphi)}-2\cos(k\theta)\right]+O_{C^5}(\varepsilon^2)\\*
 &\quad=\varepsilon\left[(k-2)\cos(k\theta)+2\sum_{m=1}^{k-1}
 m\cos(m\theta+(k-m)\varphi)\right]+O_{C^5}(\varepsilon^2).
\end{align*}
The last step follows by multiplying by \(1-\cos(\theta-\varphi)\) and expanding products.
For \(x=r e(\theta)\),
\[
 \Delta_x(r^m\cos(m\theta+(k-m)\varphi))=0,\qquad
 \left.\partial_r(r^m\cos(m\theta+(k-m)\varphi))\right|_{r=1}
 =m\cos(m\theta+(k-m)\varphi).
\]
The normal derivatives change by \(O(\varepsilon)\). Matching the corresponding modes, it follows
\[
 \left.\partial_{\nu_x}\left[\begin{aligned}
 &H_{N,D_{\varepsilon,k}}(x,X_\varepsilon(\varphi))
 -\frac{|x|^2}{4|D_{\varepsilon,k}|}\\
 &\quad-\frac{\varepsilon(k-2)}{2\pi k}r^k\cos(k\theta)
 -\frac{\varepsilon}{\pi}\sum_{m=1}^{k-1}r^m\cos(m\theta+(k-m)\varphi)
 \end{aligned}\right]\right|_{r=1+\varepsilon\cos(k\theta)}
 =O_{C^5}(\varepsilon^2).
\]
Let \(Z(x,\varphi)\) be the harmonic function in brackets
and \(\overline Z(\varphi)\) its spatial mean.
Notice that the Neumann Schauder estimate holds uniformly for smooth
perturbations of the disk. Then, together with the joint \(C^5\)
bound, it gives
\(\|\partial_\varphi^j(Z-\overline Z)\|_{C^{2,\alpha}
(\overline{D_{\varepsilon,k}})}\le C\varepsilon^2\)
for \(j=0,1,2\) and fixed \(0<\alpha<1\).
Thus, taking the boundary trace and subtracting its value at \(\theta=0\), we obtain
\begin{align*}
 &H_{N,D_{\varepsilon,k}}(X_\varepsilon(\theta),X_\varepsilon(\varphi))
 -H_{N,D_{\varepsilon,k}}(X_\varepsilon(0),X_\varepsilon(\varphi))\\
 &\quad=\frac{|X_\varepsilon(\theta)|^2-|X_\varepsilon(0)|^2}{4|D_{\varepsilon,k}|}
 +\frac{\varepsilon(k-2)}{2\pi k}(\cos(k\theta)-1)\\
 &\qquad+\frac{\varepsilon}{\pi}\sum_{m=1}^{k-1}
 [\cos(m\theta+(k-m)\varphi)-\cos((k-m)\varphi)]+O_{C^2}(\varepsilon^2).
\end{align*}
Adding the formula at \((\varphi,0)\), using symmetry and reindexing \(m\mapsto k-m\), we find
\begin{equation}\label{radial:regular-expansion}
\begin{aligned}
 &H_{N,D_{\varepsilon,k}}(X_\varepsilon(\theta),X_\varepsilon(\varphi))
 -H_{N,D_{\varepsilon,k}}(X_\varepsilon(0),X_\varepsilon(0))\\
 &\quad=\frac{(k-1)\varepsilon}{\pi k}
 [\cos(k\theta)+\cos(k\varphi)-2]
 +\frac{\varepsilon}{\pi}\sum_{m=1}^{k-1}
 [\cos(m\theta+(k-m)\varphi)-1]+O_{C^2}(\varepsilon^2).
\end{aligned}
\end{equation}
Setting \(\varphi=\theta\), it holds
\begin{equation*}
 R_{N,D_{\varepsilon,k}}(X_\varepsilon(\theta))
 -R_{N,D_{\varepsilon,k}}(X_\varepsilon(0))
 =\frac{(k-1)(k+2)}{\pi k}\varepsilon[\cos(k\theta)-1]+O_{C^2}(\varepsilon^2).
\end{equation*}
Near \((\vartheta_{k,1},\ldots,\vartheta_{k,k})\), it follows from \eqref{geom:small-domain} that
\begin{equation}\label{radial:energy}
\begin{aligned}
 \Psi_{k,\Omega_{h,\varepsilon,k}}(hX_\varepsilon(\theta_1),\ldots,hX_\varepsilon(\theta_k))
 &=\frac{k^2}{h^2|D_{\varepsilon,k}|}+\frac{k\log h}{\pi}
 +\sum_{i,j=1}^k H_{N,D_{\varepsilon,k}}(X_\varepsilon(\theta_i),X_\varepsilon(\theta_j))\\
 &\quad-\frac1\pi\sum_{i\ne j}\log|X_\varepsilon(\theta_i)-X_\varepsilon(\theta_j)|+O_{C^2}(h^2).
\end{aligned}
\end{equation}
Rotation by \(2\pi/k\) cycles the points, so the Hessian has equal row sums.
For the eigenvector \((1,\ldots,1)\), set \(\theta_j(\alpha)=\alpha+2\pi(j-1)/k\).
Then \(\theta_j(\pi/k)=\vartheta_{k,j}\) and \(\cos(k\theta_j(\alpha))=\cos(k\alpha)\).
The angles are equally spaced and the radii coincide, so
\begin{equation}\label{radial:orbit}
\begin{gathered}
 \sum_{i=1}^k e(m\theta_i(\alpha))=0
 \quad\Longrightarrow\quad
 \sum_{i,j=1}^k\cos(m\theta_i(\alpha)+(k-m)\theta_j(\alpha))=0
 \quad(1\le m<k),\\
 |X_\varepsilon(\theta_i(\alpha))-X_\varepsilon(\theta_j(\alpha))|
 =2(1+\varepsilon\cos(k\alpha))\left|\sin\frac{\pi(i-j)}k\right|.
\end{gathered}
\end{equation}
Substituting \eqref{radial:regular-expansion} and \eqref{radial:orbit} into \eqref{radial:energy} and differentiating in \(\alpha\), we find
\begin{align*}
 &\frac{d}{d\alpha}\Psi_{k,\Omega_{h,\varepsilon,k}}(hX_\varepsilon(\theta_1(\alpha)),\ldots,hX_\varepsilon(\theta_k(\alpha)))\\*
 &\quad=\frac{k(k-1)}{\pi}\frac{d}{d\alpha}
 [2\varepsilon\cos(k\alpha)-\log(1+\varepsilon\cos(k\alpha))]
 +O_{C^1,k}(\varepsilon^2)+O_{C^1,k,\varepsilon}(h^2)\\*
 &\quad=-\frac{k^2(k-1)}\pi\varepsilon\sin(k\alpha)
 +O_{C^1,k}(\varepsilon^2)+O_{C^1,k,\varepsilon}(h^2).
\end{align*}
Since \(h|X_\varepsilon'(\vartheta_{k,j})|=h(1-\varepsilon)\), the eigenvalue in arc length coordinates is
\begin{align*}
 &\left.\frac1{kh^2(1-\varepsilon)^2}\frac{d^2}{d\alpha^2}
 \Psi_{k,\Omega_{h,\varepsilon,k}}(hX_\varepsilon(\theta_1(\alpha)),\ldots,hX_\varepsilon(\theta_k(\alpha)))
 \right|_{\alpha=\pi/k}\\*
 &\quad=\frac{1}{h^2(1-\varepsilon)^2}
 \left[\frac{k^2(k-1)}{\pi}\varepsilon+O_k(\varepsilon^2)+O_{k,\varepsilon}(h^2)\right].
\end{align*}
Taking first \(\varepsilon>0\) and then \(h>0\) small, we get from \eqref{radial:regular-expansion} and \eqref{radial:energy} uniformly for \(\displaystyle\sum_{j=1}^k\xi_j=0\)
\begin{align*}
 &h^2(1-\varepsilon)^2\,\xi^{\mathsf T}
 D_\tau^2\Psi_{k,\Omega_{h,\varepsilon,k}}(a_1,\ldots,a_k)\xi\\
 &\quad=-\left.\frac2\pi\frac{d^2}{dt^2}
 \sum_{i<j}\log|e(\vartheta_{k,i}+t\xi_i)-e(\vartheta_{k,j}+t\xi_j)|\right|_{t=0}
 +(O_k(\varepsilon)+O_{k,\varepsilon}(h^2))|\xi|^2\\
 &\quad=\frac1{2\pi}\sum_{i<j}\frac{(\xi_i-\xi_j)^2}{\sin^2(\pi(i-j)/k)}
 +(O_k(\varepsilon)+O_{k,\varepsilon}(h^2))|\xi|^2,\\
 &\sum_{i<j}(\xi_i-\xi_j)^2=k|\xi|^2
 \quad\Longrightarrow\quad
 h^2(1-\varepsilon)^2\,\xi^{\mathsf T}D_\tau^2\Psi_{k,\Omega_{h,\varepsilon,k}}(a_1,\ldots,a_k)\xi
 \ge\tfrac{k}{4\pi}|\xi|^2.
\end{align*}
The eigenvalue along \((1,\ldots,1)\) is positive and below \(k/[4\pi h^2(1-\varepsilon)^2]\). Hence
\[
 \lambda_{\min}(D_\tau^2\Psi_{k,\Omega_{h,\varepsilon,k}}(a_1,\ldots,a_k))
 =\frac1{h^2}\left[\frac{k^2(k-1)}\pi\varepsilon+O_k(\varepsilon^2)+O_{k,\varepsilon}(h^2)\right]>0 .\qedhere
\]
\end{proof}

\subsection{The boundary Robin function on an ellipse} $\,$ \vskip 0.2cm

Following the Appendix~F.2 of \cite{GrebenkovWard}, we use elliptic coordinates
\begin{align*}
 &E=\left\{x\in\mathbb R^2:\frac{x_1^2}{121}+\frac{x_2^2}{81}<1\right\},
 \qquad \gamma(\theta)=(11\cos\theta,9\sin\theta),\\
 &X(r,\theta)=\sqrt{40}\,(\cosh r\cos\theta,\sinh r\sin\theta),
 \qquad 0\le r\le\tfrac12\log 10,\\
 &X(\tfrac12\log 10,\theta)=\gamma(\theta),\qquad
 \partial_rX(r,\theta)\big|_{r=\frac12\log 10}
 =(9\cos\theta,11\sin\theta)=|\gamma'(\theta)|\,\nu(\gamma(\theta)).
\end{align*}
Since \(|E|=99\pi\) and \(\partial_r|X(r,\theta)|^2\big|_{r=\frac12\log 10}=198\), we have
\[
 \Delta_x\left(N_E(x,\gamma(\phi))-\frac{|x|^2}{396\pi}\right)=0
 \qquad (x\in E),
\]
\[
 \left.\partial_r\left(N_E(X(r,\theta),\gamma(\phi))
 -\frac{|X(r,\theta)|^2}{396\pi}\right)\right|_{r=\frac12\log 10}
 =\delta_\phi(\theta)-\frac1{2\pi}.
\]
Off the focal segment, \(\partial_r X\cdot\partial_\theta X=0\) and
\(|\partial_r X|^2=|\partial_\theta X|^2=40(\sinh^2r+\sin^2\theta)\).
Thus, for~\(n\ge1\),
\[
 \Delta_x\begin{pmatrix}\cosh(nr)\cos(n\theta)\\[2mm] \sinh(nr)\sin(n\theta)\end{pmatrix}
 =\frac{\partial_r^2+\partial_\theta^2}{40(\sinh^2r+\sin^2\theta)}
 \begin{pmatrix}\cosh(nr)\cos(n\theta)\\[2mm] \sinh(nr)\sin(n\theta)\end{pmatrix}=0.
\]
Both modes are invariant under \((r,\theta)\mapsto(-r,-\theta)\) and thus extend harmonically
across the open segment. Boundedness at the foci makes the singularities removable.
Green's identity then gives
\[
 \int_0^{2\pi}\!\left(N_E(\gamma(\theta),\gamma(\phi))
 -\frac{|\gamma(\theta)|^2}{396\pi}\right)
 \begin{pmatrix}\cos(n\theta)\\[2mm] \sin(n\theta)\end{pmatrix}\,d\theta
 =\frac1n\begin{pmatrix}\dfrac{10^n+1}{10^n-1}\cos(n\phi)\\[6pt]\dfrac{10^n-1}{10^n+1}\sin(n\phi)\end{pmatrix}.
\]
For \(\theta-\phi\notin2\pi\mathbb Z\), by Fourier inversion with
\(|\gamma(\theta)|^2=101+20\cos(2\theta)\), we obtain
\begin{align*}
 &\pi N_E(\gamma(\theta),\gamma(\phi))-\frac12\int_0^{2\pi}N_E(\gamma(u),\gamma(\phi))\,du\\*
 &\quad=\frac5{99}\cos(2\theta)+\sum_{n=1}^\infty
 \frac{(1+10^{-2n})\cos(n(\theta-\phi))
 +2\cdot10^{-n}\cos(n(\theta+\phi))}{n(1-10^{-2n})}.
\end{align*}
By the symmetry of \(N_E\), \(\frac12\displaystyle\int_0^{2\pi}N_E(\gamma(u),\gamma(\phi))\,du-\frac5{99}\cos(2\phi)\)
is constant.
To pass to the diagonal, we isolate the singularity using
\begin{align*}
 &\sum_{n=1}^\infty\frac{\cos(n(\theta-\phi))}{n}
 =-\log\bigl(2|\sin((\theta-\phi)/2)|\bigr),\\
 &\lim_{\phi\to\theta}\frac{|\gamma(\theta)-\gamma(\phi)|}{2|\sin((\theta-\phi)/2)|}
 =|\gamma'(\theta)|=\sqrt{101-20\cos(2\theta)}.
\end{align*}
The remaining series converges in \(C^2\). Letting \(\phi\to\theta\) and
subtracting the value at \(\theta=0\) gives
\begin{align*}
 &\pi[R_{N,E}(\gamma(\theta))-R_{N,E}(\gamma(0))]\\
 &\quad=\frac{10}{99}[\cos(2\theta)-1]+\frac12\log\frac{101-20\cos(2\theta)}{81}
 +\sum_{n=1}^\infty\frac{2\cdot10^{-n}[\cos(2n\theta)-1]}{n(1-10^{-2n})}.
\end{align*}
Absolute convergence allows us to sum first in \(n\), so
\begin{equation*}
 \sum_{n=1}^\infty\frac{10^{-n}\sin(2n\theta)}{1-10^{-2n}}
 =\sum_{m=0}^\infty
 \frac{10^{2m+1}\sin(2\theta)}{10^{4m+2}-2\cdot10^{2m+1}\cos(2\theta)+1}.
\end{equation*}
Differentiating and combining the \(m=0\) and logarithmic terms, it follows
\begin{equation}\label{ellipse:robin-derivative}
\begin{aligned}
 \pi\frac{d}{d\theta}R_{N,E}(\gamma(\theta))
 &=-2\sin(2\theta)\left(\frac{10}{99}+\frac{10}{101-20\cos(2\theta)}+2\displaystyle\sum_{m=1}^\infty
 \frac{10^{2m+1}}{10^{4m+2}-2\cdot10^{2m+1}\cos(2\theta)+1}\right).
\end{aligned}
\end{equation}
The factor in parentheses is at least \(10/99\). Hence
\begin{equation}\label{ellipse:critical-angles}
 \frac{d}{d\theta}R_{N,E}(\gamma(\theta))=0
 \quad\Longleftrightarrow\quad \theta\in\tfrac\pi2\mathbb Z,\qquad
 (-1)^j\pi\frac{d^2}{d\theta^2}R_{N,E}(\gamma(\theta))\Big|_{\theta=j\pi/2}
 \le-\frac{40}{99}\qquad(j\in\mathbb Z).
\end{equation}
For \(\Omega_h=hE\), by \eqref{geom:small-domain} and reflection symmetry, one has
\begin{equation}\label{ellipse:scaled-symmetry}
\begin{aligned}
 \pi R_{\Omega_h}(h\gamma(\theta))
 &=\frac1{99h^2}+\log h+\pi R_{N,E}(\gamma(\theta))+O_{C^2}(h^2),\\
 R_{\Omega_h}(h\gamma(-\theta))
 &=R_{\Omega_h}(h\gamma(\theta))=R_{\Omega_h}(h\gamma(\pi-\theta)).
\end{aligned}
\end{equation}
Thus each \(j\pi/2\) remains critical. For small \(\delta\in(0,\pi/4)\) and then small \(h>0\), \eqref{ellipse:robin-derivative}, \eqref{ellipse:critical-angles} and \eqref{ellipse:scaled-symmetry} give
\[
 |\theta-j\pi/2|\le\delta
 \ \Longrightarrow\ (-1)^j\pi\frac{d^2}{d\theta^2}R_{\Omega_h}(h\gamma(\theta))\le-\frac{20}{99},
\]
\[
 \operatorname{dist}(\theta,\tfrac\pi2\mathbb Z)\ge\delta
 \ \Longrightarrow\ \pi\left|\frac{d}{d\theta}R_{\Omega_h}(h\gamma(\theta))\right|
 \ge\frac{20}{99}\sin(2\delta)-C h^2>0.
\]
This excludes other critical points. In terms of arc length, we have
\[
 D_\tau^2 R_{\Omega_h}(h\gamma(j\pi/2))
 =\frac{1}{h^2(101-20(-1)^j)}\frac{d^2}{d\theta^2}R_{\Omega_h}(h\gamma(\theta))\Big|_{\theta=j\pi/2}.
\]
Hence, by central symmetry, it holds
\begin{equation}\label{geom:ellipse-critical}
 \begin{gathered}
 \{x\in\partial\Omega_h:D_\tau R_{\Omega_h}(x)=0\}
 =\{(\pm11h,0),(0,\pm9h)\},\\
 \operatorname*{arg\,max}_{\partial\Omega_h}R_{\Omega_h}
 =\{(\pm11h,0)\},\qquad D_\tau^2R_{\Omega_h}(\pm11h,0)<0,\\
 \operatorname*{arg\,min}_{\partial\Omega_h}R_{\Omega_h}
 =\{(0,\pm9h)\},\qquad D_\tau^2R_{\Omega_h}(0,\pm9h)>0.
 \end{gathered}
\end{equation}

\vskip 0.5cm

\noindent\textbf{Acknowledgments}

\vskip 0.1cm

Jiaoping Chen was supported by the Southwest University Graduate Research Innovation Project (No. SWUB25030). Shengbing Deng was supported by the National Natural Science Foundation of China (Grant No. 12371121). Peng Luo was supported by National Key R\&D Program (No. 2023YFA1010002), and was partially supported by the National Natural Science Foundation of China (Grant Nos. 12631005,  12422106).

\vskip 0.2cm

\noindent\textbf{Declaration of AI-assisted tools}

\vskip 0.1cm

The main ideas underlying the proofs were developed by the authors. During the preparation of this manuscript, the authors used ChatGPT (OpenAI) for exploratory mathematical discussions and to assist in constructing relevant examples, identifying potential gaps in the arguments, and improving the language of the manuscript. The authors take full responsibility for the mathematical correctness of the results and proofs, as well as for the final content of the manuscript.

\vskip 0.2cm

\noindent\textbf{Data Availability}

\vskip 0.1cm

Data sharing is not applicable to this paper as no new data were created or analyzed in this study.

\vskip 0.2cm

\noindent\textbf{Declarations}	

\vskip 0.1cm

The authors declare that they have no conflict of interest.

%-------------------------------------------------------------------------------------------------------------

\renewcommand\refname{References}
\raggedbottom

\end{document}